\pdfoutput=1
\documentclass[aos,preprint]{imsart}
\PassOptionsToPackage{hypertexnames=false}{hyperref}

\AtBeginDocument{\addtocontents{toc}{\protect\setcounter{tocdepth}{-2}}}

\newcommand{\proofsupplement}{\hyperref[arxiv:proofs]{appendix}}
\newcommand{\arxivappendix}{%
  \clearpage
  \renewcommand{\contentsname}{Contents of the appendix}%
  \setcounter{section}{0}%
  \setcounter{subsection}{0}%
  \setcounter{theorem}{0}%
  \setcounter{equation}{0}%
  \setcounter{figure}{0}%
  \setcounter{table}{0}%
  \ifdefined%
  \clearpage
  \renewcommand{\contentsname}{Contents of the appendix}%
  \setcounter{section}{0}%
  \setcounter{subsection}{0}%
  \setcounter{theorem}{0}%
  \setcounter{equation}{0}%
  \setcounter{figure}{0}%
  \setcounter{table}{0}%
  \ifdefined\arxivappendix\else
\documentclass[aos]{imsart}
\RequirePackage{amsthm,amsmath,amsfonts,amssymb}
\RequirePackage{booktabs,graphicx,longtable}
\RequirePackage[numbers,sort&compress]{natbib}
\RequirePackage[hyphens]{url}
\RequirePackage[hidelinks]{hyperref}
\graphicspath{{figures/}}
\startlocaldefs
\theoremstyle{plain}
\newtheorem{theorem}{Theorem}
\newtheorem{prop}[theorem]{Proposition}
\newtheorem{cor}[theorem]{Corollary}
\newtheorem{lemma}[theorem]{Lemma}
\newcommand{\R}{\mathbb R}
\newcommand{\Prob}{\mathbb P}
\newcommand{\E}{\mathbb E}
\newcommand{\one}{\mathbf 1}
\newcommand{\conv}{\operatorname{conv}}
\newcommand{\rad}{\operatorname{rad}}
\newcommand{\pos}{\mathbb S_{++}}
\newcommand{\diag}{\operatorname{diag}}
\newcommand{\tr}{\operatorname{tr}}
\newcommand{\argmax}{\operatorname*{arg\,max}}
\newcommand{\argmin}{\operatorname*{arg\,min}}
\newcommand{\norm}[1]{\lVert#1\rVert}
\endlocaldefs
\fi

\renewcommand{\thesection}{S\arabic{section}}
\renewcommand{\thetheorem}{S\arabic{theorem}}
\renewcommand{\theequation}{S\arabic{equation}}
\renewcommand{\thefigure}{S\arabic{figure}}
\renewcommand{\thetable}{S\arabic{table}}

\ifdefined\arxivappendix
\section*{Appendix. Proofs and further results}\label{arxiv:proofs}
\addtocontents{toc}{\protect\setcounter{tocdepth}{1}}
\else
\begin{document}
\begin{frontmatter}
\title{Supplement to ``Honest confidence balls with auxiliary data''}
\runtitle{Supplement to honest confidence balls}

\begin{aug}
\author[A,B]{\fnms{Lei}~\snm{You}\corref{cor1}}
\author[B,C]{\fnms{Jinran}~\snm{Yi}}
\author[D]{\fnms{Lele}~\snm{Cao}}
\address[A]{The Maersk Mc-Kinney Moller Institute, University of Southern Denmark}
\address[B]{Technical University of Denmark}
\address[C]{The University of Tokyo}
\address[D]{University College London}
\end{aug}
\runauthor{L. You, J. Yi, and L. Cao}

\begin{abstract}
This supplement gives proofs, finite-sample confidence rules and numerical details for a trusted study combined with possibly biased auxiliary studies. It includes the proof at the point where a reliable label becomes identifiable, and the conditions for transferring the Gaussian results to independent original observations.
\end{abstract}
\end{frontmatter}

\section*{Guide to the proofs}
\fi
Section~\ref{sec:finite} gives a finite-sample criterion for a proposed collection of widths, and Section~\ref{sec:gram} gives the Gaussian reduction used in the proofs. For a single auxiliary study, the sharp profile at each bias length is in Section~\ref{sec:all-bias-profile}. Sections~\ref{sec:multisource} and~\ref{sec:allorbits} treat a guaranteed set of reliable studies and arbitrary configurations of several biases. Section~\ref{sec:labelbias} combines a guaranteed reliable label with a specified bias length. It includes the rational bounds for the example and the proof that the downward jumps persist under covariance perturbations. Sections~\ref{sec:design} and~\ref{sec:raw} give the covariance criterion and the comparison with original observations. For the contact comparison, Proposition~\ref{sup:rawaway}, Lemma~\ref{sup:strongcomparison} and Corollary~\ref{sup:rawat} give the three steps of the proof. Numerical verification and the certificate are supplied in the companion computational supplement, and Section~\ref{sec:simulations} reports finite-sample Monte Carlo experiments.

\setcounter{tocdepth}{1}
\begingroup
\makeatletter
\renewcommand*\l@section{\@dottedtocline{1}{0pt}{2.4em}}
\makeatother
\tableofcontents
\endgroup

\section{Two measurements of equal precision}\label{sec:two-source}
Suppose two studies report independent vectors
\begin{equation}\label{gaussmodel}
 X\sim N_d(\theta,I_d/n),\qquad Y\sim N_d(\theta+b,I_d/n),\qquad
 \norm b\le \rho_n .
\end{equation}
The first study measures the target. The second may have systematic error in any direction. Write \(L=\log(1/\delta)\). A ball \(C\) is honest if
\(\Prob_{\theta,b}(\theta\in C)\ge1-\delta\) for every \(\theta,b\) allowed by \eqref{gaussmodel}. Define \(R_0\) as the infimum of \(r\) for which an honest procedure also satisfies
\[
  \inf_\theta\Prob_{\theta,0}\{\theta\in C,\ \rad(C)\le r\}\ge1-\delta.
\]
We allow external randomization and reporting the whole space. The latter is a convenient convention when a diagnostic rejects. In the Gaussian upper bound it can be replaced by a sufficiently conservative ball about \(X\) using an \(o(\delta)\) share of the error probability.

Let \(L\to\infty\), \(d/L\to\tau\in(0,\infty)\) and \(\rho_n\sqrt{n/L}\to c\in[0,\infty]\). Put
\[
 \begin{aligned}
 J(q)&=\tfrac12\{q-\tau-\tau\log(q/\tau)\},
 &K_c(q)&=\inf_{0\le B\le c^2}J_B(q),\\
 J_B(q)&=\sup_{h<1/2}\{hq+\tfrac{\tau}{2}\log(1-2h)-Bh/(1-2h)\}.
 \end{aligned}
\]
Here \(q>0\), \(J_0=J\), and \(\tau\) is held fixed. Write \(q_-<\tau<q_+\) for the two roots of \(J(q)=1\). For \(S=\left(\begin{smallmatrix}x&z\\z&y\end{smallmatrix}\right)\succ0\) set
\begin{align}
 t&=x+y-2z,& g(S)&=(xy-z^2)/t, \label{tg}\\
 I_c(S)&=\tfrac{x-\tau}{2}-
        \tfrac{\tau}{2}\log\{(x-z^2/y)/\tau\}+K_c(y). \label{rate}
\end{align}
These three entries represent the squared lengths and inner product of the two scaled errors. The experimenter observes \(t=n\norm{Y-X}^2/L\).

\begin{theorem}\label{th:gauss}
In \eqref{gaussmodel} the sharp squared radius is
\begin{equation}\label{front}
 \lim \frac{n R_0^2}{L}=
 G_\tau(c):=
 \max_{\substack{S\succ0,\ I_c(S)\le1\\2q_-\le t\le2q_+}} g(S).
\end{equation}
The maximum is attained. A deterministic procedure attains the limit. On accepting the diagnostic interval it uses one fixed linear combination of \(X,Y\), chosen from the model and confidence level. The lower bound applies to all centers and data-dependent radii.
\end{theorem}

\begin{cor}\label{cor:gains}
For every \(0<\tau<\infty\),
\[
 G_\tau(0)=q_+/2,\qquad
 q_+/2<G_\tau(c)\le G_\tau(\infty)<q_+\quad (0<c\le\infty).
\]
The curve is nondecreasing. Write \(\mathcal M_\infty\) for the maximizers in \eqref{front} at \(c=\infty\). Then \(G_\tau(c)=G_\tau(\infty)\) exactly when \(c\ge c_*(\tau)\), where
\[
 c_*(\tau)=\min_{S\in\mathcal M_\infty}\sqrt{(y-\tau)_+},\qquad
 0<c_*(\tau)\le \sqrt{(1+\sqrt2)^2q_+-\tau}.
\]
\end{cor}

\begin{figure}[htbp]
\centering
\includegraphics[width=\linewidth]{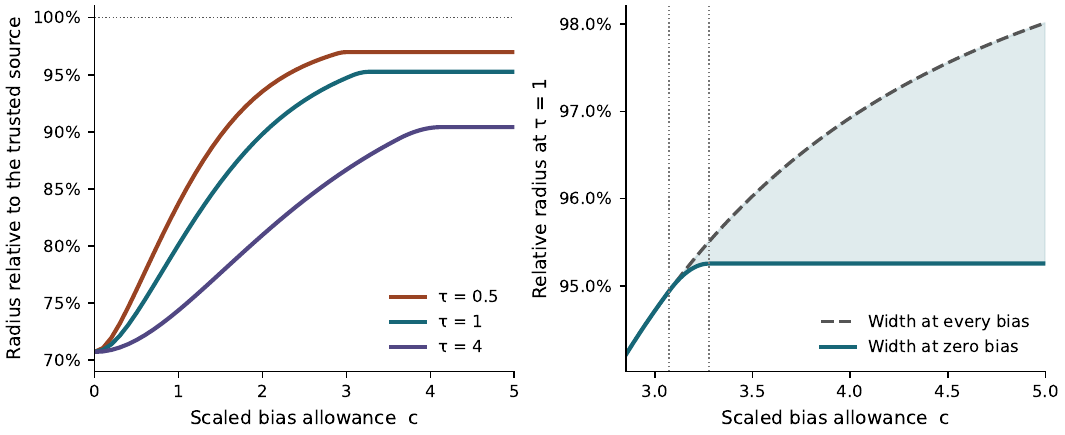}
\caption{Left, the optimal radius at zero bias as the allowance for possible bias increases. Right, the same radius and the band-wide requirement for \(\tau=1\). The dotted lines in the right panel mark \(c_{\mathrm a}\) and \(c_*\), respectively. Both panels divide by the radius from \(X\) alone.}\label{fig:curves}
\end{figure}

The zero-bias and band-wide questions have different answers even within this simple experiment. At \(\tau=1\) their optimal radii coincide until the scaled bias allowance reaches about \(3.072\). The zero-bias radius then continues to increase, stays strictly below the band-wide radius, and reaches its final value at about \(3.277\). Theorem~\ref{th:threshold} determines both thresholds at every \(\tau\). Figure~\ref{fig:curves} shows the change across confidence requirements.

Using \(X\) alone has squared constant \(q_+\). Knowing \(b=0\) gives \(q_+/2\) by averaging. At \(\tau=1\), unrestricted bias gives a radius about \(95.26\%\) of the radius from \(X\) alone. The extra source helps at the nominal model even though the coverage requirement allows its mean to be anywhere. Section~\ref{sec:application} proves the theorem and corollary.

Two earlier results address the same practical concern for scalar parameters. Chen, Li, Zhang and Ye characterize minimax rates for confidence interval length when experimental and observational estimates are combined \cite{chen}. Armstrong and Koles\'ar study inference under local moment misspecification, including efficiency bounds at correct specification; Armstrong, Kline and Sun discuss what this implies for average interval length near zero bias \cite{sensitivity,aks}. Here both the target dimension and the log confidence grow. The criterion is a radius bound achieved on the coverage event. At this scale it is possible to calculate exactly where precision at zero bias first improves on the band-wide precision.

Cai and Low characterize adaptation of expected interval lengths for linear functionals by a between-class modulus, and Armstrong and Koles\'ar derive optimal affine bias--variance choices for scalar regression functionals \cite{cailow,ak}. Juditsky and Nemirovski give near-optimal linear recovery under squared Euclidean risk for Gaussian models with ellitopic parameter sets \cite{jn}. The loss here requires high-probability coverage and puts a separate width constraint on a specified submodel. Baraud constructs finite-sample confidence balls in Gaussian regression \cite{baraud}. Robins and van der Vaart relate adaptive diameters to testing and estimation rates across models \cite{robins}. Diakonikolas, Gao, Kane and Luo study adaptive diameter and computational barriers in the high-dimensional Gaussian Huber contamination model \cite{dgl}. Recentered confidence spheres have also been optimized numerically for expected volume near a specified normal mean \cite{akab}.

\section{States that one ball can cover}\label{sec:finite}
Let \(P_i\), \(i\in\Theta\), be probability laws on a standard Borel observation space dominated by a probability measure \(\nu\). The target in state \(i\) is \(u_i\in\R^d\), \(d\ge1\). Let \(H\subseteq\Theta\) be the submodel on which a small reported radius is required. Fix a trial radius \(r\ge0\). Failure in \(H\) means missing \(u_i\) or exceeding \(r\). Failure outside \(H\) means missing \(u_i\). Let \(e(r)\) be the infimum over randomized balls of the supremum of these failure probabilities.

Take a finite list \(I\) of states with prior probabilities \(\pi_i\). Upon seeing \(y\), assign each state its likelihood weight \(w_i(y)=\pi_i\,dP_i/d\nu(y)\). Mark a group \(F\subseteq I\) whenever
\[
 F\cap H\ne\varnothing,\qquad \rad\{u_i:i\in F\}>r,
\]
where the radius is that of a smallest enclosing Euclidean ball. Any action fails somewhere in a marked group. Let \(h_k(I,r,w)\) be the least total weight of states removed so as to hit every marked group of at most \(k+1\) members. The removed states form an ordinary integral vertex cover of this finite hypergraph. The budget limits the size of each group. The prior can involve arbitrarily many states. Put
\[
 V_k(r)=\sup_{I,\pi}\int h_k(I,r,w(y))\,d\nu(y),
 \qquad s_k(\delta)=\inf\{r\ge0:V_k(r)\le\delta\}.
\]
Write \(k=\infty\) when all groups are used, and \(R_H(\delta)=\inf\{r:e(r)\le\delta\}\). An empty infimum is infinite.

\begin{theorem}\label{th:finite}
For every trial radius, \(e(r)=V_\infty(r)=V_{d+1}(r)\). For every integer \(2\le k\le d+1\), let
\(A_{d,k}=\sqrt{dk/((d+1)(k-1))}\). Then
\begin{align}
 e(A_{d,k}r)&\le V_k(r)\le e(r), \label{test}\\
 s_k(\delta)&\le R_H(\delta)\le A_{d,k}s_k(\delta). \label{radius}
\end{align}
The factor is best possible at each \(d,k\) as a uniform statement over experiments and confidence levels, even with one nominal state and a single observation value.
\end{theorem}
For example, checking groups of at most twelve states gives a factor at most \(\sqrt{11/10}<1.049\) at the original confidence level, regardless of dimension. The optimization over priors and weighted covers still depends on the experiment. Finite states and finite records give a finite linear program.

\begin{proof}
Replace every reported ball of radius at most \(r\) by the concentric ball of radius \(r\), and every wider report by the whole space. This can only improve success. The action space is now \(A=\R^d\cup\{\infty\}\) with its one-point compactification, where \(\infty\) denotes the whole space. For each nominal state the successful centers form a compact ball. For each other state also include \(\infty\). Thus each failure indicator \(\ell_i\) on \(A\) is lower semicontinuous.

We give the minimax argument because the state set may be uncountable. Randomized kernels, modulo \(\nu\)-null sets, form a convex weak-star compact subset of \(L^1(\nu;C(A))^*\). Indeed they correspond to the positive functionals whose value at \(f(y)\one_A\) is \(\int f\,d\nu\) for every \(f\in L^1(\nu)\). These constraints are closed and imply norm one. Conversely evaluation on a countable dense rational vector subspace of \(C(A)\) containing constants gives, by scalar Radon--Nikodym derivatives and positivity, a probability functional on \(C(A)\) for almost every \(y\). Its representing measure gives a measurable kernel. Each risk is lower semicontinuous in this topology by approximating the bounded lower semicontinuous \(\ell_i\) from below with continuous functions on \(A\), weighted by \(dP_i/d\nu\). Finite minimax (or Sion's theorem \cite{sion}) gives the worst finite-prior Bayes risk for any finite list. If all finite minimax risks are at most \(a\), the closed sets of kernels with risk at most \(a\) at each individual state have the finite intersection property. Compactness proves the assertion for the full state class, with attainment at a fixed \(r\).

For a finite prior the successful states of any action contain no marked group. Conversely any surviving list with that property is covered by one admissible action. Use \(\infty\) if it contains no nominal state, and otherwise use an enclosing ball of radius \(r\). A minimum-weight deletion therefore gives exactly the pointwise Bayes loss. A measurable action is obtained by listing the finitely many feasible survivor sets and preselecting one center per set. Integrating gives \(e=V_\infty\).

Consider a finite set of points of radius \(R>0\). Translate its smallest enclosing center to zero. This center belongs to the convex hull of its contact points, since strict separation would give a direction in which moving the center reduces the maximum distance. Some \(j\le d+1\) contacts of norm \(R\) thus have barycenter zero with positive weights. If \(j>k\), remove a contact of least weight \(\lambda\le1/j\). The barycenter of the remaining reweighted contacts has norm \(\lambda R/(1-\lambda)\). Their weighted variance gives a lower bound for their squared radius of at least \(R^2(1-1/(j-1)^2)\). Recompute the enclosing ball of these \(j-1\) retained contacts and repeat with its own contacts. Since these contacts are drawn from the remaining finite list, every deletion reduces its size. The worst product is
\[
 \prod_{l=k}^{d}(1-l^{-2})=\frac{(k-1)(d+1)}{kd}.
\]
Consequently some set of at most \(k\) points has radius at least \(R/A_{d,k}\). With \(k=d+1\) take the original contacts. This is the finite-point circumradius inequality associated with the generalized Jung theorem \cite{henk,cech}.

After deleting a cover of the marked groups of at most \(k+1\) states, suppose a nominal state survives. If the remaining points have radius greater than \(A_{d,k}r\), at most \(k\) of them have radius greater than \(r\). Adjoin that nominal state, if needed, to get an unhit group. This proves \eqref{test} after integration and finite-prior minimax. Taking infima yields \eqref{radius}.

For sharpness let all observations be identical in law. The sole nominal target is zero. The other \(N=d+1\) targets are the unit vertices of a regular simplex centered at zero with mutual inner product \(-1/d\). For \(k\ge2\) the centroid of any \(k\) vertices has squared norm \((N-k)/(dk)\) and their common squared distance from it is \(r_k^2=N(k-1)/(dk)\). This ball also covers zero. Every group containing the nominal state and at most \(k\) vertices fits at \(r_k\), while one such group fails to fit at each \(r<r_k\). A uniform prior on the latter gives \(V_k(r)\ge1/(k+1)\). For \(0<\delta<1/(d+2)\), \(s_k(\delta)=r_k\). To succeed at each of the \(d+2\) states, a procedure must have positive probability of simultaneous success under their common law by the union bound. This requires radius at least one, and one suffices. The resulting ratio is exactly \(A_{d,k}\).

The same factor holds for identifiable smooth distributions with distinct means. Use the nominal law \(P_0=N(0,I_d)\), and \(P_i=(1-\epsilon)P_0+\epsilon N(u_i/\epsilon,I_d)\) for each simplex vertex \(u_i\). For any fixed sample size \(n\), \(P_i^n\ge\alpha P_0^n\) as measures, with \(\alpha=(1-\epsilon)^n\). On the common part, any small marked group costs at least \(\alpha/(k+1)\) under its uniform prior. For \(r<1\) every action fails at one of the \(d+2\) states, so summing risks on the common part forces maximum risk at least \(\alpha/(d+2)\). These inequalities give the same equalities for \(0<\delta<\alpha/(d+2)\).

The limiting dimension-free factor \(\sqrt{k/(k-1)}\) is sharp even if \(0<\delta<1/2\) is held fixed and \(k\) is fixed. Choose \(\alpha\) so \(\delta/\alpha<1/2\). Under \(P_0^n\) each state succeeds with probability at least \(1-\delta/\alpha\). For each vertex, the event of joint success there and at the nominal state has probability at least \(1-2\delta/\alpha\) under this same law. Some nominally successful small report therefore contains at least \(N(1-2\delta/\alpha)\) vertices. The formula for the radius of a simplex face shows \(R_H(\delta)\to1\) as \(d\to\infty\), while \(s_k(\delta)\le r_k\).
\end{proof}
For finite experiments one can also construct the rule in \eqref{test} by listing all survivor sets containing no small marked group. For each record choose a probability vector on these lists. Minimize the maximum statewise probability of deletion by linear programming. Use a preselected enclosing ball at the enlarged radius whenever a nominal state survives. The classical geometric witness bound and statistical minimax duality have separate roles in the result. In particular, replacing weighted deletion by the hardest single small group would discard information about simultaneous errors.

\subsection{Joint attainment of a radius profile}\label{sec:feasibleprofile}
Consider the same dominated experiment, now with a desired radius \(r_i\in[0,\infty]\) specified at each state \(i\). A successful report at \(i\) must cover its target \(u_i\) and have radius at most \(r_i\). Assigning \(r_i=\infty\) imposes ordinary coverage at that state. This formulation permits unequal bounds at overlapping submodels by using the smallest prescribed bound at each state. Write \(e(\boldsymbol r)\) for the least achievable worst failure probability.

\begin{prop}\label{pr:profilefeasible}
For a finite list \(I\) and prior \(\pi\), write \(w_i=\pi_i\,dP_i/d\nu\). Then
\[
 e(\boldsymbol r)=
 \sup_{I,\pi}\int
 \left[\sum_{i\in I}w_i-
 \max_{\substack{J\subseteq I\\
 \rad\{u_j:j\in J\}\le\min_{j\in J}r_j}}\sum_{j\in J}w_j\right]\,d\nu .
\]
The empty list contributes zero to the maximum. Some single randomized procedure attains worst failure at most \(\delta\) exactly when this expression is at most \(\delta\). It suffices in testing a candidate \(J\) to check its sublists of size at most \(d+2\).
\end{prop}
\begin{proof}
Compactify the action space to \((\R^d\cup\{\infty\})\times[0,\infty]\), respectively the proposed center and radius. An infinite radius reports the whole space and succeeds precisely at states with infinite cap. A center at infinity paired with a finite radius fails everywhere; it can subsequently be replaced by any ordinary ball of that radius. For finite \(r_i\) successful actions form a closed set, since both radius and distance of the center from \(u_i\) are bounded. For infinite \(r_i\) every possible limit of successful actions with diverging radius also succeeds. Each statewise risk is therefore lower semicontinuous in the compact kernel space used in Theorem~\ref{th:finite}. The finite-intersection and finite-prior minimax argument gives equality with the supremum of finite-prior risks, with attainment. For a finite prior the greatest weight coverable at an observation is exactly the displayed maximum. A smallest enclosing ball for the selected surviving list achieves it, and finite enumeration yields a measurable choice. If a nonempty list violates its smallest cap, at most \(d+1\) contact points certify its enclosing radius. Adding a state realizing the smallest cap, if necessary, gives the stated witness size.
\end{proof}

In particular this criterion applies at finite sample size to any number of correlated Gaussian studies with any known positive definite covariance on the stacked observations. The likelihoods in the integral are their ordinary multivariate Gaussian densities. It allows promises on unknown reliable subsets, sparse coordinate biases, and simultaneous caps specified by any collection of bias sizes. In a design without replicated coordinates the formula is variational and may require optimization over many finite priors. The replicated designs in Sections~\ref{sec:multisource}--\ref{sec:gramoracle} admit much smaller calculations.

\subsection{An exact formula with observed diagnostics}
A common structure in measurement error and data fusion allows a further reduction at fixed sample size. Observe \(X=\theta+U\) and a diagnostic \(Z\). For a nuisance value \(i\), the joint law of \((U,Z)\) is specified and independent of the unrestricted translation \(\theta\in\R^d\). There is no rotational assumption. Only the diagnostic laws must be dominated by a probability measure \(\nu\). Write \(f_i=dP_i^Z/d\nu\), and
\[
  p_i(a,z)=\Prob_i\{\norm{U+a}\le r\mid Z=z\}.
\]
Take measurable regular conditional distributions on standard Borel spaces. Let \(e_{\rm loc}(r)\) be the worst failure risk minimized over arbitrary procedures, requiring small width at every translation of a specified nuisance submodel \(H\), and coverage everywhere.

\begin{prop}\label{pr:loc}
With the finite priors of Theorem~\ref{th:finite}, \(w_i(z)=\pi_i f_i(z)\) and \(v(z)=\sum_{i\notin H}w_i(z)\), the exact error is
\begin{equation}\label{loc}
 e_{\rm loc}(r)=\sup_{I,\pi}
 \left\{\pi(H)-\int
    \big[\sup_{a\in\R^d}\sum_{i\in I}w_i(z)p_i(a,z)-v(z)\big]_+
    \,d\nu(z)\right\}.
\end{equation}
For a Gaussian bias experiment with independent errors
\(X=\theta+A h+G\), \(Z=B h+W\), \(G\sim N(0,C)\), \(W\sim N(0,V)\), \(V\succ0\), use \(f_h\) from \(N(Bh,V)\) and \(p_h(a,z)=\Prob(\norm{G+Ah+a}\le r)\). Formula \eqref{loc} holds for any bias set, any pair of known maps \(A,B\), and any positive semidefinite \(C\).
\end{prop}
\begin{proof}
Translation invariance is also used to remove the unrestricted scalar target under squared error by Armstrong, Kline and Sun \cite{aks}. For the present coverage and radius loss, first restrict the rule to choosing an offset \(a\) from \(X\), or the wide action, by a kernel given \(Z\). At the wide action the weighted success is \(v(z)\). At a finite offset it is the weighted sum in \eqref{loc}. The best of these two rewards gives the stated Bayes risk upon integration. For a finite prior the conditional small-ball probability is upper semicontinuous in \(a\) by reverse Fatou and tends to zero at infinity. On the compactified action space the success is upper semicontinuous and jointly measurable in \((z,a)\). A measurable maximizer follows from the measurable selection theorem for Borel sets with compact sections, which also covers atomic error laws.

For this restricted problem the compact-kernel argument of Theorem~\ref{th:finite} applies with observation law \(\nu\). For details on lower semicontinuity when the conditional error law depends on \(z\), at fixed \(U=u\) the successful offset set is the closed ball about \(-u\) together with the wide action if \(i\notin H\). Approximate its failure indicator from below by the minimum of one and a growing multiple of the distance to this closed set, using a metric on the compactification. Conditional expectation in \(u\) gives bounded measurable \(C(A)\)-valued approximations, continuous in the offset by dominated convergence. Multiply by \(f_i\) and integrate to get lower semicontinuous risk. Finite-prior minimax and compactness give the full restricted value with attainment.

Conversely, given any original rule succeeding at all translations with worst risk at most \(b\), fix a finite list of nuisances. Replace its anchor input by an independent \(A_0\) uniform on \([-B,B]^d\), keeping the actual diagnostic and returning the resulting offset from \(X\). The risk difference from the original rule averaged over translations in this cube is bounded by the expected total variation distance between \(A_0\) and \(A_0+U\), conditional on \((U,Z)\). This tends to zero at each nuisance as \(B\to\infty\). Thus every finite-list restricted risk is at most \(b\) in the limit. The preceding compactness argument proves \eqref{loc} for the original problem.
\end{proof}
Here the outer prior only concerns the nuisance. In particular \eqref{loc} gives a finite-confidence answer for anisotropic Gaussian experiments without requiring eigenvalues or bias directions to follow any asymptotic pattern. For example, consider the original sample of \(n\) independent measurements with densities \(\varphi_i(x-\theta)\), where each noise law has mean zero. Take \(X=X_1\) as anchor and \(z_j=X_j-X_1\), \(z_1=0\). With Lebesgue measure on the differences the small-report weight in \eqref{loc} has the explicit factor
\[
  f_i(z)p_i(a,z)=\int_{\norm{u+a}\le r}\prod_{j=1}^n \varphi_i(u+z_j)\,du .
\]
The diagnostic density is the same integral without the ball restriction. A positive reference probability density gives the equivalent dominated formulation. Centered mixtures with unknown weights and arbitrary positive definite component covariances fit this expression at their original sample size. Evaluating the least favorable nuisance prior can still be difficult.

\section{Several measurements of a common translation}\label{sec:gram}
The finite-prior formula still requires optimization over all confusing states. For a fixed number of vector measurements a reduction to matrices is possible. Its assumptions describe observable and unobservable error probabilities that can be calculated before optimizing the confidence procedure.

Use units in which the squared radius has a nonzero finite limit. At each index observe a \(d\times m\) matrix \(Z=\xi\one^\top+U\), with columns \(Z_j=\xi+U_j\), unrestricted \(\xi\in\R^d\), fixed \(m\ge2\), and \(d\ge m\) eventually. Let the law of \(U\) range over a family indexed by \(\gamma\), with a specified nominal subfamily. The family and its nominal subfamily are each closed under simultaneous orthogonal transformations of the columns. Individual laws may have a bias in a fixed direction and need not be rotationally invariant. Define \(R\) as in Section~\ref{sec:two-source} with these families, threshold \(\delta=e^{-L}\), and target \(\xi\). The data contain precisely these columns, or an experiment equivalent to observing them for this decision problem.

Let \(D\) have columns \(e_2-e_1,\ldots,e_m-e_1\) and put
\[
 S=U^\top U,\qquad M=ZD=UD,\qquad H=M^\top M=h(S)=D^\top S D .
\]
Thus \(H\) is the Gram matrix of the measured differences. For any affine weights \(\one^\top w=1\), the center \(Zw\) has squared error \(w^\top S w\). Put \(g_m(S)=(\one^\top S^{-1}\one)^{-1}\), the smallest of these errors if \(S\) were known.

We specify the required tail and local probability conditions. They hold, for example, for the explicit Gaussian and hidden-variance laws in Sections~\ref{sec:application} and~\ref{sec:hidden}. Let \(I\) on symmetric \(m\times m\) matrices and \(J_H\) on symmetric \((m-1)\times(m-1)\) matrices be nonnegative lower semicontinuous functions, infinite outside their respective positive definite cones. Write \(K_a=\{I\le a\}\) and \(T_a=\{J_H\le a\}\). For some \(a_0>1\), \(T_{a_0}\) and \(K_{a_0}\cap h^{-1}(T_{a_0})\) are compact, and there is a feasible pair at level one. Assume the following conditions as \(L\to\infty\).

\begin{enumerate}
\item For every sufficiently small fixed \(\epsilon>0\),
\begin{equation}\label{tails}
 \sup_{\rm nominal}\Prob(H\notin T_{1+\epsilon})
 +\sup_{\rm all}\Prob(H\in T_{1+\epsilon},\ S\notin K_{1+2\epsilon})
 =o(e^{-L}).
\end{equation}
\item At each \(H_0\) with \(J_H(H_0)<1\), a sequence of nominal states gives a Lebesgue density for \(H\) bounded below by \(e^{-(1-\eta)L}\) on a neighborhood of \(H_0\), for some \(\eta>0\), eventually. Both the neighborhood and \(\eta\) are fixed in the index, and the bound is Lebesgue-almost everywhere. At each \(S_0\) with \(I(S_0)<1\) a sequence from the full model gives the analogous joint density bound for \(S\) on a neighborhood of \(S_0\). Constants and states may depend on the point. Lebesgue measure is on the independent matrix entries.
\item Whenever finitely many \(S_i\in K_1\) share \(h(S_i)=H_0\in T_1\), there exist sequences of matrices converging to the \(S_i\), with all \(I<1\), sharing a common diagnostic at each step with \(J_H<1\).
\end{enumerate}

\begin{theorem}\label{th:gram}
Under these conditions the squared minimax radius in the chosen units satisfies
\begin{align}
 \lim R^2
 &=\max_{H\in T_1:\,\mathcal F(H)\ne\varnothing}
     \ \min_{\one^\top w=1}\ \max_{S\in\mathcal F(H)}w^\top S w \label{primalgram}\\
 &=\max_{H\in T_1:\,\mathcal F(H)\ne\varnothing}
       \ \max_{S\in\conv\mathcal F(H)} g_m(S),
 &\mathcal F(H)&=K_1\cap h^{-1}(H). \label{dualgram}
\end{align}
A deterministic center attains the upper limit. Convex combinations in \eqref{dualgram} may use at most \(m\) matrices. They must have the same diagnostic \(H\).
\end{theorem}

\begin{proof}
For any nonempty compact fiber the loss is linear in \(S\) and convex differentiable in affine weights \(w\). Its maximum over the fiber equals its maximum over the convex hull. Compactness inside the positive definite cone gives uniform coercivity in \(w\). Sion's theorem interchanges min and max, and minimizing \(w^\top S w\) gives \(g_m(S)\), attained at \(S^{-1}\one/(\one^\top S^{-1}\one)\). To see the support bound, write \(w=e_1+Dv\). At the minimizing \(v\), zero belongs to the convex hull of the gradients of the active quadratic functions of \(v\). Otherwise strict separation supplies a descent direction, by compactness of the fiber and continuity of the gradients. By Carath\'eodory at most \(m\) active matrices suffice to cancel the gradients in \(\R^{m-1}\). Their convex combination has this same minimizing \(v\) and its minimum equals the common active value. Compactness of the finite-product constraint in \eqref{dualgram} now also gives an outer maximum.

For an upper rule accept \(H\in T_{1+\epsilon}\). Use a minimizing, or arbitrarily near-minimizing, weight for the fiber \(K_{1+2\epsilon}\cap h^{-1}(H)\). Report the worst accepted squared loss bound for these choices. Outside acceptance report the whole space. An empty fiber can use any fixed affine weights with the same reported radius. On the nominal event of acceptance with \(S\in K_{1+2\epsilon}\) the ball succeeds and is small. At every other state noncoverage requires acceptance with \(S\notin K_{1+2\epsilon}\). Equation~\eqref{tails} pays for both errors. For measurability, maxima for fixed \(w\) over the compact graph are upper semicontinuous in \(H\), with empty maximum \(-\infty\). Enumerate rational affine weights and choose the first within a fixed positive tolerance of the infimum, treating empty fibers separately. As \(\epsilon\downarrow0\), compactness, the finite support bound and continuity of \(g_m\) show that the worst accepted value decreases to \eqref{dualgram}. Fixed tolerances followed by a diagonal choice give a procedure at level \(e^{-L}\) for all sufficiently large indices. At earlier indices a whole-space report always covers.

For the converse, fix a squared radius \(r^2\) strictly below \eqref{dualgram}. The finite support reduction, the common-diagnostic approximation in condition 3, and continuity give matrices \(S_1,\ldots,S_s\) and their common \(H_0\) with strict costs, and
\begin{equation}\label{strict}
 \inf_{\one^\top w=1}\max_{1\le i\le s} w^\top S_iw > r^2 .
\end{equation}
Let one sequence of nominal laws and \(s\) sequences of alternative laws be supplied by condition 2. They may change with sample size. Suppose a procedure met all the required risk bounds along a subsequence at radius \(r\).

We first reduce its risks at these laws to those of a translation- and rotation-equivariant randomized rule, allowing an additive \(e^{-2L}\). Represent the original rule by a kernel for the center offset from \(Z_1\) and the radius given the anchor \(Z_1\) and the differences \(M\). In this kernel replace the anchor input by an independent uniform vector \(A\) in a cube \([-B,B]^d\). Add the sampled offset back to the actual anchor. Compare this rule to averaging the original rule over translations uniform on the same cube. Conditional on the errors, the two anchor inputs have laws \(A\) and \(A+U_1\). Their total variation distance is at most \(\min(1,\sqrt d\norm{U_1}/(2B))\). At each index the finite list of radial laws of \(U_1\) is tight and rotations preserve norms. Choose \(B\) large enough for the expected distance to be at most \(e^{-2L}\) on every rotation of this list. Uniformity of the original guarantees in \(\xi\) bounds the averaged risks. The resulting rule is exactly translation equivariant. Average it over Haar orthogonal rotations, rotating its output back each time. This gives both equivariances with risks at most \(e^{-L}+e^{-2L}\) at the selected states. Only these states and their rotations enter this reduction.

For \(H\succ0\) project the sampled offset onto the columns of \(M\), obtaining \(Mv\). The conditional law of \(w=e_1+Dv\) and the reported radius depends only on \(H\), because \(M\)'s with the same Gram matrix are related by a rotation. Denote by \(Q_H(dw,\mathrm{small})\) its subprobability measure for reports of radius at most \(r\). A canonical frame obtained from \(H^{1/2}\) gives a measurable version. Any center for a whole-space report can be fixed at the anchor. Reflection of the orthogonal complement of \(\operatorname{span}(M)\) preserves the kernel given \(M\). Thus the off-span offset and its negative have the same conditional law jointly with \(w\) and radius. For each fixed \(U\), if \(w^\top S w>r^2\), at least one of the two reflected small balls misses the target: the average of their squared center errors is \(w^\top S w\) plus the squared off-span offset. Consequently the conditional noncoverage probability is at least
\[
 \tfrac12\int \one_{\{w^\top S w>r^2\}}Q_{h(S)}(dw,\mathrm{small}).
\]
The reflection here acts on the reporting kernel. It does not impose a symmetry assumption on a particular alternative's error distribution.

Use linear coordinates \((H,B')\) on symmetric matrices extending the surjection \(S\mapsto h(S)\). Take a common open box \(A_0\) about \(H_0\) and boxes \(A_i\) about the remaining coordinates of \(S_i\). Shrink them so the density bounds apply, and so that for each \(w\) at least one \(i\) satisfies \(w^\top S w>r^2\) throughout \(A_0\times A_i\). Indeed, all matrices in sufficiently small boxes have a common positive lower eigenvalue, which handles large \(\norm w\). For the remaining compact weight set use the strict margin in \eqref{strict} and uniform continuity. The coordinate Jacobian is a fixed positive constant.

The nominal density and the width guarantee give
\[
  \int_{A_0}[1-Q_H(\R^m,\mathrm{small})]\,dH=o(1).
\]
Integrate the reflection inequality on each alternative's box using its density lower bound. Sum the noncoverage probabilities. For each \(H,w\), at least one entire \(A_i\) contributes. The sum is at least a constant times
\(e^{-(1-\eta)L}\int_{A_0}Q_H(\R^m,\mathrm{small})\,dH\)
for a common \(\eta>0\). This contradicts the upper bound \(s(e^{-L}+e^{-2L})\) along the subsequence. This proves \eqref{primalgram} for unrestricted procedures.
\end{proof}
If the entire accepted matrix set \(K_a\cap h^{-1}(T_b)\) is convex, one can use one weight over the whole diagnostic acceptance region. Apply the same minimax interchange to this compact convex set before slicing it. Its maximum of \(g_m\) equals the maximum over its individual fibers. In general, taking the convex hull before fixing \(H\) can bring together constraints that the data distinguish.

\section{The radius at every bias magnitude under unrestricted coverage}
\label{sec:all-bias-profile}

Let
\[
 X=\theta+n^{-1/2}g_1,\qquad Y=\theta+b+n^{-1/2}g_2,
 \qquad g_1,g_2\ \text{independent }N_d(0,I_d).
\]
Both \(\theta\) and \(b\) range over \(\mathbb R^d\). A possibly randomized ball must cover
\(\theta\) with probability at least \(1-\delta\) throughout this experiment. For a set
\(H\) of biases and a procedure \(C\), define its joint width by
\[
 W(C,H)=\inf\{w\ge0:\ \inf_{\theta\in\R^d,\,b\in H}
  \mathbb P_{\theta,b}(\theta\in C,\ \operatorname{rad}(C)\le w)\ge1-\delta\}.
\]
Write \(R^{=}(r)\) and \(R^{\le}(r)\) for the infima of this width over honest
procedures when \(H\) is the sphere \(\|b\|=r\) or the ball \(\|b\|\le r\).
In taking either infimum the procedure may know \(r\). Coverage is always required
outside \(H\) as well. The same procedure below attains both profiles at every
radius without knowing \(r\). Write \(L=\log(1/\delta)\).

For \(a>0,k\ge0,w>0\), introduce the radial cost
\[
 \begin{aligned}
 J_{a,k}(w)&=\sup_{h<1/2}\{hw+(a/2)\log(1-2h)-kh/(1-2h)\},\\
 J_a(w)&=J_{a,0}(w)=\tfrac12\{w-a-a\log(w/a)\}.
 \end{aligned}
\]
For \(u>0\) let \(Q_{a,u}(k)\) be the unique upper root of \(J_{a,k}(w)=u\).
To compute it, solve
\begin{equation}\label{ap:root}
 a(v-1-\log v)+k(v-1)^2=2u,\qquad v>1.
 \quad\text{Then}\quad Q_{a,u}(k)=av+kv^2 .
\end{equation}
These identities follow by putting \(v=(1-2h)^{-1}\) at the optimizing tilt.
The derivative in \(k\) of the upper root is \(v\), by implicit differentiation.
Set \(K_a(y)=J_a(y)\) for \(0<y<a\) and \(K_a(y)=0\) for \(y\ge a\).
Indeed, \(K_a(y)=\min_{k\ge0}J_{a,k}(y)\), attained at \((y-a)_+\),
because the derivative in \(k\) of the cost is \((1-v)/2\), where \(y=av+kv^2\).

For a positive definite matrix \(S=\left(\begin{smallmatrix}x&z\\z&y\end{smallmatrix}\right)\)
define
\begin{align}
 t(S)&=x+y-2z,& g(S)&=x-\frac{(x-z)^2}{t(S)}=\frac{\det S}{t(S)},\label{ap:geometry}\\
 I_a(S)&=\frac{x-a}{2}-\frac a2\log\frac{x-z^2/y}{a}+K_a(y),
 &h_a(t)&=\max_{I_a(S)\le1,\ t(S)=t}g(S).\label{ap:fibre}
\end{align}
Use value zero for an empty fiber. With \(q_a=Q_{a,1}(0)\) put
\begin{equation}\label{ap:profile}
 T_a(B)=2Q_{a,1}(B/2),\qquad
 P_a(B)=h_a(T_a(B)),\qquad P_a(\infty)=q_a .
\end{equation}

\begin{theorem}\label{ap:main}
If \(L\to\infty\) and \(d/L\to\tau\in(0,\infty)\), then
\[
 \sup_{r\ge0}\left|\frac{n R^{=}(r)^2}{L}-
           P_\tau(nr^2/L)\right|\longrightarrow0 .
\]
The same statement holds for \(R^{\le}\), and for both joint widths of the
single finite-sample procedure defined below. The profile is continuous and
strictly increasing in the scaled squared bias \(B\). At its endpoints
\[
 q_\tau/2<P_\tau(0)<P_\tau(B)<q_\tau\quad(0<B<\infty),
 \qquad \lim_{B\to\infty}P_\tau(B)=q_\tau .
\]
Thus the squared radius at zero bias includes the cost of allowing all other
biases in the coverage requirement.
\end{theorem}

\paragraph*{A rule with finite-sample coverage}
For \(d\ge2\), put \(a=d/L,\ a'=(d-1)/L,\ h=L/(1+L)\) and
\[
 \begin{aligned}
 u_L&=\frac{L+\log 2+3\log[2(1+L)]}{hL},\qquad v_L=1+\frac{\log2}{L},\\
 \widetilde I(S)&=\frac{x-a'}2-\frac{a'}2\log\frac{x-z^2/y}{a'}+K_a(y).
 \end{aligned}
\]
Observe \(t=n\|Y-X\|^2/L\). In its fiber maximize \(g(S)\) subject to
\(\widetilde I(S)\le u_L\). Call the value \(H_L(t)\) and take a maximizing
matrix \(S^*\). Report the ball with center and squared radius
\begin{equation}\label{ap:rule}
 X+\lambda(Y-X),\qquad (L/n)H_L(t),
 \qquad \lambda=(x^*-z^*)/t .
\end{equation}
For an empty fiber or \(t=0\), set \(H_L(t)=0\) and report the point \(X\).
When \(d=1\) the trusted Gaussian ball can be used. The inputs to
\eqref{ap:rule} are \(n,d,\delta,X,Y\).

For the proof put \(U=\sqrt{n/L}(X-\theta)\) and \(V=\sqrt{n/L}(Y-\theta)\).
Their Gram matrix has entries \(x=\|U\|^2,z=U^\top V,y=\|V\|^2\).
Conditional on \(V\), the variable \(z/\sqrt y\) is \(N(0,1/L)\) and
\(x-z^2/y\) is an independent \(\chi^2_{d-1}/L\). These two laws do not
depend on \(V\). Also \(Ly\) is noncentral chi-square with \(d\) degrees of
freedom and noncentrality \(LB\), where \(B=n\|b\|^2/L\).
Consequently \(L\widetilde I(S)\) is bounded by the sum of three independent costs
\[
 L J_{a'}(x-z^2/y),\qquad Lz^2/(2y),\qquad L J_{a,B}(y).
\]
Each has upper tail at most \(2e^{-s}\) at \(s\ge0\), by optimizing the
Gaussian or chi-square exponential bound on each side of its mean. Its
exponential moment at \(h\) is therefore at most \(2/(1-h)\).
Markov's inequality gives
\begin{equation}\label{ap:pivot}
 \sup_{\theta,b}\mathbb P_{\theta,b}\{\widetilde I(S)>u_L\}\le\delta/2.
\end{equation}

The cost in \eqref{ap:fibre} and its finite-sample counterpart are convex.
Indeed, \(x-z^2/y\) is concave, the negative logarithm is convex and decreasing,
and \(K_a\) is convex. On bounded cost and bounded \(t\), \(x\) is bounded by
its central radial cost, \(y\le(\sqrt x+\sqrt t)^2\), and the cost bounds
\(y\) and \(x-z^2/y\) away from zero. The nonempty fibers are compact.
Their maximizing matrices admit a Borel selection by the measurable maximum
theorem (the graph is closed over compact diagnostic intervals).
At a fixed \(S\), \(g(S)\) is the minimum over \(\lambda\in\mathbb R\) of the affine
loss \(x+2\lambda(z-x)+\lambda^2t\). Its differential in \(S\) is this affine
loss evaluated on the matrix increment at the minimizing coefficient.
The first-order inequality for a maximizer on a convex fiber shows that the
coefficient chosen in \eqref{ap:rule} has loss at most \(H_L(t)\) everywhere
on that fiber. Equation \eqref{ap:pivot} proves coverage.

Increasing \(y\) while holding \(x,z\) fixed increases \(t\), decreases the
cost weakly, and increases \(g=x-(x-z)^2/t\) weakly. Thus both fiber values
are nondecreasing. At every \(r\), put \(B_r=nr^2/L\) and
\(T_L(B_r)=2Q_{a,v_L}(B_r/2)\). For a bias of squared size \(B\le B_r\),
\(Lt/2\) has the noncentral chi-square distribution with noncentrality
\(LB/2\). Its upper exponential bound and the monotonicity of the upper root
give \(\mathbb P_b(t>T_L(B_r))\le\delta/2\).
Together with \eqref{ap:pivot} this proves, simultaneously as a collection
of finite-sample guarantees,
\begin{equation}\label{ap:uniform-finite}
 \inf_{\theta,\,\|b\|\le r}\mathbb P_{\theta,b}
 \{\theta\in C,\ n\operatorname{rad}(C)^2/L\le H_L(T_L(B_r))\}
 \ge1-\delta\qquad\text{for every }r\ge0 .
\end{equation}
There is a single reported ball per record. The bound at the true bias uses
one diagnostic probability and one Gram probability, independently of how
many radii are of interest.

\paragraph*{The converse for arbitrary procedures}
Fix a sequence of target spheres with \(B_r\to B<\infty\) and \(d/L\to\tau>0\).
On bounded positive definite sets the finite-sample costs converge locally
uniformly to \(I_\tau\), and \(T_L(B_r)\to T_\tau(B)\).
The compactness bounds above are uniform on this sequence, so
\(\limsup H_L(T_L(B_r))\le P_\tau(B)\). It remains to rule out smaller widths
on the sphere itself.

For a fixed limiting squared bias \(k\), the Gram matrix has Lebesgue density
at least \(e^{-(I(S,k)+\epsilon)L}\) on a neighborhood of any given positive
definite \(S\), eventually, where
\[
 I(S,k)=J_\tau(x-z^2/y)+z^2/(2y)+J_{\tau,k}(y).
\]
Here the neighborhood can depend on \(\epsilon>0\), and the claim applies to
any sequence of actual squared biases tending to \(k\). To see the radial
part, rotate the mean of \(V\) into the first coordinate and write
\(y=s^2+p\), with \(s\) Gaussian of mean tending to \(\sqrt k\) and variance
\(1/L\), and independent \(p\sim\chi^2_{d-1}/L\). Stirling's formula gives
log density divided by \(L\) tending to \(-J_\tau(p)\) locally uniformly at
positive \(p\). Integrate the density of \((s,y-s^2)\) on a small interval
around \(s=v\sqrt k\), with \(v>0\) solving \(y=\tau v+kv^2\).
Here \(y-s^2=\tau v>0\) and the total cost is \(J_{\tau,k}(y)\), by the
optimizing tilt. The conditional Gaussian decomposition above and the
Jacobian \(1/\sqrt y\) give the asserted Gram bound. The same argument for
\((V-U)/\sqrt2\) gives diagnostic density bounded below on a neighborhood
of \(t\) with exponent arbitrarily close to \(J_{\tau,B/2}(t/2)\).

For any \(w<P_\tau(B)\) there exists a positive definite \(S\) with
\[
 g(S)>w,\quad I_\tau(S)<1,\quad J_{\tau,B/2}(t(S)/2)<1 .
\]
Indeed start with a maximizing matrix at \(T_\tau(B)\) and mix it with a
small proportion of \(\operatorname{diag}(\tau,\tau+B)\), where both costs
are zero. Convexity yields the strict inequalities. Choose the alternative
squared bias \(k=(y-\tau)_+\) so that \(I(S,k)=I_\tau(S)\). The true bias
in this alternative may differ from the target bias. On a product box
\(E\times A\) in the coordinates \((x,z,t)\), \(g>w\) and the joint
alternative density exceeds \(e^{-(1-\eta)L}\) for some \(\eta>0\).
The target-sphere diagnostic density has the same lower bound on the same
interval \(A\), after shrinking the box. The transformation from
\((x,z,y)\) to \((x,z,t)\) has unit Jacobian.

For any randomized rule, take the offset of its center from the first
observation in scaled coordinates, and retain the indicator of a report
of squared radius at most \(w\). Assign an arbitrary offset to a report
of the entire space. Replace the first observation supplied to the offset rule by an
independent uniform point in a cube, and supply the actual difference
\(D=V-U\). Relative to the original risk averaged over translations in that
cube, the change in either risk is at most the expected total variation
distance between a uniform cube point and its translate by \(U\). The cube
may be taken so large, at each index, that this is \(o(e^{-L})\). The
marginal law of \(U\) is common to all biases. Next average over a
simultaneous Haar rotation of the observations, rotating the resulting
offset back. Uniform coverage and the entire target sphere preserve the
risk bounds. The kernel for the offset and small-report indicator now
depends on \(D\) equivariantly. In particular its small-report probability
is a function \(p(t)\).

Reflection through the line spanned by \(D\) preserves this kernel and flips
the perpendicular offset. The squared losses of a reflected pair average
to the squared loss of its projected offset plus the squared length of
the discarded offset. The projected loss, for an offset \(\lambda D\), is
at least \(g(S)\) for every \(\lambda\). Thus on the joint box at least one
member of each reflected pair of small reports misses, with conditional
probability of a miss at least \(p(t)/2\). Under the target sphere the
wide-report probability is at most \(\delta+o(\delta)\), hence the target
density gives \(\int_A(1-p(t))\,dt=o(1)\). Under the alternative the
miss probability is therefore at least
\[
 \tfrac12 |E| e^{-(1-\eta)L}(|A|-o(1))>\delta+o(\delta).
\]
This proves the lower limit for the sphere, hence also for the ball.

\paragraph*{Shape of the profile and large biases}
Write \(q=q_\tau\), \(h=h_\tau\), and consider \(t\ge 2q\).
The matrix \(\operatorname{diag}(\tau,t-\tau)\) has zero cost and gives
\(g_0=\tau(1-\tau/t)\). Adding a small positive multiple of
\((1,1)^\top(1,1)\) preserves \(t\), so \(h(t)>g_0\). In the coordinates
\(g,t,\lambda=(x-z)/t\),
\[
 x=g+t\lambda^2,\quad y=g+t(1-\lambda)^2,\quad
 z=g-t\lambda(1-\lambda).
\]
One can minimize the cost at fixed \(g,t\) with \(\lambda\le1/2\).
If \(x>y\), swapping \(x,y\) decreases cost weakly, since
\(J_\tau-K_\tau\) is nondecreasing. For \(g\ge g_0\) and \(\lambda\le1/2\)
we have \(y\ge g_0+t/4>\tau\). Thus it suffices to minimize
\[
 F(g,t,\lambda)=\tfrac12\{g+t\lambda^2-\tau
              -\tau\log[gt/(\tau y)]\}.
\]
Its unique minimizer on this half-line solves
\begin{equation}\label{ap:weight}
 0<\lambda<1/2,\qquad
 \frac{\lambda y}{1-\lambda}
 =\frac{g\lambda}{1-\lambda}+t\lambda(1-\lambda)=\tau .
\end{equation}
The derivative of \(F\) has the sign of \(\lambda-\tau(1-\lambda)/y\).
It is negative for \(\lambda\le0\), and the middle expression in
\eqref{ap:weight} increases strictly on \([0,1/2]\). At \(g_0\) the
solution is \(\tau/t\). It decreases in \(g\). At \(g>g_0\),
\[
 g-\tau(1-\lambda)=(1-\lambda)^2(\tau/\lambda-t)>0.
\]
After minimization the partial derivatives with respect to \(g,t\) are
\(\{1/(1-\lambda)-\tau/g\}/2>0\) and \((\lambda-\tau/t)/2\).
The upper solution of \(F=1\) is \(g=h(t)\), with \(\lambda\) from
\eqref{ap:weight}. This gives a scalar computation and
\begin{equation}\label{ap:derivative}
 h'(t)=\frac{\tau h(t)}{t\{h(t)+t(1-\lambda)^2\}}>0 .
\end{equation}
The one-sided derivative at \(2q\) suffices here.

For every finite \(t\), \(g\le x\le q\) on the cost set. Equality
\(x=q\) would force \(z=0\), since \(I_\tau\ge J_\tau(x)\) with strict
inequality for \(z\ne0\). Then \(g=x-x^2/t<x\). On the other hand
\(S=\operatorname{diag}(q,t-q)\) is feasible at all sufficiently large
\(t\), giving \(h(t)\ge q-q^2/t\). Thus \(h(t)\to q\).
For the lower inequality at zero bias, take
\(S_0=\tau I_2+(q-\tau)(1,1)^\top(1,1)/2\).
Its cost at actual zero bias is \(J_\tau(q)=1\), its diagnostic is \(2\tau\),
and \(g(S_0)=q/2\). Since \(y=(q+\tau)/2>\tau\), optimizing the bias
strictly reduces the radial cost. Add a sufficiently small positive
multiple of \((1,1)^\top(1,1)\) to increase \(g\) with cost below one.
Monotonicity then gives \(h(2q)>q/2\).

More precisely, if \(y_0\) is the value of \(y\) from \eqref{ap:weight}
at \(t=2q,g=P_\tau(0)\), equation \eqref{ap:derivative} and
\(T_\tau'(0)=q/\tau\) give
\[
 P_\tau(B)=P_\tau(0)+\frac{P_\tau(0)}{2y_0}B+o(B)
 \quad(B\downarrow0).
\]
For \(t\to\infty\), \eqref{ap:weight} gives \(\lambda=O(1/t)\).
Hence \(y=t+O(1)\), \(h=q+O(1/t)\), and
\(h'(t)=\tau q/t^2+O(t^{-3})\).
Equation \eqref{ap:root} gives \(T_\tau(B)=B+O(\sqrt B)\), whence
\[
 P_\tau(B)=q-\frac{\tau q}{B}+O(B^{-3/2})\quad(B\to\infty).
\]
These expansions concern the limiting profile.

For an arbitrary diverging sequence \(B_r\), \eqref{ap:rule} has normalized
squared radius at most \(Q_{a',u_L}(0)\to q\) at every record, since
\(g\le x\) and \(\widetilde I\ge J_{a'}(x)\).
For the converse fix any finite \(B_0\). Add to a \((d-1)\)-dimensional
experiment an independent coordinate with known target zero and known
bias \(\sqrt{(B_r-B_0)L/n}\). Every bias on the smaller sphere of scaled
squared radius \(B_0\) then belongs to the original sphere.
Other biases are covered by unrestricted honesty. Projecting the reported
ball back to the first \(d-1\) coordinates proves the lower bound
\(P_\tau(B_0)\). Send \(B_0\to\infty\). We have proved convergence for every
sequence \(B_r\) converging in \([0,\infty]\). Compactness of this extended
interval and continuity of \(P_\tau\) give the uniform assertions of
Theorem~\ref{ap:main}.

\paragraph*{Dimensions below and above the confidence exponent}
The same observations also give the leading profiles when \(d/L\) has a
boundary limit. For \(d=o(L)\), with \(d\ge1\), both optimal squared widths
are \((2+o(1))L/n\) uniformly in \(r\). The trusted Gaussian ball gives the
upper bound by the central chi-square exponential inequality. For a lower
bound choose any single target bias \(b_0\) on the sphere and subtract it
from \(Y\). At the resulting null choose \(\theta=b=0\). The two alternatives
\(\theta=\pm A e_1/\sqrt n, b=-\theta\) leave the law of \(Y\) unchanged.
On \(|\sqrt n X_1|\le1\) both likelihood ratios relative to the null are at
least \(\exp(-A^2/2-A)\). A ball of radius strictly less than \(A/\sqrt n\)
cannot contain both targets. Under the null it must be small on a subset
of this event of probability bounded away from zero. With
\(A^2=(2-\epsilon)L\) one alternative therefore violates honesty.
Rule \eqref{ap:rule} also attains this bound throughout \(d=o(L)\).
For \(d\ge2\) its normalized squared radius is at most \(Q_{a',u_L}(0)\to2\)
by the central upper-root equation. For \(d=1\) it uses the trusted ball.

For \(L=o(d)\), let \(A=nr^2/d\) and \(p(A)=(1+A)/(2+A)\), with
\(p(\infty)=1\). Then both optimal normalized squared widths
\(nR^2/d\), and both widths of \eqref{ap:rule} in the same normalization,
equal \(p(A)+o(1)\) uniformly over \(r\ge0\).
To see the upper bound along \(A\to A_0<\infty\), take a diagnostic
threshold equal to the exact \(1-\delta/2\) upper quantile at \(B=nr^2/L\)
in \eqref{ap:uniform-finite}. Divided by \(a=d/L\), this threshold tends
to \(2+A_0\). Indeed the noncentral chi-square upper bound for
\(Z\sim\chi^2_d(m)\) is
\(\mathbb P(Z>d+m+2\sqrt{(d+2m)s}+2s)\le e^{-s}\), obtained from its
Gaussian moment generating function. Ordinary concentration around
\(d+m\) gives the other inequality for this quantile. On every feasible
fiber \(x/a\to1\) uniformly by the central radial cost. For bounded
\(t/a\), \(y=O(a)\) and \(z^2/y\le2u_L\), so \(z/a\to0\). Evaluating
\eqref{ap:geometry} at the threshold gives the upper limit
\(1-1/(2+A_0)\). The bound on \(x/a\) alone handles \(A\to\infty\).

For the converse use translation averaging and rotation as in the
common-fiber proof, this time under the target sphere itself. Under its
law \(x/a\to1\), \(y/[a(1+A)]\to1\), and
\(z/\sqrt{xy}\to0\) in probability, by independence and the uniform
direction of the centered Gaussian \(U\). Equation \eqref{ap:geometry}
gives \(g(S)/a\to p(A_0)\) for finite \(A_0\), and \(g(S)/a\to1\) for
\(A\to\infty\) since then \(y/x\to\infty\).
The small-report probability tends to one, so reflection rules out any
width strictly below this limit. Compactification gives uniformity in
\(r\) as before. This leading normalization does not resolve terms
of order \(\sqrt{dL}/n\) at small biases.

\paragraph*{What a pointwise guarantee specifies}
At a preassigned vector \(b_0\), the optimal width equals the optimal
zero-bias width exactly at every sample size, since subtracting \(b_0\) from
\(Y\) gives the equivalence in both directions. The spherical problem
requires joint width uniformly over all directions with the stated norm.
Since \(P_\tau(B)>P_\tau(0)\) for \(B>0\), the individual oracle values
cannot be attained uniformly on such a sphere. The rule
\eqref{ap:rule} supplies valid widths for sparse biases as well. A
smaller class of directions has its own minimax problem, for which the
full orthogonal averaging in the spherical converse requires the
corresponding symmetry.

\section{Several studies with an unknown set of unbiased sources}
\label{sec:multisource}

Study \(0\) measures the target without bias. Among \(K\) additional studies, the identities of the unbiased ones may be unknown. For example, an investigator may know that at least one of two registries is unbiased and want a radius guarantee whenever the first registry is unbiased, regardless of the error in the second. We give the optimal radius for every such guarantee. The studies may have different precisions and correlated errors.

Write \(V=\{0,\ldots,K\}\). For each of the \(d\) coordinates, the vector of study errors has law \(N(0,\Gamma/n)\), independently across coordinates, with known \(\Gamma\succ0\). Study \(i\) has mean \(\theta+b_i\), with \(\theta\in\R^d\) unrestricted. A nonempty finite collection \(\mathcal A\) lists the allowed sets of unbiased studies. Each \(A\in\mathcal A\) contains \(0\). The model is the union of the faces
\[
  \Theta_A=\{(\theta,b): b_i=0\text{ for every }i\in A\}.
\]
Biases outside \(A\) are arbitrary vectors, including zero. To allow every auxiliary configuration take \(\mathcal A=\{\{0\}\}\). To require at least \(s\) unbiased auxiliary studies take all sets consisting of the anchor and \(s\) auxiliaries. The data reveal the study identities and \(\Gamma\). Membership in a face is unknown. An interpretation specifying the exact unbiased set gives the same uniform bounds. At each finite index, perturbing the remaining zero biases to arbitrarily small nonzero values gives convergence of the data laws in total variation, at fixed target. Hence both risk inequalities on an exact set extend to its closed face.

Fix \(J\subseteq V\) containing at least one member of \(\mathcal A\). Let \(R_J\) be the infimum of \(r\) for which a possibly randomized ball covers \(\theta\) with probability at least \(1-\delta\) throughout \(\bigcup_{A\in\mathcal A}\Theta_A\), and both covers \(\theta\) and has radius at most \(r\) with probability at least \(1-\delta\) throughout \(\Theta_J\). The quantifiers include all orientations and magnitudes of the other biases, which may depend on \(n,d,\delta\). We take \(L=\log(1/\delta)\to\infty\), \(d/L\to\tau\in(0,\infty)\), with \(K\) fixed.

An anchor guarantees identifiability even if every auxiliary is biased. If there is no anchor and the only promise on \(m\) studies is that at least \(q\) have the right mean, \(2q\le m\) precludes any finite uniform width for \(\delta<1/2\). Set the means of two disjoint groups of \(q\) studies to \(u\) and \(v\), respectively. The same joint observation law admits both targets. Under this law the two joint successes have intersection probability at least \(1-2\delta>0\), which requires radius at least \(\|u-v\|/2\). The separation is arbitrary.

\subsection{Computing the cost of a possible Gram matrix}

For a positive definite \(k\times k\) covariance \(G\), define
\[
 \mathcal W_G(T)=\tfrac12\{\tr(G^{-1}T)-k\tau
       -\tau\log\det(G^{-1/2}TG^{-1/2}/\tau)\},\qquad T\succ0 .
\]
For a set \(A\) of column indices, put
\begin{equation}\label{eq:ms-profile}
 \mathcal I_{G,A}(S)
 =\min_{0\prec T\preceq S}
 \left\{\mathcal W_G(T)
       +\tfrac12\tr\big[G_{AA}^{-1}(S-T)_{AA}\big]\right\},
 \qquad S\succ0 .
\end{equation}
The trace term is zero for \(A=\varnothing\). The cost is infinite outside the positive definite cone. In dimension zero the unique empty matrix has cost zero. With every mean known to be zero, the minimum is attained at \(T=S\), giving the central Wishart cost \(\mathcal W_G(S)\).

\begin{lemma}\label{lem:ms-profile}
Let \(U\) have \(k\) columns, deterministic mean with columns in \(A\) equal to zero, and independent Gaussian rows of covariance \(G/L\) about that mean. On compact sets of positive definite matrices, \(\mathcal I_{G,A}\) is the exponential cost, at speed \(L\), of observing \(S=U^\top U\) when the remaining column means are unrestricted. More precisely, for a compact set \(C\) the upper exponent of \(\sup_{\Theta_A}\Prob(S\in C)\) is at most \(-\inf_C\mathcal I_{G,A}\). At any \(S_0\succ0\) and any \(a>\mathcal I_{G,A}(S_0)\), there is a sequence of admissible means for which the density of \(S\) is at least \(e^{-aL}\) on a fixed neighborhood of \(S_0\), eventually. The cost is convex and continuous on the positive definite cone. On bounded sets it diverges as the smallest eigenvalue tends to zero.
\end{lemma}

\begin{proof}
Rotate the rows so all mean columns are supported on the first \(k\) coordinates, possible eventually since \(d\ge 2k\). Write \(M\) and \(Y\) for the mean and the observations on those coordinates. The remaining rows give an independent central Wishart matrix \(T\), and \(S=Y^\top Y+T\). The density of \(Y\), up to a factor whose logarithm is \(o(L)\), is
\(\exp[-L\norm{(Y-M)G^{-1/2}}_F^2/2]\).
The central density for \(T\) is proportional to
\(\det(T)^{(d-2k-1)/2}\exp[-L\tr(G^{-1}T)/2]\).
Stirling's formula for its normalizing constant gives \(L^{-1}\log f_T(T)=-\mathcal W_G(T)+o(1)\) uniformly on positive definite compact sets. On a bounded set where \(\lambda_{\min}(T)\downarrow0\), the determinant factor gives an arbitrarily large decay exponent by taking the eigenvalue cutoff small. Here \((d-2k-1)/(2L)\to\tau/2>0\).

The density of \(S\) is the integral over \(Y^\top Y\prec S\) of these two densities at \(Y\) and \(S-Y^\top Y\). This domain in \(Y\) has bounded volume on bounded sets of \(S\). For each \(Y\), minimizing \(\norm{(Y-M)G^{-1/2}}_F^2\) over \(M_A=0\) gives \(\tr(G_{AA}^{-1}Y_A^\top Y_A)\), by minimizing the Gaussian quadratic form row by row with its coordinates in \(A\) fixed. Every positive semidefinite \(S-T\) has the form \(Y^\top Y\). These facts give the stated uniform upper estimate, including means of arbitrarily large norm. For the lower estimate choose such a factor \(Y_0\) at a minimizer \(T_0\succ0\), and a corresponding minimizing \(M\). Integrate over a fixed small open ball about \(Y_0\). For \(S\) close to \(S_0\), \(S-Y^\top Y\) stays positive definite there and the sum of the two costs stays below its value at the minimizer plus the required tolerance. Embedding this \(M\) in the first \(k\) rows gives an admissible sequence.

The minimum exists since \(-\log\det T\) diverges at a bounded singular boundary. Partial minimization of the jointly convex objective proves convexity. Taking \(T=S\) gives finiteness, hence continuity on the open cone. Finally \(T\preceq S\) implies \(\lambda_{\min}(T)\le\lambda_{\min}(S)\). This proves the claimed divergence. The integral bound above gives an arbitrarily large decay exponent on a sufficiently thin singular-boundary region of any bounded set.
\end{proof}

\subsection{Sharp radius on each face}

Let \(\phi_\tau(q)=(q-\tau-\tau\log(q/\tau))/2\), and write \(q_\tau(a)>\tau\) for the upper root of \(\phi_\tau(q)=a\) when \(a>0\). Put \(v_j=\Gamma_{jj}+\Gamma_{00}-2\Gamma_{0j}\). Fix any \(T_*>0\) with
\begin{equation}\label{eq:ms-cut}
 T_*^2>q_\tau(3)\max_{1\le j\le K}v_j .
\end{equation}
For a retained set \(I\) with \(J\subseteq I\subseteq V\), write \(k=|I|\), \(G=\Gamma_{II}\), and let \(D\) have columns \(e_j-e_0\) for \(j\in I\setminus\{0\}\), in coordinates indexed by \(I\). Use
\[
 h_I(S)=D^\top S D,\qquad
 N_{I,J}(H)=\mathcal I_{D^\top GD,\,J\setminus\{0\}}(H),
 \qquad g_I(S)=(\one^\top S^{-1}\one)^{-1}.
\]
The labels of the difference columns are \(I\setminus\{0\}\). With \(U_i=\sqrt{n/L}(X_i-\theta)\), \(S=U_I^\top U_I\) is unobserved, but \(H=h_I(S)\) is the observed Gram matrix of \(\sqrt{n/L}(X_j-X_0)\). The cost \(N_{I,J}\) follows by applying Lemma~\ref{lem:ms-profile} to these differences. For \(H\succ0\), form the union
\[
 \mathcal F_I(H)=
 \bigcup_{\substack{A\in\mathcal A\\ A\subseteq I}}
 \{S\succ0:h_I(S)=H,\ \mathcal I_{G,A}(S)\le1\}.
\]

\begin{theorem}\label{th:ms-front}
For each \(J\) as above, the exact leading squared radius is
\begin{equation}\label{eq:ms-front}
 \lim\frac{n R_J^2}{L}=\mathcal G_J:=
 \max_{J\subseteq I\subseteq V}
 \ \max_{\substack{N_{I,J}(H)\le1,\ H_{jj}\le T_*^2\ \forall j\\
                   \mathcal F_I(H)\ne\varnothing}}
 \ \max_{\bar S\in\conv\mathcal F_I(H)}g_I(\bar S).
\end{equation}
The maximum is attained and is independent of the choice in \eqref{eq:ms-cut}. At each \(H\), at most \(|I|\) matrices are needed in the mixture. One deterministic procedure attains all the face constants simultaneously. The lower bound includes all measurable randomized centers and radii. For \(I=\{0\}\), \(H\) is empty and the contribution is \(\Gamma_{00}q_\tau(1)\).
\end{theorem}

\begin{proof}
For a fixed \(H\), any affine weight \(w\) on \(I\) gives squared error \(w^\top S w\) in the scaled units. The minimax interchange in \eqref{primalgram}--\eqref{dualgram} gives
\[
 \min_{\one^\top w=1}\max_{S\in\mathcal F_I(H)}w^\top S w
   =\max_{\bar S\in\conv\mathcal F_I(H)}g_I(\bar S)
\]
and its support bound. To check compactness, every cost constraint \(\mathcal I_{G,A}(S)\le a\) in this union implies \(\phi_\tau(S_{00}/G_{00})\le a\). Indeed the anchor marginal has that central cost, and the density lower bound of Lemma~\ref{lem:ms-profile} applied at \(S\) gives the inequality by projection to its anchor entry. The Gram triangle inequality gives
\(\sqrt{S_{jj}}\le\sqrt{S_{00}}+\sqrt{H_{jj}}\).
The cost bound now keeps \(\lambda_{\min}(S)\) away from zero by the lemma. These estimates also give compactness for costs slightly above one. The feasible set is nonempty at \(S=\tau G\), \(H=\tau D^\top GD\). Compactness, the finite support bound, and continuity give attainment.

For the upper bound keep the anchor and every \(j\) with \(\sqrt{n/L}\norm{X_j-X_0}\le T_*\), obtaining \(I\). Deleting any unbiased column has probability \(o(e^{-L})\) uniformly, by \eqref{eq:ms-cut} and a central chi-square tail. At the observed Gram \(H\), minimize over weights summing to one the worst squared loss over the union fiber, using joint cost cutoff \(1+2\epsilon\). Use the resulting weighted center and report the square root of that worst loss at the \emph{observed} \(I,H\), in physical units. An empty fiber may return the whole space. The weight may be chosen measurably to arbitrary positive tolerance by enumerating rational weights, as in the proof of Theorem~\ref{th:gram}. This construction uses the list of allowed faces and never receives the particular face on which width is evaluated.

On a full-model face \(\Theta_A\), apart from deleting an unbiased column the true \(S\) belongs to that union unless \(\mathcal I_{\Gamma_{II},A}(S)>1+2\epsilon\) for some retained \(I\supseteq A\). On \(\Theta_J\), outside those same failures, \(I\) contains \(J\) and the observed fiber is nonempty. If \(N_{I,J}(H)\le1+\epsilon\), the reported value is bounded by the maximum in \eqref{eq:ms-front} with the two enlarged cutoffs. For all considered sets the retained \(H_{jj}\le T_*^2\). The anchor norm exceeds any sufficiently large fixed bound with probability \(o(e^{-L})\), uniformly in the biases. The Gram triangle inequality then bounds all entries of \(S\). Lemma~\ref{lem:ms-profile} on these bounded sets, including its singular-boundary estimate, gives \(o(e^{-L})\) for each cost violation, uniformly on its face. Away from the boundary the closure of a strict violation has cost at least its threshold by continuity. The same argument for the difference matrix gives the nominal probability bound. Taking the finite union does not require independence from the rule selecting \(I\). Compactness of the enlarged fibers and the finite support bound give convergence of the worst accepted squared bound from above to \(\mathcal G_J\) as \(\epsilon\downarrow0\). A slow diagonal sequence works for every one of the finitely many faces.

For the lower bound fix \(I\supseteq J\). Full-model procedures also yield procedures based on \(I\) alone for the reduced family \(\bigcup_{A\subseteq I,\,A\in\mathcal A}\Theta_A\) with width required on \(\Theta_J\). Here is the precise risk comparison, needed when errors across studies are correlated. In scaled units independently draw each population mean outside \(I\) uniformly on a cube \([-B,B]^d\). These means are allowed for all the reduced states, even if they depend on \(\theta\) through the resulting biases. The errors inside and outside \(I\) have their original joint law. Conditional on all those errors, each padded observation has a translated uniform law. Replacing it by an independent unshifted uniform vector changes the full joint law in total variation by at most
\[
  \sum_{j\notin I}\E\min\{1,\sqrt d\,\norm{\varepsilon_j}/(2B)\},
\]
where \(\varepsilon_j\) is its scaled Gaussian noise. This follows by the volume of overlap of two cubes and a product coupling given the noises. Choose \(B\) at each index so this is at most \(e^{-2L}\). Uniform coverage and width for the original rule therefore pass to the independently padded rule, with an additive \(e^{-2L}\), for all reduced parameters. The padded rule can be run on the reduced observations.

Now take a value strictly below the right side for this \(I\). Choose finitely many matrices realizing a strict minimax loss margin above that value at one diagnostic. Simultaneously interpolate each \(S_i\) toward \(\tau G\), and \(H\) toward \(\tau D^\top GD\). Convexity of the individual branch costs and the nominal cost makes all the costs strictly below one, preserving the common diagnostic and, for sufficiently little interpolation, the loss margin. Lemma~\ref{lem:ms-profile} supplies one reduced nominal law with density at least \(e^{-(1-\eta)L}\) on a neighborhood of this \(H\) and a reduced alternative for each \(S_i\) with the same density bound there in full Gram coordinates, for a common \(\eta>0\).

The local converse of Theorem~\ref{th:gram} now applies. Its translation averaging and Haar rotation give an equivariant randomized rule at this finite list with a further additive \(e^{-2L}\). At a common observed \(H\), the projected affine weight and the indicator of a small report have one conditional distribution. Reflection of the center offset orthogonal to the difference span yields conditional miss probability at least half the probability of a small report whose projected affine loss exceeds the claimed squared radius. The nominal density forces small reports on a set of positive Lebesgue measure in a common diagnostic box. The strict loss margin and the alternative densities force the sum of their miss probabilities to be at least a constant times \(e^{-(1-\eta)L}\), a contradiction. This argument uses only the displayed finite list and common neighborhoods, so the unrestricted nuisance biases require no global compactness assumption in the converse. For the one-column case the same reflection has an empty difference span, and the diagnostic space is a singleton of mass one. Maximizing over \(I\) proves the lower limit. Since the limit defines \(R_J\) without a cutoff, its value is the same for every \(T_*\) satisfying \eqref{eq:ms-cut}.

The realized-fiber rule in the upper bound therefore attains all the face constants simultaneously.
\end{proof}

\paragraph*{Finite-sample calibration}
The cost thresholds of the attaining rule can also be chosen directly from \(d,\delta,\Gamma\). Use \(\tau_L=d/L\) in the costs and assume \(d\ge2(K+1)\). For a profile with \(k\) columns, \(a\) of them known unbiased on the face being tested, let \(W\) be a central \(k\times k\) Wishart matrix with \(d-k\) degrees of freedom and identity scale. Independently let \(P\sim\chi^2_{ka}\), taking \(P=0\) for \(a=0\). Define
\[
 Z_{k,a}=\tfrac12\{\tr(W)/L-k\tau_L
                    -\tau_L\log\det(W/(L\tau_L))\}+P/(2L).
\]
The true Gram cost is bounded in distribution by \(Z_{k,a}\), uniformly in the unrestricted column means. Indeed, use the actual \(T\) from the rotation in Lemma~\ref{lem:ms-profile} as a feasible choice in \eqref{eq:ms-profile}. Its central cost is the first term, since \(LG^{-1/2}TG^{-1/2}\) has law \(W\). The penalty evaluated there is \(\tr(G_{AA}^{-1}Y_A^\top Y_A)/2\), independently distributed as \(P/(2L)\). This comparison also applies to the observed differences with \(k=|I|-1\), \(a=|J|-1\). An empty diagnostic always passes.

Allocate equal positive shares \(\epsilon\) of the error budget to the finitely many joint face tests, nominal diagnostic tests, and unbiased-column deletion events, with the shares summing to at most \(\delta\). Use the \(1-\epsilon\) quantile of \(Z_{k,a}\) for the corresponding cost cutoff, and use \((\max_j v_j)\max\{q_{\tau_L}(4),\chi^2_{d,1-\epsilon}/L\}\) as the squared deletion cutoff. The same rule now reports the maximum loss of its chosen weights on the realized union fiber with these joint cost cutoffs. The probability of a miss or of exceeding the nominal enlarged-program bound is at most \(\delta\) by a union bound. The nominal diagnostic cutoffs are needed only to compute or prove that bound. For \(d<2(K+1)\) the trusted Gaussian ball suffices. For fixed \(k\ge1,a\) the pivot quantile tends to one. The central density in Lemma~\ref{lem:ms-profile} and the fixed-dimensional chi-square density give joint cost \(\mathcal W_{I_k}(T)+c\) at \(T=W/L\succ0\) and \(P/(2L)=c\ge0\), restricted to \(c=0\) if \(a=0\). The central trace upper tail and the determinant bound at the singular boundary make the cost sublevels compact. Cost values just below and above one give the quantile limit by integration. The squared deletion cutoff tends to \((\max_j v_j)q_\tau(4)\), which satisfies \eqref{eq:ms-cut}. Compactness of the accepted sets again gives \eqref{eq:ms-front}.

\subsection{Evaluation and a three-study example}

At fixed \(H\), each individual face gives a convex set of \(S\), so several matrices from that face can be replaced by their average. To evaluate \eqref{eq:ms-front}, enumerate \(I\) and lists of at most \(|I|\) distinct faces in \(\mathcal A\) contained in \(I\). Fix mixture proportions \(p_a\) on such a list. Maximize \(s\) over \(H\) and one \(S_a\) per listed face, subject to the constraints in \eqref{eq:ms-front} and
\begin{equation}\label{eq:ms-lmi}
 \sum_a p_a S_a \succeq s\one\one^\top,\qquad h_I(S_a)=H .
\end{equation}
This matrix inequality is equivalent to \(s\le g_I(\sum_a p_a S_a)\). Exposing \(T\) in each cost constraint in \eqref{eq:ms-profile} gives a convex program with linear matrix inequalities and log determinants. Taking the maximum over the simplex of proportions gives the exact answer. Faces with zero proportion may be omitted by using a shorter list.

Computing the report from a given data set is simpler than computing its worst value over a nominal face. The observed \(H\) is fixed. Introduce \(\widetilde S_a=p_aS_a,\ \widetilde T_a=p_aT_a\) and \(\sum_a p_a=1,\ p_a\ge0\). The common-diagnostic equations become \(D^\top\widetilde S_aD=p_aH\), which are linear. Each joint cost bound becomes the convex perspective constraint \(p_a\mathcal I_{G,A_a}(\widetilde S_a/p_a)\le p_a u_a\) with the appropriate finite cutoff \(u_a\); one may expose \(\widetilde T_a\) as in \eqref{eq:ms-profile}. At \(p_a=0\) the closure allows only \(\widetilde S_a=0\): the bounded anchor norm and Gram triangle inequality bound every original fiber at fixed \(H\). Maximize \(s\) subject to these constraints and \(\sum_a\widetilde S_a\succeq s\one\one^\top\). A maximizing sum determines the weights by generalized least squares with that sum as covariance. Thus one convex program computes the realized center and radius, even with several competing labels.

The numerical implementation checks the loss of the selected weight on each face. Let \(P_A\) embed \(G_{AA}^{-1}\) into its indexed block, with zeros elsewhere. For any \(\alpha>0\) and symmetric matrix \(Y\) such that
\[
 V=DYD^\top-ww^\top,\qquad V+\alpha P_A/2\succeq0,\qquad
 M=G^{-1}+2V/\alpha\succ0,
\]
the squared loss on that face is bounded above by
\[
        \alpha u_a+\tr(YH)-(\alpha v/2)\log\det(MG).
\]
Here \(v\) is the dimension parameter in the finite cost. To obtain the inequality, add \(\alpha\) times the cost slack and the multiplier for \(D^\top SD=H\) to \(w^\top S w\). Maximization in \(S\succeq T\) gives the upper value at \(S=T\). The remaining central-cost maximum occurs at \(T=vM^{-1}\). Feasible multipliers thus bound the loss independently of the accuracy of the primal optimizer.

One convenient explicit calibration uses \(h_0=2(K+1)\) rows for the mean factor, \(N=d-h_0\) central rows, and \(v=N/L\). For \(j\) retained columns with \(a\) valid, the joint cost is bounded by the parameter-free pivot \(\mathcal W_{v,I_j}(W/L)+\chi^2_{h_0 a}/(2L)\), with \(W\) independent central Wishart of \(N\) degrees of freedom. This follows by the same rotation used above. With \(0<h<1-(j-1)/N\), the log moment of the pivot multiplied by \(hL\) is
\[
\begin{aligned}
 \log M_h={}&\tfrac{Nj}{2}\big[h\{\log(N/2)-1\}-(1-h)\log(1-h)\big]\\
 &+\log\Gamma_j((1-h)N/2)-\log\Gamma_j(N/2)
          -(h_0a/2)\log(1-h).
\end{aligned}
\]
Integration of the central Wishart and chi-square densities gives this expression, with \(\Gamma_j\) the multivariate gamma function. A level-\(\epsilon\) cutoff is \(\{\log(1/\epsilon)+\log M_h\}/(hL)\). Taking \(1-h=\max(N^{-1/2},(j+1)/N)\) for sufficiently large \(N\) gives \(\log M_h=O_j(\log N)\) at fixed \(K\) by Stirling's formula. With a fixed share of \(e^{-L}\) allocated to each test the cutoff tends to one. The routine uses the trusted study for small \(N\). Under unrestricted coverage the configuration rule in Section~\ref{sec:allorbits} keeps all the diagnostic columns so that large individual biases can cancel.

The simplex search admits an explicit approximation bound. For a list of \(b\) faces and any \(p\), set \(u_a=\lceil Np_a\rceil\), \(m=\sum_a u_a\) and \(p'_a=u_a/m\). Then \(N\le m\le N+b\) and
\(\sum p_a S_a\preceq(m/N)\sum p'_a S_a\).
The feasible \(H,S_a\) for the list do not depend on the proportions. Monotonicity and homogeneity of \(g_I\) show that the maximum over the finite grids with denominators \(N,\ldots,N+b\) lies within a multiplicative factor \(1+b/N\) of the exact maximum. This gives a prescribed accuracy for the outer search, independent of the dimension of \(H\).

Consider two auxiliaries, with \(\mathcal A=\{A_1,A_2\}\), \(A_i=\{0,i\}\), \(\tau=1\), and
\begin{equation}\label{eq:ms-example}
 \Gamma=\begin{pmatrix}
  1&1/20&0\\ 1/20&1/8&1/40\\ 0&1/40&1/5
 \end{pmatrix}.
\end{equation}
At least one auxiliary has the right mean. The following entries are squared radii in units \(L/n\). The right column is the benchmark when the indicated face is given to the analyst, with the remaining means unrestricted.
\[
 \begin{array}{c|c|c}
 \text{face requiring small reports}&\mathcal G_J\ \text{(numerical)}
       &\text{revealed face (exact)}\\ \hline
 A_1&2.153&q_1(1)\,49/410\\
 A_2&2.153&q_1(1)/6\\
 \{0,1,2\}&1.004&q_1(1)\,191/2235
 \end{array}
\]
Here \(q_1(1)=4.5052415\ldots\). For clarity about the benchmark, the generalized least-squares estimator based on a known unbiased subset \(J\) has covariance \((\one^\top\Gamma_{JJ}^{-1}\one)^{-1} I_d/n\). The other observations can be removed by the independent padding argument in the proof. Within \(J\), the Gaussian residuals about this estimate are independent of it and of the target. Thus its central norm quantile is sharp for the revealed-face model.

The companion script \texttt{check\_multisource\_frontier.py} evaluates the middle column. Take \(T_*=4\). For \(I=V\) and a two-face list take \(p\) on \(A_1\) and \(1-p\) on \(A_2\). Solve \eqref{eq:ms-lmi} with the two joint profile constraints, the nominal diagnostic constraint \(N_{V,J}(H)\le1\), and \(H_{11},H_{22}\le16\). In the third row the nominal constraint is \(\mathcal W_{D^\top\Gamma D}(H)\le1\). For an interval \([l,u]\subset[0,1]\), evaluate this convex program at \(p'=u/(1+u-l)\). Its value times \(1+u-l\) bounds the maximum over the interval, by the same matrix inequality as in the grid argument. Bisect the interval with the largest bound until its excess over the largest value evaluated is at most \(0.00015\). Floating-point log-determinant solves give respectively lower and upper search values \(2.153178,\,2.153325\) for either \(A_i\), and \(1.004205,\,1.004349\) for the all-unbiased face (rounded). The maximizing proportions are approximately \(0.4961\) and \(0.4759\). Single-face lists and two-column subsets give at most \(\max(49/410,1/6)q_1(1)<0.751\), using the estimator for the one face in the list. The numerical values describe the optimization. The following analytic argument establishes the gap caused by hiding the unbiased label.

Let \(v=\operatorname{Var}(\varepsilon_0\mid\varepsilon_1,\varepsilon_2)=191/195\) for one row of noise with covariance \(\Gamma\). In two states, set the two auxiliary population means to \(a e_1\) and \(-a e_1\) respectively, in the original measurement units, and let the trusted target be either \(a e_1\) or \(-a e_1\). These states belong to \(A_1\) and \(A_2\). Conditional on the auxiliary observations the relevant residual is one Gaussian coordinate with variance \(v/n\) and means differing by \(2a\). The equal-prior testing error is \(\Phi(-a\sqrt{n/v})\). Take \(a^2=2v(1-\eta)L/n\) for fixed \(0<\eta<1\). This error exceeds \(e^{-L}\) eventually. If the nominal radius on either face were smaller than \(a\), joint success there excludes the other target from the ball, since the targets are distance \(2a\) apart. Testing by inclusion of the other target would have both errors at most \(e^{-L}\), by the other face's coverage guarantee. Letting \(\eta\downarrow0\) proves
\(\mathcal G_{A_i}\ge 382/195\) for both \(i\), strictly above both revealed-face constants. Their equality to each other in this example also follows analytically. A two-face list with both faces present automatically satisfies either single-face nominal constraint, since each feasible joint Gram cost contracts to its diagnostic cost. A list containing only one face falls below the testing bound.

There is a strict oracle gap on the all-unbiased face as well. Put \(v_*=(\one^\top\Gamma^{-1}\one)^{-1}\), \(q=q_\tau(1)\), and \(S_0=\tau\Gamma+(q-\tau)v_*\one\one^\top\). Then \(g_V(S_0)=qv_*\), \(\mathcal W_\Gamma(S_0)=1\), and \(h_V(S_0)=\tau D^\top\Gamma D\) has zero cost when all studies are unbiased. On a permitted face omitting \(j\), choose \(T=S_0-h e_je_j^\top\) in \eqref{eq:ms-profile} for small \(h>0\). Its trace penalty is zero. At \(h=0\),
\[
 \frac{d}{dh}\mathcal W_\Gamma(S_0-h e_j e_j^\top)
   =-\frac{(q-\tau)v_*}{2q}\{(\Gamma^{-1}\one)_j\}^2<0
\]
whenever the omitted study has nonzero generalized least-squares weight. Both auxiliary weights in \eqref{eq:ms-example} are nonzero. The joint face cost at \(S_0\) is therefore strictly below one. By continuity \(S_0+\epsilon\one\one^\top\) is feasible for small \(\epsilon>0\), has the same nominal diagnostic, and increases \(g_V\) by \(\epsilon\). This proves the strict third-row gap analytically.

For this very same covariance design the low-, critical- and high-dimensional results give the following limiting ratios of radii to the trusted-study radius. At least one of the two auxiliaries is valid throughout, and its identity is hidden. In each column the other bias is unrestricted.
\[
 \begin{array}{c|cc}
     & A_1\text{ valid} & A_2\text{ valid}\\ \hline
 d/L\to0 &1&1\\
 d/L\to1 &0.6913&0.6913\\
 d/L\to\infty &0.3457&0.4082
 \end{array}
\]
The first row follows from the disjoint-label construction in Theorem~\ref{th:lowsources}; the last row follows from \eqref{eq:oracleface}. Revealing the label gives \(7/\sqrt{410}\) and \(1/\sqrt6\), respectively, in every row. Thus exactly the same two registries can give no first-order radius gain when confidence is extremely demanding relative to dimension, a partial gain at \(d/L\to1\), and the entire revealed-label gain when \(d/L\to\infty\).

\subsection{Different covariance shapes across target directions}

The same calculation permits a fixed number of independent coordinate blocks. Within a block one may also observe a fixed number of correlated coordinates per replicate. This allows study covariance shapes whose eigenvectors differ from one another. In block \(r\), each study observes \(d_r\) rows of \(p_r\) coordinates, where \(p_r\) is fixed and \(d_r/L\to\tau_r>0\). The joint Gaussian noise in a row of all studies has known positive definite covariance \(\Gamma_r/n\) of size \((K+1)p_r\). Rows and blocks are independent. The target and biases are arbitrary arrays of these shapes. The same study label \(A\) is unbiased across all blocks. The squared target norm sums the squared entries over all blocks.

\begin{cor}\label{cor:ms-blocks}
In \eqref{eq:ms-front} replace \(S,H\) by tuples \((S_r)_r,(H_r)_r\). For retained \(I\), let \(G_r\) be the principal matrix of \(\Gamma_r\) on \(I\) and all its coordinates, and set
\(D_r=D\otimes I_{p_r}\), \(B_r=\one_k\otimes I_{p_r}\).
The common diagnostic is \(H_r=D_r^\top S_rD_r\) in each block. The joint cost of a face \(A\) and its nominal diagnostic cost are respectively
\[
  \sum_r \mathcal I_{G_r,\, A\times[p_r]}(S_r),
  \qquad
  \sum_r\mathcal I_{D_r^\top G_rD_r,\, (J\setminus\{0\})\times[p_r]}(H_r),
\]
using \(\tau_r\) in the \(r\)th cost, where \([p]=\{1,\ldots,p\}\). Cap each diagonal entry \(H_{r,jt,jt}\) by any fixed number strictly greater than
\(q_{\tau_r}(3)(D_r^\top G_rD_r)_{jt,jt}\), consistently across retained sets. For a convex combination of tuples \(\bar S_r=\sum_a p_a S_{a,r}\), the objective is
\begin{equation}\label{eq:ms-blockg}
   \sum_r \tr\!\left[(B_r^\top\bar S_r^{-1}B_r)^{-1}\right].
\end{equation}
At most \(1+(|I|-1)\sum_r p_r^2\) tuples of matrices are needed, with one common set of mixture proportions across blocks. The resulting maximum is the exact leading squared radius on each face, simultaneously attainable as in Theorem~\ref{th:ms-front}.
\end{cor}

\begin{proof}
Independence gives product Gram densities. Rotate the \(d_r\) rows separately in each block and use Lemma~\ref{lem:ms-profile} with \(kp_r\) columns. For a fixed label \(A\), the free mean vectors in different blocks can be chosen independently, giving exactly the sum of its costs. Delete a study when any of its difference columns exceeds its cap. The finite union of central bounds for an unbiased study again gives \(o(e^{-L})\). Bounds on each anchor column and all the retained differences give the compactness used above.

In block \(r\) an affine center has matrix weight \(W_r\) with \(B_r^\top W_r=I_{p_r}\). Its squared loss is \(\tr(W_r^\top S_rW_r)\). Minimization over \(W_r\) gives the \(r\)th term of \eqref{eq:ms-blockg} at \(S_r\). The minimax interchange uses the sum of these losses on the common tuple fiber. The affine weights have \((k-1)\sum_r p_r^2\) free scalar entries, giving the support bound by the gradient argument of Theorem~\ref{th:gram}. For fixed proportions the semidefinite inequalities are \(\bar S_r\succeq B_r Q_r B_r^\top\) with symmetric \(Q_r\), and the objective is to maximize \(\sum_r\tr Q_r\).

For the converse, average over translations of the whole target and the product of the orthogonal groups acting on the replicate rows in each block. Project each column of the sampled center offset onto that block's span of differences. These projections give exactly the affine weights above, with a joint conditional law depending only on the tuple of diagnostics. In all blocks simultaneously reflect the orthogonal complements of those spans. The two reflected squared errors average to the sum of the projected losses plus the sum of the squared off-span offsets. Thus at least one reflected report misses whenever the projected loss exceeds the claimed squared radius. The product-density argument on common diagnostic boxes and the independent padding of discarded studies now give the same unrestricted lower bound. Simultaneous interpolation uses \(S_r=\tau_rG_r\) in every block.
\end{proof}

Additional studies can give exactly the anchor radius even as \(K\) grows. Suppose in the first model that \(\Gamma_{0j}=\Gamma_{00}\) for every \(j\). The entire vector of contrasts \(X_j-X_0\) is then independent of \(X_0\). On the all-unbiased face its law is independent of \(\theta\). At every finite \(d,n,K\) and on every eligible face the exact minimax squared radius is
\(\Gamma_{00}\chi^2_{d,1-\delta}/n\), where \(\chi^2_{d,1-\delta}\) is the central quantile. The anchor attains this. For the lower bound put a \(N(0,t^2I_d)\) prior on the common target on the all-unbiased face. Given all observations its posterior covariance is \((t^{-2}+n/\Gamma_{00})^{-1}I_d\). For any reported ball of radius at most \(r\), its posterior mass is at most the mass of the radius-\(r\) ball about the posterior mean, by radial monotonicity. Letting \(t\to\infty\) gives the stated bound. For example, \(\Gamma_{00}=1\), \(\Gamma_{01}=\Gamma_{02}=1\), \(\Gamma_{11}=2\), \(\Gamma_{12}=3/2\), \(\Gamma_{22}=4\) give two correlated auxiliaries of different variances with this exact behavior. The general optimizations above assume a fixed number of studies and coordinate types.

\section{The complete configuration of several biases}\label{sec:allorbits}
With three or more studies, replacing the list of biases by their separate lengths can discard information about how they can be combined. We now compute the radius at every configuration, including sequences of arbitrarily large, possibly nearly canceling biases. Coverage is required at every bias configuration, with an always trusted anchor. In the critical regime this yields a single procedure for the continuum of configurations. Theorem~\ref{th:ms-front} handles the different experiment in which a promise about the number or identities of valid sources can restrict the \emph{coverage} obligation.

Subtract the anchor from the other studies and whiten their joint diagnostic noise. In units \(\sqrt{n/L}\), the centered errors are \(U=(U_0,U_D)\) with \(a\) anchor columns, \(k\) diagnostic columns, and independent Gaussian rows of covariance \(\Gamma/L\), where \(\Gamma_{DD}=I_k,\ \Gamma\succ0\). There are \(d\) rows and \(d/L\to\tau\in(0,\infty)\); \(a,k\) are fixed. The target is an unrestricted \(d\times a\) matrix with Frobenius loss, equivalently a Euclidean vector. The anchor errors have zero mean; the diagnostic mean matrix \(M\) is arbitrary. In the ordinary \(K\)-study application \(a=1,k=K\). Allowing groups of \(a>1\) correlated features per row includes study covariances acting in different directions. Set \(B=M^\top M\); if desired, the whitening can be undone by congruence to express \(B\) in the original bias coordinates.

Write \(\mathcal W_{v,G}\) for the central cost in Section~\ref{sec:multisource} with dimension parameter \(v\). For \(S\succ0\) put \(H=S_{DD}\),
\[
 I_{v,\Gamma}(S)=\min_{0\prec T\preceq S}
 \left\{\mathcal W_{v,\Gamma}(T)
       +\tfrac12\tr[\Gamma_{00}^{-1}(S-T)_{00}]\right\},
 \qquad
 g(S)=\tr(S_{00}-S_{0D}H^{-1}S_{D0}).
\]
Here \(0\) denotes the entire anchor block. Define the cost for an observed diagnostic Gram at a specified true bias Gram by
\begin{equation}\label{cfg:noncentral}
 N_{v,B}(H)=\min_{\substack{T\succ0,\,Y^\top Y+T=H\\M_1^\top M_1=B}}
       \left\{\mathcal W_{v,I}(T)+\tfrac12\|Y-M_1\|_F^2\right\}.
\end{equation}
One may take \(2k\) rows for \(Y,M_1\). This is a convex matrix optimization: replace the pair by its joint positive semidefinite Gram with diagonal blocks \(H-T,B\), and use half the trace of the sum of those blocks minus both off-diagonal blocks. Every such Gram is realizable in \(2k\) rows. In particular \(N\) is jointly convex in \(H,B\). On \(H\succ0,\ B\succeq0\) it is continuous, also as \(v>0\) varies locally. Indeed by row rotations fix \(M_1\) to be the principal square root of \(B\) padded by zero rows; the optimizing \(Y\) are bounded on compacts and \(T=H-Y^\top Y\) stays away from singularity on bounded costs. Fixed feasible choices of \(Y\) give the reverse continuity inequality. The same compactness argument gives continuity of \(I\) for nonsingular \(S,\Gamma\).

There is also a direct evaluation of the nominal cost. Its dual is
\[
 N_{v,B}(H)=\sup_{A\prec I/2}
 \{\tr(AH)+(v/2)\log\det(I-2A)-\tr[B A(I-2A)^{-1}]\}.
\]
In fact, writing \(Q=(I-2A)^{-1}\), the unique optimum solves \(H=vQ+QBQ\). It is
\[
 Q=2H^{1/2}\bigl[vI+(v^2I+4H^{1/2}BH^{1/2})^{1/2}\bigr]^{-1}H^{1/2}.
\]
The equation follows by substituting this expression and using the spectral decomposition of \(H^{1/2}BH^{1/2}\). To verify equality in the dual, subtract \(\tr[A(T+Y^\top Y-H)]\) from the objective of \eqref{cfg:noncentral} and minimize separately in \(T,Y\) for any fixed \(M_1\) of Gram \(B\). The minimizers \(T=vQ,\ Y=M_1Q\) satisfy the Gram constraint at the displayed \(Q\); thus both bounds coincide even when \(B\) is singular.

\begin{theorem}\label{th:allorbits}
Let \(R(B)\) be the smallest width bound for joint coverage and width on the entire orbit \(M^\top M=B\), among procedures honest for all \(M\). Define
\begin{equation}\label{cfg:value}
 \Phi_{\tau,\Gamma}(B)=
 \max_{S\succ0}\{g(S):I_{\tau,\Gamma}(S)\le1,\
                           N_{\tau,B}(S_{DD})\le1\}.
\end{equation}
The objective is concave and the constraints are convex. Uniformly over every positive semidefinite \(k\times k\) matrix \(B\),
\[
   \frac{n R(B)^2}{L}=\Phi_{\tau,\Gamma}(B)+o(1).
\]
One fully honest procedure attains this uniform bound without receiving \(B\). For any class that is a union of these orbits, the sharp value is the supremum of \(\Phi\) over that class, with the same uniform additive error. These conclusions also hold when the physical bandwidths and Gram eigenvalues diverge at arbitrary speeds. In the computation, a divergent eigenvalue removes its diagnostic \emph{linear combination}; other, bounded combinations of the same original sources can still contribute.
\end{theorem}

\begin{proof}
Here is a finite-sample confidence region for all means. Write \(m=a+k,\ h_0=2m,\ v=(d-h_0)/L\), taking \(d\ge h_0+m\). Rotate the rows so all diagnostic means are supported on the first \(h_0\) rows. The Gram \(S=U^\top U\) splits as \(Y^\top Y+T\) with \(T\) an independent central Wishart Gram from \(d-h_0\) rows. For the true means the cost \(I_{v,\Gamma}(S)\) is bounded by the sum of \(\mathcal W_{v,\Gamma}(T)\) and half the squared Frobenius norm of the whitened noise on the first rows. The bound follows from the quadratic minimization with the anchor coordinates fixed, exactly as in Lemma~\ref{lem:ms-profile}. The same assertion holds for \(N_{v,B}(H)\) on the diagnostic alone, with the true \(M\) a candidate in \eqref{cfg:noncentral}. Thus each cost is bounded in distribution by the following parameter-free pivot, with \(j=m\) or \(j=k\):
\[
 \mathcal W_{v,I_j}(W^\top W/L)+\chi^2_{h_0 j}/(2L),
\]
where \(W\) has \(d-h_0\) rows with independent standard normal entries and the two terms are independent. Let \(u_L\) be the maximum of one and the \(1-e^{-L}/2\) quantiles of these pivots for \(1\le j\le m\). Then \(u_L\to1\). For each fixed \(0<h<1\), the log moment of the exponential of \(hL\) times a pivot is \(o(L)\). To check the Wishart term, its density before exponentiation is proportional to \((\det T)^{-(j+1)/2}\exp[-L\mathcal W_{v,I_j}(T)]\). The moment is the ratio of the two normalizing integrals with \(L\) replaced in the exponent by \((1-h)L\) and \(L\), respectively. The Wishart gamma integral and Stirling's formula give logarithm \(O_{h,j}(\log L)\), as \(v\to\tau>0\). The chi-square factor contributes a constant. Markov's inequality and then \(h\uparrow1\) prove the assertion.

At the observed \(H\) maximize \(g(S)\) over the fiber \(I_{v,\Gamma}(S)\le u_L,\ S_{DD}=H\). Report its square root in physical units. Use the anchor plus a linear combination of diagnostic columns; the coefficient matrix on the diagnostics is \(-H^{-1}S^*_{D0}\) at a maximizer. The minimum linear loss at fixed \(S\) is the displayed Schur complement trace. Its supporting differential at \(S^*\) gives the upper bound on the loss across this convex fiber. An empty fiber may return radius zero, and singular \(H\) is a null event. On each bounded diagnostic region the fibers are compact: the anchor trace stays bounded by the central anchor marginal cost, and then the whole Gram is bounded, with the cost excluding singular limits. The marginal bound follows either by projection in Lemma~\ref{lem:ms-profile} or by minimizing the central Gaussian cost over the omitted covariance blocks. A measurable selection follows as in Section~\ref{sec:all-bias-profile}. A miss costs at most \(e^{-L}/2\), uniformly in \(M\). On the orbit \(B\), width is also bounded by maximizing over \(N_{v,B}(H)\le u_L\), whose complement costs at most \(e^{-L}/2\).

First let \(B_n\to B\) be bounded. The nominal-cost sublevels have uniformly bounded \(H\): in \eqref{cfg:noncentral} bounded cost bounds \(\|T\|\) and \(\|Y-M_1\|_F\), and \(B_n\) bounds \(\|M_1\|_F\). Compactness gives the upper limit \eqref{cfg:value}. For the lower limit interpolate any maximizing matrix toward \(S^\circ=\tau\Gamma+\operatorname{diag}(0,B)\), where both costs vanish. This produces a common diagnostic with both costs strictly below one and the objective arbitrarily close to its maximum. The joint lower density at such a matrix comes from Lemma~\ref{lem:ms-profile}. The nominal diagnostic lower density follows from the same Gaussian integration, now fixing the mean factor to the padded square root of \(B_n\). Integrate about an optimizing \(Y\) from \eqref{cfg:noncentral}; the remaining \(T\) is positive definite and its local Wishart density gives the central term. Uniformity on a sufficiently small fixed neighborhood follows by continuity. Translation averaging, simultaneous row rotations and reflection through the observed diagnostic span now rule out any smaller width, exactly as for \eqref{ap:main}. Reflection acts on all anchor columns at once and uses the Frobenius parallelogram identity. This proof also gives bounded-parameter continuity of \(\Phi\) as \(\Gamma,\tau,B\) vary locally: compactness gives the upper limit and the strict interpolation gives the lower. It applies along converging sequences of positive definite designs.

We detail the unbounded case to avoid imposing any condition on the logarithm of the bias norm. Rotate the whitened diagnostics to diagonalize \(B_n\); the transformation preserves the loss and both the procedure's fiber value and the program by congruence. Along a subsequence the rotations converge. Split the diagnostic coordinates into \(F\), whose eigenvalues converge to finite limits \(B_F\), and \(H'\), whose eigenvalues tend to infinity. In this paragraph \(H'\) denotes an index set. The limit on this subsequence is the value \(\Phi_F(B_F)\) for the reduced experiment keeping the anchor and only the diagnostic coordinates \(F\), with the corresponding limiting covariance. An empty \(F\) gives the sharp trusted Gaussian value.

For the upper bound the full fiber value never exceeds the reduced value at the retained diagnostic Gram, evaluated at the same \(v,u_L\). Indeed \(g\) can be bounded by using only the retained regressors, and the full joint cost dominates its marginal cost. For the latter, project a feasible \(T\) and use contraction of its central cost under taking a principal block. To see the contraction, extend any prescribed marginal covariance by taking the conditional regression and conditional covariance of the reference Gaussian; this minimizes the full Gaussian covariance cost at the marginal cost. Equivalently, diagonal block Schur decomposition gives the same inequality directly. The nominal cost also contracts by projection in \eqref{cfg:noncentral}. The reduced target Gram is bounded, giving the desired upper bound both for the realized procedure and for the deterministic program.

For the reverse inequality fix \(b>0\) and replace all divergent eigenvalues by \(b\). Denote the resulting bounded matrix by \(B_n'\preceq B_n\), eventually. Any procedure for the full orbit gives a procedure on \(d-k\) rows with nominal Gram \(B_n'\): append \(k\) independent rows with known zero target and known diagnostic mean having Gram \(B_n-B_n'\), jointly simulating their noises. Project the reported center back onto the original rows, with the same radius. All off-orbit states are covered by unrestricted honesty. The dimension ratio of the smaller experiment still tends to \(\tau\). Thus the limiting lower bound is the full program for \(\operatorname{diag}(B_F,bI)\) at the limiting rotated covariance. The deterministic program itself is nondecreasing in \(B\) under Loewner order: append the same positive semidefinite increment to the diagnostic block of \(S\), which can only increase \(g(S)\) and leaves the bound on the full joint cost unchanged. For the nominal cost append the same increment to the two diagonal blocks and both cross blocks of the joint Gram of \(Y,M_1\) in \eqref{cfg:noncentral}. This preserves the quadratic noise cost and positive semidefiniteness. It consequently suffices to send \(b\to\infty\).

Take a strictly feasible reduced matrix \(S_r\) with \(r\) indexing all retained columns, including the anchor. Use a central optimizer \(T_r\) in its joint cost. With \(P=\Gamma_{rr}^{-1}\Gamma_{rH'}\) and \(\Lambda=\Gamma_{H'H'}-\Gamma_{H'r}P\), set
\[
 T_{\rm full}=
 \begin{pmatrix}T_r&T_rP\\P^\top T_r&\tau\Lambda+P^\top T_rP\end{pmatrix},
 \qquad S_{\rm full}=T_{\rm full}+\operatorname{diag}(S_r-T_r,bI).
\]
The central cost is unchanged by this conditional extension, as is the anchor penalty. The Schur complement loss converges to \(g(S_r)\), since the extra cross blocks are bounded and the new diagnostic corner is \(bI+O(1)\). It remains to realize its nominal diagnostic cost at the specified full Gram. Start from minimizing factors \(Y_F,M_F\) and \(T_0\succ0\) for the retained diagnostic block. On new, orthogonal rows put \(M_{H'}=\sqrt b I\) and \(Y_{H'}=(H_{H'H'}-\tau I)^{1/2}=\sqrt b I+O(b^{-1/2})\), where \(H\) is the diagnostic block of \(S_{\rm full}\). Extend \(Y_F\) on these new rows by \(E=Y_{H'}^{-\top}H_{H'F}=O(b^{-1/2})\), and extend \(M_F\) by zero. Use \(\operatorname{diag}(T_0-E^\top E,\tau I)\) for the central diagnostic Gram. It is positive definite for large \(b\), all the observed and mean Gram constraints now hold exactly, and the central diagnostic cost changes by \(o(1)\) because the whitened diagnostic covariance is the identity. The added squared noise cost is also \(o(1)\). The construction uses at most \(2k\) factor rows and works with empty \(F\). The full tuple is therefore feasible for all sufficiently large \(b\). The same construction accommodates unequal divergence rates directly. Replace \(bI\) by the actual strong block \(B_{H',n}\) and \(\sqrt b I\) by its principal square root. For a bounded symmetric perturbation \(E_0\),
\[
 \|(B_{H',n}+E_0)^{1/2}-B_{H',n}^{1/2}\|_F
 \le\frac{\|E_0\|_F}
 {\sqrt{\lambda_{\min}(B_{H',n}+E_0)}+\sqrt{\lambda_{\min}(B_{H',n})}}
 =o(1).
\]
This follows by solving the Sylvester equation for the difference of the two square roots. The reduced covariance and bounded eigenvalues converge along the chosen subsequence, so strict feasibility persists by continuity. Thus the deterministic limit also holds for the actual strong block irrespective of its condition number. Approaching the reduced optimum proves the claimed deletion limit. The bounded and unbounded arguments cover a further subsequence of every sequence of Gram matrices, proving uniformity.
\end{proof}

The natural bounded coordinate for the entire parameter space is \(C=(I+B)^{-1}\). At a singular limit \(C_*\), the retained diagnostic space is \(\operatorname{range}C_*\); its finite bias Gram there is \((C_*|_{\operatorname{range}C_*})^{-1}-I\). The deletion proof therefore gives a continuous extension of the value function to \(0\preceq C\preceq I\), jointly in \(\tau\) and positive definite \(\Gamma\) locally. Indeed every subsequence of eigenbases has a convergent subsequence, and any two limiting bases differ only by orthogonal transformations within repeated eigenspaces; congruence leaves the reduced value invariant. In particular a congruence \(B\mapsto P^\top B P\) with \(P\to I\) changes the critical constant by \(o(1)\) uniformly in \(B\succeq0\). The identity
\[
 (I+P^\top B P)^{-1}
 =P^{-1}(P^{-\top}P^{-1}+B)^{-1}P^{-\top}
\]
and the resolvent identity bound the change in \(C\) by \(O(\|P-I\|_{\rm op})\) independently of \(\|B\|_{\rm op}\).

For two scalar-column studies of unequal variances or with correlated errors this theorem gives the entire norm profile at \(d/L\to\tau\) after rescaling the diagnostic norm by its known variance. For multiple studies with a guarantee of unrestricted coverage, optimizing \eqref{cfg:value} over the allowable true Gram matrices describes classes specified by lengths, by a subset of exactly unbiased columns, or by constraints on relative angles.

Several independent groups of replicated features are also possible. Suppose there are fixed numbers of groups and anchor and diagnostic columns per group, with \(d_j/L\to\tau_j>0\). Whiten diagnostics within each group. Replace the objective by \(\sum_j g(S_j)\), the two cost constraints by sums of the corresponding costs with parameter \(\tau_j\), and \(B\) by the tuple of true diagnostic Grams. The proof uses the sum of independent pivots with the same log moment bound, and one simultaneous reflection in all row groups. The typical strictifying tuple is \(S_j^\circ=\tau_j\Gamma_j+\operatorname{diag}(0,B_j)\). In the unbounded case diagonalize and pad within each group and sum the unchanged costs. Thus the same uniform conclusion holds with arbitrary relative study eigenspaces in each replicated group.

\section{The bias length at which the reliable source is identified}
\label{sec:labelbias}

Suppose one of two registries is reliable. Theorem~\ref{th:ms-front}
takes the worst bias of the other registry. We now hold its actual
length fixed while continuing to require coverage whichever registry
is reliable. At a particular bias length, the two explanations for the
data cease to overlap at the prescribed confidence level. The radius can
drop discontinuously there. Even keeping the scaled bias length fixed,
two sequences with the same limiting dimension-to-confidence ratio can
then have different minimax radii.

Use the three-study Gaussian experiment of Section~\ref{sec:multisource}
with any fixed \(\Gamma\succ0\) and faces \(A_i=\{0,i\}\), \(i=1,2\).
On face \(i\), write \(f=3-i\) for the other registry and
\(B=n\|b_f\|^2/L\). Let \(W_{i,n}(B)=nR_{i,n}(B)^2/L\), where the
joint width and coverage requirement is imposed at every translation and
orientation on this exact sphere, and coverage is imposed throughout
\(\Theta_{A_1}\cup\Theta_{A_2}\). The separate infimum at each sphere
allows its designer to know \(i,B\). Our attaining procedure receives
neither. Throughout this section \(v>0\) is a dimension parameter and
\(\tau\) denotes its limiting value. The formulas use squared radii.

\subsection{The radius on either side of the change in labels}

Let \(D=(e_1-e_0,e_2-e_0)\), \(C=D^\top\Gamma D\), and let \(H\) be
the observed Gram of the two differences in units \(\sqrt{n/L}\).
For a symmetric matrix \(A\), put \(K=C^{1/2}AC^{1/2}\).
The log moment generating function divided by \(L\) of
\(L\mathop{\rm tr}(AH)\), on a sphere with bias in column \(f\), is
\[
 \Lambda_v(A;B,f)=-\tfrac v2\log\det(I-2K)
 +B e_f^\top C^{-1/2}K(I-2K)^{-1}C^{-1/2}e_f,\qquad K\prec I/2,
\]
with \(v=d/L\). Denote its convex conjugate in \(A\) by \(N_{v,i}(H,B)\).
It is the whitened cost in \eqref{cfg:noncentral}. In particular it is
jointly convex in \(H,B\). Write \(J_{v,i}(H)=\min_{B\ge0}N_{v,i}(H,B)\).
This is the diagnostic cost \eqref{eq:ms-profile} for face \(i\).
Its sublevel consists of observations that some bias on that face can
produce at the specified exponential cost.

The largest squared bias on face \(i\) still compatible with the
other label at unit cost is the convex optimization
\begin{equation}\label{lb:contact}
 B_i^*(v)=\max\{B:\ N_{v,i}(H,B)\le1,\ J_{v,f}(H)\le1
                         \text{ for some }H\succ0\}.
\end{equation}
For fixed \(H\), call \(\mathcal F_{v,j}(H)\) the full three-column slice
in \eqref{eq:ms-front} for the single face \(A_j\), without column
deletion. Its projection is exactly \(J_{v,j}(H)\le1\). This follows by
extending the diagnostic Gaussian by its conditional Gaussian law at
its typical residual mean and covariance. Equivalently, transform the
first observation to the all-study generalized least-squares estimate,
whose noise is independent of the differences. Extend the central Gram
by its independent typical variance and the mean factor by the true
mean of that estimate. These extensions preserve the diagnostic cost.

Let \(F_{v,i}(B)\) be the sharp value if label \(i\) is revealed and
coverage is required on its whole face. It equals the maximum of
\(g(S)=(\one^\top S^{-1}\one)^{-1}\) over
\(S\in\mathcal F_{v,i}(H)\), \(N_{v,i}(H,B)\le1\).
This also follows by the single-face version of the proof below.
For lengths for which both explanations remain possible define
\begin{equation}\label{lb:mixed}
 M_{v,i}(B)=
 \max_{\substack{N_{v,i}(H,B)\le1,\ 0\le p\le1\\
                  S_1\in\mathcal F_{v,1}(H),\ S_2\in\mathcal F_{v,2}(H)}}
 g\{pS_1+(1-p)S_2\}.
\end{equation}
An empty maximum has value \(-\infty\). For fixed \(p\) this is a convex
optimization of fixed dimension. The one-dimensional outer maximization
admits the interval bounds of Section~\ref{sec:multisource}.

\begin{theorem}\label{th:labelbias}
For every positive definite design and \(0<\tau<\infty\),
\(0<B_i^*(\tau)<\infty\). On sequences \(d/L\to\tau\), \(B_n\to B\)
away from the contact, the limit of \(W_{i,n}(B_n)\) is
\begin{equation}\label{lb:curve}
 \begin{cases}
 \max\{F_{\tau,i}(B),M_{\tau,i}(B)\}, & 0\le B<B_i^*(\tau),\\
 F_{\tau,i}(B), & B>B_i^*(\tau).
 \end{cases}
\end{equation}
At \(B=\infty\) the second line means \(q_\tau(1)s_i\), with
\(s_i=(\one^\top\Gamma_{A_i A_i}^{-1}\one)^{-1}\).
At \(B=B_i^*(\tau)\) the second line holds if
\(|d-\tau L|+L|B_n-B_i^*(\tau)|=O(1)\).
One honest ball attains these statements on both faces. Convergence is
uniform on compact subsets separated from the contacts and extends to
arbitrarily large biases. The left limit at contact is the maximum of
the two closed optimizations there.
\end{theorem}

\begin{proof}
For finite \(B\), a bounded nominal cost keeps \(H\) in a compact subset
of the positive definite cone. In the Gaussian mean-factor representation
of \eqref{cfg:noncentral}, bounded cost bounds the central matrix \(T\)
above and away from zero and bounds the noise in the factor \(Y\).
For \(B\) on a compact set this also bounds its mean \(M\).
The full Gram slices above a bounded \(H\) are compact by the anchor
marginal bound in the proof of Theorem~\ref{th:ms-front}.
The infimum in \(J\) is attained and is continuous on positive definite
compact sets. In fact for the rank-one mean it has the explicit formula
given below in \eqref{lb:radial}. The same formula, or the differential
of the strictly convex Gaussian log moment, shows that \(N(\cdot,B)\)
is strictly convex and differentiable. Its optimizing tilt is unique
and interior by the equation \(H'=vQ+QB'Q\) in whitened coordinates
from Section~\ref{sec:allorbits}.

In \eqref{lb:contact} the nominal bias column is an unbiased
diagnostic under the competing label. Its observed length is at most
\(\sqrt{C_{ff}q_v(1)}\) under that cost constraint.
Under the nominal cost constraint its distance from its mean is at most
the same number in the factor representation. To verify the latter bound
in any direction \(u\), put \(t=u^\top Tu/(u^\top Cu)\) and
\(z=\|(Y-M)u\|^2/(u^\top Cu)\).
The cost dominates \(\phi_v(t)+z/2\ge\phi_v(t+z)\).
Thus \(B_i^*(v)\le4C_{ff}q_v(1)\). A strictly feasible pair exists
for small \(B\), using \(H=vC\) and continuity. Compactness gives a
maximizer. Joint convexity and interpolation toward \((vC,0)\) show
that every \(B<B_i^*(v)\) is feasible with both costs strictly below
one, including \(B=0\). At the greatest \(B\) both costs equal one.
If one were slack, a small interpolation in \(H\) toward the zero of
the other cost would make both strict, allowing a larger \(B\).
Strict convexity of \(N(\cdot,B)\) then implies a unique contact \(H_*\).

For \(B<B_i^*(\tau)\), choose a strictly feasible common diagnostic
at this same \(B\). Lift it on both faces to joint Grams with costs
strictly below one, using the cost-preserving extension above. Interpolate
any optimizing pair in \eqref{lb:mixed} toward these lifts. This keeps the
diagnostic common, makes all three inequalities strict, and changes the
loss continuously. The lower density in Lemma~\ref{lem:ms-profile}
therefore holds on a fixed joint neighborhood on each alternative face.
On the nominal sphere the diagnostic density has the same local lower
bound at its own cost. Fix its mean factor at a padded square root of
the prescribed Gram for \(B_n\) and integrate the Gaussian factor and
central Wishart density over a small neighborhood of a minimizing
factor as in Theorem~\ref{th:allorbits}. The translation averaging,
row rotation and reflection in the proof of Theorem~\ref{th:ms-front}
give the lower bound \(M_{\tau,i}(B)\) for every randomized ball.
Restricting coverage to face \(i\) gives the separate lower bound \(F\).
For the single-face optimization strict interpolation always works at
the nominal typical Gram. All these arguments apply along convergent
sequences. At contact, interpolation of all the Grams toward the central
typical ones, now scaling \(B\) by the same proportion, proves the
asserted left limit. Compactness gives the reverse inequality.

For the upper bound, retain all three columns. At the observed \(H\)
choose weights minimizing the largest loss over the union of the two
joint slices, using the calibrated cutoffs of
Theorems~\ref{th:ms-front} and~\ref{th:allorbits}. On a fixed sphere
add the nominal event \(N(H,B_n)\le1+o(1)\) when bounding its width.
The nominal cutoff is a proof device, so the procedure does not take
the bias length as input. Each joint or nominal test uses a fixed
fraction of the failure budget. The mean-factor pivot in
Section~\ref{sec:allorbits} controls the nominal test uniformly in
\(B_n\). On the event where the true joint and nominal costs pass, the
true branch is present. If both branches are present, convexity within
each branch groups every mixture into the two matrices of
\eqref{lb:mixed}. If only the true branch is present the value is
bounded by the single-face optimization. Compactness gives the upper
bound in the first line and, in the absence of overlap, the second.
Empty slices may return the whole space.

The boundary itself requires using the actual confidence level. The
two diagnostic sublevels in \eqref{lb:contact} have disjoint interiors
at \(B=B_i^*(\tau)\). Separate them by a supporting hyperplane at \(H_*\).
The normal cone rule for a convex sublevel with strictly feasible
points supplies the two opposing normals
\[
 A=\nabla_H N_{\tau,i}(H_*,B_i^*),\qquad -tA\in\partial J_{\tau,f}(H_*),
 \qquad t>0 .
\]
They are nonzero. Put \(h=\tr(AH_*)\). Identify \(i\) as reliable
on the side \(\tr(AH)\le h\). On the nominal sphere the Chernoff tilt
for failure to identify \(i\) is \(A\), with exponent
\(h-\Lambda_\tau(A;B_i^*,f)=1\). On the competing face the tilt is
\(-tA\). Since \(J_{\tau,f}\) is the infimum of the fixed-length
costs, its conjugate is \(\sup_{b\ge0}\Lambda_\tau(-tA;b,i)\).
The supporting equality bounds the cumulant for every competing
length and gives error exponent at least one. Both tilts are in the
interior of their Gaussian moment domains. Moreover the coefficient
of \(B\) in \(\Lambda_\tau(A;B,f)\) is strictly negative. The central
mean \(H=\tau C\) is interior to the competing sublevel and
\(\tr(A\tau C)>h\), while \(\Lambda_\tau(A;0,f)\ge\tr(A\tau C)\).

Both tail bounds have a prefactor \(O(L^{-1/2})\), uniformly in the
competing mean. Under the tilted Gaussian law rotate the mean onto the
first row. In the other \(d-1\) rows one nonzero eigenvalue of the
tilted quadratic form supplies a constant times \(\chi^2_{d-1}\)
independent of the other summands. Its density has supremum
\(O(d^{-1/2})\) by Stirling's formula. Convolution preserves that bound
for the tilted density of \(L\tr(AH)\), or of \(L\tr(-tAH)\).
Integration against \(e^{-x}\) over \(x\ge0\) proves the prefactor.
Changes \(d-\tau L=O(1)\) and \(L(B_n-B_i^*)=O(1)\) introduce only
bounded factors. Hence the error of the comparison at contact is
\(o(e^{-L})\) on either side, also at larger nominal biases.

For a rule depending only on the data and the design, compute the
contact and supports at \(v=d/L\). Compactness and strict interpolation
give continuity of the contact,
and uniqueness gives continuity of \(H_*\). The competing cost is
differentiable by \eqref{lb:radial}, so both nonzero gradients and their
ratio are consequently continuous. The tilted density bounds are
uniform over nearby \(v\). To see local Lipschitz continuity of the
contacts, observe that on compact positive definite sets the costs change by \(O(|\Delta v|)\)
by the Gaussian formulas. Mixing with the central pair gives a margin
proportional to the proportion mixed, at a proportional cost in \(B\).
Applying this comparison in both directions gives the claim.
Thus the data-dependent-dimension calibration retains the contact
conclusion under the stated \(O(1)\) perturbations.

Run this comparison for each label. When it selects a label, its
single-face honest ball is eligible. The union-slice ball is always
eligible. Use the eligible ball of smallest radius. A union bound over
the original balls and false selections gives full coverage and the
claimed joint widths after allocating fixed shares of \(\delta\).
For finite-sample calibration multiply the Chernoff bound by the
supremum of the scaled central chi-square density in the tilt argument,
capped at one. Use the threshold giving the allocated false-selection
probability under this bound. This shifts \(h\) by
\((\log L)/(2tL)+O(1/L)\) towards the competing region, improving
power while preserving coverage. For the single-face
rule, reduce \(X_0,X_i\) to their generalized least-squares estimate
and their centered difference. Residualizing the remaining diagnostic
on this difference leaves a scalar diagnostic Gaussian column with
mean \(b_f\), independent of the discarded difference. Theorem
~\ref{th:allorbits} gives the claimed values along unbounded sequences,
and the lower bound by revealing the label applies as before.
The numerical implementation also makes this pair estimate's usual
Gaussian ball eligible when its label is selected. An additional
selection test compares the norm of the other registry's difference
from the trusted study with its central chi-square quantile. All
reports and comparisons share a fixed total failure budget.
Subsequence compactness establishes the uniform assertions away from
the contacts.
\end{proof}

\begin{cor}\label{cor:labels-nested}
If the width guarantee on face \(i\) is required for all
\(n\|b_f\|^2/L\le B\), its sharp normalized squared radius, uniformly
for \(0\le B<\infty\) whenever \(d/L\to\tau\), is
\[
 E_{\tau,i}(B)+o(1),\qquad
 E_{\tau,i}(B)=\sup_{0\le b\le B}
                  \max\{F_{\tau,i}(b),M_{\tau,i}(b)\}.
\]
The same ball attains both nested profiles. The closed value of \(M\)
can be included at contact in this formula.
\end{cor}

\begin{proof}
For the upper bound take any sequence of squared allowances converging
in \([0,\infty]\) and any sequence of true squared lengths below them.
At bounded lengths the joint and nominal pivot bounds with closed
constraints give, by compactness, at most the displayed supremum,
also for a subsequence approaching contact at any speed. At divergent
lengths the label selection and the revealed-face rule give \(q_\tau(1)s_i\).
These bounds hold for the joint failure after the fixed budget
allocations in Theorem~\ref{th:labelbias}. For the lower bound a nested
class contains any fixed smaller sphere eventually. Every value of
the closed optimization at a positive right endpoint can be approached
from below: mix the diagnostics and joint matrices with their central
typical values and scale the squared bias by the same proportion.
Use continuity for the revealed branch and include zero separately.
Compactness gives the reverse semicontinuity of the running supremum.
It is consequently continuous on the compactified interval, including
infinity by boundedness and monotonicity. The subsequence argument
proves uniformity for the minimax and the attaining procedure.
\end{proof}

\subsection{Least favorable bias lengths}

In the three-study example, the maximum occurs over an interval of
bias lengths. The rule has to protect against two different targets
on the same observed differences, and a range of true bias lengths can
produce the observations giving that maximum.

Two scalars suffice to recover the maximizing bias lengths. Put
\[
 h_f=e_f^\top C^{-1}e_f,\qquad z_f=e_f^\top C^{-1}HC^{-1}e_f .
\]
Define
\[
 A_v(x)=\max_{-1<t<1}\{xt+(v/2)\log(1-t^2)\},\qquad
 J_v^+(y)=\phi_v(y)\one_{\{y>v\}}.
\]
Then
\begin{equation}\label{lb:radial}
\begin{split}
 N_{v,i}(H,B)&=\mathcal W_{v,C}(H)+Bh_f/2-A_v(\sqrt{Bz_f}),\\
 J_{v,i}(H)&=\mathcal W_{v,C}(H)-J_v^+(z_f/h_f).
\end{split}
\end{equation}
To compute the density relative to the central Gram law, rotate the
mean uniformly on its orbit. For a uniform spherical direction \(U\)
the likelihood ratio becomes
\[
 e^{-LBh_f/2}\mathbb E\exp(L\sqrt{Bz_f}\,U_1).
\]
The density of \(U_1\) is proportional to \((1-t^2)^{(d-3)/2}\).
Integration gives the stated log limit, also at zero. Optimizing first
over \(\sqrt B\) and then over \(t\) gives the second line.
The minimizing squared bias is \((z_f-vh_f)_+/h_f^2\).

Let \(\mathcal H_{\max}\) be the maximizing diagnostics in
\eqref{lb:mixed} with the nominal constraint deleted, retaining both
faces, and denote the maximum by \(m\). Compactness follows because
each difference column is unbiased on one of the two faces, so its
diagonal is bounded by \(C_{jj}q_v(1)\). The full Gram bounds used
above then apply. If \(m>\max_j s_jq_v(1)\), single-face values lie
strictly below \(m\). Each \(H\in\mathcal H_{\max}\) gives the closed
interval
\begin{equation}\label{lb:peakset}
 \mathcal B_i(H)=\{B\ge0:\ \mathcal W_{v,C}(H)+Bh_f/2
                            -A_v(\sqrt{Bz_f})\le1\}.
\end{equation}
On the canonical sequence \(d=vL+O(1)\), the exact set of global
maximizers, whenever this union has a member below contact, is
\(\bigcup_{H\in\mathcal H_{\max}}\mathcal B_i(H)\cap[0,B_i^*(v))\).
This follows by attainment in \eqref{lb:mixed} in both directions.
The scalar interval endpoints can be found by root finding on either
side of the minimizing squared bias. This description keeps distinct
the worst face value, the set of bias lengths that attain it, and the
contact where the competing label becomes statistically identifiable.

\begin{cor}\label{cor:labels-shape}
For \eqref{eq:ms-example} and \(v=1\), the sharp curve on either face
is nondecreasing up to one closed interval of global maxima, then
nonincreasing up to its left limit at contact. Its maximum lies in
\([2.153172433,2.153209613]\). The following intervals enclose the
two ends of the plateau and the contact, in units of \(c=\sqrt B\).
\[
 \begin{array}{c|cc|c}
 \text{reliable registry}&\text{left endpoint}&\text{right endpoint}
             &\sqrt{B_i^*(1)}\\ \hline
 1 &[2.4516,2.4816]&[2.9830,3.0002]&[3.14935336,3.14935337]\\
 2 &[2.2247,2.2513]&[2.8092,2.8235]&[2.91066820,2.91066821]
 \end{array}
\]
The two plateaus overlap. Requiring the width bound on either label
at the same bias length gives the maximum of the two curves, with
one global maximizing interval. This common bound has a single jump,
at \(\sqrt{B_1^*(1)}\). Its value there is \(F_{1,2}(B_1^*(1))\).
The nested-class radius on each face
follows its increasing part and stays at the peak thereafter.
\end{cor}

\begin{proof}
Change coordinates to the anchor and its two differences, of covariance
\(G\). A joint Gram has anchor diagonal \(x\), cross column \(z\), and
diagnostic block \(H\), with \(g=x-z^\top H^{-1}z\). For any pair
at a common \(H\), \(g(pS_1+(1-p)S_2)\) is quadratic in \(p\) with
quadratic coefficient \(-\Delta=-(z_1-z_2)^\top H^{-1}(z_1-z_2)\).
The anchor constraint gives \(\Delta\le4q_1(1)<19\). Every global
maximizing weight is interior because the pure values are at most
\(q_1(1)\max_i s_i<0.752\). Moving a globally maximizing pair to the
midpoint of its weight cell of length \(1/400\) costs at most
\(19/(4\cdot400^2)\).

Here are the rational certificates used in this proof. For a proposed
weight vector \(w=(1,w_D)\) and symmetric matrix \(E\), upper bound
the midpoint value plus \(\tr(EH)\) by splitting \(E=E_1+E_2\), with
\(p_1=p,p_2=1-p\). Let \(P_j\) be half the inverse of the clean
principal block of \(G\), padded by zeros. Put
\[
 U_j=(p_jww^\top+\operatorname{diag}(0,E_j)-e_jI)/\lambda_j,
 \qquad e_j\ge0,\quad\lambda_j>0 .
\]
If \(U_j\preceq P_j\) and \(G^{-1}-2U_j\succ0\), an upper bound is
\[
 \sum_{j=1}^2\{\lambda_j[1-\tfrac12\log\det(G(G^{-1}-2U_j))]+15e_j\}.
\]
Indeed \(\tr S_j\le q_1(1)(1+C_{11}+C_{22})<15\) by the clean
marginals, and \(\tr(U_j(S_j-T_j))\le\tr(P_j(S_j-T_j))\).
Maximization of the remaining central Gaussian conjugate gives the
display. A rational primal witness supplies the lower bound on the peak.
Taking \(E=0\) excludes all but one weight cell. Both signs of each
diagnostic coordinate functional on that cell enclose \emph{every}
globally maximizing \(H\) in
\[
 \begin{aligned}
 H_{11}&\in[2.933814,2.958333],& H_{22}&\in[3.303556,3.334844],\\
 H_{12}&\in[-0.924374,-0.901094].
 \end{aligned}
\]
At \(c_1^0=2.73\) on face 1 and \(c_2^0=2.53\) on face 2, the nominal
cost at all eight vertices is strictly below one. Convexity extends the
bound to the box. All the intervals \eqref{lb:peakset} on a given face
therefore contain the same interior length. Their union is an interval.
Compactness makes it closed. Vertex bounds and supporting planes at
the box center give the endpoint enclosures above. Strict diagnostic
witnesses at \(c=3.10,2.87\) place both plateaus below contact.
For contact itself, rational candidate diagnostics and positive normal
multipliers give upper bounds on \(B\) by summing the two supporting
inequalities. Mixing with the central pair gives the lower bounds.

To establish monotonicity on the entire overlap interval, first fix
\(p=1/2\) in \eqref{lb:mixed}. The optimum is concave in \(B\).
A primal witness at zero gives a value greater than \(0.98\). At
contact, the two typical full Gram lifts already give more than \(1.7\)
at this same weight. To verify the latter bound, use the contact box
from the supporting inequalities. The central cost has Hessian at
least \(1/(2\cdot11^2)\) in squared Frobenius norm when \(\tr H<11\),
and the angular contribution to \(N\) is convex in \(H\). Thus the slack
and gradient residual of the summed supporting inequalities also
bound the distance to the true contact diagnostic. In a typical lift
with mean length \(\sqrt b\) in column \(j\), the projection of that
mean on the observed diagnostic plane is
\[
 \frac{2b}{1+\sqrt{1+4b z_j}}\,ZC^{-1}e_j,\qquad Z^\top Z=H.
\]
This follows by maximizing the spherical tilt in \eqref{lb:radial}.
Conditional on its axial coordinate all remaining directions are
uniform, giving zero projection on the other fixed diagnostic
direction in the limit. The squared perpendicular norm tends to \(b\)
minus the squared norm of the displayed projection. The independent
all-study noise contributes \(s=(\one^\top\Gamma^{-1}\one)^{-1}\)
to the squared loss. Equivalently these same lifts follow from the
minimizing noncentral factors in \eqref{cfg:noncentral}. Use
\(b=B_i^*\) for the actual label and \(b=(z_j-h_j)_+/h_j^2\) for the
competing label. Projecting the difference of the two fitted centers
on the observed external difference gives the stated lower bound,
verified with rational intervals.

Concavity now gives \(M_{1,i}(B)>0.98\) throughout the overlap.
This exceeds the pure values. For any optimizing pair put
\(a=g(S_1)<0.539,\ b=g(S_2)<0.751\), and write \(m_0\) for its
value at its maximizing weight. The quadratic identity gives
\(m_0=a+(1-p)^2\Delta=b+p^2\Delta\), so
\(p/(1-p)=\sqrt{(m_0-b)/(m_0-a)}\). Thus every active weight is in
\([0.30,0.62]\). For each such \(p\), the separate certificate encloses
all maximizing diagnostics of the free program at that weight and
checks \(N_{1,i}(H,(c_i^0)^2)<1\) on the box. It uses 32 weight
intervals. On each cell \([l,r]\), the objective at an intermediate
weight is bounded above by linear interpolation of the endpoint
upper bounds plus \(19(r-l)^2/4\). A common primal tuple gives a
concave quadratic lower bound on the same cell. The six coordinate
perturbations then enclose the maximizers as above. The verified
upper bounds on the nominal costs are \(0.914305\) and \(0.860109\).
For fixed \(p\) the constrained value is concave in \(B\) and achieves
its free maximum at \((c_i^0)^2\). It is nondecreasing before this
point and nonincreasing afterwards. Maximizing over the active
weights preserves both inequalities. The claims for a hidden nominal
label and for nested classes follow by simultaneous attainment and
Corollary~\ref{cor:labels-nested}. The second contact falls strictly
inside the first registry's plateau. Between the two contacts the first
curve exceeds \(0.98\) and the second is below \(0.752\).
At and beyond the first contact the second revealed curve is the larger
one. To verify this, use its unwhitened pair estimate and residual
diagnostic, of covariance \(\left(\begin{smallmatrix}s_2&k\\k&V
\end{smallmatrix}\right)\), with \(s_2=1/6,\ k=-11/80\), \(V>0\). Put
\(q=q_1(1)\). A central Gram at anchor diagonal \(q s_2\) and typical
conditional regression has cross entry \(qk\), diagnostic diagonal
\(V+(q-1)k^2/s_2\), and cost one. Increase only its diagnostic diagonal
to \(V+B\). The joint cost remains at most one, and the diagnostic is
typical on the prescribed sphere. For \(B\ge8\) this gives
\[
 F_{1,2}(B)\ \ge\ q s_2-\frac{q^2 k^2}{V+B}
 >0.70>0.539>F_{1,1}(B).
\]
Continuity between the contacts follows from convex interpolation
at a strictly feasible common diagnostic. Thus the first face's jump
is the only discontinuity of the common bound.
\end{proof}

At one numerically maximizing diagnostic the feasible length intervals have endpoints near \(2.47,2.99\) and \(2.24,2.82\). The certified enclosures above cover the endpoints over all maximizing diagnostics. At the two contacts the left limits are numerically
about \(1.95,2.02\), and the values at contact on \(d=L+O(1)\) are
about \(0.536,0.745\), respectively. The normalized squared radii tend to
\(0.5384313\ldots\) and \(0.7508736\ldots\) at infinite bias.
For a width required under either label, the single jump goes from
about \(1.95153\) to \(0.74525\), followed by an increase to
\(0.7508736\ldots\).

The script \nolinkurl{label_bias_frontier.py} computes the numerical
curves. Run \nolinkurl{verify_label_bias.py} with the accompanying
\nolinkurl{label-bias-certificate.json} to check the stated bounds.
The verifier uses principal minors in rational arithmetic and
brackets logarithms by a power series with its remainder.

\subsection{Discontinuity in the three-study example}

\begin{cor}\label{cor:labels-jump}
In \eqref{eq:ms-example} with \(v=1\), on each face the left limit
at contact strictly exceeds \(s_iq_1(1)\), while the value at contact
on \(d=L+O(1)\) lies strictly below \(s_iq_1(1)\). Beyond contact the
sharp squared radius increases strictly to \(s_iq_1(1)\).
There is no function of the limiting dimension ratio and the scaled
bias length giving a sharp first-order constant on all sequences
\(d/L\to1\), even when the scaled bias length is fixed. Even on
\(d=L\) there is no function of the scaled length that approximates
all the separate shell benchmarks with uniformly vanishing error.
\end{cor}

\begin{proof}
Write \(q=q_1(1)\in(4.5052,4.5053)\). Set \(s=(\one^\top\Gamma^{-1}\one)^{-1}\) and \(\alpha=s\Gamma^{-1}\one\).
The all-study generalized least-squares observation has independent
noise of variance \(s/n\) per coordinate after taking the differences.
All three weights are positive in this design.

First \(B_i^*(v)\ge8C_{ff}\) for any design. Put the nominal mean
and a competing mean on the same row direction. Choose the free
competing coefficient to minimize their squared whitened distance,
which is \(B/C_{ff}\) by Gaussian marginal projection. Set \(Y\) to
the midpoint of the two mean factors and use central Gram \(T=vC\).
Both costs are at most \(B/(8C_{ff})\).

At contact take factor realizations of the two diagnostic inequalities,
one at the nominal squared length \(B_i^*\) and one at an optimizing
competing length. Represent their data by stacking \(Y\) above a square
root of \(T\). By rotating the realizations, the resulting two-column
data matrix \(Z\) can be taken to be the same on both faces since its
Gram is \(H_*\). Let \(P\) project on its span. Write \(b,b'\) for the
two bias vectors in these scaled factor coordinates. Projecting
\(ZC^{-1}e_f/h_f\), an estimate with mean \(b\) under the first
realization, gives
\[
 \|Pb\|\ge\sqrt{B_i^*-q/h_f}.
\]
This follows from the directional bound in the proof of
Theorem~\ref{th:labelbias}. The external difference in the two
realizations has means \(b\) and \(-b'\), up to a common sign.
Thus \(\|P(b+b')\|\le2\sqrt{q\,v_{12}}\), where
\(v_{12}=\Gamma_{11}+\Gamma_{22}-2\Gamma_{12}\).
Extend both realizations by the typical independent central Gram \(s\)
of the all-study estimate and its respective mean \(\alpha_f b\)
or \(\alpha_i b'\). Both full Gram costs stay within one. Averaging
the two squared losses at any common choice of weights gives at least
\[
 s+\tfrac14\|\alpha_f Pb-\alpha_i Pb'\|^2
 \ \ge\
 s+\tfrac14\left[
  (\alpha_i+\alpha_f)\sqrt{8C_{ff}-q/h_f}
                 -2\alpha_i\sqrt{qv_{12}}\right]_+^2 .
\]
Here the square root is real for both choices in \eqref{eq:ms-example}.
This bounds the closed mixed value and hence its left limit.
Substituting \(s=191/2235\), \(v_{12}=11/40\),
\((\alpha_1,\alpha_2)=(1320,790)/2235\), and
\((h_1,h_2)=(640,1640/3)/149\) gives lower bounds greater than
\(0.58,0.83\) respectively. The corresponding trusted-pair limits
are \(q(49/410)<0.539\) and \(q/6<0.752\).

For completeness, a known valid pair can still gain from any finite
bias length here. In its reduced model write \(T\) for the pair
estimate, \(Y\) for the residualized remaining difference of variance
one in whitened units, \(s_i\) for the anchor variance and \(k_i\)
for the anchor--diagnostic covariance. Before rescaling the diagnostic
these cross-covariances are \(-79/820\) and \(-11/80\).
In the program of Theorem~\ref{th:allorbits} write the entries of the
two-column Gram as \(x,z,y\). Its loss is \(x-z^2/y\), and all feasible
points have \(x\le q s_i\). Equality in this last bound requires that
the central anchor Gram equal \(x\) and that its cross Gram be
\(k_i x/s_i\). Indeed, for central anchor entry \(t\le x\) the joint
cost dominates \(\phi_1(t/s_i)+(x-t)/(2s_i)\), with equality at the
anchor boundary forcing \(t=x\) and the typical conditional regression.
A positive semidefinite residual with zero anchor diagonal has zero
cross entry. Thus \(z=k_i q\ne0\). At every finite \(B\), compactness
gives \(F_{1,i}(B)<q s_i\). Concavity of \(F\) in \(B\) follows since
its hypograph is the projection of the convex constraints for a single
face and a concave loss. It tends to \(q s_i\) by the large-bias limit.
Concavity together with the strict inequality at each finite point
implies strict increase.

Finally \(B_i^*(v)\) is strictly increasing in \(v\). In whitened
coordinates translate a feasible diagnostic \(H'\) to \(H'+aI\) when
increasing \(v\) by \(a>0\). At any nonzero tilt \(K\) the conjugate
objective changes by \(a\{\tr K+\tfrac12\log\det(I-2K)\}<0\).
Evaluating at the attained new tilt shows that every positive
fixed-mean cost decreases strictly. A zero new tilt gives zero cost.
Choosing an optimizing nuisance gives the same strict decrease for
the competing positive cost. At contact both costs consequently become
strict, permitting a further positive increase in \(B\).
Continuity follows from the compactness and interpolation used above.
Fix \(B=B_i^*(1)\). At fixed \(v<1\) close to one the revealed value
applies. At fixed \(v>1\) close to one, translate the contact diagnostic
and each joint Gram by \((v-1)C\) and \((v-1)\Gamma\), respectively.
The diagnostic constraints persist, the joint costs decrease by the
same conjugate argument at any fixed compatible mean, and \(g\) cannot
decrease under a positive semidefinite increment. Hence the lower
bound just obtained persists. Let these two choices of \(v\) tend
slowly to one, choosing \(d,L\) along a diagonal sequence using the
already proved away-from-contact limits. This proves nonuniqueness at
the same fixed bias. With \(d=L\), the points \(B_n=B_i^*(1)-1/L\)
have the revealed limit by the calibrated contact comparison.
The pointwise curve evaluated at these points tends instead to the
strictly larger left limit. This proves the failure of uniform
approximation even by a discontinuous limiting curve.
\end{proof}

\subsection{Bias lengths changing with the sample size}

For \(d=\tau L+O(1)\) the two values in Theorem~\ref{th:labelbias}
also describe approaches to contact from the left on two different
scales. Let \(\Delta_n=B_i^*(\tau)-B_n\downarrow0\).
If \(L\Delta_n=o(\log L)\), the revealed value applies. The change in
the logarithm of the tilted tail bound is \(O(1+L\Delta_n)\), absorbed
by its factor \(L^{-1/2}\). If \(L\Delta_n/\log L\to\infty\), the
closed left limit applies. To see the lower bound, interpolate a
maximizing contact tuple with the central tuple in proportion
\(\Delta_n/B_i^*(\tau)\). The three costs acquire margins of at least
this proportion. On compact sets bounded away from singularity the
central Wishart density with a fixed number of columns has logarithm
\(-L\mathcal W_{\tau,C}(T)+O(\log L)\) uniformly. Integrating the mean
factor over a ball of radius \(1/L\) gives the same error bound for the
lower densities at the optimized costs. All mean factors and the
central matrices used in this interpolation can be kept in compact
sets with positive minimum central eigenvalue. The common diagnostic
box and joint boxes of side proportional to \(1/L\) have polynomial
volumes, so the loss margin and the reflection argument survive.
The same calculation applies with a single maximizing face. The
upper limit follows from compactness with the closed costs.

For the design in \eqref{eq:ms-example} one can locate the change to
within \(O(1/L)\) in squared bias. To include a changing dimension
ratio put \(v=d/L\) and define
\[
 \rho_{v,i}(B)=\min_H\max\{N_{v,i}(H,B),J_{v,f}(H)\},\qquad
 z_n=L[1-\rho_{v,i}(B_n)]-\tfrac12\log L .
\]
When \(v\to1\), \(B_n\to B_i^*(1)\), the limit is the revealed value
if \(z_n\to-\infty\), and the closed left value if \(z_n\to+\infty\).
In particular, at \(d=L+O(1)\) the center of the transition is
\[
 B_i^*(1)-\beta_i\,\frac{\log L}{L},\qquad
 \beta_i=\frac{1}{2\rho_{1,i}'(B_i^*(1))}.
\]
The two coefficients are approximately \(4.805\) and \(4.104\).

Here is a proof retaining the polynomial probability factor. Near
the contact of either face, the optimizing competing squared length
\((z_i-vh_i)/h_i^2\) is positive, as can also be checked in the
contact enclosures above. Both costs are smooth there. At their
common minimum they have opposing nonzero gradients. Write
\(\nabla_H N+w\nabla_H J=0\), \(w>0\). The minimizing \(H_B\) and
the multiplier vary smoothly near contact, also with \(v\).
Indeed, in the equations for stationarity and \(N=J\) the weighted
Hessian in \(H\) is positive definite by strict curvature of the
central cost in \(N\). The border is the nonzero gradient of \(N-J\)
when the two objective weights are normalized to sum to one.
The bordered system is invertible. Convexity identifies the local
solution as the unique global optimizer. In particular
\(\rho'=\partial_B N/(1+w)>0\) at contact, with \(w=1/t\) for the
two tilts above. The upper bound follows from the calibrated contact
test. Writing \(\Delta=B_i^*(v)-B_n\), its nominal rejection probability
divided by \(\delta\) is bounded by a fixed constant times
\[
 \exp\{L\Delta\,\partial_B N-\tfrac12(1+w)\log L\}.
\]
For nonnegative \(\Delta\) with \(z_n\to-\infty\) one has
\(\Delta=O((\log L)/L)\), so the Taylor expansion of \(\rho\) has error
\(O(L\Delta^2)=o(1)\) in the exponent. Negative \(\Delta\) only
improves the test.

For the converse use the nominal orbit and the competing orbit of
the minimizing length at \(H_B\), with a uniform direction on each
orbit. Uniformly on compact positive definite sets, their diagnostic
densities are bounded above and below by constant multiples of
\(L^{3/2}\exp(-L N_{v,j}(H,b))\) for the respective lengths \(b\).
The central density has this prefactor by Stirling's formula and the
three-dimensional Wishart density. In the spherical likelihood ratio
the maximizer stays strictly between \(-1\) and \(1\), with curvature
bounded away from zero. Integration over an interval of width
\(L^{-1/2}\), and the corresponding Gaussian upper bound, cancel
the normalization of the spherical coordinate density.
Around \(H_B\) take a box of width \(1/L\) in the common normal and
\(1/\sqrt L\) in each of the two tangent directions. Both orbit costs
equal \(\rho\) at its center and have collinear gradients there.
Their variation on the box is \(O(1/L)\). Each density times the
volume of the box is therefore uniformly comparable to
\(L^{-1/2}e^{-\rho L}\), which exceeds \(\delta\) by a diverging
factor in the asserted lower regime.

At the limiting contact the competing joint slice has exactly one
Gram \(S_f^*\). All its cost is spent on the diagnostic and the
minimizing length is unique by \eqref{lb:radial}. For this fixed
length, the full-mean-factor contraction at the optimizing diagnostic
tilt has unique central Gram \(vQ\) and tilted factor \(MQ\) in
whitened coordinates, by strictness of the Gaussian quadratic and
central log-determinant minimizations in \eqref{cfg:noncentral}.
Indeed, for the whitened tilt \(K\), put \(Q=(I-2K)^{-1}\).
Subtracting \(\tr[K(T+Y^\top Y)]\) from the whitened cost separates
the two minimizations. Their first-order equations are
\(vT^{-1}=I-2K\) and \(Y(I-2K)=M\). Each objective is strictly convex.
Extending to the independent all-study estimate at zero additional
cost fixes its typical central variance, regression and mean factor.
These equalities determine the entire Gram. Conditional on \(H\)
in the shrinking box the competing full Gram concentrates at this
lift. More explicitly, the tilted spherical coordinate concentrates
at its unique maximizing value, its projection on a further fixed
unit vector is \(o_P(1)\), and the independent all-study Gaussian
noise has typical norm and \(o_P(1)\) projection on each of finitely
many bounded factor columns. These conclusions hold uniformly on the
box by the same curvature bound and Gaussian concentration.

On the true face \(J_{1,i}(H_*)<1\). Otherwise \(J_{1,i}\le N_{1,i}\)
and differentiability at equality would give the same gradient.
Both profiled costs vanish at \(H=C\), which is strictly inside
their sublevels. Their gradients at \(H_*\) could not then be
opposite. Hence any optimizing true-face matrix at contact can be
perturbed, at this same diagnostic, to a strictly feasible \(S_i\)
while preserving any strict loss margin below the closed optimum.
If the revealed value already supplies this lower bound, no mixture
is needed. Otherwise fix a width below the closed optimum and pick
this \(S_i\), \(S_f^*\) and a mixture with a positive loss margin.
The nominal width guarantee forces small reports on a fraction
\(1-o(1)\) of the box in normalized Lebesgue measure. The strict
true-face alternative has joint density at least \(e^{-(1-\eta)L}\)
on a fixed neighborhood of \(S_i\), also over this shrinking diagnostic
box. Honesty and reflection force the fraction of small reports whose
projected loss at \(S_i\) exceeds the trial width by a fixed squared
margin to vanish. For the other reports the projected loss at
\(S_f^*\) exceeds the width by a fixed margin, by the mixture
inequality. Neighborhoods of these two positive definite matrices
can be chosen to dominate \(1-\epsilon\) times each matrix, so this
comparison is uniform even over unbounded proposed weights. Competing
conditional concentration and reflection now force misses on at least
\(1/2-o(1)\) of the remaining reports on the box. Its probability
lower bound contradicts honesty. This gives the entire closed left
value, with the reverse bound from compactness.

The finite-sample question in the intervening window has an exact
answer that retains the confidence budget itself. Here is a reduction
whose integration dimensions stay fixed even when \(d\) grows.
Use the scaled all-study estimate and whitened difference data \(Z\).
Writing \(a_f=C^{-1/2}e_f\), on a state \(\ell=(i,B)\) their means
are the scaled target plus \(\alpha_f\sqrt B\,u\) and
\(\sqrt B\,u a_f^\top\), respectively. The former has independent
noise of covariance \(sI/L\), and the noise in \(Z\) has independent
\(N(0,1/L)\) entries. In this paragraph put \(H=Z^\top Z\) and
\(\psi_d(t)=\mathbb E\exp(tU_1)\) for uniform \(U\) on the unit sphere.
Relative to the central law \(P_0^H\), the density of this Gram is
\[
 f_\ell(H)=e^{-LB\|a_f\|^2/2}
       \psi_d\!\left(L\sqrt{B a_f^\top H a_f}\right).
\]
Choose the two columns of \(ZH^{-1/2}\) as the first coordinate axes.
For \(d\ge4\), the first three coordinates \(z\) of the uniform
direction have density proportional to
\((1-\|z\|^2)^{(d-5)/2}\) on the open unit ball in \(\mathbb R^3\).
Given the data, the conditional density is obtained by multiplying by
\[
 \frac{\exp(L\sqrt B\,z_{1:2}^\top H^{1/2}a_f)}
 {\psi_d(L\sqrt{Ba_f^\top Ha_f})}.
\]
For a center offset with first coordinates \(x\in\mathbb R^2\) and
perpendicular length \(l\ge0\), let \(p_\ell(t,x,l,H)\) be the
expectation under this tilted density of
\[
 \Pr\{\chi_d^2(\lambda)\le Lt^2/s\},\qquad
 \lambda=\tfrac Ls\{\|x\|^2+l^2+\alpha_f^2B+
               2\alpha_f\sqrt B(x^\top z_{1:2}+lz_3)\}.
\]
Thus \(p_\ell\) is the conditional coverage of a ball of scaled
radius \(t\). To prescribe any collection of caps \(w_\ell\) in these
units take \(w_\ell=\infty\) wherever only coverage is required. At
the common zero-bias state use the smaller prescribed cap. For a finite
prior \(\pi\) on labels and nonnegative squared lengths put
\(W_\ell=\pi_\ell f_\ell(H)\) and let \(\mathcal T_\pi\) be the
distinct finite cap values on its support. Define
\begin{align}
 S(\pi,w)=\int\max\bigg\{&
    \sum_{w_\ell=\infty}W_\ell,\notag\\[-2pt]
 &\max_{t\in\mathcal T_\pi}\
    \sup_{x\in\mathbb R^2,\ l\ge0}
    \sum_{\ell:w_\ell\ge t} W_\ell p_\ell(t,x,l,H)
                         \bigg\}\,dP_0^H .\label{lb:finite}
\end{align}
Omit the finite maximum if \(\mathcal T_\pi\) is empty. Then
\(1-\inf_\pi S(\pi,w)\) is the exact minimax joint failure probability.
Taking just one finite cap and inverting at \(e^{-L}\) gives the
individual sharp radius at any moving shell. Taking all the caps at
once gives a necessary and sufficient condition for joint attainment
at that sample size. The finite prior is optimized over a scalar
length and a binary label. The data integral and the direction
integral each have dimension three.

To prove the assertion, translation averaging as in
Proposition~\ref{pr:loc} removes dependence of the offset rule on the
all-study location. It suffices first to do this on each finite list
of orbits, since rotations of the bounded means on that list give uniform
cube-translation errors tending to zero. Haar averaging then makes
the direction uniform on each orbit and the rule equivariant. The
stabilizer of \(Z\) is transitive on perpendicular vectors of any
fixed length, giving the coordinates \((x,l)\) above. For a finite
prior the optimum at a fixed data record uses the whole space or one
of the prescribed finite radii, since increasing a radius to the
next cap can only improve coverage among its eligible states. This
gives \eqref{lb:finite}. The compact randomized-kernel minimax and
finite-intersection argument of Propositions~\ref{pr:loc}
and~\ref{pr:profilefeasible}, applied to the orbit states, gives the
assertion for arbitrary cap collections, including attainment. This
formula also distinguishes two different assertions about uniformity.
Corollary~\ref{cor:labels-jump} rules out a limiting one-variable curve.
Comparison to a separate, sample-size-dependent optimum at each shell
is a different decision problem, for which \eqref{lb:finite} retains
the full joint feasibility constraint.

\subsection{Perturbing the study covariance}\label{sup:perturb}
The jump in the three-study example persists if the precisions and correlations are changed slightly. We give the argument for the common width as well as for the two label-specific widths. In this subsection \(v=1\); the continuity assertions below also hold locally for \(v>0\).

\begin{cor}\label{sup:open}
There exists an open set of positive definite study covariances containing \eqref{eq:ms-example} such that on \(d=L+O(1)\) both label-specific limiting curves have a downward jump at their own contact. The common curve has a downward jump at the larger contact and increases strictly after it.
\end{cor}
\begin{proof}
Write \(C=D^\top\Gamma D\). On a compact neighborhood in \((\Gamma,v)\) all relevant covariance matrices are bounded and bounded away from singularity. Formula \eqref{lb:radial} gives continuity of both diagnostic costs in \((H,B,\Gamma,v)\), including at zero length. At contact the covariance-marginal bounds in Theorem~\ref{th:labelbias} bound \(B,H\) uniformly. A bounded nominal cost excludes singular \(H\) uniformly by the central factor representation. Therefore any limit of contact tuples is feasible for the limiting design. For the reverse inequality interpolate a limiting contact tuple toward \((vC,0)\), taking any fixed small positive interpolation proportion. Both costs are now strictly below one, and strict feasibility persists for nearby designs. Letting the proportion decrease to zero proves continuity of \(B_i^*\). Uniqueness of the optimizing \(H_*\) then gives its continuity. In fact the contact lengths are locally Lipschitz. On the compact positive definite sets just obtained the costs are locally Lipschitz in covariance and \(v\), by \eqref{lb:radial}. A change of size \(\epsilon\) therefore raises each cost by at most \(c\epsilon\). Interpolation with the central pair for the new parameters in proportion \(2c\epsilon\) restores feasibility, at a loss \(O(\epsilon)\) in \(B\). Interchange the two designs to get the opposite inequality.

At contact consider the typical extension of the diagnostic on each of the two orbits used in the proof of Corollary~\ref{cor:labels-shape}. The nominal squared length is \(B_i^*\). On the competitor it is \((z_j-vh_j)_+/h_j^2\), which is continuous. For clarity write \(Z=H_*^{1/2}\) with columns representing the unwhitened differences. At squared length \(b\) in column \(j\), the projection of the mean onto this plane is
\[
  m_\parallel=\frac{2b}{v+\sqrt{v^2+4bz_j}}\,
                    Z C^{-1} e_j .
\]
This follows by maximizing the spherical tilt. In coordinates consisting of the all-study GLS observation and the differences, the typical full Gram has upper diagonal \(sv+\alpha_j^2b\), cross row \(\alpha_j m_\parallel^\top Z\), and diagnostic block \(H_*\). The GLS variance \(s\) and weights \(\alpha\) are smooth in \(\Gamma\). Returning to the original study coordinates is an invertible, continuously varying congruence. This constructs continuous feasible Grams on the two faces, even though a full slice can have more than one element.

At \eqref{eq:ms-example} the rational lower bounds for \(g\) at the equal mixture of these two Grams exceed \(1.73\) on each nominal label. They persist above, for example, \(1.5\) in a neighborhood. The two revealed values never exceed \(q_1\max_j s_j\), which is below \(0.752\) at the original design and below \(0.9\) nearby. Theorem~\ref{th:labelbias} therefore separates the left limit from the value at each contact. The contacts are distinct and remain in the same order locally. At the larger contact, both labels have their revealed values, whereas the common left limit is at least the left limit on the label reaching its contact. This gives the common jump. Finally the two reduced anchor--diagnostic cross-covariances are nonzero at \eqref{eq:ms-example} and remain nonzero locally. The strict-increase proof of Corollary~\ref{cor:labels-jump} used only this nonzero covariance, concavity and the infinite-bias limit. Both revealed curves increase strictly, hence so does their maximum above the larger contact.
\end{proof}

\section{The radius at every bias in high dimension}\label{sec:strength}
Keep the two independent measurements \eqref{gaussmodel} and require coverage for every \(b\in\R^d\), irrespective of its norm. Let \(R(r)\) be the smallest width bound for which the joint event of coverage and small width has probability at least \(1-e^{-L}\) for all translations and all \(\|b\|=r\). It is permissible to use a different procedure when taking each individual infimum. Attainment of their entire curve by one procedure is a stronger assertion. In this section \(d/L\to\infty\).

\begin{theorem}\label{th:fullstrength}
Write \(p=nr^2/d\), and define
\[
 a(p)=\frac{1+p}{2+p},\qquad
 c(p)=\frac{4\sqrt{1+p}}{(2+p)^2}
       +\frac{2\sqrt{p^2+2p+2}}{2+p}.
\]
Uniformly for \(0\le r<\infty\),
\begin{equation}\label{eq:fullstrength}
 nR(r)^2=d\,a(p)+\sqrt{dL}\{c(p)+o(1)\}.
\end{equation}
A single confidence ball, using neither \(r\) nor an upper bound on \(r\), attains this expansion simultaneously on all spheres. Replacing the sphere by \(\|b\|\le r\) gives the same expansion. Coverage throughout is over the unrestricted bias class.
\end{theorem}

At \(p=0\) the coefficient is \(1+\sqrt2\); as \(p\to\infty\) it tends to \(2\). The leading term retains the dependence on \(p\), including when it diverges slowly. For example, at \(nr^2=z\sqrt{dL}\) with fixed \(z\ge0\), the squared radius in units \(1/n\) is \(d/2+(1+\sqrt2+z/4+o(1))\sqrt{dL}\). This is a profile in the \emph{actual} bias under unrestricted honesty. A procedure informed of a binding upper bound on bias can satisfy a different coverage requirement, as in Theorem~\ref{th:diffuse}.

\begin{proof}
Use noise units (\(n=1\)), and normalize Gram entries by \(d\) in this proof only. Write \(U=X-\theta,\ V=Y-\theta,\ x=\|U\|^2/d,\ y=\|V\|^2/d,\ z=U^\top V/d,\ t=\|Y-X\|^2/d\). Put \(e=\sqrt{L/d}\) and
\[
 q=x-z^2/y,\qquad v=z/\sqrt y .
\]
Then \(dq\sim\chi^2_{d-1},\ \sqrt d\,v\sim N(0,1)\); the two are independent of each other and of \(y\). Further \(t=q+(\sqrt y-v)^2\). A zero \(y\) has probability zero.

Here is a finite-sample implementable rule for \(d\ge2\). Let \(u_0=(d-1)/d\), \(J_u(q)=(q-u-u\log(q/u))/2\), \(h=L/(1+L)\) and \(k_L=\{L+\log4+2\log[2(1+L)]\}/h\). Use the region
\[
 d\{J_{u_0}(q)+v^2/2\}\le k_L .
\]
It contains the true \(q,v\) with probability at least \(1-e^{-L}/4\), uniformly in \(b\). Indeed the two summands times \(d\) have tails bounded by \(2e^{-x}\) individually by central chi-square or normal Chernoff inequalities. Independence gives the bound by exponential Markov at \(h\) as in Proposition~\ref{pr:finitegauss}. At an observed \(t\), use center \(X+\lambda(Y-X)\), \(\lambda=1/\max(1,t)\). The squared radius divided by \(d\) is the maximum of
\[
 x+2\lambda(z-x)+\lambda^2t,\qquad
 x=q+v^2,\quad z=v\sqrt y
\]
over this region and \(y\ge0\) satisfying \(t=q+(\sqrt y-v)^2\). An empty set can use radius zero. This optimization is compact at every fixed \(t\); the existential constraints, or direct maximization over the two possible square roots, give a Borel rule. The coverage conclusion holds at every bias.

For the width bound, put \(T=2+p,\ A=1+p\), and introduce local coordinates
\[
 U_1=(q-1)/e,\qquad U_2=v/e,\qquad H=(t-T)/(e\sqrt A).
\]
Throughout the accepted \(q,v\) region, \(U_1^2/4+U_2^2/2\le1+o(1)\) uniformly. This follows by the scalar Taylor expansion of \(J_{u_0}\) on \(q=1+O(e)\); \(1/d=o(e)\). At the true shell \(t\sim 2\chi^2_d(dp/2)/d\), where the parameter in parentheses is the noncentrality. The Gaussian squared-norm bounds \eqref{eq:twogausstails} at \(L+\log 8\) give \(|H|\le4+o(1)\), except on probability \(e^{-L}/4\), uniformly in \(p\). On this event \(t>1\) eventually. For bounded \(U_1,U_2,H\) the positive square root is uniquely \(\sqrt y=v+\sqrt{t-q}\) and \(y=A+O(e\sqrt A)\) in relative-noise units, uniformly in \(p\ge0\). The minimum over all affine weights and the loss at the prescribed weight both have the expansion
\begin{equation}\label{eq:fibertaylor}
 a(p)+e\left\{\frac{p}{T}U_1+\frac{2\sqrt A}{T}U_2+
                       \frac{\sqrt A}{T^2}H\right\}+O(e^2).
\end{equation}
Indeed the minimum is \(g=x-(x-z)^2/t\). The excess at \(1/t\) is \((1-x+z)^2/t=O(e^2)\). Expanding \(x=1+eU_1+O(e^2),\ z=e\sqrt A\,U_2+O(e^2)\) and \(1/t\) gives the formula; \(\sqrt A/T\) and \(A/T\) are bounded uniformly. Maximizing the first two linear terms over the ellipse gives \(2\sqrt{p^2+2p+2}/T\). The last term supplies \(4\sqrt A/T^2\). Combining the coverage and shell events proves the uniform upper bound.

For completeness we give a local density bound without requiring \(\log d=o(L)\) or bounding \(p\). If \(N\sim\chi^2_d(dB)\), the density of
\[
 H_B=\frac{N-d(1+B)}{\sqrt{d(1+2B)L}}
\]
on every fixed compact set of values \(h_0\) is at least \(\exp\{-[h_0^2/4+o(1)]L\}\), uniformly in \(B\ge0\). To prove this, tilt \(N\) by \(\exp(sN)\) so its mean is the desired argument. The exact cumulant is \(-d\log(1-2s)/2+dBs/(1-2s)\). Its second derivative at zero is \(2d(1+2B)\); its third derivative for \(|s|\le1/8\) is \(O(d(1+2B))\). Inverting its first derivative gives \(s=O(\sqrt{L/[d(1+2B)]})\) and the tilt cost \((h_0^2/4+o(1))L\), uniformly. Under the tilt the variable is a scaled noncentral chi-square with scale \(1+o(1)\) and new noncentrality \(dB/(1-2s)\). At its mean a \(\chi^2_d(dB')\) density is at least \(c/\sqrt{d(1+B')}\), uniformly. For \(B'\le1\) decompose it as \(\chi^2_{d-1}+(Z+\sqrt{dB'})^2\) and integrate over \(|Z|\le1\); the central density is bounded below by \(c/\sqrt d\) within a fixed number of standard deviations of its mean by Stirling's formula. For \(B'\ge1\) instead keep the central summand within \(\sqrt d\) of its mean, an event of constant probability. The density of the shifted normal square at the remaining argument is at least \(c/\sqrt{dB'}\) by its positive square root. The Jacobian to \(H_B\) now leaves a factor of order \(\sqrt L\), whose logarithm is \(o(L)\). This proves the claimed bound. It also gives the corresponding bound for \(U_1\) with cost \(U_1^2/4\); \(U_2\) has the exact Gaussian local cost \(U_2^2/2\).

Consider any sequence \(p\ge0\), possibly diverging. For a small fixed \(\eta>0\) take \(H_*=4(1-\eta)\) and choose \(u_*,v_*\ge0\) achieving \(1-\eta\) times the maximum of the first two terms of \eqref{eq:fibertaylor} on the unit ellipse. Thus \(u_*^2/4+v_*^2/2=(1-\eta)^2\). Put
\[
  t_*=T+e\sqrt A H_*,\quad q_*=1+eu_*,
  \quad y_*=(ev_*+\sqrt{t_*-q_*})^2 .
\]
For \(\eta<1/4\) and large indices, \(y_*\ge1\) since \(u_*\le2\). Use an alternative bias of squared length \(d(y_*-1)\), which is allowed by unrestricted honesty. Near the tuple, the coordinate transformation
\[
 (U_1,U_2,H)\longmapsto
 (U_1,U_2,(y-y_*)/(e\sqrt{1+2(y_*-1)}))
\]
has Jacobian bounded above and below by positive constants uniform in \(p\); this follows by differentiating \(y=(eU_2+\sqrt{t-q})^2\), using \(y_*\asymp A\). More explicitly put \(w=\sqrt{t-q}\), \(\ell=\sqrt{2y_*-1}\). Its derivatives in the order \(H,U_1,U_2\) are
\[
  \frac{\sqrt{Ay}}{w\ell},\qquad -\frac{\sqrt y}{w\ell},\qquad
  \frac{2\sqrt y}{\ell}.
\]
They are bounded on a fixed small box, and the first stays bounded away from zero. Under the alternative the last component has its mean at zero. The preceding local density bounds and independence give joint density at least \(e^{-(1-\eta')L}\) on such a box, for some \(\eta'>0\), by choosing the box small enough depending on \(\eta\). At the target shell the marginal density of \(H\) on the same interval also exceeds \(e^{-(1-\eta')L}\), since \(H=2H_{p/2}\) in law. These bounds use dimensionless coordinates throughout.

Average a putative rule over translations and rotations as in Theorem~\ref{th:gram}, using the target and alternative shell orbits at each index. Given the difference, the projected center uses some coefficient on \(Y-X\); the probability of a report within the proposed radius depends only on \(H\). Its complement has integral \(o(1)\) over the common \(H\) interval by the target-shell density. On the alternative box every projected-center loss is at least \(g\); reflection through the observed difference gives a miss on at least half the small reports if \(g\) exceeds the proposed squared radius. Formula \eqref{eq:fibertaylor} puts \(g\) within \(O(\eta)e+o(e)\) below the upper coefficient there, with an absolute constant independent of \(p\). The joint density bound forces a miss probability larger than \(e^{-L}\) for any smaller proposed coefficient with a fixed strict margin. Since \(\eta\) is arbitrary this proves the lower bound along every sequence, hence uniformly.

For a closed ball of target biases the sphere is included. For the upper bound maximize \(a(v)+e c(v)\) over \(0\le v\le p\). This differs from \(a(p)+e c(p)\) by \(o(e)\) uniformly: along any sequences with \(a(p)-a(v)=O(e)\), both arguments converge along a further subsequence to the same point of the compactified interval \([0,\infty]\), since \(a\) is continuous and strictly increasing there. The function \(c\) is continuous on that interval, so \(c(v)-c(p)=o(1)\). Larger differences in \(a\) cannot increase the maximum. This gives the stated ball assertion.
\end{proof}

\section{Arbitrarily large biases on an unknown set of coordinates}\label{sec:sparsebias}
The radius on a norm sphere is a worst case over its directions. If large distortions occur on only a few coordinates, the same honest procedure can often promise more. We retain the coverage requirement for \emph{all} biases, including dense biases. A basis is specified in which the number of biased coordinates is measured; their locations, magnitudes and signs are unknown. Write \(R_s(r)\) for the minimax joint width on \(\{\|b\|_0\le s,\|b\|=r\}\) in \eqref{gaussmodel} with unrestricted honesty. For nonempty shells take \(1\le s\le d\). All assertions below are uniform in \(r\), including arbitrarily fast divergence.

\begin{theorem}\label{th:sparsebias}
If \(d/L\to\tau\in(0,\infty)\) and \(s=o(d)\), then
\[
           \sup_{r\ge0}\left|\frac{n R_s(r)^2}{L}-G_\tau(\infty)\right|\to0 .
\]
If \(d/L\to\infty\) and \(s=o(d)\), then \(n R_s(r)^2/d\to1/2\). Under \(s\log(ed/s)=o(L)\) in this latter regime the sharp expansion is, uniformly,
\[
 n R_s(r)^2=d/2+(1+\sqrt2+o(1))\sqrt{dL}.
\]
In each assertion the width bound holds even on the union of the shells over all \(r\). One procedure attains these sparse bounds together with the dense norm profiles, without knowing \(r\), \(s\), or the support.
\end{theorem}

For instance, in the critical regime an arbitrarily large error in a single unidentified coordinate costs no additional first-order radius relative to zero bias. For unrestricted directions the radius at very large bias tends to the trusted radius. The two guarantees can be achieved by the same reported ball. Earlier sparse confidence-set problems include adaptation to sparsity of the \emph{target} in regression \cite{nicklsparse}; here the target is unrestricted and it is an auxiliary bias which can be sparse.

\begin{proof}
For any specified vector \(b_0\), the width optimum at that single vector under full honesty equals the zero-bias optimum exactly: translate \(Y\) by \(-b_0\), or reverse the translation. Every nonempty shell therefore has the lower bound \(R_0(L)\) of the unrestricted honest problem. Theorems~\ref{th:gauss} and~\ref{th:diffuse} give all three required lower bounds.

First fix a candidate support \(J\), \(a=|J|\ge1\). Ignore the auxiliary observation on \(J\), using \(X_J\) there. Write \(u=n\|(X-\theta)_J\|^2/L\). On its complement let \(S\) be the two-column error Gram in units \(L/n\), with \(t,g\) as in \eqref{tg}. Write \(\tau_b=(d-a)/L,\ \tau_b'=(d-a-1)/L,\ \tau_a=a/L\). A finite Gaussian construction for \(d-a\ge2\) uses the diagnostic and joint cutoffs in Proposition~\ref{pr:finitegauss}, with the following changes. Use \(\tau_b\) in the diagnostic and radial costs and \(\tau_b'\) in the perpendicular cost. Add \(J_{\tau_a}(u)\) to the joint cost \(\widetilde I_\infty(S)\), and use four instead of three independent costs in the exponential moment cutoff. Thus, for \(h=L/(1+L)\), maximize \(u+g(S)\) subject to
\[
 LJ_{\tau_b}(t/2)\le L+\log4,\qquad
 L\{J_{\tau_a}(u)+\widetilde I_\infty(S)\}
       \le \{L+\log2+4\log[2(1+L)]\}/h .
\]
Upon accepting the first inequality use the maximizer's supporting weights on the complement, and use the square root of the maximized value in physical units as radius. Otherwise report the whole space. The additional central cost is independent of the other three and has the same two-sided Chernoff bound. The supporting hyperplane for \(u+g\) has linear \(u\) coefficient one. This proves coverage uniformly over every bias, including ones outside the putative support. If the true support is contained in \(J\), the central diagnostic and joint-cost bounds also give the nominal joint-width guarantee. At \(a=0\) use the original two-source rule. At \(d-a<2\) one may use the trusted ball.

In the critical regime \(a=o(L)\), all feasible \(u\) stay bounded, and for \(u_L\to u\ge0\), \(\liminf J_{\tau_a}(u_L)\ge u/2\) (use its formula for \(u>0\) and nonnegativity at zero). The bulk Gram matrices stay in a compact subset of the positive definite cone by the argument for Proposition~\ref{pr:finitegauss}. Each limit therefore satisfies \(I_\infty(S)+u/2\le1,\ J_\tau(t/2)\le1\). To compare to the zero-bias problem form \(S'=S+u\one\one^\top\). This preserves \(t\), and \(g(S')=g(S)+u\). Its perpendicular term \(x-z^2/y=\min_h (1,h)S(1,h)^\top\) can only increase, while \(K_\infty(y)\) is nonincreasing. Hence \(I_\infty(S')\le I_\infty(S)+u/2\). The definition \eqref{front} bounds every limit objective by \(G_\tau(\infty)\), as needed. This use of a shared error budget is important when \(d\) and \(L\) have comparable sizes.

For \(d/L\to\infty\), another candidate at each \(J\) uses a trusted Gaussian ball on \(J\) and a globally honest two-source ball on the complement. Center the full ball at the concatenation of the two centers, and add their squared radii, splitting the allowed error between them. Once the candidate's log error level \(L'\) is fixed, the trusted coordinates use squared radius \(O((a+L')/n)\) by \eqref{eq:twogausstails}. If \(J\) contains all biases and \(a+L'=o(d)\), the complement has zero bias and contributes \((1+o(1))(d-a)/(2n)\) by Theorem~\ref{th:fullstrength}. If \(a=o(L)\), \(L'=L+o(L)\), this same theorem gives the second-order expansion, since \(a+L'=o(\sqrt{dL})\).

To cover unknown supports, assign a total weight proportional to \(1/(a+1)^2\) to each size \(a\), divided uniformly among the \(\binom da\) supports. Reserve fixed positive shares for the unrestricted norm-profile rules and the trusted rule. Split each support's share between the two candidates just described. Run each candidate at a fixed fraction of its weighted error level and select a ball with smallest reported radius, using deterministic ties. With total probability at least \(1-e^{-L}/2\) every candidate covers, by a union bound. The remaining half pays for the chosen benchmark candidate's own width event, for each class separately. The effective log error for a support of size \(a\) is
\[
 L'=L+\log\binom da+2\log(a+1)+O(1).
\]
In the critical regime \(a\le s=o(d)\) makes \(L'=L+o(L)\), and in the high-dimensional regime it gives \(a+L'=o(d)\); the stronger entropy condition gives \(L'=L+o(L)\) there as well. Dense candidates incur only an \(O(1)\) change in \(L\), which preserves each displayed sharp limit and expansion. This proves simultaneous attainment. For \(d=o(L)\), Theorem~\ref{th:trace} and the single-vector lower bound already make the trusted radius first-order sharp for every nonempty bias class.
\end{proof}

\section{Several studies below the confidence exponent}\label{sec:lowsources}
If the total observation dimension is small relative to \(L\), the Gaussian noise at the confidence boundary is described by one ellipsoid. This yields a different sharp formula for the unknown-label problem. It also permits arbitrary correlations among \emph{all} target coordinates and studies in a single experiment.

Observe \(Z\sim N_p(\mu,\Omega/n)\) with known covariance \(\Omega\succeq0\). There is an always trusted study measuring \(\theta\in\R^d\), so the target is identifiable from \(\mu\). The full class \(\mathcal M\) of allowed population means is the union of the prescribed validity faces; \(\mathcal M_J\subseteq\mathcal M\) is the class on which width is required, with sources in \(J\) valid. Both classes are homogeneous and the target \(\theta(\mu)\) is linear. Write \(|x|_\Omega^2=x^\top\Omega^\dagger x\) for \(x\in\operatorname{range}\Omega\) and \(|x|_\Omega=\infty\) otherwise. For \(z\in\R^p\), define
\begin{align}
 U_t(z)&=\{\theta(\mu):\mu\in\mathcal M,\ |z-\mu|_\Omega\le t\},\notag\\
 D_J(t)&=\sup_{z:\ \exists\mu\in\mathcal M_J,\ |z-\mu|_\Omega\le t}
              \rad U_t(z).
 \label{eq:low-source-geom}
\end{align}
The radius of \(U_t(z)\) is that of its smallest enclosing ball. Homogeneity gives \(D_J(t)=tD_J(1)\) for \(t>0\). Each set is a finite union of compact, possibly degenerate ellipsoids. It is contained in the trusted marginal ellipsoid with shape \(\Omega_{00}\). In particular its affine dimension is at most \(a=\operatorname{rank}\Omega_{00}\).

\begin{theorem}\label{th:lowsources}
Put \(k=\operatorname{rank}\Omega\). At every sample size,
\[
 \bigl[\Phi^{-1}(1-\delta)-\Phi^{-1}(1-1/[2(a+2)])\bigr]_+D_J(1)
 \ \le\ \sqrt n\,R_J
 \ \le\ \chi_{k,1-\delta}\,D_J(1),
\]
where \(\chi_{k,1-\delta}\) is the central chi norm quantile (zero if \(k=0\)). Consequently if \(L\to\infty\) and \(k=o(L)\), then
\[
 R_J=(1+o(1))\sqrt{2L/n}\,D_J(1)
\]
uniformly over nominal faces and covariance designs. One ball attains all the upper bounds without knowing any label. The number of studies may grow subject to the condition on \(k\). If honesty allows all biases outside the trusted study, the sharp first-order radius at every individual bias vector, and on every nonempty class of bias vectors, is \(\sqrt{2L\|\Omega_{00}\|_{\rm op}/n}\).
\end{theorem}
\begin{proof}
Work first in noise units (\(n=1\)). Take \(t_+\) to be the \(1-e^{-L}\) quantile of \(\chi_k\). At the observed \(z\) report the smallest enclosing ball of \(U_{t_+}(z)\), using any fixed report if the set is empty. Existence and measurability follow by enumerating the finitely many faces, projecting each ellipsoid, and minimizing the maximum over its nonempty images. Equivalently, on each of the finitely many Borel sets specifying which faces meet the ellipsoid, this is a continuous coercive minimization in the center with Borel dependence on \(z\) and a unique Euclidean enclosing center. On the event \(|Z-\mu|_\Omega\le t_+\) the ball covers and its radius is at most \(D_J(t_+)\) for every \(J\) containing this state. The central chi-square exponential bound gives \(t_+\le(1+o(1))\sqrt{2L}\).

For the converse let \(t_-\) be the positive part of the difference of normal quantiles in the statement. A zero value is immediate. Otherwise choose any \(w<D_J(t_-)\) and a witness \(z\) in \eqref{eq:low-source-geom}. At most \(a+1\) full-model states with means within distance \(t_-\) of \(z\) have targets whose enclosing radius exceeds \(w\). Indeed the radius-\(w\) balls centered at all targets have empty intersection in their common affine subspace. Compactness gives a finite sublist, and the contact-point argument in Theorem~\ref{th:finite} gives the stated size. Add one nominal state whose mean is within \(t_-\) of \(z\). Put \(Q=N(z,\Omega)\), which can have a mean outside the model. For any chosen state \(P=N(\mu,\Omega)\), the two measures are equivalent on their common affine support. The Gaussian likelihood ratio is monotone in the one-dimensional projection along the whitened displacement \(\Delta=|z-\mu|_\Omega\). Among events \(E\) of \(P\)-probability at most \(\delta\), a threshold on this projection maximizes \(Q(E)\), with value \(\Phi(\Phi^{-1}(\delta)+\Delta)\). This also holds with independent randomization and at \(\Delta=0\). By the choice of \(t_-\) the bound is at most \(1/[2(a+2)]\). Apply it to each miss and to the one nominal joint failure. With positive \(Q\)-probability a putative ball of width \(w\) would cover all the selected targets, a contradiction. This proves \(R_J\ge D_J(t_-)\) in noise units. If \(k=o(L)\), the central chi upper bound and the normal quantile asymptotic squeeze the two factors between \((1-o(1))\sqrt{2L}\) and \((1+o(1))\sqrt{2L}\), since \(a\le k\). If \(k=0\) the target is observed precisely. Restoring \(n\) gives the theorem.

Under unrestricted auxiliary bias the projection of the full ellipsoid on the target is the trusted marginal ellipsoid, with radius \(t\sqrt{\|\Omega_{00}\|_{\rm op}}\) for every \(z\). For an arbitrary nonempty nominal bias class select any one of its states and use its own mean as \(z\) in the preceding lower argument. This does not require the nominal class to be homogeneous. The trusted Gaussian ball gives the same upper bound for every state.
\end{proof}

The low-dimensional formula gives a simple threshold for unknown reliability. Suppose there is an allowed full-model face \(A\) whose intersection with the nominal \(J\) consists only of the trusted study. Then
\[
                D_J(1)=\sqrt{\|\Omega_{00}\|_{\rm op}}.
\]
To see this, project the unit noise ellipsoid onto the trusted coordinates. Choose a displacement \(h\) in the full ellipsoid whose trusted component is a longest radius of that projection. Construct one mean in \(\mathcal M_J\) and one on face \(A\) differing by \(2h\), with targets differing by \(2h_0\). On each non-anchor column at least one of the two means is unrestricted, so this is possible column by column. Their midpoint is at distance at most one from either state and its possible targets include both ends. The trusted marginal radius bounds the enclosing radius above. In particular, if at least \(q\) among \(K\) external studies are guaranteed valid and \(2q\le K\), every nominal face specifying just \(q\) valid auxiliaries has the trusted-study radius to first order. This holds even for strongly correlated studies. For the same promise in sufficiently high dimension, \eqref{eq:oracleface} gives the precision of the \(q\) reliable auxiliaries together with the anchor.

For an arbitrary positive definite \(\Omega\), let \(E_A\) replicate a target into the studies in \(A\), let \(W_A=(E_A^\top\Omega_{AA}^{-1}E_A)^{-1}\), and put \(\widehat\theta_A=W_A E_A^\top\Omega_{AA}^{-1}z_A\), \(h_A=|z_A-E_A\widehat\theta_A|_{\Omega_{AA}}^2\). The contribution of \(A\) to \(U_1(z)\) is the ellipsoid \(|\theta-\widehat\theta_A|_{W_A}^2\le1-h_A\), empty when \(h_A>1\), by marginal projection and completion of squares. In \eqref{eq:low-source-geom} one may set \(z_0=0\) by translation. If a column \(j\) belongs to some feasible face, its norm is then bounded by \(\|(P_j-P_0)\Omega^{1/2}\|_{\rm op}\), where \(P_j\) extracts that study: its difference from the anchor is the corresponding projection of a feasible unit noise. Setting columns outside all feasible faces to zero preserves every original feasible ellipsoid and the nominal feasibility; any new faces can only enlarge the radius. Thus the outer supremum may be restricted to an explicitly bounded closed box. Feasibility on \(J\) is closed and the radius of the union is upper semicontinuous there, by compactness of the face ellipsoids, so the supremum is attained.

In the replicated model with positive definite covariance \(\Gamma\) across sources, write \(z_A\) for the matrix of \(d\)-vectors with study labels \(A\). Let \(c_A=\one^\top\Gamma_{AA}^{-1}\one\), \(\widehat\theta_A=z_A\Gamma_{AA}^{-1}\one/c_A\), and \(h_A=\|(z_A-\widehat\theta_A\one^\top)\Gamma_{AA}^{-1/2}\|_F^2\). Profiling the unused columns and completing the quadratic in the target gives
\[
 U_1(z)=\bigcup_{\substack{A\in\mathcal A\\h_A\le1}}
      \bigl\{\theta:\|\theta-\widehat\theta_A\|^2\le(1-h_A)/c_A\bigr\}.
\]
Thus the expression \eqref{eq:low-source-geom} has a direct evaluation: over \(z\) with \(h_J\le1\), maximize the enclosing radius of this union. At fixed \(z\) that radius equals \(\min_u\max_{A:h_A\le1}\{\|u-\widehat\theta_A\|+\sqrt{(1-h_A)/c_A}\}\). All formulas use the given known covariance, without a lower bound on its smallest eigenvalue uniform in the design. Proposition~\ref{pr:profilefeasible} also gives an exact, generally larger, optimization for arbitrary finite dimension and confidence.

\section{The high-dimensional radius for many studies}\label{sec:gramoracle}
The identities of the unbiased studies do not describe the whole fusion problem. Two biased studies may drift in the same direction or in opposite directions. A single observed matrix of differences determines how much precision can be retained when enough target coordinates are observed. This section allows the number of studies to grow.

Write \(m=K+1\), including study \(0\) as the always valid source. Let \(Z=[X_0,\ldots,X_K]\) have means \(\theta+b_i,\ b_0=0\), with \(\theta\) unrestricted. In a block of \(d\) coordinates the rows of the Gaussian noise are independent, with known positive definite \(m\times m\) covariance \(\Gamma/n\). The covariance may vary with the experiment and includes arbitrary correlations between studies in the block. The joint shape of the biases is \(G=M^\top M/d\), with \(M=\sqrt n[b_0,\ldots,b_K]\); its zero row and column correspond to the trusted source. The class at \(G\) includes every orientation with this Gram matrix. All biases, including configurations with no valid external studies, are allowed by the coverage obligation.

Let \(D\) denote the \(m\times K\) matrix with columns \(e_j-e_0,\ 1\le j\le K\), and let \(P\) drop coordinate zero. Define
\[
 \begin{aligned}
 A_\Gamma&=\|\Gamma^{-1/2}P^\top(D^\top\Gamma D)P\Gamma^{-1/2}\|_{\rm op},
 & x&=L+\log2+m\log9,\\
 \epsilon&=4\{\sqrt{x/d}+x/d\},
 & \zeta&=\epsilon\max(1,A_\Gamma).
 \end{aligned}
\]
For \(V\succ0\) put \(v(V)=(\one^\top V^{-1}\one)^{-1}\). This is the least value of \(w^\top Vw\) over weights with \(\one^\top w=1\).

\begin{theorem}\label{th:gramoracle}
If \(\zeta<1\) and \(e^{-L}<1/3\), the squared width optimum on each feasible Gram orbit is bracketed by
\[
 \frac dn(1-\epsilon)v(\Gamma+G)\quad\hbox{and}\quad
 \frac dn\frac{(1+\epsilon)(1+\zeta)}{1-\zeta}\,v(\Gamma+G).
\]
One fully honest procedure attains all the upper bounds simultaneously. Thus when \(\zeta\to0\) the exact first-order radius squared is \(d\,v(\Gamma+G)/n\), with uniform relative error over all Gram matrices, including diverging ones. For \(\Gamma=I_m\) it suffices that \(m^2(m+L)=o(d)\). For fixed \(K,\Gamma\) it suffices that \(K+L=o(d)\).
\end{theorem}
\begin{proof}
Let \(S=(n/d)(Z-\theta\one^\top)^\top(Z-\theta\one^\top)\) and \(V=\Gamma+G\). For any fixed \(w\), \(dw^\top Sw\) is a squared Gaussian norm with covariance \(w^\top\Gamma w\,I_d\) and squared displacement \(d\,w^\top Gw\). Formula \eqref{eq:twogausstails} shows that the difference from \(dw^\top Vw\), relative to this mean, is at most \(2\sqrt{x/d}+2x/d\) outside probability \(2e^{-x}\). Take a \(1/4\)-net in the unit sphere of \(V\)-coordinates, of size at most \(9^m\). The net bound for the operator norm of a symmetric quadratic form gives, with probability \(1-e^{-L}\) or greater,
\[
              (1-\epsilon)V\preceq S\preceq(1+\epsilon)V.
\]
Only the proof uses the unknown \(V\) in choosing this net.

The observable difference Gram is \(H=(n/d)(ZD)^\top(ZD)=D^\top SD\). Set \(\widehat V=\Gamma+P^\top(H-D^\top\Gamma D)P\). Since \(G\) has a zero first row and column, \(P^\top D^\top GDP=G\). On the same event
\[
 |w^\top(\widehat V-V)w|\le
  \epsilon\,w^\top\{G+P^\top D^\top\Gamma DP\}w\le\zeta w^\top Vw .
\]
If \(\widehat V\succ0\), use center \(Z\widehat w\), where \(\widehat w=\widehat V^{-1}\one/(\one^\top\widehat V^{-1}\one)\), and report radius squared \((d/n)(1+\epsilon)v(\widehat V)/(1-\zeta)\). Otherwise report the whole space. The two displayed matrix comparisons imply both coverage and the asserted width for every \(G\) on this same event. When \(\Gamma=I_m\) the design factor is \(m\).

For the converse, average over translations and over rotations of an arbitrary bias configuration with the specified \(G\), as in Theorem~\ref{th:gram}. Equivalently, use the Haar mixture of those rotations as a single invariant noise law and then a growing translation cube. An equivariant reporting kernel, conditional on \(ZD\), has an offset from \(X_0\) invariant under reflection through the span of \(ZD\). Projecting the offset onto this span gives an affine weighted center. For the two reflected offsets, at least one squared error is at least the projected squared error, by the parallelogram identity. On the displayed matrix event the latter is at least \((d/n)(1-\epsilon)v(V)\) regardless of weights. A smaller joint-width threshold would therefore give success probability at most \(1-(1-e^{-L})/2<1-e^{-L}\), even allowing non-affine randomized rules. Translation averaging errors can be made arbitrarily small at each index, preserving this strict inequality. This proves the lower bound.
\end{proof}

If only a particular subset \(J\) of sources (including \(0\)) is correct and the others have arbitrary biases, the worst sharp squared radius on this face is
\begin{equation}\label{eq:oracleface}
                (1+o(1))\frac dn\,(\one_J^\top\Gamma_{JJ}^{-1}\one_J)^{-1}.
\end{equation}
Using only weights supported on \(J\) bounds \(v(\Gamma+G)\) above by the displayed variance. For the reverse bound take \(G\) equal to \(tI\) on \(J^c\) and zero elsewhere, then send \(t\) to infinity at each index. The dimension condition permits these orthogonal biases. The same procedure works on every face without knowing its identity. If the only known fact is that at least \(q\) external sources are correct, maximize \eqref{eq:oracleface} over subsets of \(q\) external sources together with the anchor. For independent studies of equal precision the worst radius squared is asymptotic to \(d/[n(q+1)]\). The lower proof used only each individual orbit, so knowledge of the promise does not improve this first-order result.

For two external studies of unit independent noise, let their squared bias norms both equal \(p d/n\) and their angle have cosine \(h\). Direct minimization in the common external weight gives
\[
             v(I+G)=\frac{1+p(1+h)}{3+p(1+h)} .
\]
At \(p=2\) the squared constants are \(5/7\) for parallel biases and \(1/3\) for opposite biases, although both external studies are biased in both cases. In a single external study the formula reduces to \(v(I+G)=(1+p)/(2+p)\), the leading term of Theorem~\ref{th:fullstrength}.

The result also permits \(J_0\) independent known feature blocks, of dimensions \(d_j\), with unrelated study covariance matrices \(\Gamma_j/n\). The \(\Gamma_j\) need not have common eigenspaces. Use \(x=L+\log(2J_0)+m\log9\) and form \(\epsilon_j,\zeta_j,G_j\) separately in each block. Stack the block centers and add their squared radii. If \(\max_j\zeta_j\to0\), the joint sharp width squared on every orbit is
\[
       (1+o(1))\,\frac1n\sum_{j=1}^{J_0}d_j
               (\one^\top(\Gamma_j+G_j)^{-1}\one)^{-1}.
\]
The upper comparison holds simultaneously in all blocks by a union bound. For the lower bound reflect the perpendicular components in all blocks at once under the product rotation group, and use their joint matrix event. The factor \(1/2\) in the reflection argument is unchanged. For a class specified by norm or support constraints on the block Gram matrices one takes the supremum of this expression over the feasible tuples. This deduction uses the uniform relative error and that the class contains the corresponding rotations.

\section{A design criterion for borrowing with unrestricted bias}\label{sec:design}
A trial may measure some coordinates precisely and others poorly. An auxiliary study with an unrestricted systematic error can be used to reduce the radius at zero error only if it reveals enough of the noise in the trusted study. The relevant amount is a trace that can be calculated before observing either study.

In units absorbing the standard \(1/\sqrt n\) scale, observe a trusted vector \(T\) and a diagnostic \(D\) with Gaussian law, means \((\theta,b)\), and covariance
\begin{equation}\label{eq:designcov}
 \begin{pmatrix}\Sigma&K\\K^\top&I_m\end{pmatrix}\succeq0,\qquad
 \theta\in\R^d,\quad b\in\R^m .
\end{equation}
Here and below the asymptotic statements concern sequences of experiments. An auxiliary vector with a known linear dependence on \(\theta\) becomes a diagnostic by subtracting that linear function of \(T\). Any known nonsingular diagnostic covariance can then be whitened. We allow \(\Sigma\ne0\) to be singular. Write \(R_0(L)\) for the minimax radius with uniform coverage and joint width at \(b=0\) at error probability \(\delta=e^{-L}\). More precisely, we minimize \(r\) over all randomized balls \(\mathcal C\) satisfying
\[
 \inf_{\theta,b}\Prob_{\theta,b}(\theta\in\mathcal C)\ge1-\delta,\qquad
 \inf_{\theta}\Prob_{\theta,0}(\theta\in\mathcal C,\ \rad(\mathcal C)\le r)\ge1-\delta.
\]
Write \(R_{\rm all}\) when the second guarantee is also required throughout the allowed bias set. Let \(q_L(S)\) be the \(1-e^{-L}\) quantile of \(\norm{N(0,S)}\). If zero bias were known, regressing out \(D\) would remove \(K K^\top\) from the covariance of \(T\).

\begin{theorem}\label{th:trace}
Let \(L\to\infty\). The target and diagnostic dimensions, covariance eigenvalues and eigenspaces may vary arbitrarily with the index. Then
\begin{equation}\label{eq:traceiff}
 \limsup\frac{R_0(L)}{q_L(\Sigma)}<1
 \quad\Longleftrightarrow\quad
 \liminf\frac{\tr(KK^\top)}{\tr\Sigma+L\norm{\Sigma}_{\rm op}}>0 .
\end{equation}
If the trace ratio tends to zero, the radius ratio tends to one. The improvement in the forward construction is uniform given any fixed positive lower bound on the trace ratio. Requiring small width at every \(b\) gives the trusted radius \(q_L(\Sigma)\) exactly. No simultaneous diagonalization or lower eigenvalue bound is needed.
\end{theorem}

For two independent coefficient vectors with noise covariances \(S_1,S_2\), the numerator is \(\tr\{S_1(S_1+S_2)^\dagger S_1\}\), obtained by using their difference on the range of \(S_1+S_2\) as the diagnostic. The dagger denotes the Moore--Penrose inverse. A deterministic component of that difference can be checked exactly. For a trusted isotropic measurement and independent auxiliary moment with mean \(F\theta+b\) and identity noise, it is \(\sum_j a_j^2/(1+a_j^2)\), where \(a_j\) are the singular values of \(F\). A direction measured very accurately in the auxiliary moment contributes nearly one. A weakly measured direction contributes about \(a_j^2\). Theorem~\ref{th:trace} determines whether the aggregate is large enough for a fixed proportional reduction. Section~\ref{sec:spectral} calculates how the gain varies with the measurement strengths.

A single precisely measured direction illustrates the lower bound. Let
\(\Sigma=e_1e_1^\top,\ T=\theta+e_1 g,\ D=b+g\) with \(g\sim N(0,1)\).
Knowing \(b=0\) recovers \(\theta\) exactly. A rule covering every \(b\) still needs \((1+o(1))\Phi^{-1}(1-e^{-L}/2)\) at zero bias. Adding independent variance \(L^{-2}\) in each of \(O(L)\) perpendicular directions makes the trusted covariance nonsingular and retains the separation.

\section{The cost of checking for bias in many directions}\label{sec:many}
Two covariance matrices play different roles in \eqref{eq:designcov}. Put \(S=KK^\top\) and \(C=\Sigma-S\). The error in the center \(T-KD\) has covariance \(C\) and bias \(-Kb\). The observable \(KD\) measures this bias with covariance \(S\). These covariances govern both the uncertainty remaining after correction and the cost of deciding when to make that correction.

For unrestricted bias we have the following bound with an absolute constant, uniformly over dimensions and shapes at \(L\ge1\):
\begin{equation}\label{eq:traceenvelope}
 \left|R_0^2-\tr C\right|\ \le\
 c\left\{\sqrt{\tr\Sigma\,\norm{\Sigma}_{\rm op}L}
                    +\norm{\Sigma}_{\rm op} L\right\}.
\end{equation}
Thus if \(\tr\Sigma/(L\norm{\Sigma}_{\rm op})\to\infty\), the fraction of trusted squared radius saved at zero bias is \(\tr S/\tr\Sigma+o(1)\). When almost all the noise can be corrected, this first-order comparison can leave the entire remaining radius undetermined. The next theorem resolves that case when the fluctuations of squared lengths are spread across sufficiently many directions.

The zero-noise experiment has both radii zero. Otherwise let \(f_S=\norm S_{\rm F}=\sqrt{\tr(S^2)}\), \(f_C=\norm C_{\rm F}\), \(f=(f_S^2+f_C^2)^{1/2}>0\). Consider the condition
\begin{equation}\label{eq:diffuse}
      \sqrt L\max(\norm S_{\rm op},\norm C_{\rm op})=o(f).
\end{equation}
It controls the largest direction relative to the fluctuations of a squared error. The matrices may have different eigenspaces. When a bias bound is supplied in this section it is on \(\norm{K b}\), the actual displacement of the corrected center in the target metric.

\begin{theorem}\label{th:diffuse}
Under \eqref{eq:diffuse} and \(L\to\infty\), with unrestricted bias the sharp expansion is
\begin{equation}\label{eq:secondorder}
 R_0^2=\tr C+2\sqrt L\{f_S+\sqrt{f_S^2+f_C^2}\}+o(f\sqrt L).
\end{equation}
For a known band \(\norm{Kb}^2\le w_n\), suppose \(w_n/(f\sqrt L)\to B\in[0,\infty]\), \(f_S/f\to\alpha\in[0,1]\), and set \(\gamma=\sqrt{1-\alpha^2}\). For the band-wide result also take \(\tr S/(f\sqrt L)\to p\in[0,\infty]\). Then
\begin{equation}\label{eq:diffuseband}
 \frac{R_{\rm all}^2-\tr C}{f\sqrt L}\ \longrightarrow\
       2\gamma+\frac{Bp}{B+p}.
\end{equation}
The fraction is zero if either argument is zero, equals the finite argument if the other is infinite, and is infinite if both are infinite. A positive \(\alpha\) entails \(p=\infty\).

The nominal radius at every \(B\) satisfies \(R_0^2=\tr C+s(B)f\sqrt L+o(f\sqrt L)\). If \(\alpha=0\) then \(s(B)=2\). For \(\alpha>0\),
\begin{equation}\label{eq:diffuseprofile}
 s(B)=\max_{\substack{0\le z\le B\\j(z)\le1}}
         \{z+2\gamma\sqrt{1-j(z)}\},\qquad
 j(z)=\frac{(z-2\alpha)_+^2}{4\alpha^2}.
\end{equation}
If \(\gamma>0\), the two second-order constants first separate beyond \(B=2\alpha\). The nominal constant grows strictly until \(B=2\alpha+2\alpha^2\), and equals \(2\alpha+2\) afterwards. If \(\gamma=0\), \(s(B)=\min(B,4)\); separation and saturation occur at the same bandwidth.
\end{theorem}

\begin{figure}[htbp]
 \centering
 \includegraphics[width=.94\linewidth]{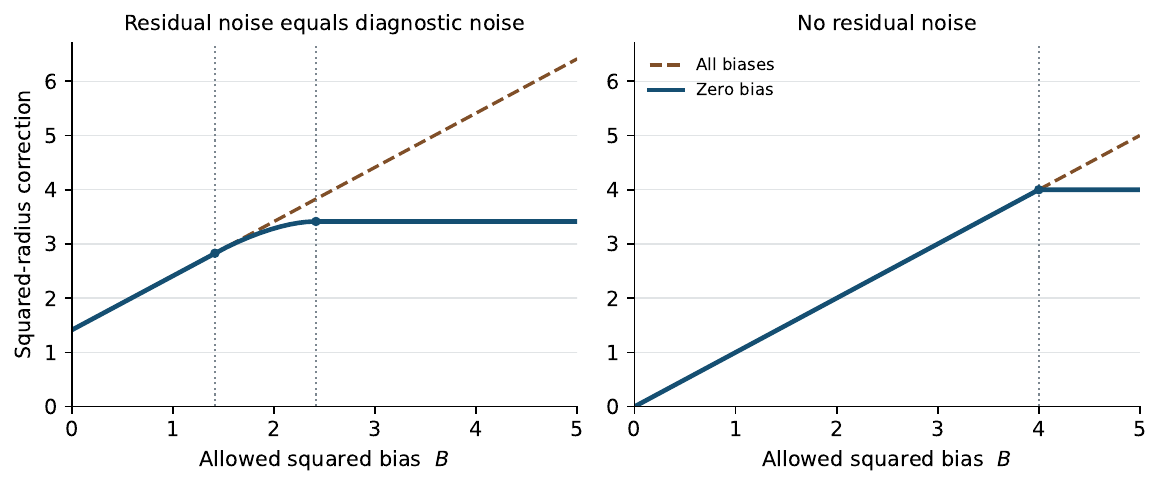}
 \caption{Sharp squared-radius corrections after subtracting \(\tr C\) and dividing by \(f\sqrt L\). On the left \(S=C=I\); separation starts at \(B=\sqrt2\) and saturation at \(B=\sqrt2+1\). On the right \(S=I,C=0\) and both thresholds are \(4\). In both panels \(d/L\to\infty\).}\label{fig:many}
\end{figure}

For example, consider the ideal diagnostic \(T=\theta+g,\ D=b+g,\ g\sim N(0,I_d)\). Knowing that \(b=0\) would give the target exactly. If \(d/L\to\infty\) and the bias is unrestricted, the smallest honest radius at zero bias is instead \((2+o(1))(dL)^{1/4}\). In this example a loss of precision comes entirely from the need to check the second measurement. If the independent corrected-center noise has covariance \(\sigma^2 I_d\) and \(S=I_d\), its nominal squared radius is
\[
 \sigma^2d+\big\{2+2\sqrt{1+\sigma^4}+o(1)\big\}\sqrt{dL}
\]
for fixed \(\sigma\ge0\). The correction term includes both the diagnostic and the error of the corrected center. Figure~\ref{fig:many} shows how residual noise splits a single threshold into two.

For two independent studies of equal precision \(I_d/n\) with means \(\theta,\theta+h\), take \(D=\sqrt{n/2}(X-Y)\). Then \(S=C=I_d/(2n)\), \(\norm{K b}^2=\norm h^2/4\). In the original measurement units, at \(d/L\to\infty\),
\begin{equation}\label{eq:twostudysecond}
 R_0^2=\frac{d}{2n}+(1+\sqrt2)\frac{\sqrt{dL}}{n}
                    +o\big(\sqrt{dL}/n\big)
\end{equation}
for unrestricted bias. Knowing \(h=0\) gives coefficient \(1\) on \(\sqrt{dL}/n\). Thus the extra squared radius required by honesty is \((\sqrt2+o(1))\sqrt{dL}/n\). With a bound \(\norm h\le\rho_n\), write \(a=n\rho_n^2/\sqrt{dL}\). The two thresholds on this scale are \(4\) and \(4+2\sqrt2\). Equation~\eqref{eq:twostudysecond} also gives an expansion of the critical-dimension function from Section~\ref{sec:two-source}: \(G_\tau(\infty)=\tau/2+(1+\sqrt2+o(1))\sqrt\tau\) as \(\tau\to\infty\). Indeed for any diverging sequence of fixed ratios, choose \(L\) sufficiently large at each ratio to approximate its defining limit to within \(o(\sqrt\tau)\), then apply \eqref{eq:twostudysecond} to this diagonal sequence.

For the orthogonal regression submodel, Baraud's finite-sample confidence ball uses a chi-square test and bounds the joint probability of accepting the model and missing the target by multiplying two independent tail probabilities \cite[Lemma~2.1]{baraud}. That construction already gives the upper-bound mechanism in the projection case. Our lower bound allows every data-dependent center and radius. It gives the same constants across the bias band for \(C,S\) with arbitrary relative eigenspaces.

The role of \(\sqrt{\sum_i\lambda_i(S)^2}\) in testing against a dense Gaussian signal is classical. Laurent, Loub\`es and Marteau develop separation rates for testing with heterogeneous variances \cite{het}. Cai and Low give minimax lower bounds and constructions for the expected squared radius of adaptive confidence balls \cite{clballs}. Here the nominal requirement puts radius and coverage on the same event at error \(e^{-L}\). In the proof the cost of accepting a biased diagnostic and the cost of missing the target after acceptance enter with their respective error exponents. This gives both constants in the transition in \eqref{eq:diffuseprofile}.

\section{An explicit radius for low-rank moment misspecification}\label{sec:rank}
In a model with many moment restrictions, the directions in which misspecification affects the estimator can be far fewer than the number of restrictions. One scalar optimization determines the entire bias curve in that case, even when the covariance and the moment maps have unrelated eigenspaces.

Observe the independent anchor and diagnostic
\begin{equation}\label{eq:indep-canonical}
 Y=\theta+A u+G,\qquad D=B u+Z,\qquad
 G\sim N(0,C),\quad Z\sim N(0,I_m),\quad G\perp Z .
\end{equation}
Here \(u\in\R^k,\ \norm u\le M\), with finite \(M\ge0\). The matrices \(A,B\) can be rectangular and rank deficient; \(C\succeq0\). Put \(P_s=I-2C/s,\ k_C(h)=-\frac12\log\det(I-2hC)\). Write \(R_{\rm all}\) for the minimax radius with the width requirement at every \(u\), and \(r_A=\operatorname{rank}A\). Define
\begin{align}
 H(s)&=s\{L+k_C(1/s)\},&
 E(s)&=\big[\lambda_{\max}\{A^\top P_s^{-1}A-\tfrac s2 B^\top B\}\big]_+,\notag\\
 V(M,L)&=\inf_{s>2\norm C_{\rm op}}\{H(s)+M^2 E(s)\}. \label{eq:lowrank}
\end{align}
Thus the optimization uses the spectrum of the known noise and a largest eigenvalue, both in the original loss metric.

\begin{theorem}\label{th:lowrank}
Uniformly over such designs and bandwidths, as \(L\to\infty\),
\[
 (1-o(1))V(M,L)\ \le\ R_0^2\ \le\ R_{\rm all}^2\
 \le (1+\eta)\left\{1+\frac{r_A}{2L}\log(1+1/\eta)\right\}V(M,L)
 \qquad(\eta>0).
\]
The right inequality holds at finite confidence and uses a fixed affine center. In particular for \(r_A=o(L)\), both squared radii equal \((1+o(1))V(M,L)\) for every sequence of bandwidths. There is no dimension bound in this Gaussian theorem.
\end{theorem}
The proof in Section~\ref{sec:designproof} constructs the affine correction and identifies a single pair of opposed biases that gives the lower bound.

\subsection{Thresholds for low-rank misspecification}
For \(C\ne0\) and \(\ker B\subseteq\ker A\), let \(T_f=AB^\dagger\), \(s_f=2\norm{C+T_fT_f^\top}_{\rm op}\), and let \(s_0\) minimize \(H\). There is a direct decision from these two numbers. If \(s_0\ge s_f\), \(V(M,L)=H(s_0)\) for all bandwidths. If \(s_0<s_f\), it increases strictly in \(M^2\) up to
\begin{equation}\label{eq:lostgate}
 M_*^2=\frac{H'(s_f)}{-E'_-(s_f)}
\end{equation}
and equals \(H(s_f)\) from then on. These are exact statements about the finite-\(L\) proxy in \eqref{eq:lowrank}; a change in that proxy is visible in the first-order radius when its relative size persists in the limit.

Indeed \(E(s)=0\) exactly when \(A^\top P_s^{-1}A\preceq (s/2)B^\top B\). Since \(A=T_fB\) and \(T_f\) vanishes on the complement of \(\operatorname{range} B\), this means \(C+T_fT_f^\top\preceq(s/2)I\). The function \(H\) is strictly convex, and \(E\) is convex and nonincreasing. Restricting the nuisance to \((\ker B)^\perp\) removes shared zero directions; on this space the active derivative from the left at \(s_f>2\norm C\) is strictly negative since \(B^\top B\succ0\) and \((P_s^{-1})'\preceq0\). The one-sided derivatives at \(s_f\) give \eqref{eq:lostgate}. Before this value every minimizer has \(E(s)>0\); the infimum of the affine objectives is concave in \(M^2\), so it increases strictly up to its plateau. If a direction in \(\ker B\) has nonzero image under \(A\), the term \(M^2E(s)\) is bounded below by \(M^2\norm{A v}^2\) for a fixed unit \(v\in\ker B\), and there is no finite plateau as \(M\) increases. Under \(\ker B\subseteq\ker A\) the low-rank equality also holds for unrestricted \(u\): apply the lower bound at arbitrarily large finite \(M\), and use \(Y-T_fD\) and the same determinant bound at any \(s\ge s_f,\ s>2\norm C_{\rm op}\) for the upper bound.

For example, take \(C=I_d,\ A=e_1,\ B=1\). If \(d/L\to\tau\in(0,\infty)\) then \(s_f=4\) and \(H'(4)=L-d(1-\log2)/2\). For \(\tau<2/(1-\log2)\) the nominal and band-wide curves rise together and saturate together; their limiting squared values at zero and at infinity, divided by \(L\), are \(q_+(\tau)\) and \(4+2\tau\log2\). Here \(q_+(\tau)\) solves \(q-\tau-\tau\log(q/\tau)=2\) with \(q>\tau\). The saturation bandwidth satisfies \(M_*^2/L\to1-\tau(1-\log2)/2\). For \(\tau\ge2/(1-\log2)\) all bandwidths have the same first-order radius (at equality use continuity of the objectives). Replacing \(e_1\) by the identity and allowing a bias in every coordinate gives exactly the equal-noise two-source experiment of Section~\ref{sec:two-source} after taking its orthogonal sum and difference, up to scale. Its two distinct thresholds occur at rank comparable to \(L\). Thus the order \(o(L)\) in Theorem~\ref{th:lowrank} is sharp as a uniform condition precluding a separation. High rank alone does not ensure a gain; Theorem~\ref{th:trace} uses the strength of the directions as well.

\subsection{Reading the matrices from a moment design}
Take independent observations with mean \(F\theta+H_0\eta\) and known covariance \(\Omega\succ0\), with \(F\) of full column rank. A row of \(H_0\) which is zero represents an exactly specified moment. In units \(\sqrt n\) take \(U=\Omega^{-1/2}F,\ H_1=\Omega^{-1/2}H_0\), \(C=(U^\top U)^{-1}\), \(A=CU^\top H_1\), \(B=Q_\perp^\top H_1\), where \(Q_\perp\) has orthonormal columns spanning \(\operatorname{range}(U)^\perp\). Apply \((CU^\top,Q_\perp^\top)\) to \(\sqrt n\,\Omega^{-1/2}\overline W\), stacking the two maps vertically. The resulting anchor and diagnostic have \eqref{eq:indep-canonical} exactly for Gaussian rows, with parameter \(\sqrt n\,\theta\) and \(u=\sqrt n\,\eta\). The transformation is invertible on the sample mean and the raw Gaussian residuals are ancillary. Divide the resulting radii by \(\sqrt n\) for \(\theta\). An ellipsoidal bound on \(\eta\) can be incorporated in \(H_0\) by a change of nuisance coordinates. Section~\ref{sec:raw} gives the same answer uniformly for a raw-sample class including non-Gaussian rows. Thus the relevant rank bound can be checked on \(F^\top\Omega^{-1}H_0\) in the original design.

\section{Borrowing at different measurement strengths}\label{sec:spectral}
The trace criterion answers whether a fixed gain is possible. Its size depends on where the auxiliary information lies. To compute it, consider independent Gaussian measurements
\begin{equation}\label{eq:spectralobs}
 X\sim N(\theta,I_d/n),\qquad Y\sim N(F\theta+b,I_d/n),\qquad
 \norm b\le\rho_n .
\end{equation}
Here \(F\) is a known square matrix, with unrestricted singular vectors. Orthogonal changes of coordinates in the two studies preserve both norms. We may thus take \(F\) diagonal with its singular values on the diagonal. Set \(c_n=\sqrt{n/L}\rho_n\to c\in[0,\infty]\). First suppose there are \(J\) blocks, with \(J\) fixed, singular value \(a_{j,n}\to a_j\ge0\), and size \(d_j/L\to\tau_j>0\). The strengths and block sizes need not be equal.

Write \(J_{\tau,B}(y)\) for the radial rate from \eqref{nb}, and \(J_\tau=J_{\tau,0}\). In block \(j\), let \(S_j=\left(\begin{smallmatrix}x_j&z_j\\z_j&y_j\end{smallmatrix}\right)\) be the Gram matrix of \(\sqrt{n/L}(X-\theta)_j,\sqrt{n/L}(Y-F\theta)_j\). Put
\begin{align*}
 t_j&=a_j^2x_j+y_j-2a_jz_j,\qquad
 g_j=x_j-(z_j-a_jx_j)^2/t_j=\det(S_j)/t_j,\\
 I_\tau(S,B)&=\tfrac12\{x-\tau-\tau\log[(x-z^2/y)/\tau]\}+J_{\tau,B}(y),\\
 D(\mathbf t)&=\sum_{j=1}^J J_{\tau_j}(t_j/(1+a_j^2)).
\end{align*}
At finite \(n\), use \(a_{j,n}\) in the observed diagnostic \(t_j=(n/L)\|(Y-FX)_j\|^2\). For any confidence exponent multiplier \(u>0\) define the following convex optimization problem (the normalization of the bandwidth stays fixed):
\begin{equation}\label{eq:blockprogram}
 \mathcal G(u,c)=\max\left\{\sum_jg_j:
 \begin{array}{l}
  S_j\succ0,\ B_j\ge0,\ \sum_j B_j\le c^2,\\[-1pt]
  \sum_jI_{\tau_j}(S_j,B_j)\le u,\quad D(\mathbf t)\le u
 \end{array}\right\}.
\end{equation}
When \(c=\infty\), omit the constraint on the sum of the \(B_j\). The objective is concave, and all displayed inequality constraints are convex. In particular a common bias budget allows the least favorable bias to choose its own allocation across strengths.

\begin{theorem}\label{th:blocks}
Under \eqref{eq:spectralobs}, \(n R_0^2/L\to\mathcal G(1,c)\). For finite \(c\), the band-wide squared radius has the same formula with the diagnostic constraint deleted. For \(c=\infty\) the band-wide limit is \(q_+(\sum_j\tau_j)\), the upper root of \(J_{\sum_j\tau_j}(q)=1\). Both limits at confidence \(1-e^{-uL}\) use thresholds \(u\) in the same normalization, with the corresponding upper root for the unrestricted band-wide value.
\end{theorem}
\begin{proof}
A center on an accepted diagnostic uses \(X_j+\lambda_j(Y_j-a_{j,n}X_j)\) in block \(j\). Its scaled squared error is the sum of \(x_j+2(z_j-a_{j,n}x_j)\lambda_j+t_j\lambda_j^2\). Minimizing at a fixed tuple gives \(g_j\) with \(\lambda_j=(a_{j,n}x_j-z_j)/t_j\). This establishes concavity of \(g_j\). The derivative of \(\sum g_j\) at any positive definite tuple is the linear loss at that tuple's minimizing weights. Hence the weights taken at a maximizer support the entire convex feasible set: their loss never exceeds the maximum there. Convexity of the rates follows from the radial dual representation and concavity of \(x-z^2/y\). For fixed cost and bounded diagnostic, each \(x_j\) is bounded by the central radial cost and \(y_j\le(a_j\sqrt{x_j}+\sqrt{t_j})^2\). Bounded cost also bounds \(y_j\) and \(x_j-z_j^2/y_j\) away from zero. The radial rate bounds \(B_j\) on this compact range of \(y_j\), for example by evaluating its dual at a fixed negative tilt. These bounds give a maximizer. For a finite bias band they also give compactness without conditioning on the diagnostic.

Here is a finite-sample upper procedure when \(d_j\ge2\). For the proof take \(u=1\); replacing the target exponent by \(uL\) in the probability bounds gives the assertion at any fixed \(u>0\). Use \(\tau_{j,L}=d_j/L\) in the radial and diagnostic rates, and \(\tau'_{j,L}=(d_j-1)/L\) in the first term of \(I\). Use the actual \(a_{j,n},c_n\) throughout. With \(h=L/(1+L)\) set
\[
  w_m=\{L+\log2+m\log[2(1+L)]\}/h .
\]
Use the program with \(D\le w_J/L\) and total joint cost at most \(w_{3J}/L\). The tuple \(S_j=\tau_{j,L}I_2,\ B_j=0\) lies in it: its diagnostic cost is zero and its joint cost times \(L\) is less than \(J/2\). On acceptance of the diagnostic constraint use the supporting center and radius \(\sqrt{L\sum g_j^*/n}\). Otherwise report the trusted ball about \(X\) at error probability \(e^{-L}/2\). For fixed bias the joint cost times \(L\), evaluated at the true bias allocation, is the sum of \(3J\) independent nonnegative variables, those in the proof of Proposition~\ref{pr:finitegauss} for each block. Each has upper tail at most \(2e^{-v}\) at \(v\ge0\). The diagnostic cost at zero bias similarly uses \(J\) independent central radial costs. Their exponential moments at \(h\) are at most \(2/(1-h)\), proving both failure bounds. The nominal joint failure is contained in the union of diagnostic rejection and joint-cost failure. A miss at other states is contained in the union of joint-cost failure and trusted-ball failure. Without a diagnostic constraint a fixed-radius center suffices at finite bandwidth. As \(L\to\infty\), the thresholds divided by \(L\) tend to one and the rates converge locally on positive definite tuples. The preceding compactness bounds hold uniformly, including for diverging \(c_n\) when the diagnostic is retained. They give the claimed upper limits.

For the converse, select a tuple with both rate inequalities strict and \(\sum g_j>r^2\). Such tuples approach a maximum by interpolation with \(S_j=\tau_jI_2,\ B_j=0\). At the selected tuple choose a sequence of bias vectors with block lengths approaching the prescribed scaled lengths \(\sqrt{B_j}\); if necessary multiply them all by \(\min(1,c_n/\sqrt{\sum B_j})\), taking the multiplier one when all are zero. Independence and the density calculation in Section~\ref{sec:application} give joint Gram density at least \(e^{-(1-\eta)L}\) on a neighborhood for some \(\eta>0\). The nominal diagnostic has a similar lower bound on a neighborhood in the \(J\) diagnostic coordinates. These remain true after replacing each limiting \(a_j\) by \(a_{j,n}\), by the invertible coordinate map \((x_j,z_j,y_j)\mapsto(x_j,z_j,t_j)\) and its unit Jacobian. Compactly contained product boxes can be used uniformly.

Average a putative rule over translations and the product of the orthogonal groups of the blocks as in the proof of Theorem~\ref{th:gram}. Translations use \((X,Y)\mapsto(X+h,Y+Fh)\). Given the observed difference vectors, project the center's offset from \(X\) onto their respective spans. The law of the resulting coefficients and the small-report flag depends only on the vector of their squared lengths. Reflection through those spans in every block simultaneously changes the signs of the perpendicular parts of the offset and preserves its conditional law. For at least one of the two reflected offsets, the squared loss on a small report is at least the loss of the projected center, by the parallelogram identity. For every choice of its coefficients this last loss is at least \(\sum g_j\). Thus throughout an open joint box where \(\sum g_j>r^2\), the conditional miss bound after averaging over offsets is at least half the conditional probability of a small report. In the common diagnostic box the integral of the conditional wide-report probability is \(o(1)\) by the nominal density bound. Integrating the joint lower bound there gives a miss probability strictly larger than \(e^{-L}\) for all large indices. Translation averaging may be performed at each index with error \(o(e^{-L})\) for the finitely many laws used. For a band-wide rule replace all reports by radius-\(r\) balls first; the same reflection then needs only the joint lower density. In the unbounded-band limit use increasing finite scaled bandwidths for the lower bound. On the full cost sublevel take \(z_j=0\) and let \(y_j\to\infty,\ B_j=y_j-\tau_j\), keeping \(\sum J_{\tau_j}(x_j)=1\) and choosing \(x_j\) proportional to \(\tau_j\) to reach \(\sum x_j=q_+(\sum\tau_j)\). The trusted ball gives the reverse inequality.
\end{proof}

\subsection{Approximation for a continuum of strengths}
Suppose every singular value of every \(F_n\) belongs to a fixed interval \([0,A]\), \(A>0\), and the finite measures \(L^{-1}\sum_{i=1}^{d}\delta_{a_{i,n}}\) converge weakly to a nonzero measure \(\mu\) with support \([0,A]\). Partition that interval into finitely many bins of mesh \(\Delta\), with no interior bin endpoint an atom. Give each bin one representative strength and dimension parameter equal to its \(\mu\)-mass. Write \(\mathcal G_\Delta\) for \eqref{eq:blockprogram} with these inputs.
\begin{cor}\label{cor:continuous}
Under these assumptions the sharp limit \(nR_0^2/L\) exists and equals \(\lim_{\Delta\downarrow0}\mathcal G_\Delta(1,c)\) for any such partitions. For sufficiently small fixed mesh its lower and upper limits are bounded by \((1-C\Delta)\mathcal G_\Delta(1,c)\) and \((1+C\Delta)\mathcal G_\Delta(1,c)\), respectively, with \(C\) independent of the number of bins.
\end{cor}
\begin{proof}
In singular coordinates replace \(F\) by the binned \(F'\). The observable invertible transformation \(Y'=Y+(F'-F)X\) preserves the new mean \(F'\theta+b\) exactly, including the physical bias band. The two centered standardized joint Gaussian densities, after transformation and in the coordinates of the binned experiment, differ in log by at most \(C_K(\Delta+\Delta^2)L\) on \(\norm u^2+\norm v^2\le KL\). Indeed the determinant of the shear is one and its Gaussian cross term has magnitude at most \(\Delta\norm u\norm v\). Outside this ball both probabilities are at most \(e^{-3L}\) for fixed sufficiently large \(K\), uniformly in the means, because \(d=O(L)\). The same comparison holds for every failure event in either direction, including one involving a randomized decision. Thus for small fixed \(\Delta\) one can compare to the binned radii at exponents \((1\pm C\Delta)L\), keeping the normalization \(L\) in \(c_n\) and the dimension parameters. Enlarge \(C\) slightly to absorb the tail. Each bin has strictly positive \(\mu\)-mass and its realized count divided by \(L\) tends to this mass. Apply Theorem~\ref{th:blocks} for this fixed partition. The value in \eqref{eq:blockprogram} is nonnegative, nondecreasing and concave in the common cost threshold by convexity of its hypograph after projection, with a feasible tuple at zero. Consequently its values at \(1\pm e\) are bracketed on the respective sides by \((1\pm e)\mathcal G_\Delta(1,c)\). The trusted bound \(q_+(\mu([0,A]))\) is uniform in the partition. Sending \(\Delta\) to zero proves existence and the formula.
\end{proof}
The spectral support assumption excludes a genuine difficulty. For \(d/L\to1,\ c=0\), take \(F=10I\), then replace one of its singular values by zero. The empirical measures have the same limit. In the first design the sharp squared constant is \(q_+(1)/101\); in the second it is at least \(2\) by restricting attention to the unmeasured direction. Exceptional directions can therefore affect the numerical radius even when they disappear from the limiting empirical measure. The unrestricted-bias gain criterion in Theorem~\ref{th:trace} allows such directions.

\subsection{The two thresholds for bias in a known subspace}
Suppose \(F=I\) and bias acts in a known \(r\)-dimensional subspace. The other \(d-r\) coordinates are measured without bias by both sources and can be averaged. The number of potentially biased coordinates determines whether the two radius criteria separate. In this example the full-band benchmark pools the unbiased coordinates at every bandwidth.

\begin{cor}\label{cor:partialrank}
Let \(r/L\to\kappa>0,\ (d-r)/L\to\nu>0\). Write \(G(c),B(c)\) for the limiting nominal and band-wide squared constants in units \(L/n\). There are two thresholds \(0<c_{\mathrm a}<c_*<\infty\). Up to \(c_{\mathrm a}\) the two constants coincide. Beyond \(c_{\mathrm a}\) the nominal one is strictly smaller. It is strictly increasing up to \(c_*\) and constant thereafter. Precisely,
\[
 G(c)=\max_{u>0,\,S\succ0}
 \{u+g(S):J_\nu(2u)+I_{\kappa,c}(S)\le1,\
                      J_\kappa(t/2)\le1\},
\]
where \(t=x+y-2z\), \(g=\det(S)/t\), and here \(I_{\kappa,c}(S)=\min_{0\le b\le c^2}I_{\kappa}(S,b)\). For finite \(c\), deleting the diagnostic constraint gives \(B(c)\). The second threshold is \(\min\sqrt{y-\kappa}\) over the unrestricted nominal maximizers. The first is the unique solution of
\[
  \lambda(c_{\mathrm a})=\kappa/(2q_+(\kappa)),
\]
where \(\lambda(c)\) is the optimal band-wide weight on the second source in the possibly biased subspace.
If \(r=o(L)\), there is no first-order separation at any bandwidth. If \(r/L\to\kappa>0,\ (d-r)/L\to0\), the two constants are those of the fully biased model of dimension ratio \(\kappa\).
\end{cor}
\begin{proof}
The pooled vector on the unaffected coordinates is sufficient there. Its scaled squared error \(u\) is independent of the active block's Gram matrix and has local cost \(J_\nu(2u)\). Its own difference is ancillary. In the block proof one now includes this independent coordinate in the cost and averages over the unaffected orthogonal group: simultaneous reflection sends the perpendicular offset on the active block and the entire offset on the unaffected block to their negatives. The projected-center loss is \(u+g\) at its minimizing weight. This gives the two formulas, including the converse for arbitrary procedures. For the upper tail bound the additional cost is one independent central radial cost; use \(w_4\) for the joint cutoff and the one-block diagnostic cutoff. The typical strict tuple is \(u=\nu/2,S=\kappa I_2\).

For finite \(c>0\) all band-wide maximizers give a common unique minimizing weight \(\lambda=\lambda(c)\). Indeed the maximum affine loss over the compact band-wide cost set is strongly convex in \(\lambda\), since \(t\) has a positive minimum there, and at each maximizer of \(u+g\) the supporting weight minimizes that maximum. For fixed \(\lambda\) the error covariance in scaled Gaussian coordinates has variances \(1/2\) and \(a=(1-\lambda)^2+\lambda^2\), with total squared scaled displacement \(\lambda^2 c^2\) in the active block at worst bias. The maximum affine loss on the cost set equals its first-order upper quantile, by the density argument or direct contraction onto this loss. Put \(v=(1-2ha)^{-1},\ v_0=(1-h)^{-1},\ k=\lambda^2 c^2/a\). Its upper quantile is
\(\nu v_0/2+\kappa a v+\lambda^2 c^2 v^2\); the unique upper tilt \(h\) solves
\[
  \nu(v_0-1-\log v_0)+\kappa(v-1-\log v)+k(v-1)^2=2.
\]
Differentiating the Chernoff optimum in \(\lambda\) at fixed optimal \(h\), then dividing by \(2v\), gives
\[
   \lambda c^2-(1-2\lambda)\{\kappa+k(v-1)\}.
\]
It is negative at zero and positive at \(1/2\). At fixed \(0<\lambda<1/2\), \(v\) decreases with \(c^2\) by the tilt equation. Dividing the derivative expression by \(c^2\) makes it strictly increasing in \(c^2\). Strong convexity and continuity now show that \(\lambda(c)\) decreases continuously from \(1/2\) at zero to zero at infinity; any weight bounded away from zero has diverging squared bias. The band-wide value is strictly increasing for finite positive \(c\), since at its optimal positive weight increasing squared bias strictly increases its upper quantile (the envelope derivative is \(\lambda^2 v\)).

At a band-wide maximizer the total rate equals one; increasing the active Gram by \(\epsilon\one\one^\top\) keeps \(t\) fixed and increases \(g\) by \(\epsilon\). Holding \(u,g\) fixed, the active cost is minimized in the two free variables \(t,\lambda=(x-z)/t\). The derivative equations from Theorem~\ref{th:threshold}, now with \(\kappa\), give \(t=\kappa/\lambda(c)\). The diagnostic thus leaves the central interval precisely at the asserted \(c_{\mathrm a}\). At equality all nominal maximizers are band-wide maximizers and have \(t=2q_+(\kappa)\). Beyond equality compactness gives strict separation. Mixing any nominal maximizer with a small amount of a band-wide maximizer shows that the upper diagnostic endpoint must be active there too.

At \(c=c_{\mathrm a}\) the active block satisfies \(y>\kappa+c^2\). Indeed \(y\le\kappa\) would make this point feasible at zero bandwidth, contradicting strict increase of \(B\). For \(\kappa<y\le\kappa+c^2\), the radial cost and its derivative vanish. The active first-order equations then give \(x=\kappa,z=0\); the entire active cost and its gradient vanish. Therefore \(J_\nu(2u)=1\) at its upper root (moving upwards excludes the lower root). Increasing the active Gram by \(\epsilon\one\one^\top\) costs \(o(\epsilon)\), payable by decreasing \(u\) by \(o(\epsilon)\) since \(J_\nu'(2u)>0\). The objective increases, a contradiction. Removing the bandwidth at \(c_{\mathrm a}\) therefore frees strictly positive cost, so \(G(\infty)>G(c_{\mathrm a})\).

Finally the accepted unrestricted set is compact and every maximizing point has total cost one. Any maximizer with \(y\le\kappa\) would be feasible at \(c=0\), also impossible. At all such points the unrestricted cost is reproduced at a finite bandwidth exactly when \(c^2\ge y-\kappa\). This proves the claimed finite \(c_*>c_{\mathrm a}\). The feasible hypograph is convex in \(c^2\), so the nondecreasing value grows strictly before its first plateau. At unrestricted bias the full-band radius is the Gaussian trusted radius after pooling the unaffected coordinates, and Theorem~\ref{th:trace} gives a strict nominal gain, since the removable trace from the active block is \(r/2\) in noise units. The same full-band benchmark is the limit for \(c_n\to\infty\), by letting finite bandwidths increase (or taking \(y\to\infty,z=0\) in the active cost set). This proves the strict separation also at infinity.

For \(r=o(L)\), the independent sum and difference representation on the active block has a bias map of rank at most \(r\), and Theorem~\ref{th:lowrank} applies to the whole vector. For \((d-r)/L\to0\) sandwich the experiment between the fully biased \(d\)-dimensional problem and the fully biased \(r\)-dimensional one: for the latter restriction hold the remaining target coordinates at zero, simulate their independent observations, then project the reported ball. Both comparison models have the same limits by Theorems~\ref{th:gauss} and~\ref{th:threshold}.
\end{proof}

\section{Inference from the original observations}\label{sec:raw}
A Gaussian approximation at a fixed probability does not control failure at probability \(e^{-L}\). We give a comparison at this smaller scale. The Gaussian upper procedure may use any measurable function of its observation, including a discontinuous diagnostic. The lower bound comes from the Gaussian members of the raw-data model.

Let \(W_i\in\R^p\) be independent and identically distributed with mean \(\mu\) and covariance \(\Omega\succ0\). Write \(Z_i=\Omega^{-1/2}(W_i-\mu)\). Assume \(p\le D_1L,\ L\to\infty,\ L=o(n)\). Use either one of the following classes, with fixed known bounds large enough to include the Gaussian law:
\begin{align}
 &\sup_{\norm v=1}\E\exp(|v^\top Z_i|/K)\le2 ;
       \label{eq:exp-mom}\\
 &\sup_{\norm v=1}\E|v^\top Z_i|^{2+\nu}\le K,\quad
       \nu>0,\quad \frac{L\,p^{\,1+1/\nu}}{n}\longrightarrow0 .
       \label{eq:poly-mom}
\end{align}
Arbitrary dependence among coordinates is allowed. At \(p\asymp L\) a sufficient sample size for the fourth-moment case is \(L^{5/2}=o(n)\).

\begin{theorem}\label{th:raw}
There is a randomized statistic \(M_n\) and a deterministic \(\epsilon_n\downarrow0\) such that uniformly over the indicated class, for every measurable \(E\subseteq\R^p\),
\begin{equation}\label{eq:raw}
 \Prob_\mu(M_n\in E)\le e^{\epsilon_n L}
           \Prob\{N(\mu,\Omega/n)\in E\}+e^{-2L}.
\end{equation}
For an unknown covariance there is a pilot estimate \(\widehat\Omega\) such that, except on probability \(e^{-3L}\), the same comparison holds conditionally on the pilots with reference \(N(\mu,\widehat\Omega/n)\), and \((1-o(1))\Omega\preceq\widehat\Omega\preceq(1+o(1))\Omega\). The unconditional comparison with the true covariance holds as well, with a possibly larger \(\epsilon_n\).
\end{theorem}

Consequently, consider any known family of admissible means, a Euclidean target function of the state, and a nominal subset. The Gaussian and original-sample minimax radii at fixed covariance obey
\begin{equation}\label{eq:rawdecision}
 R_G(L;\Omega)\ \le\ R_{\rm raw}(L;\Omega)\
 \le R_G((1+o(1))L;\Omega),
\end{equation}
where the upper bound also allows one procedure to work simultaneously over unknown positive definite covariances, assessing the radius at each covariance. In this interpretation the whole state family, including its mean map, target map and nominal subset, is specified independently of the unknown covariance. For each state the raw class includes the Gaussian sample with that same mean, covariance and target. For multiply indexed states the same \(\mu\) may occur at several target or nuisance values. The upper conclusion concerns Gaussian procedures based on the single summary, with covariance supplied. In the lower comparison the fixed-covariance Gaussian sample mean is sufficient. The radii may be defined by infima; either inequality is understood by taking arbitrarily small tolerances. The theorem does not require the two sides at distinct error exponents to coincide in every decision problem.

\subsection{Comparison for light tails}
First assume \(\Omega\) is known and use standard coordinates. Put \(x=L/n,\ v=x^{1/2},\ r=x^{1/8}\) and smooth \(S=n^{-1/2}\sum_iZ_i\) by adding an independent \(\sqrt v\,G\), \(G\sim N(0,I_p)\). Fix \(A>0\). On \(\norm z\le A\sqrt L\) the resulting density is at most \(e^{o(L)}\) times the standard normal density, uniformly. We prove this pointwise claim.

Tilt the smoothed sum by the linear functional \(h^\top(S+\sqrt v G)\), \(h=z\). The log normalizer is at most \((1+v+O_{A,K}(\sqrt x))\norm h^2/2\). This follows by the scalar third-order expansion of the row moment generating function at \(h/\sqrt n\) using \eqref{eq:exp-mom}. Under the tilt the rows remain independent, at tilt \(a=h/\sqrt n\), and the smoothing noise has the same covariance. In every direction the tilted row variance is \(1+O_K(\norm a)\) and its centered third absolute moment is bounded uniformly. For the variance bound apply Hölder's inequality to \((u^\top Z)^j(e^{a^\top Z}-1)\) for \(j=1,2\), using \(|e^t-1|\le |t|e^{|t|}\). The exponential assumption controls each factor with dimension-free constants. Expanding the tilted characteristic function, or its squared modulus using an independent row difference, gives
\[
 |\phi_a(u)|\le \exp\{-(1-O_K(\norm a+r))\norm u^2/2\}
                       \qquad(\norm u\le r).
\]
Fourier inversion bounds the supremum of the tilted density by \((2\pi)^{-p}\) times the integral of the absolute characteristic function. On \(\norm t\le r\sqrt n\) the integral is at most \((2\pi)^{p/2}e^{O_K(p(r+\norm a))}\) by the preceding inequality to power \(n\). On the complement, splitting the smoothing factor in half gives at most
\[
 (4\pi/v)^{p/2}\exp(-v n r^2/4).
\]
Here \(vnr^2/L=x^{-1/4}\) dominates \(\log(1/v)\). Undoing the tilt at \(z\) proves the stated density bound. For sufficiently large fixed \(A=A(D_1,K)\), the probability outside \(\norm z\le A\sqrt L\) is at most \(e^{-5L}\), by the directional moment bound and a \(1/2\)-net of size at most \(5^p\). This proves \eqref{eq:raw} after translating and rescaling. The essential comparison is one-sided and at logarithmic precision; smoothing allows the original observations to be lattice-valued. For related local limit and quadratic-form comparisons see \cite{smoothed,quadratic}.

Two uniform variants of the argument will be used. If the covariance of the centered row is within \(1\pm o(1)\) of the identity, the same proof changes the log-density bound by \(o(L)\). A standardized deterministic displacement \(o(\sqrt L)\) changes the Gaussian log density on the central ball by \(o(L)\) as well. If the centered rows instead have norm at most \(C R\), covariance \(I+o(1)\), and \(y=R^2L/n\to0\) with \(R\ge1\), use \(v=y^{1/2}\) and the Fourier cutoff \(\norm t\le y^{1/8}\sqrt n/R\). On the row tilt \(\|a\|\le A\sqrt{L/n}\), all likelihood weights differ from one by \(o(1)\) uniformly since \(\|a\|R=o(1)\), and the variance changes by \(o(1)\) in operator norm. The centered third absolute moment of a projection in direction \(u\) is \(O(R\norm u^3)\) by its bounded range and variance. Thus every local expansion above has an \(o(1)\) relative error in its quadratic term. The far-frequency exponent divided by \(L\) is now \(y^{-1/4}/4\). The scalar net bound outside the central ball works at the same tilts. These estimates give the same one-sided comparison in this bounded-row case.

\subsection{Polynomial tails and unknown covariance}
First consider the covariance estimate. The following construction gives relative error with the confidence needed here; it does not require the mean. It is included to specify what information the procedure uses. Robust covariance estimation with fourth moments is studied, for example, in \cite{robustcov}. Form independent pair differences divided by \(\sqrt2\) and divide them into \(k_0=\lceil c(p+L)\rceil\) groups of length \(m_0\to\infty\), taking \(k_0m_0=o(n)\). One can take \(m_0=\lfloor\sqrt{n/(p+L)}\rfloor\) up to an absolute sample-splitting factor. Let \(S_j\) be the mean outer product of the differences in group \(j\). Set \(\beta=\min(1,\nu/2)\) in \eqref{eq:poly-mom}, and \(\beta=1\) in \eqref{eq:exp-mom}. For each \(u\ne0\),
\[
 \E\left|u^\top S_j u/(u^\top\Omega u)-1\right|^{1+\beta}
       \le C_K m_0^{-\beta}.
\]
Indeed symmetrize the sum of centered squared projections by an independent copy. Conditional Rademacher signs give a \(1+\beta\) moment bounded by the sum of the \(1+\beta\) moments of the differences, since \(1+\beta\le2\). Hence for \(\zeta=m_0^{-\beta/[2(1+\beta)]}\) each relative upper and lower violation has small probability.

This statement holds simultaneously for the median in every direction except on probability \(e^{-5L}\). For each sign separately the class of violating sets in the observed matrix \(S_j\) has VC dimension \(O(p)\): on any list of \(N\ge p\) matrices the signs are those of quadratic polynomials in the \(p\) real coordinates of \(u\). Warren's sign count bounds their number by \((cN/p)^{O(p)}\) \cite{warren}. For weak boundary signs one can perturb all polynomials downwards by a sufficiently small common constant on a finite set of representatives of the realized strict-positive patterns. The usual independent ghost sample and sign symmetrization then bound the probability of a uniform deviation larger than \(1/4\) by \(8(c k_0/p)^{O(p)}\exp(-c' k_0)\), at most \(e^{-5L}\) for a sufficiently large choice of the splitting constant. On the good event the directional medians \(m(u)=\operatorname{median}_j u^\top S_j u\) lie in \((1\pm\zeta)u^\top\Omega u\). Choose a positive definite rational matrix whose quadratic forms lie between \((1-3\zeta)m(u)\) and \((1+3\zeta)m(u)\) whenever \(\zeta<1/10\). A countable dense list of unit directions suffices by continuity of the median, and a rational approximation to \(\Omega\) with strict slack exists there. Choose the first such matrix in an enumeration, with the identity as default if there is none. This is a measurable construction. It gives relative error \(O(\zeta)\); its role here is statistical, and efficient computation of this pilot is not assumed.

For exponential tails, whiten the remaining observations with this pilot. Conditionally on the good pilot their covariance is \(I+o(1)\) and their projections satisfy the same exponential bound with a fixed change of \(K\). Apply the first variant above to the normalized centered sum, adding independent Gaussian smoothing in these pilot coordinates. This calculation analyzes the error about the unknown mean; the actual statistic smooths the sample mean and does not use \(\mu\).

For polynomial tails take an additional independent preliminary estimate \(a_0\) with \(\norm{\widehat\Omega^{-1/2}(a_0-\mu)}\le1\) except on probability \(e^{-5L}\) on the good covariance event. Use the geometric median, in the pilot metric, of \(cL\) group means from groups of \(c'(p+1)\) rows each. Markov's inequality for the squared norm makes each mean within \(1/4\) with probability at least \(0.9\) for large \(c'\), since the standardized trace is at most \(2p\). The binomial tail bounds the event that more than \(1/4\) of the groups fail. Comparing the median's sum of distances to that at \(\mu\) gives distance at most one if at least \(3/4\) of the groups are good. The pilot uses \(O((1+p)L)=o(n)\) rows.

Let \(N\sim n\) be the main sample size and choose \(R\) so
\[
 \sqrt p\,(N/L)^{1/[2(1+\nu)]}\ll R\ll\sqrt{N/L}.
\]
The geometric mean of the two ends suffices by \eqref{eq:poly-mom}. Replace a row outside the ball of radius \(R\) about \(a_0\) in the pilot metric by \(a_0\). Conditionally on good pilots the probability of replacement is \(O((\sqrt p/R)^{2+\nu})\). Indeed the standardized norm has \(2+\nu\) moment \(O(p^{1+\nu/2})\) by convexity applied to its coordinate squares. Hölder's inequality in each unit direction, followed by a supremum in the direction, bounds the norm of the resulting bias by \(O((\sqrt p/R)^{1+\nu})=o(\sqrt{L/N})\) in pilot coordinates. The change in covariance in operator norm is \(O((\sqrt p/R)^\nu)=o(1)\), by the same calculation with a squared projection. The centered clipped row has norm \(O(R)\). Smooth the clipped average in pilot coordinates by the bounded-row variance specified above on the standardized-sum scale. Its centered covariance, deterministic bias and range meet all three requirements of that comparison.

Finally \(N/n=1-o(1)\); changing the reference covariance from \(\widehat\Omega/N\) to \(\widehat\Omega/n\), or to \(\Omega/n\) on a good pilot, changes the centered log density by \(o(L)\) on a Mahalanobis ball of radius \(O(\sqrt L)\). The outer Gaussian tails and all pilot failures can be made at most \(e^{-5L}\) individually. This proves Theorem~\ref{th:raw}.

For \eqref{eq:rawdecision}, take a Gaussian procedure calibrated at \(L_1=L+\epsilon_n L+2\sqrt L\), increasing \(\epsilon_n\to0\) to dominate the uniform conditional comparison slack. Apply it to \(M_n\), also averaging over its own independent seed. Both an ordinary miss and a nominal joint failure are measurable events to which \eqref{eq:raw} applies. With unknown shape use the rule for the pilot covariance. On the good pilot the two Gaussian covariances compare in either direction at a cost \(e^{o(L)}\) on the central ball, with \(e^{-5L}\) tails, uniformly over means. In particular a true-covariance rule calibrated at \(L_2=L_1+\eta_n L+2\sqrt L\), where \(\eta_n=o(1)\) dominates this second comparison slack, is feasible under the pilot covariance at \(L_1\). Thus the pilot's optimal Gaussian radius is at most the true-covariance optimum at \(L_2\). One may preselect near-minimizing rules on the countable set of possible pilot matrices, ensuring measurability. This proves the upper comparison simultaneously in shape. The lower comparison follows by restricting the raw laws to Gaussians of the given shape. For small initial sample sizes one can always use the whole-space report; the comparison and its finite error probability apply for all sufficiently large indices.

In particular \eqref{eq:traceiff} holds under \eqref{eq:exp-mom} or \eqref{eq:poly-mom} for raw pairs of total dimension \(p=d+m=O(L)\) with mean \((\theta,b)\) and known or unknown positive definite covariance. The numerator becomes \(\tr(K V^{-1}K^\top)\) if the diagnostic covariance is \(V\). For the upper implication use the Gaussian construction with slightly increased \(L\); the positive trace margin survives. For the lower implication use the Gaussian submodel. The trusted Gaussian benchmark divided by \(\sqrt n\) is first-order attainable by the same comparison and Lemma~\ref{lem:displaced}. For the linear moment experiment in Section~\ref{sec:rank}, \eqref{eq:lowrank} is stable since \(V(M,(1+\epsilon)L)\le(1+\epsilon)V(M,L)\) at a fixed design and \(M\). For a single unconstrained mean with no auxiliary data this also gives, under the stated moment and sample-size conditions, the sharp Gaussian norm quantile for the uniform minimax error of point estimation. With unknown shape one uses the smoothed statistic as the point estimate and the pilot to calibrate its radius. These deductions use the actual observations and permit covariance estimation. In the hidden-regime example of Section~\ref{sec:hidden} the common regime is drawn once for the pair of summary vectors. Independent sampling of rows with the stated moment bounds is a different observation model.

\begin{cor}\label{cor:rawprofiles}
For fixed numbers of studies and feature groups, suppose each row of the original iid sample is the stacked vector of all study summaries before averaging. Its mean satisfies the corresponding Gaussian model and its covariance has that model's replicated structure. Under \eqref{eq:exp-mom} or \eqref{eq:poly-mom} with the dimension and sample-size conditions of Theorem~\ref{th:raw}, the sharp critical-regime norm, sparse-bias, unknown-label and joint-configuration profiles in Theorems~\ref{ap:main}, \ref{th:sparsebias}, \ref{th:ms-front} and~\ref{th:allorbits} hold for the original observations. Each simultaneous Gaussian guarantee transfers to one procedure on these observations. The repeated-block covariance matrices may be unknown in a fixed compact subset of the positive definite cone when the grouping and the covariance structure are given. For \(p=o(L)\), Theorem~\ref{th:lowsources} transfers with arbitrary unknown positive definite \(\Omega\).
\end{cor}
\begin{proof}
Use the statistic \(M_n\) of Theorem~\ref{th:raw}, followed by the corresponding single Gaussian rule at \(L'=L+o(L)\) with enough slack as in \eqref{eq:rawdecision}. Comparison applies to the joint failure for each fixed mean and width bound, uniformly in that state, including any external randomization used by the rule. The procedures do not receive the nominal submodel on which their width is being evaluated. In the Gaussian formulas \(d/L'\to\tau\); the bias Grams in \(L'\)-units are multiplied by \(L/L'\to1\). On bounded Grams the constants are continuous along these sequences by strict interpolation toward the typical Gram. In unbounded configurations the divergent eigenvalues remain divergent, their eigenvectors are unchanged, and the same reduced finite configuration survives by the deletion limit in Theorem~\ref{th:allorbits}. The scalar version follows by continuity at infinity. The finite face formulas have the same limits by their compact cutoff and interpolation argument. The critical sparse guarantee has a constant independent of all amplitudes. Finally restrict the raw class to Gaussian observations: their sample mean is sufficient at fixed covariance and their residuals can be generated independently of the mean. Every Gaussian lower bound therefore applies to the original experiment.

For unknown repeated-block covariance, average the pilot from Theorem~\ref{th:raw} over simultaneous orthogonal transformations of the row index within each known feature group, independently across groups. Equivalently set cross-group covariances to zero and repeat the average of each group's diagonal feature blocks. In the equal-precision isotropic model average also over its stipulated source symmetries to obtain a scalar covariance. These averages preserve the true covariance and both relative Loewner bounds on the good pilot event. Invertible fixed changes of variables, including subtracting the anchor, preserve these bounds as well. Conditional on the pilots, the new structured Gaussian reference and the original reference in Theorem~\ref{th:raw} compare at log-density cost \(o(L)\) on a Mahalanobis ball of radius \(O(\sqrt L)\), with \(e^{-5L}\) outer tails by the argument for \eqref{eq:rawdecision}. Use the structured estimate to calibrate one Gaussian procedure at the enlarged exponent. Its target and full-model mean constraints are expressed in the original coordinates and require no estimated labels.

On a good pilot sequence the estimated feature blocks and their true values converge to the same subsequential limits. For the finite face program the compact upper and strict-interpolation lower proof of Theorem~\ref{th:ms-front} applies along these convergent designs. For the configuration program the estimated whitening and the change from \(L\) to \(L'\) take the true diagnostic Gram to \(P^\top BP\) with \(P\to I\). The bounded-coordinate argument following Theorem~\ref{th:allorbits} makes this change uniform even for arbitrarily large physical biases. On the compact covariance family the resulting error in the reported sharp constant is uniformly \(o(1)\) on the good pilot event. For the norm and sparse assertions the corresponding scalar rescaling preserves all constants in their physical units. In the low-dimensional case use the full positive definite pilot directly. A relative Loewner error at most \(\eta=o(1)\) puts the pilot noise ellipsoid between the true ellipsoids at radii \(\sqrt{1-\eta}\) and \(\sqrt{1+\eta}\). This applies to both the full and nominal feasible sets in \eqref{eq:low-source-geom}. Homogeneity puts the pilot's \(D_J(1)\) between those same factors times the true value, simultaneously over \(J\). The Gaussian submodel with the covariance revealed still supplies all lower bounds.
\end{proof}

\subsection{Two regressions with different designs}\label{sec:regression}
In two independent studies observe \(n\) original pairs in each study,
\[
 y_{si}=x_{si}^\top\beta_s+\varepsilon_{si},\quad
 \beta_1=\theta,\quad \beta_2=\theta+b,\quad s=1,2 .
\]
Rows are iid within each study and the law of the designs is independent of the coefficients. Suppose \(\E x_{si}x_{si}^\top=Q_s\succ0\); standardized design projections are uniformly sub-Gaussian. Errors are independent of their own design, centered, have variance \(\sigma_s^2>0\), and have uniformly sub-Gaussian standardized tails. The class permits Gaussian errors. Take \(d=O(L),\ L=o(n)\). For this regression result take the design second moments and error variances supplied. With \(S_s=\sigma_s^2 Q_s^{-1}\), the sharp test for a fixed proportional reduction relative to the first study is
\begin{equation}\label{eq:olsindex}
 \liminf\frac{\tr\{S_1(S_1+S_2)^{-1}S_1\}}{L\norm{S_1}_{\rm op}}>0 .
\end{equation}
The criterion concerns procedures using the original designs and responses. Coverage is uniform in \(\theta,b\), while the small-width requirement is uniform in \(\theta\) at \(b=0\). Its benchmark is \(q_L(S_1)/\sqrt n\). The matrices may be ill conditioned and need not commute.

For the upper comparison, in coordinates standardized by \(S_s\), the \(\sqrt n\)-scaled least-squares error is \(\widehat G_s^{-1}Z_s\), where
\[
 \widehat G_s=\frac1n\sum_i Q_s^{-1/2}x_{si}x_{si}^\top Q_s^{-1/2},
 \qquad Z_s=n^{-1/2}\sum_i Q_s^{-1/2}x_{si}\varepsilon_{si}/\sigma_s .
\]
A \(1/4\)-net and scalar exponential bounds for squared sub-Gaussian projections give \(\|\widehat G_s-I\|_{\rm op}\le C\sqrt{L/n}\), except on probability \(e^{-5L}\) with a large fixed \(C\). Score directions have uniform exponential moments since they are products of sub-Gaussian variables. Thus \(\norm{Z_s}\le C'\sqrt L\) except on \(e^{-5L}\), and replacing \(Z_s\) by the full least-squares error costs \(O(\sqrt{L/n}\sqrt L)\) in Euclidean norm on that event. A singular sample design can return the whole space. To transfer an arbitrary Gaussian confidence rule despite this dependent remainder, compare the smoothing kernels: for \(\alpha>0\) and covariance \(vI\),
\[
 \phi_v(z-S-r)\le(1+\alpha)^{p/2}
      \exp\{\norm r^2/(2\alpha v)\}\,\phi_{(1+\alpha)v}(z-S).
\]
This follows by completing squares. Apply it in the stacked standardized coordinates with \(v=\sqrt{L/n},\ \alpha=(L/n)^{1/4}\), integrating on the good event and paying the bad-event probability separately. The factor is \(e^{o(L)}\), so the light-tail proof applies to the scores and gives the upper comparison for the smoothed regressions.

For the lower comparison fix one admissible design law, common to all coefficients, and use independent Gaussian errors of the supplied variances for every coefficient pair. Given the designs, the two least-squares estimators are sufficient, with conditional standardized covariances \(\widehat G_s^{-1}\). Simulate an independent pair of designs and, from candidate Gaussian coefficient observations, produce the responses as \(y_s=X_s\widetilde\beta_s+\sigma_s(I-P_{X_s})g_s\), where \(g_s\) are independent standard Gaussian vectors and \(P_{X_s}\) projects onto each design column space. Under the Gaussian conditional coefficient distribution this exactly reproduces the data on full-rank designs. Compare this kernel using instead coefficients with covariances \(S_s/n\), independent of the designs. On the good-design event the conditional density ratios in either direction are at most \(e^{o(L)}\) on a centered standardized ball of radius \(C\sqrt L\); its complements cost at most \(e^{-5L}\) under both laws for sufficiently large \(C\). Thus every raw rule with error \(e^{-L}\) yields a fixed-covariance Gaussian rule with error \(e^{-(1-o(1))L}\). This applies to joint width and coverage as well. Theorem~\ref{th:trace} and Gaussian level stability now prove \eqref{eq:olsindex} in both directions. The independence of the errors and the design is used in this argument. Ordinary convergence in probability of a fitted Jacobian would not justify an exponentially small failure guarantee.

\subsection{The label profile for original observations, including contact}\label{sup:rawcontact}
The comparison in Theorem~\ref{th:raw} has a logarithmic error \(o(L)\). We first specify exactly what it yields for the label experiment. We then refine the same construction at a larger sample size. All constants in this subsection can depend on the fixed moment bounds and on an upper bound for \(p/L\). Supplied covariances are fixed. Statements uniform in a varying supplied or estimated design take \(\Gamma\) in a fixed compact positive definite family and use the contact for the true design. Width at a given true covariance is minimax over all row laws in the selected moment class at that covariance. For unknown covariance, coverage is required over the whole design family. The upper procedure may use an independent seed.

\begin{prop}\label{sup:rawaway}
Under the assumptions of Corollary~\ref{cor:rawprofiles} for three studies, the exact-sphere conclusions of Theorem~\ref{th:labelbias} transfer uniformly on closed sets of squared lengths separated by a positive distance from contact, including divergent lengths. The nested-class conclusion of Corollary~\ref{cor:labels-nested} transfers uniformly on the whole half-line.
\end{prop}
\begin{proof}
Run the Gaussian rule on the statistic of Theorem~\ref{th:raw}, with its structured pilot if needed, at exponent \(L'=L+o(L)\) chosen as in \eqref{eq:rawdecision}. Conditional on a good pilot, a Gaussian joint failure bound at that exponent gives raw failure at most \(e^{-L}\) after including the pilot failures. The dimensions and physical squared lengths in the reference experiment are \(d/L'\) and \(B'=BL/L'\). For a sequence of bounded \(B\) away from contact take any subsequence on which the design and nominal length converge. Both costs and all joint costs converge locally uniformly on positive definite compact sets, by \eqref{eq:ms-profile} and \eqref{lb:radial}. On the overlap an interior common diagnostic at that same limiting length exists. Interpolating toward its strictly feasible lifts gives continuity from below of the constrained value; compactness gives continuity from above. Outside the overlap the single-face argument applies. The locally continuous contacts in Corollary~\ref{sup:open}'s proof ensure that a fixed separation is preserved by the pilot and \(L'\).

For divergent \(B\), the additional marginal selection test in Theorem~\ref{th:labelbias} identifies the reliable label except on \(o(e^{-L'})\) uniformly along convergent designs. Project the biased difference onto its mean direction: its scaled noise has variance \(C_{ff}/L'\), its mean length tends to infinity, and the central rejection cutoff stays bounded. A one-dimensional Gaussian tail proves the assertion. The revealed-face limit follows from Theorem~\ref{th:allorbits} along the same converging designs. For nested classes take any sequence of allowances and then a sequence of actual squared lengths below them. At bounded contact lengths the closed joint constraints bound every upper limit by the running supremum. At other lengths the preceding bounds apply. Strict interpolation from below, including in the allowance, proves the continuity of that supremum as in Corollary~\ref{cor:labels-nested}. A Gaussian subclass gives the matching lower bounds in the three cases: once the covariance is supplied its sample mean is sufficient. Given the mean observation \(\bar W\), draw independent standard Gaussian \(g_j\) and return \(\bar W+\Omega^{1/2}(g_j-\bar g)\) to simulate the full sample. These arguments apply to subsequences of all possible good pilots and hence give the required uniform upper bounds.
\end{proof}

We next prove a comparison with multiplicative error tending to one on the part of the sample space relevant to confidence balls. Assume \(p=O(L)\). For exponential moments impose \(L^9=o(n)\). For the polynomial moment with exponent \(2+\nu\) impose \(L^{10+11/\nu}=o(n)\). These sufficient powers let us keep an explicit bound throughout the Fourier calculation.

\begin{lemma}\label{sup:strongcomparison}
In either class there is a statistic \(M_n\) such that, on a pilot event of probability at least \(1-O(e^{-5L})\), for every measurable \(E\),
\[
 \Prob_\mu(M_n\in E\mid \text{pilots})
 \le e^{o(1)}\,\Prob\{N(\mu,\widehat\Omega/n)\in E\}
          +O(e^{-5L}) .
\]
Here the \(o(1)\) and the tail constant are uniform, and the good pilot satisfies
\(\|\Omega^{-1/2}\widehat\Omega\Omega^{-1/2}-I\|_{\rm op}=o(1/L)\).
With supplied covariance take \(\widehat\Omega=\Omega\). The bound remains valid for independently randomized rules by integration.
\end{lemma}
\begin{proof}
For the covariance pilot take \(k_0=\lceil C(p+L)\rceil\) groups of independent pair differences as in the proof of Theorem~\ref{th:raw}. In the exponential case take each group of size \(m_0=\lceil L^5\rceil\). In the polynomial case put \(\beta=\min(1,\nu/2)\) and use
\(m_0=\lceil L^{3(1+\beta)/\beta}\rceil\). The uniform median-of-quadratic-forms bound proved there gives relative error \(O(m_0^{-\beta/[2(1+\beta)]})=o(1/L)\), using \(\beta=1\) in the exponential case. Its exceptional probability is at most \(e^{-5L}\). Averaging the estimate over the known covariance symmetries preserves both Loewner bounds. For polynomial tails use also the independent preliminary center \(a_0\) from Theorem~\ref{th:raw}, with pilot-metric distance at most one from the true mean outside probability \(e^{-5L}\). It costs \(O((1+p)L)\) rows. If \(N\) rows remain, the assumptions imply \(L(n-N)/n=o(1)\): the covariance pilot costs \(O(L^6)\) rows in the first case and \(O(L^{1+3(1+\beta)/\beta})\) in the second.

Condition on good pilots and whiten their covariance. With exponential moments, use the empirical mean of the remaining rows with independent Gaussian smoothing in these coordinates. For the centered normalized sum let \(x=L/N,\ a_*=1,\ r=x^{1/8},\ v=x^{1/2}\), where \(vI\) is the added covariance on the standardized sum scale. Write \(\eta=o(1/L)\) for the operator error of a row covariance from \(I\) in these coordinates. The row exponential moment bound is uniform after this whitening.

For polynomial moments replace a row beyond pilot distance \(R\) from \(a_0\) by \(a_0\). Choose \(R\) by taking \(R^2\) to be the geometric mean of
\[
  p(NL)^{1/(1+\nu)}\quad\hbox{and}\quad N/L^9 .
\]
The ratio of the first quantity to the second tends to zero: its \((1+\nu)\)-th power is \(p^{1+\nu}L^{10+9\nu}/N^\nu\), and \(p=O(L)\). The directional clipping bounds in Theorem~\ref{th:raw} give a standardized row bias \(\Delta\) and covariance error bounded by
\[
 \sqrt{NL}\|\Delta\|=o(1),\qquad
 \eta\le o(1/L)+O((\sqrt p/R)^\nu)=o(1/L).
\]
For the second assertion \(R^2/p\gg(NL)^{1/(1+\nu)}\), and the sample-size condition gives \((NL)^{\nu/[2(1+\nu)]}\gg L\). A centered clipped row has norm at most a fixed multiple of \(R\). In this case take \(a_*=R,\ x=R^2L/N,\ r=x^{1/8},\ v=x^{1/2}\). In both constructions \(Lr=o(1)\). Polynomial clipping and the extra mean pilot can be used also with a supplied covariance.

For precision we record the density estimate. Let \(S=N^{-1/2}\sum_{\ell=1}^N Z_\ell+\sqrt v\,G\), where the \(Z_\ell\) are the centered main-sample rows in pilot coordinates (clipped in the polynomial case) and \(G\sim N(0,I_p)\) independently. At \(\|z\|\le A\sqrt L\) tilt the whole sum by \(h=z\). The row tilt is \(h/\sqrt N\). Uniformly over these tilts, a centered row projection has third absolute moment at most \(C a_*\|u\|^3\) and tilted variance between \((1\pm C(\eta+\sqrt x))\|u\|^2\). For exponential tails these follow by the directional exponential moment bounds and Hölder's inequality, as in Theorem~\ref{th:raw}. For clipped rows, the density multiplier changes by \(O(R\|h\|/\sqrt N)=O(\sqrt x)\) uniformly; boundedness times the variance bounds the third moment. Integrating the directional variance twice along the tilt gives
\[
 \log \E e^{h^\top S}\le \tfrac12\|h\|^2[1+C(\eta+\sqrt x+v)] .
\]
For \(\|t\|\le r\sqrt N/a_*\), Taylor expansion applied to the difference of two independent tilted rows bounds the modulus of the row characteristic function raised to power \(N\) by
\(\exp[-(1-C(\eta+\sqrt x+r))\|t\|^2/2]\).
Here the third-order remainder relative to the quadratic term is at most \(Ca_*\|t\|/\sqrt N\le Cr\). The integral over this region is at most
\((2\pi)^{p/2}\exp[O(p(\eta+\sqrt x+r))]\).
On its complement the smoothing factor alone bounds the integral by
\[
 (4\pi/v)^{p/2}\exp[-vNr^2/(4a_*^2)] .
\]
After division by \((2\pi)^{p/2}\) this is \(o(1)\), since the negative exponent is \(Lx^{-1/4}/4\), dominating \(O(p\log(2/v))\). Fourier inversion for the tilted density followed by the inverse tilt therefore gives
\[
  f_S(z)\le(2\pi)^{-p/2}e^{-\|z\|^2/2}
          \exp[O(L(\eta+\sqrt x+r+v))+o(1)] .
\]
The exponent error tends to zero. A \(1/2\)-net and a one-dimensional Chernoff bound at tilts of order \(\sqrt L\) give tail at most \(e^{-5L}\) outside \(A\sqrt L\) for a sufficiently large fixed \(A\), since \(p=O(L)\). Adding back the clipping displacement \(\sqrt N\,\Delta=o(1/\sqrt L)\) changes the Gaussian log density there by \(o(1)\); the density bound can first be used at a slightly larger fixed \(A\). Finally replacing \(N\) by \(n\) in the Gaussian reference changes that log density by \(O((p+L)|n-N|/n)=o(1)\). Integration proves the lemma.
\end{proof}

\begin{cor}\label{sup:rawat}
Under Lemma~\ref{sup:strongcomparison}, the revealed value in Theorem~\ref{th:labelbias} holds for original observations at \(B=B_i^*(\tau)\) whenever \(|d-\tau L|+L|B_n-B_i^*(\tau)|=O(1)\). In the three-study example, the two moving-window limits for \(z_n\to-\infty\) and \(z_n\to+\infty\) hold as well.
\end{cor}
\begin{proof}
Apply the Gaussian procedure at \(L'=L+\log4\) to \(M_n\). On good pilots, its conditional probability of joint failure transfers with factor \(e^{o(1)}\) and additive \(O(e^{-5L})\). The unused fraction of \(e^{-L}\) absorbs the pilot tails. The physical change of exponent replaces \(v=d/L,\ B_n\) by \(v'=d/L',\ B'=B_nL/L'\). At bounded \(B_n\) both move by \(O(1/L)\). The structured pilot changes each positive definite study covariance block by \(o(1/L)\), uniformly on a compact design family. By the local Lipschitz bound in the proof of Corollary~\ref{sup:open}, \(L'|B'-B_i^*(v';\widehat\Gamma)|=O(1)\) on the stipulated contact sequence. The two supporting tilts and the unique contact diagnostic converge; their nonzero density factors stay uniformly bounded, as in Theorem~\ref{th:labelbias}. This gives the revealed upper value along every good pilot sequence. Revealed-face constants are continuous at these bounded lengths by single-face strict interpolation. The Gaussian submodel gives the converse.

For the specified example the transition coordinate computed at \((L',v',B',\widehat\Gamma)\) differs from its true value by \(O(1)\). Indeed the minimized maximum of the two costs is locally Lipschitz in all these parameters, by their compact positive definite minimizing diagnostics and locally bounded partial derivatives in \eqref{lb:radial}. Near these contacts the competing optimal length is strictly positive and the Hessian and gradients in the moving-window proof remain nondegenerate under sufficiently small perturbations. On the negative-divergence side the same calibrated test therefore supplies the revealed upper value uniformly. On the positive-divergence side the closed upper bound follows from compactness, including for varying pilot designs. In both cases the corresponding Gaussian lower bound at the true design applies. This proves the claimed limits.
\end{proof}

\section{Proofs for general Gaussian designs}\label{sec:designproof}
\subsection{Gaussian radii at exponential confidence}\label{sec:quantile-tool}
For \(C\succeq0,\ C\ne0\), set \(k_C(h)=-\frac12\log\det(I-2hC)\) and, for \(s>2\norm C_{\rm op}\), put \(P_s=I-2C/s\).
\begin{lemma}\label{lem:displaced}
Let \(m_0\) be any displacement. As \(\ell\to\infty\), the squared upper quantile of \(\norm{N(m_0,C)}\) at error \(e^{-\ell}\) is \((1+o(1))U(C,m_0,\ell)\), uniformly over dimensions, covariances and displacements. Here
\[
 U(C,m_0,\ell)=\inf_{s>2\norm C_{\rm op}}
       \{s[\ell+k_C(1/s)]+m_0^\top P_s^{-1}m_0\}.
\]
It is at most \(U\) at every \(\ell>0\). In particular changing \(\ell\) to \((1+o(1))\ell\) preserves the first-order quantile.
\end{lemma}
\begin{proof}
The log moment generating function of \(Y=\norm{N(m_0,C)}^2\) is
\[
 K_0(h)=\log\E e^{hY}=k_C(h)+h m_0^\top(I-2hC)^{-1}m_0 .
\] There is a unique \(h\) satisfying \(hK_0'(h)-K_0(h)=\ell\), since the left side increases from zero to infinity. Exponential Markov gives the upper bound \(x=K_0'(h)=U\), with \(hx\ge\ell\). Under exponential tilting by \(hY\), \(h(Y-x)\) has the distribution of
\(\sum_i [a_i(Z_i^2-1)/2+b_i Z_i]\) for independent standard normal variables. In the eigenbasis of \(C\), \(a_i=2h\lambda_i/(1-2h\lambda_i)\); put \(\ell_i=h m_{0,i}^2 a_i(1+a_i)\). Direct Gaussian completion of squares gives
\[
 \ell=\tfrac12\sum_i[a_i-\log(1+a_i)]+\sum_i\ell_i,\qquad
 b_i^2=2(1+a_i)\ell_i .
\]
On \(a_i\le\sqrt\ell\), the variance of the sum is \(O(\ell^{3/2})\), using \(a^2\le2(1+a)[a-\log(1+a)]\). On the remaining set the count is \(O(\sqrt\ell)\), \(\sum a_i=O(\ell)\), and \(\sum|b_i|=O(\ell)\) by Cauchy--Schwarz. For each such \(i\), keep \(Z_i\) within \(\ell^{-1/2}\) of a zero in \([-1,1]\) of its quadratic summand (existence follows at the endpoints and zero). This costs at most \(O(\sqrt\ell\log\ell)\) in negative log probability and makes the sum there \(O(\sqrt\ell)\). Independently the remaining sum has absolute value \(O(\ell^{3/4})\) with probability at least \(3/4\). Changing measure back yields
\(\Prob(Y\ge(1-O(\ell^{-1/4}))x)\ge e^{-\ell-O(\ell^{3/4})}\).
Apply this bound first at \(\ell'=\ell-2c\ell^{3/4}\) for a sufficiently large absolute \(c\). Since \(U(C,m_0,\ell')\ge(\ell'/\ell)U(C,m_0,\ell)\) for \(\ell'\le\ell\), this proves the quantile statement. The same comparison and its reverse for an increased exponent give level stability.
\end{proof}

\subsection{When a small number of diagnostic directions can be hidden}
Here is a lower bound for all reporting rules. In the model \eqref{eq:indep-canonical}, suppose the admissible set of \(u\) contains zero and the two specified alternatives \(\pm v\).
If \(r\) is feasible at the nominal state, then, uniformly for \(\norm{Bv}\le4\sqrt L\),
\begin{equation}\label{eq:reflect}
 e^{-\norm{Bv}^2/2}\Prob\{\norm{G+Av}>r\}
       \le \exp\{-L+O(\sqrt L+1)\}.
\end{equation}
To see this, average the anchor input of the reporting rule over a growing translation cube as in Proposition~\ref{pr:loc}. For the three states this gives a kernel for the offset from \(Y\) and the radius given \(D\), with risks at most \(e^{-L}+o(e^{-L})\) by choosing the cube sufficiently large at each index. Under \(D\sim N(0,I_m)\), the event \(|(Bv)^\top D|\le2\norm{Bv}\) has probability at least \(2\Phi(2)-1\), also when \(Bv=0\). Both alternative diagnostic likelihoods there are at least \(\exp(-\norm{Bv}^2/2-2\norm{Bv})\) relative to nominal. Couple the two alternative errors as \(G+Av\) and \(-G-Av\), using the same sampled offset. On a small report their separation exceeds \(2r\) with probability \(\Prob(\norm{G+Av}>r)\), independent of the diagnostic and kernel. The baseline wide-report probability is at most \(e^{-L}+o(e^{-L})\). Summing the two alternative miss probabilities gives \eqref{eq:reflect}. This argument also applies when \(C=0\).

\begin{proof}[Proof of Theorem~\ref{th:trace}, necessity]
Rescale the target so \(\norm{\Sigma}_{\rm op}=1\). There is a contraction \(W\) with \(K=\Sigma^{1/2}W\); choose its columns in the range of \(\Sigma\) by taking a pseudoinverse. We may represent the noises in \((T,D)\) as \((\Sigma^{1/2}g,W^\top g+H)\), with \(g\) standard Gaussian and \(H\) independent Gaussian of covariance \(I-W^\top W\). For the band-wide claim take the submodel \(b=K^\top\Sigma^\dagger\theta\). The residual \(D-K^\top\Sigma^\dagger T\) is independent and parameter-free. The Gaussian translation radius for fixed-radius balls is \(q_L(\Sigma)\), by translation averaging and maximal Gaussian mass of a ball centered at zero. With width required everywhere, one can replace all reports by radius-\(r\) balls without increasing the failure probability.

First consider subsequences with \(\tr\Sigma\le D_0 L\) in these units. A vanishing trace ratio then entails \(\tr(KK^\top)=o(L)\). Choose \(\eta=\sqrt{\tr(KK^\top)/L}+L^{-1/2}\), and project onto the right singular vectors with squared singular values greater than \(\eta\), using a projection \(P\) of rank \(k=o(L)\). Restrict the unknown bias to these directions. The canonical anchor \(Y=T-KD\) is independent of \(D\), with covariance \(C=\Sigma-KK^\top\) and mean \(\theta-Kb\). The other diagnostic directions are ancillary in this restricted problem. In \eqref{eq:reflect}, integrate over \(\norm v\le4\sqrt L\) in \(\operatorname{range}(P)\) against \((2\pi)^{-k/2}\,dv\), using \(Av=-Kv,\ Bv=v\). The volume factor is at most \(\exp\{O(k[1+\log(L/k)])\}=e^{o(L)}\). The standard Gaussian mass outside the ball is at most \(e^{-2L}\) for all large indices by its squared-norm moment generating function. For \(k=0\) just use \(v=0\). We obtain
\[
 \Prob\{\norm{N(0,\Sigma')}>r\}\le e^{-L+o(L)},\qquad
 \Sigma'=C+KPK^\top=\Sigma-K(I-P)K^\top .
\]
The deleted covariance has trace \(o(L)\) and operator norm \(o(1)\). Its \(1-e^{-L}\) Gaussian radius is \(o(\sqrt L)\), by the Gaussian norm bound \(\sqrt{\tr S}+\sqrt{2L\norm S_{\rm op}}\) (also obtained from the central quadratic moment generating function). Independent Gaussian addition, the triangle inequality at error \(e^{-L}/2\) and Lemma~\ref{lem:displaced} imply \(q_L(\Sigma')/q_L(\Sigma)\to1\), since \(q_L(\Sigma)\gtrsim\sqrt L\). This proves the necessary direction on every subsequence of bounded \(\tr\Sigma/L\). If \(\tr\Sigma/L\to\infty\), the bound in \eqref{eq:traceenvelope} below gives the same conclusion for a vanishing trace ratio, since \(q_L^2(\Sigma)\sim\tr\Sigma\). Every subsequence has a further subsequence of one of these two types. A zero lower limit of the trace ratio therefore precludes a fixed proportional gain.
\end{proof}

\begin{proof}[Proof of Theorem~\ref{th:trace}, sufficiency]
Take \(\norm{\Sigma}_{\rm op}=1\) and a positive lower bound \(\alpha\) on the trace ratio. First suppose \(\tr\Sigma\le D_0L\), so \(\tr(KK^\top)\ge\alpha L\). Take the central tilt \(h\) of Lemma~\ref{lem:displaced} and \(x=k_\Sigma'(h)=U(\Sigma,0,L)\). Evaluating the infimum at \(s=4\) gives \(x\le C_x L\), \(C_x=4+2D_0\log2\), since \(-\log(1-\lambda/2)\le(\log2)\lambda\) on \([0,1]\), and \(1/C_x\le h<1/2\). Under this tilt of \(\|T-\theta\|^2\), \(g\) has covariance \(V=(I-2h\Sigma)^{-1}\), while \(H\) retains its original law. Exclude eigenvectors of \(V\) with eigenvalues greater than \(M\), for a constant \(M\) to be chosen. Their number is at most \(2hx/(M-1)\) since \(\tr(V-I)=2hx\). In the row space of \(W\) take the projection \(Q\) onto the orthogonal complement there of the image of these excluded vectors under \(W^\top\). This costs at most \(C_xL/(M-1)\) units of \(\tr(KK^\top)\), as \(\norm K_{\rm op}\le1\). Choose \(M\) so \(\tr(KQK^\top)\ge\alpha L/2\).

Accept if \(\norm{KQD}\le C_0\sqrt L\), with \(C_0\) large enough for the nominal rejection probability to be at most \(e^{-3L}\) because its noise has trace at most \(D_0L\) and largest eigenvalue at most one. On acceptance use \(T-\epsilon KQD\). On rejection use the trusted ball about \(T\) at error \(e^{-L}/4\). If \(\norm{KQb}>C_1\sqrt L\) with \(C_1>C_0+\sqrt6\), the acceptance probability is at most \(e^{-3L}\) by a one-dimensional projection. Otherwise under the tilt the cross term
\[
 Z_*=(T-\theta)^\top KQD,\qquad
 \E_h Z_*=\tr(V KQK^\top)\ge\alpha L/2
\]
is below \(\alpha L/4\) with probability at most \(e^{-\kappa L}\) for a constant \(\kappa>0\). Indeed \(WQ\) has zero component on every excluded vector, and \(\Sigma\) preserves this decomposition. After expressing \(g,H\) in independent standard coordinates, the symmetric quadratic matrix of \(Z_*\) has operator norm \(O(M+1)\) and Frobenius norm \(O((M+1)\norm{KQ}_{\rm F})=O(\sqrt L)\). For the \(g,g\) block use \(V^{1/2}\Sigma^{1/2}KQW^\top V^{1/2}\), on which both outer factors can be restricted to the retained eigenspaces. For the \(g,H\) block the second outer factor is a covariance square root of norm at most one. Its linear part has squared coefficient norm at most \(MC_1^2L\). For a centered Gaussian quadratic plus linear form with these bounds, completing squares or expanding its log determinant gives \(\log\E_h e^{-u(Z_*-\E_h Z_*)}\le C u^2L\) for all sufficiently small \(u>0\). Choosing a fixed such \(u\) proves the stated tail.

Write \(Y_*=\norm{T-\theta}^2\). Changing measure back gives
\(\Prob(Y_*\ge x-aL,\ Z_*<\alpha L/4)\le e^{-L+(ha-\kappa)L}\).
Also \(\Prob(Y_*>x+sL)\le e^{-L-hsL}\). Take a fixed \(a>0\) with \(ha<\kappa/2\) and \(a<1\). On acceptance with \(Y_*<x-aL\), the squared error is at most \(x+(-a+2\epsilon C_0\sqrt{C_x}+\epsilon^2 C_0^2)L\). Choose \(\epsilon>0\) so this is at most \(x-aL/2\) and \(\epsilon C_0^2\le\alpha/8\). In the remaining good region \(Y_*\le x+sL,\ Z_*\ge\alpha L/4\), the squared error is at most \(x+(s-\epsilon\alpha/2+\epsilon^2 C_0^2)L\). Choose \(s=\epsilon\alpha/8\). Consequently one may use squared radius \(x-cL\) on acceptance, for a fixed \(c>0\) sufficiently small. Acceptance with a miss has probability \(o(e^{-L})\) uniformly in \(b\), and rejection at the nominal state has the same bound. Since \(q_L^2(\Sigma)\sim x\le C_xL\), this is a fixed proportional gain. For \(\tr\Sigma>D_0L\) the bound \eqref{eq:traceenvelope} gives \(R_0^2\le\tr\Sigma-\tr(KK^\top)+O((D_0^{-1/2}+D_0^{-1})\tr\Sigma)\), while \(q_L^2(\Sigma)\ge\tr\Sigma-O(\sqrt{\tr\Sigma})\). Choose \(D_0\) sufficiently large depending on \(\alpha\). The two constructions give a common fixed improvement, completing the proof.
\end{proof}

\subsection{Proof of Theorem~\ref{th:lowrank}}
\begin{proof}
Assume first that \(C\ne0\). For \(q\in\R^k\) let
\[
 f(s,q)=H(s)+q^\top\{A^\top P_s^{-1}A-\tfrac s2 B^\top B\}q .
\]
This is convex and differentiable in \(s\) (use the perspective of \(k_C\) and convexity of \(s/(s-2\lambda)\)). Its maximum over \(\norm q\le M\) is the objective in \eqref{eq:lowrank}, which diverges at both ends since \(C\ne0\). At an interior minimizing \(s_*\) one can choose a maximizing \(q_*\) whose \(s\)-derivative is zero. Indeed the left and right derivatives of the maximum are the minimum and maximum of the active derivatives, by compactness and difference quotients. If the largest eigenvalue is positive, the active vectors form the radius-\(M\) sphere in its top eigenspace. The derivative quadratic form on this sphere takes an interval of values, including in dimension one where it is constant. At a zero eigenvalue use the whole ball in the nullspace. With a negative largest eigenvalue, or \(M=0\), use \(q=0\). This proves \(V=\inf_s f(s,q_*)\) with a single nuisance direction. In particular \(\norm{Bq_*}^2/2\le L\), by letting \(s\to\infty\).

Take \(q=\sqrt{1-\gamma}\,q_*\) with \(\gamma=L^{-1/4}\) for large \(L\). Then \(\ell=L-\norm{Bq}^2/2\ge\gamma L\) and \(\inf_s f(s,q)\ge(1-\gamma)V\) by affinity in \(qq^\top\). The lower bound \eqref{eq:reflect} forces the radius to dominate the displaced Gaussian quantile with exponent \(\ell-O(\sqrt L+1)\). Lemma~\ref{lem:displaced} therefore gives \(R_0^2\ge(1-o(1))\inf_s f(s,q)\) uniformly, proving the lower bound.

For attainment fix \(s>2\norm C_{\rm op}\), \(t=s/2\), \(b_0=\sqrt{E(s)}\) and \(A_0=P_s^{-1/2}A\). Since \(A_0^\top A_0\preceq t B^\top B+b_0^2 I\), there is a contraction \(J=(J_1,J_2)\) such that
\[
     A_0=\sqrt t\,J_1 B+b_0 J_2,\qquad J_1J_1^\top+J_2J_2^\top\preceq I .
\]
Define it on the range of the stacked map \(u\mapsto(\sqrt t B u,b_0u)\) by sending its image to \(A_0u\), and set it to zero on the orthogonal complement. Its range lies in that of \(A_0\); this also gives an implementation using a pseudoinverse. Use the center \(Y-TD\) with \(T=\sqrt t\,P_s^{1/2}J_1\), of rank at most \(r_A\). Its covariance is \(C'=C+TT^\top\), and its residual bias map \(A-TB\) satisfies
\[
 (A-TB)(A-TB)^\top\preceq b_0^2 (I-2C'/s).
\]
At \(s'=(1+\eta)s\) the matrix \(I-2C'/s'\) is positive definite, and the displaced term in the upper quantile bound is at most \(M^2 b_0^2\). The matrix determinant lemma increases \(k_C(1/s')\) by at most \((r_A/2)\log(1+1/\eta)\) on replacing \(C\) by \(C'\); the eigenvalues of \(2T^\top P_{s'}^{-1}T/s'\) are at most \(1/(1+\eta)\). Since \(H(s)\ge s L\), exponential Markov proves the upper inequality by taking \(s=s_*\). For the limit one can take \(\eta=\max\{1/L,r_A/L\}\).

If \(C=0\), the lower objective at fixed \(q\) is \(\|Aq\|^2+s(L-\|Bq\|^2/2)\). Extend it to \(s=0\) by continuity. At a positive minimizer the same active-derivative argument gives \(q_*\) with zero slope. At a boundary minimizer the largest active slope is nonnegative, so take an active \(q_*\) with \(\|Bq_*\|^2/2\le L\). In both cases \(V=\|Aq_*\|^2\). At \(q=\sqrt{1-L^{-1/4}}q_*\), the deterministic tail in \eqref{eq:reflect} forces \(r\ge\|Aq\|\) for all sufficiently large \(L\). The upper argument applies at every \(s>0\); if the infimum is at zero, \(Y\) itself has deterministic error at most \(M\norm A_{\rm op}=\sqrt V\).
\end{proof}

\section{Proof of the many-direction expansion}\label{sec:manyproof}
For \(H\succeq0\) and \(V=\norm{N(m,H)}^2\), set \(v_0=\tr(H^2)+2m^\top Hm\) and \(s_H=\norm H_{\rm op}\). For \(x>0\),
\begin{align}
 \Prob\{V>\tr H+\norm m^2+2\sqrt{v_0 x}+2s_Hx\}&\le e^{-x},\notag\\
 \Prob\{V<\tr H+\norm m^2-2\sqrt{v_0 x}\}&\le e^{-x}. \label{eq:twogausstails}
\end{align}
Indeed the centered log moment generating function is at most \(h^2 v_0/(1-2s_Hh)\) for \(0<h<1/(2s_H)\), and at most \(h^2v_0\) for \(h<0\), by diagonalizing the exact Gaussian formula. Exponential Markov bounds with the optimizing tilt give the inequalities. Deterministic cases can be read directly.

To prove \eqref{eq:traceenvelope} set \(x=L+\log4,\ M_1=f_S\sqrt x,\ M_2=\norm S_{\rm op}x\). Accept when
\begin{equation}\label{eq:energytest}
 \norm{KD}^2\le\tr S+2M_1+2M_2 .
\end{equation}
This has rejection probability at most \(e^{-x}\) at \(b=0\). Write \(m=Kb,\ w=\norm m^2\). By the second bound in \eqref{eq:twogausstails}, if
\(w-2\sqrt{M_1^2+2M_2w}>2M_1+2M_2\), then acceptance has probability at most \(e^{-x}\). This condition holds when \(w>w_*=8M_1+12M_2\), by \(2\sqrt{2M_2w}\le w/2+4M_2\). When \(w\le w_*\), the independent center \(T-KD\) has squared error with upper quantile at most
\[
 \tr C+w_*+2\sqrt{(\tr C^2+2\norm C_{\rm op}w_*)x}
             +2\norm C_{\rm op} x .
\]
Use that radius squared on acceptance and the whole space on rejection. The acceptance and coverage bounds prove feasibility, including the nominal joint event. Since \(S,C\preceq\Sigma\) this upper bound differs from \(\tr C\) by at most the right side of \eqref{eq:traceenvelope}. The \(b=0\) Gaussian translation model alone requires \(q_L^2(C)\). By Chebyshev's inequality this is at least \(\tr C-2\sqrt{2\tr C^2}\) at \(L\ge1\), also when \(C=0\). This proves the envelope.

To calculate the relevant Gaussian tails, take \(H\succeq0\). Assume that \(\sqrt L\norm H_{\rm op}=o(f)\) and that \(\norm H_{\rm F}/f\) tends to \(a>0\). For \(V=\norm{N(0,H)}^2\), a deviation \(y f\sqrt L\) above or below \(\tr H\), with fixed \(y>0\), has log probability \(-[y^2/(4a^2)+o(1)]L\) on the corresponding outer side. Indeed
\[
 L^{-1}\log\E\exp\{h\sqrt L(V-\tr H)/f\}\ \longrightarrow\ h^2a^2
\]
for each fixed real \(h\) by expanding the log determinant. Derivatives of orders one and two converge as well by the same convergent power series. For the lower probability bound on a short open interval tilt so the limiting mean is in its interior: the variance of \((V-\tr H)/(f\sqrt L)\) under this tilt is \(O(1/L)\). Change measure back and let the interval shrink to the target deviation. The upper probability bound follows from exponential Markov. The same argument brackets drifting thresholds with the same positive limit, and at thresholds \(o(f\sqrt L)\) on either side of the mean the one-sided probability has log scale \(o(L)\). In particular the \(1-e^{-L}\) quantile is \(\tr H+(2a+o(1))f\sqrt L\). When \(\norm H_{\rm F}=o(f)\), direct Chernoff bounds at any fixed real \(h\) instead give arbitrarily large decay exponents for every nonzero fixed deviation on this scale.

\begin{proof}[Proof of Theorem~\ref{th:diffuse}]
\emph{Nominal upper bound.}
Use \eqref{eq:energytest}, with center \(T-KD\) on acceptance and the whole space on rejection. The band-wide criterion is treated below. Consider a subsequence on which \(f_S/f\to\alpha,\ f_C/f\to\gamma\), first allowing either to be zero. Biases with \(w/(f\sqrt L)\) above a sufficiently large constant can be handled by the diagnostic alone with acceptance \(o(e^{-L})\): use the preceding bound for \(w_*\) with \(x=2L+\log4\), which only enlarges the diagnostic cutoff. For the remaining biases take any further subsequence where \(w/(f\sqrt L)\to z\ge0\).

For a squared radius \(\tr C+s f\sqrt L\), the upper exponential costs (lower bounds on negative log probabilities divided by \(L\)) for diagnostic acceptance and for an error of the corrected center greater than the radius have respective lower limits
\[
 j_\alpha(z)=\frac{(z-2\alpha)_+^2}{4\alpha^2},
 \qquad k_\gamma(s,z)=\frac{(s-z)_+^2}{4\gamma^2}.
\]
Interpret a zero denominator as \(+\infty\) for a positive numerator and zero otherwise. To see the bounds, centered noncentral squared norms have the same log moment limits at fixed tilts as their central counterparts: the additional term after centering is bounded by \(O(h^2 L\,\norm H_{\rm op}w/f^2)=o(L)\) for \(H=C,S\). The threshold in \eqref{eq:energytest} is \(\tr S+(2\alpha+o(1))f\sqrt L\). Apply exponential Markov with the optimal sign, using arbitrarily large fixed tilts when the limiting variance coefficient is zero.

The diagnostic and corrected-center errors are independent for each fixed bias. Their costs therefore add. For \(\alpha>0\) and \(s>s(B)\), every \(0\le z\le B\) has \(j_\alpha(z)+k_\gamma(s,z)>1\), including points with \(j_\alpha(z)=1\). This is uniform on the bounded range of \(z\) by compactness, lower semicontinuity and the subsequence argument. Hence an accepted miss has probability \(o(e^{-L})\) uniformly over the band. Nominal rejection costs at most \(e^{-L}/4\). In the case \(\alpha=0\), each fixed \(z>0\) is rejected with arbitrarily large exponential cost, and \(s>2\) pays for a miss at \(z=0\). Each fixed strict \(s\) is feasible at the prescribed error for all sufficiently large indices. Letting \(s\) decrease to the limiting coefficient gives the upper bound on the minimax radius.

\smallskip\noindent\emph{Lower bounds.}
An arbitrary center can use both observations, and a bias-dependent direction of its offset cannot be fixed in advance. We use priors to obtain a bound for all centers. Let \(R=K^\top K\) and introduce a translation \(\xi\sim N(0,\lambda I_d)\). At the nominal prior set \(b=0,\ \theta=\xi\). At the alternative take independently \(b\sim N(0,tR)\), \(\theta=\xi+Kb\). The observations can be written as \(Y=T-KD=\xi+G_C,\ D=b+Z\) with independent noises. Consequently the marginal law of \(Y\) is identical under the two priors and is independent of \(D\). The variance \(\lambda\) can be taken arbitrarily large at each index.

First assume \(\alpha>0\). Fix \(z>0\), with \(z<B\) for a finite band. Put \(t=z f\sqrt L/f_S^2\). Then \(t\norm S_{\rm op}=o(1)\), and under the alternative prior \(Kb\sim N(0,tS^2)\), with mean squared length \(z f\sqrt L\). If the band is finite with \(z<B\), its violation probability is \(e^{-\omega(L)}\). Indeed \(\tr S^2/\norm S_{\rm op}^2\gg L\), and \eqref{eq:twogausstails} at any fixed multiple of \(L\) bounds fluctuations of \(\norm{Kb}^2\) by \(o(f\sqrt L)\) with that tail probability. For \(B=\infty\) the same argument applies to a diverging finite normalized band. Averages of the prescribed risks under this prior can exceed \(e^{-L}\) by at most this negligible violation probability.

Let \(\mathcal A\) be the event of reporting a radius at most the proposed one. Under the nominal predictive law \(P_0(\mathcal A)\ge1-e^{-L}\). The alternative predictive law \(P_t\) has diagnostic covariance \(I+tR\). Its likelihood ratio relative to \(P_0\) increases in
\[
     Q=D^\top R(I+tR)^{-1}D .
\]
The independent anchor and any external random seed are ancillary for this comparison. By the Neyman--Pearson inequality \(P_t(\mathcal A)\) is at least the probability under \(P_t\) that \(Q\) is below its \(1-e^{-L}\) nominal quantile. Under \(P_0\) this quadratic has weights given by \(R'=R(I+tR)^{-1}\); under \(P_t\) they are the eigenvalues of \(R\). Both have Frobenius norm \((\alpha+o(1))f\), and
\[
 \tr R-\tr R'=\tr\{t S^2(I+tS)^{-1}\}=(z+o(1))f\sqrt L .
\]
The moderate-deviation calculation therefore yields \(P_t(\mathcal A)\ge\exp\{-[j_\alpha(z)+o(1)]L\}\). This also holds at \(z=0\) by taking the nominal prior itself.

Given the observations, the alternative target has a Gaussian posterior with deterministic covariance
\[
       H=C(I+C/\lambda)^{-1}+tS^2(I+tS)^{-1}.
\]
This follows from the independent posteriors of \(\xi\) given \(Y\) and \(b\) given \(D\), including singular prior or noise matrices by restricting to their ranges. Choose \(\lambda\) so the change from \(C\) in its first summand has trace \(o(f\sqrt L)\) and Frobenius norm \(o(f)\). The second has Frobenius norm at most \(t\norm S_{\rm op} f_S=o(f)\) and operator norm \(o(f/\sqrt L)\). Thus \(\tr H=\tr C+(z+o(1))f\sqrt L,\ \norm H_{\rm F}/f\to\gamma\), and \(\sqrt L\norm H_{\rm op}/f\to0\). For any reported center, Gaussian ball mass is maximized at the posterior mean. On a small report the conditional miss probability is at least the upper tail of \(\norm{N(0,H)}^2\) at \(\tr C+s f\sqrt L\), independently of the observed values. If \(\gamma>0\) this is at least \(\exp\{-[k_\gamma(s,z)+o(1)]L\}\) by the moderate-deviation lower bound (below the mean the exponential cost is zero). If \(\gamma=0\) and \(s<z\), Chebyshev's inequality gives a conditional miss probability tending to one.

For \(\gamma>0,\ s<s(B)\), one can choose \(z\) with \(j_\alpha(z)+k_\gamma(s,z)<1\), taking \(z<B\) when \(B>0\) is finite. To verify the endpoints, a maximizing \(z\) at \(j_\alpha=1\) and \(s<z\) can be moved slightly towards zero, and continuity permits the same inward perturbation at the band boundary whenever the exponent inequality is strict. At \(B=0\) take \(z=0\). Multiplying the predictive small-report and posterior miss bounds now violates honesty. For \(\gamma=0\), use \(s<z<\min(B,4)\), or \(z=0\) and the known nominal mean-length lower bound if \(s<0\). In the latter case the prior's squared norm concentrates to within \(o(f\sqrt L)\) of \(\tr C\) by Chebyshev, unless the negative proposed squared radius is already impossible. This proves the nominal lower bound. If \(\alpha=0,\ \gamma=1\), the translation problem at \(b=0\) already needs \(q_L^2(C)=\tr C+(2+o(1))f\sqrt L\) for every bandwidth.

A finite-sample consequence of the same lower proof is useful for computations at unrestricted bandwidth. Let \(q_R\) be the \(1-e^{-L}\) nominal quantile of \(D^\top R(I+tR)^{-1}D\), for \(t>0,\ R\ne0\). Let \(\pi_t\) be the probability that a central Gaussian quadratic with weights given by \(R\) is at most \(q_R\). Every feasible small radius \(r\) must satisfy
\[
  \pi_t\Pr\{\norm{N(0,C+tS^2(I+tS)^{-1})}>r\}\le e^{-L}.
\]
Indeed the predictive small-report bound and posterior Gaussian mass bound above are exact at finite sample size, and \(\lambda\) can be sent to infinity. In the nontrivial case \(R\ne0,\ t>0\) the limiting norm law is continuous.

\smallskip\noindent\emph{Band-wide widths.}
Write \(p_n=\tr S/(f\sqrt L)\) for the diagnostic trace on the fluctuation scale, and \(B_n=w_n/(f\sqrt L)\) for the bias budget on that scale. The inequality \(f_S^2\le\norm S_{\rm op}\tr S\) implies \(p_n\to\infty\) whenever \(\alpha>0\). At bounded \(B_n\) use the center \(Y+\ell KD\), where \(Y=T-KD\) and \(\ell=B_n/(p_n+B_n)\) (take zero when both vanish). Its covariance is \(C+\ell^2 S\) and its squared bias is at most \((1-\ell)^2w_n\). The extra trace and squared bias together contribute at most \(f\sqrt L\,B_n p_n/(B_n+p_n)\). Its covariance has Frobenius norm \((\gamma+o(1))f\): when \(p_n\to\infty\), \(\ell\to0\), and when \(p_n\) stays bounded we have \(f_S=o(f)\). The bounded-bias noncentral moment bound above therefore adds at most \((2\gamma+o(1))f\sqrt L\) to the worst mean squared error for coverage. As before, use a fixed positive tolerance on the coefficient before taking the limit.

For the converse, first take \(p>0,\ B>0\) with \(B\) finite, and \(0<z<B\). Use the same diffuse translation prior but put \(b\sim N(0,t P)\), \(P\) the projection onto \(\operatorname{range}(K^\top)\), and \(t=z/p_n\). Its induced target bias has covariance \(tS\) and mean squared length \(z f\sqrt L\). Since \(\tr S/\norm S_{\rm op}=p_n f\sqrt L/\norm S_{\rm op}\gg L\), the probability of violating the band is \(e^{-\omega(L)}\) by \eqref{eq:twogausstails}. The posterior contribution of \(Kb\) to the target covariance is \(tS/(1+t)\), with normalized trace \(zp_n/(p_n+z)\) and Frobenius norm \(o(f)\) by the same two cases as for \(\ell\). Replace all reports by fixed-radius balls first; every pointwise failure bound is preserved. The posterior central Gaussian upper tail therefore has to be at most \(e^{-L}+e^{-\omega(L)}\). Its quantile expansion gives the lower coefficient \(2\gamma+zp/(p+z)\), taking \(z\) for the fraction at \(p=\infty\). If \(\gamma=0\), use Chebyshev at any fixed distance below its mean on scale \(f\sqrt L\). Let \(z\uparrow B\). When \(p=0\) or \(B=0\) the known nominal Gaussian translation bound already gives \(2\gamma\), interpreted with this same Chebyshev convention when \(\gamma=0\).

For \(B=\infty\), the finite-band lower bounds apply at every fixed \(B'\) eventually. Let \(B'\uparrow\infty\). If \(p<\infty\), then \(\alpha=0\) and the trusted center \(T\) has covariance \(\Sigma=C+S\) of Frobenius norm \((1+o(1))f\) and trace \(\tr C+(p+o(1))f\sqrt L\). Its upper quantile matches. If \(p=\infty\), the lower bounds already diverge on this scale. This proves \eqref{eq:diffuseband} in all cases.

Finally maximize the one-variable expression. Up to \(z=2\alpha\) its value is \(z+2\gamma\). Above that point put \(h=(z-2\alpha)/(2\alpha)\in[0,1]\); the expression becomes \(2\alpha+2\{\alpha h+\gamma\sqrt{1-h^2}\}\), maximized at \(h=\alpha\). This gives both thresholds and the unrestricted value \(2\alpha+2\). With \(\gamma=0\) the eligible range ends at four. Every sequence of designs has a subsequence on which the Frobenius ratios converge. The same unrestricted expansion on every such subsequence gives \eqref{eq:secondorder} without a limit assumption on those ratios.
\end{proof}

\section{Evaluation for two Gaussian measurements}\label{sec:application}
Use \(U_1=\sqrt{n/L}(X-\theta)\) and \(U_2=\sqrt{n/L}(Y-\theta)\) as the two columns. Their entries have noise variance \(1/L\) and their mean difference has norm \(\beta\le c_n=\rho_n\sqrt{n/L}\). In this section \(S=U^\top U\) and \(t=h(S)\) is scalar.

\subsection{Local densities and uniform tail bounds}
The rate of \(y=\norm{U_2}^2\) at \(\beta^2=B\) is \(J_B(y)\). More precisely if \(\beta_n\to\sqrt B<\infty\), its log density divided by \(L\) converges locally uniformly on \((0,\infty)\) to \(-J_B(y)\). Rotate the bias onto the first coordinate and write
\[
 y=s^2+Q,\quad s\sim N(\beta_n,1/L),\quad Q\sim\chi^2_{d-1}/L,\quad s\perp Q.
\]
The density of \(y\) is the integral, over \(|s|<\sqrt y\), of the product of the Gaussian density and the density of \(Q\) at \(y-s^2\). Stirling's formula gives the latter log density divided by \(L\) as \(-J(y-s^2)+o(1)\) on compact positive arguments. On \(0<Q<\eta<\tau/2\) this density is bounded by its value at \(\eta\) for large \(L\), since its mode tends to \(\tau\). Sending \(\eta\downarrow0\) gives arbitrary exponential suppression there. On the remainder the integral has logarithmic cost
\[
 \inf_{s^2<y}\{\tfrac12(s-\sqrt B)^2+J(y-s^2)\}.
\]
For \(y\) in a compact positive interval the minimizers stay uniformly away from \(Q=0\). Integrating on a small interval around a minimizer bounds the density below, and bounding by the maximum times the integration length bounds it above. The same bounds along every convergent sequence \(y_n\to y>0\) give local uniformity. The minimizing \(s\) solves \(\tau s/(y-s^2)=\sqrt B\); the ratio on the left is strictly increasing on this interval. Write \(s=v\sqrt B\), \(y-s^2=\tau v\), including \(B=0\) by continuity. Then
\begin{equation}\label{nb}
 v=\frac{2y}{\tau+\sqrt{\tau^2+4By}},\qquad
 J_B(y)=\tfrac12\{(1-v^{-1})y-\tau\log v-B(v-1)\}.
\end{equation}
This evaluation also follows from the dual expression in Section~\ref{sec:two-source} with \(v=(1-2h)^{-1}\). The minimizing \(B\) for \(K_c(y)\) is zero below \(\tau\), \(y-\tau\) on \([\tau,\tau+c^2]\), and \(c^2\) above that interval. One way to check is to differentiate \(J_B(y)\) in \(B\), obtaining \((1-v)/2\); \(v=1\) at \(y=\tau+B\). Hence \(K_c(y)\) is respectively \(J(y),0,J_{c^2}(y)\) on these ranges. For \(c=\infty\) the last range is empty.

Conditional on \(U_2\), the projection \(z/\sqrt y\) is \(N(0,1/L)\), and \(x-z^2/y\) is an independent \(\chi^2_{d-1}/L\). The conditional distribution of this pair is constant in \(U_2\). The density in \((x,y,z)\) thus has locally uniform log cost
\[
 I(S,B)=J(x-z^2/y)+z^2/(2y)+J_B(y)
\]
for each convergent sequence of bias magnitudes. The Jacobian \(1/\sqrt y\) costs \(o(L)\) on these compacts. Minimizing over \(0\le B\le c^2\) gives \eqref{rate}. Each minimizing \(B\) is finite, including at \(c=\infty\); one may take \(\beta_n=\min(\sqrt B,c_n)\). At zero bias \(t/2\sim\chi_d^2/L\). These facts give the lower density condition of Theorem~\ref{th:gram}, with a distinct positive margin on a neighborhood at every strict-cost point.

The function \(I(S,B)\) is jointly convex. Indeed \(x-z^2/y\) is concave, the negative logarithm is convex and decreasing, and \(J_B(y)\) is a supremum of affine functions of \((y,B)\). Partial minimization preserves convexity of \(I_c\). Its extension by \(+\infty\) to singular matrices is lower semicontinuous. To check compactness on bounded cost and bounded \(t\), use \(I_c\ge J(x)+K_c(y)\), \(y\le(\sqrt x+\sqrt t)^2\), the divergence of \(K_c(y)\) at zero, and the term \(-\log(x-z^2/y)\). The corresponding extended \(J(t/2)\) has compact positive sublevels. Interpolating any \(S\) with \(\tau I_2\) makes both costs strict, and matrices on the same fiber move to the same diagnostic. This verifies simultaneous strict approximation.

For clarity, we verify the uniform upper bounds as well. If \(\beta_n\) stays bounded, \(x,y\) are exponentially tight at speed \(L\) with arbitrarily large cost outside sufficiently large intervals, by the Gaussian squared-norm moment generating function at a fixed positive tilt below \(1/2\). The probability of \(y\le\eta\) is bounded by the central \(\chi^2_{d-1}/L\) lower tail from the decomposition \(y=s^2+Q\). The same central lower tail controls \(x-z^2/y\le\eta\). These costs diverge as \(\eta\downarrow0\). On the resulting compact positive definite region the uniform density estimate applies along every subsequence on which \(\beta_n\) converges. Every such limiting rate \(I(S,B)\) dominates \(I_c(S)\). On the accepted diagnostic interval outside \(K_{1+2\epsilon}\) the infimum limiting cost is at least \(1+2\epsilon\) by continuity on that compact set. This bounds the second term in \eqref{tails} by \(o(e^{-L})\) for bounded bias subsequences. For a sequence \(\beta_n\to\infty\), the projection of \(U_2-U_1\) onto the bias direction gives
\[
  \Prob_{\beta_n}(t\le T)\le
   \exp[-L(\beta_n-\sqrt T)_+^2/4]
\]
for each fixed \(T\). The subsequence criterion now gives uniformity over the entire allowed band. The central chi-square density and tail bounds just established for its law give the first term of \eqref{tails} at cost at least \(1+\epsilon\).

\subsection{The optimal ball and the price of bias}
Theorem~\ref{th:gram} now gives \eqref{front} because the fibers of \(I_c\le1\) are convex and \(g_2=g\). The whole accepted set is also convex, so a single fixed weight attains the upper bound as described after that theorem. More explicitly, on the slightly enlarged accepted set find a maximizer \(S^*=(\begin{smallmatrix}x&z\\z&y\end{smallmatrix})\) of \(g\). Then use weights \(w_X=(y-z)/t,\ w_Y=(x-z)/t\), with entries and \(t\) evaluated at \(S^*\). These minimize \(w^\top S^*w\), and the derivative of \(g\) at \(S^*\) in a direction \(T\) is \(w^\top T w\). Optimality on a convex set gives \(w^\top(S-S^*)w\le0\) throughout the set. This proves directly that the prescribed weights attain the desired bound. Enlarging the cost thresholds handles the desired finite error level for all large indices. This proves Theorem~\ref{th:gauss}.

At \(c=0\), \(I_0(S)=(\tr S-2\tau-\tau\log(\det S/\tau^2))/2\). Write \(a=(1,1)^\top/\sqrt2\) and \(S_*=\tau I_2+(q_+-\tau)aa^\top\). Then \(t=2\tau\), \(I_0=1\), and \(g(S_*)=q_+/2\). Averaging \(X,Y\) gives the matching upper bound. The radial quantile of a single source is \(q_+\) in squared scaled units by the central density and tails. For \(c>0\), \(y_*=(q_++\tau)/2>\tau\) gives \(K_c(y_*)<J(y_*)\). Add a small positive multiple of \(\one\one^\top\) to \(S_*\); this preserves \(t\) and increases \(g\) while the matrix stays feasible. This proves \(G_\tau(c)>q_+/2\).

Since \(g\le x\) and \(I_\infty\ge J(x)\), \(G_\tau(\infty)\le q_+\). Equality requires both \(x=q_+\) and \(g=x\), the latter forcing \(z=x\). But at \(x=q_+\),
\[
 I_\infty=J(x)+\tfrac{\tau}{2}\log\{x/(x-z^2/y)\}+K_\infty(y)
\]
can be at most one only if \(z=0\). Compactness proves the strict upper inequality. Each unrestricted maximizer has \(I_\infty=1\), since adding a small multiple of \(\one\one^\top\) increases \(g\) at fixed \(t\). If at such a maximizer \(y\le\tau\), it would already be feasible at \(c=0\), contradicting the strict gain above the pooled value. Thus \(y>\tau\) there. The maximizing set is compact and equality of costs at one of its members holds exactly for \(c^2\ge y-\tau\). This gives \(c_*(\tau)\); the bound follows from \(x\le q_+,t\le2q_+\) and \(y\le(\sqrt x+\sqrt t)^2\). This proves Corollary~\ref{cor:gains}.

\begin{prop}\label{pr:curve}
As a function of \(u=c^2\), \(G_\tau(\sqrt u)\) is concave, strictly increasing up to \(c_*^2\), and has right derivative \(q_+/(4\tau)\) at zero. Every unrestricted maximizer has \(t=2q_+\).
\end{prop}
\begin{proof}
The feasible set in the variables \(S,B,u\) is convex because \(I(S,B)\le1\), \(0\le B\le u\) and the diagnostic interval are convex constraints. The objective \(g\) is concave as an infimum of linear functions. Projection of the hypograph gives concavity in \(u\). A nondecreasing concave function which has equal values at two arguments is constant thereafter. Corollary~\ref{cor:gains} determines the first value of \(u\) at which this occurs.

At \((S_*,0)\) the derivative of \(I\) in \(B\) is \(-(q_+-\tau)/(4\tau)\). Its matrix gradient is \((1-\tau/q_+)aa^\top/2\) in the trace inner product, while \(\nabla g=aa^\top/2\). The convex supporting plane for \(I\) and the concave supporting plane for \(g\) give
\(G_\tau(\sqrt u)\le q_+/2+u q_+/(4\tau)\).
For the opposite derivative take \(S=S_*+saa^\top,\ B=u\); this keeps the diagnostic fixed. The derivative in \(s\) of \(I(S,0)\) at zero is \((1-\tau/q_+)/2>0\), so the equation \(I(S,u)=1\) has a local solution \(s=u q_+/(2\tau)+o(u)\) by \eqref{nb} and implicit differentiation. Here \(g(S)=(q_++s)/2\). Finally, \(\diag(q_+,M')\) for \(M'\ge\tau\) has \(I_\infty=1\) and its \(g\) tends to \(q_+\) as \(M'\to\infty\). If an unrestricted maximizer had \(t<2q_+\), mixing in a small amount of this matrix with sufficiently large \(M'\) would keep \(t\) admissible and increase \(g\) by concavity.
\end{proof}

\subsection{A finite-sample choice of the ball}
The preceding large-deviation argument identifies the optimal constant. In the Gaussian model every input to an honest attaining rule can also be chosen directly from \(n,d,\rho_n,\delta\), without an asymptotic tolerance or a search over true bias values. In this paragraph subscripts on \(J_{\tau,B},J_{\tau},K_{\tau,c}\) show the dimension parameter used in Section~\ref{sec:two-source}.

\begin{prop}\label{pr:finitegauss}
Let \(d\ge2,\ L=\log(1/\delta)>0,\ \tau_L=d/L,\ \tau'_L=(d-1)/L,\ c_n=\sqrt{n/L}\rho_n\) (possibly infinite). Set
\[
 a_L=L+\log4,\qquad h_L=L/(1+L),\qquad
 b_L=\{L+\log2+3\log[2(1+L)]\}/h_L .
\]
Define the convex set \(\mathcal A_L\) of positive definite Gram matrices by
\begin{align*}
 L J_{\tau_L}(t/2)&\le a_L,\\
 L\widetilde I(S)&\le b_L,\qquad
 \widetilde I(S)=\tfrac12\{x-\tau'_L-\tau'_L\log[(x-z^2/y)/\tau'_L]\}
                 +K_{\tau_L,c_n}(y).
\end{align*}
Choose \(S^*\) maximizing \(g\) on this set and the weights \(w_X,w_Y\) obtained from it in Section~\ref{sec:application}. If the observed \(t\) passes the first inequality, use the ball about \(w_XX+w_YY\) of radius \(\sqrt{Lg(S^*)/n}\). Otherwise report the ball about \(X\) with radius \(\sqrt{\chi^2_{d,1-\delta/2}/n}\), where the symbol under the square root denotes a chi-square quantile. The procedure is honest for every allowed bias at every sample size. At zero bias it covers and reports radius at most \(\sqrt{Lg(S^*)/n}\) with probability at least \(1-\delta\). It attains \eqref{front} along every sequence in Theorem~\ref{th:gauss}.
\end{prop}
\begin{proof}
The diagonal choice \(x=y=\tau_L,z=0\) is feasible: the second cost times \(L\) is \(\{1-(d-1)\log(d/(d-1))\}/2<1/2\). Compactness inside the positive definite cone and convexity follow as in the limiting program. For the true \(B=n\norm b^2/L\), the three variables
\[
 W_1=L J_{\tau'_L}(x-z^2/y),\qquad
 W_2=L z^2/(2y),\qquad W_3=L J_{\tau_L,B}(y)
\]
are independent by the orthogonal Gaussian decomposition above. Each satisfies \(\Prob(W_i>v)\le2e^{-v}\) for \(v\ge0\). For the central and noncentral squared norms, apply the exact exponential-moment bound separately above and below their mean, optimizing the tilt on each side. Their exact log moment generating functions divided by \(L\) give the displayed rates. For the projected scalar use the two Gaussian tail bounds. Hence \(\E e^{hW_i}\le1+2h/(1-h)\le2/(1-h)\) for \(0<h<1\). Since \(L\widetilde I\le W_1+W_2+W_3\), independence and Markov's inequality at \(h=h_L\) give \(\Prob(L\widetilde I>b_L)\le\delta/2\) uniformly in \(b\). At zero bias \(t/2\sim\chi^2_d/L\) gives \(\Prob(LJ_{\tau_L}(t/2)>a_L)\le\delta/2\). On acceptance with \(S\in\mathcal A_L\), the supporting weight inequality ensures coverage by the small ball. The trusted-source fallback can miss with probability at most \(\delta/2\) under any bias. Union bounds prove both guarantees.

In the limiting regime \(a_L/L,b_L/L\to1\), both dimension parameters tend to \(\tau\), and the rates converge locally uniformly on positive definite matrices, including when \(c_n\to\infty\). Feasible matrices lie in a common compact subset of that cone for all large indices by the bounds on \(x,t,y,x-z^2/y\) from Section~\ref{sec:application}. Every limit point of maximizers is feasible in \eqref{front}, yielding the desired upper limit. Theorem~\ref{th:gauss} supplies the matching lower limit.
\end{proof}

\begin{cor}\label{cor:width}
Let \(B_\tau(c)\) denote the sharp squared-radius constant when the joint width and coverage guarantee is required for \emph{every} allowed bias. For finite \(c\),
\[
 B_\tau(c)=\max_{S\succ0:\,I_c(S)\le1} g(S).
\]
For each \(\tau\), \(G_\tau(c)=B_\tau(c)\) on a neighborhood of zero. For all sufficiently large finite \(c\), \(G_\tau(c)<B_\tau(c)\), and \(B_\tau(\infty)=q_+\). Moreover, in the iterated limits of the critical-dimension family,
\[
 \lim_{\tau\downarrow0}\sqrt{G_\tau(\infty)/q_+}=1,\qquad
 \lim_{\tau\to\infty}\sqrt{G_\tau(\infty)/q_+}=1/\sqrt2.
\]
\end{cor}
\begin{proof}
When width is required throughout the model, every wide report can be replaced by an arbitrary radius-\(r\) report, and smaller reports enlarged to \(r\). For finite \(c\) the unrestricted cost sublevels are compact, since \(K_c(y)\to\infty\) as \(y\to\infty\). The uniform tail proof applies on the whole space for bounded bias. A constant affine weight optimized over the whole cost sublevel therefore attains the claimed limit from above. For the converse fix any \(S\) of strict cost with \(g(S)>r^2\); throughout a neighborhood \(\min_w w^\top S'w>r^2\). The translation averaging and reflection in the proof of Theorem~\ref{th:gram} give conditional miss probability at least \(1/2\) there for fixed-radius rules, and the density lower bound gives probability greater than \(2e^{-L}\) by an exponential factor. Boundary points follow by interpolation with \(\tau I_2\).

At \(c=0\) the unconstrained maximum is achieved uniquely at \(S_*\). Indeed \(g(S)\le a^\top S a/2\); in the orthogonal basis \(a,(1,-1)^\top/\sqrt2\), the rate \(I_0\) is at least the sum of \(J\) of the two diagonal entries, with strict inequality for a nonzero off-diagonal entry. Equality at \(g=q_+/2\) forces those diagonal entries to be \(q_+,\tau\) and the off-diagonal to vanish. Compactness of bounded-band sublevels and joint continuity imply that all maximizers converge to \(S_*\) as \(c\downarrow0\). Its diagnostic \(2\tau\) is strictly inside the acceptance interval. For large finite \(c\), diagonal matrices \(\diag(q_+,M')\) with \(M'\ge\tau,\ c^2\ge M'-\tau\) give \(B_\tau(c)\ge q_+M'/(q_++M')\), tending to \(q_+\). The trusted-source rule bounds \(B_\tau\) by \(q_+\) at every bandwidth, proving the comparison and the unbounded case.

As \(\tau\downarrow0,\ q_+\to2\). For any fixed \(0<\epsilon<1\) set \(x=z=(1-\epsilon)q_+\) and \(y=x+2q_+\). Then \(g=x,\ t=2q_+\), and \(I_\infty=J(x)+(\tau/2)\log(y/(2q_+))\to1-\epsilon\). This proves the first limit. As \(\tau\to\infty,\ q_\pm/\tau\to1\), by their defining equation. For all feasible matrices \(x/\tau\to1,\ t/\tau\to2\) uniformly. Also \(y=O(\tau)\) and \(z^2/(xy)\le1-e^{-2/\tau}\) by the positive correlation penalty in \(I_\infty\). Hence \(z/\tau\to0,\ y/\tau\to1\), and \(g/\tau\to1/2\). These are limits of \eqref{front} after taking \(d/L\to\tau\).
\end{proof}

\subsection{Separation of the zero-bias and band-wide radii}
The two criteria agree for small bias limits. One can identify the exact point where they separate. For \(k\ge0\), let \(s(k)>1\) be the unique root of
\[
 \tau\{s-1-\log s\}+k(s-1)^2=2,\qquad
 Q(k)=\tau s(k)+k s(k)^2.
\]
Thus \(Q(k)\) is the upper radius-squared quantile constant of a unit-variance Gaussian vector with squared scaled bias \(k\); \eqref{nb} gives \(J_k(Q(k))=1\). Put \(a_\lambda=(1-\lambda)^2+\lambda^2\).

\begin{theorem}\label{th:threshold}
For \(0<c<\infty\), the band-wide optimal weight \(\lambda(c)\) on \(Y\) is the unique minimizer of
\[
 B_\tau(c)=\min_{0\le\lambda\le1/2} a_\lambda Q(\lambda^2c^2/a_\lambda).
\]
It decreases continuously from \(1/2\) to \(0\) as \(c\) goes from zero to infinity. There is a unique \(c_{\mathrm a}\in(0,c_*)\) with
\[
               \lambda(c_{\mathrm a})=\tau/(2q_+).
\]
For \(0\le c\le c_{\mathrm a}\), \(G_\tau(c)=B_\tau(c)\). For \(c_{\mathrm a}<c<c_*\), \(G_\tau(c)<B_\tau(c)\) and \(G_\tau\) is strictly increasing. For \(c\ge c_*\), \(G_\tau(c)=G_\tau(\infty)<B_\tau(c)\). At every finite \(c\ge c_{\mathrm a}\) the extremal diagnostic in \eqref{front} is \(t=2q_+\). The unrestricted maximizing matrix is unique.
\end{theorem}
\begin{proof}
For a fixed \(\lambda\), the scaled error of the affine center has noise variance \(a_\lambda/L\) and squared bias at most \(\lambda^2c_n^2\). Its worst upper quantile constant is \(a_\lambda Q(k)\) with \(k=\lambda^2c^2/a_\lambda\), by the radial density calculation and monotonicity of the radial upper quantile in the bias. Equivalently this constant is the maximum of \(w^\top S w\), \(w=(1-\lambda,\lambda)^\top\), over the unrestricted cost sublevel \(I_c\le1\): the joint density upper and lower bounds applied to this continuous linear functional give that quantile, with strict points obtained by interpolation with \(\tau I_2\). The affine minimax interchange proves the first formula. On this compact sublevel the diagnostics have a positive common lower bound, so the maximum of the quadratics is strongly convex in \(\lambda\).

Differentiating \(J_k(Q(k))=1\) gives \(Q'(k)=s(k)\) by the envelope derivatives of \(J_k\). For \(B=c^2>0\) the derivative of \(a_\lambda Q(k)\), divided by \(2s(k)\), is
\[
 \lambda B-(1-2\lambda)\{\tau+k(s(k)-1)\}.
\]
It is negative at zero and positive at \(1/2\); strong convexity gives an interior minimizer. For fixed \(0<\lambda<1/2\), the derivative divided by \(2s(k)B\) is strictly increasing in \(B\), since \(s(k)\) is strictly decreasing and \(k/B\) is fixed. Uniqueness, continuity and the signs of the derivative now give strictly decreasing \(\lambda(c)\). Continuity at zero follows by uniqueness at \(c=0\). Its limit at infinity is zero because any weight bounded away from zero has diverging squared bias and the trusted-source bound stays finite.

At any unconstrained maximizer of \(g\) for \(c>0\), write \(v=(y-x)/(2t)\), \(\lambda=1/2-v\), so \(x=g+t\lambda^2,\ y=g+t(1-\lambda)^2\). The gradient supporting-plane argument gives this same unique optimal weight. The maximizer has \(y>\tau\), since otherwise its cost would also make it feasible at zero bandwidth. At fixed \(g\) the cost is minimized in \(v,t\) at this point; a smaller cost would permit a larger \(g\). It equals
\[
  \frac{g+t\lambda^2-\tau}{2}
    -\frac{\tau}{2}\log\{gt/(\tau y)\}+K_c(y).
\]
All variables are interior and \(K_c\) is differentiable at both joins. Setting the derivatives in \(v,t\) to zero gives
\[
 \frac{\lambda}{1-\lambda}=\frac{\tau}{y}+2K'_c(y),\qquad
 \frac{\tau}{t}=\lambda^2+(1-\lambda)^2\{\tau/y+2K'_c(y)\}=\lambda .
\]
Thus \emph{every} band-wide maximizer has \(t=\tau/\lambda(c)\). This diagnostic increases from \(2\tau\) to infinity. It is acceptable exactly until \(c=c_{\mathrm a}\). At equality every accepted maximizer also maximizes the band-wide objective, hence has \(t=2q_+\). For \(c>c_{\mathrm a}\) all band-wide optimizers are excluded, so compactness gives strict separation. In this range, if an accepted maximizer had \(t<2q_+\), mixing in a small amount of a band-wide maximizer would keep it feasible and increase \(g\). This proves the claimed diagnostic at and above the threshold.

At \(c=c_{\mathrm a}\) one has \(y>\tau+c^2\). Otherwise \(K'_c(y)=0\), and the last two equations give \(y=t-\tau,\ g=\tau(1-\lambda),\ x=\tau,\ z=0\). Its cost is zero, contradicting optimality on the cost-one boundary. Thus replacing \(K_c\) by \(K_\infty\) creates strict slack at this point. Adding a small multiple of \(\one\one^\top\) increases \(g\) at the same diagnostic. This proves \(c_{\mathrm a}<c_*\), and Proposition~\ref{pr:curve} yields the remaining assertions about the curve.

For uniqueness at infinity fix \(T=2q_+,\ g=G_\tau(\infty)>q_+/2\). At each maximizer \(y>\tau\); locally \(K_\infty=0\). Set \(u=(v-1/2)\sqrt T\), so \(y=g+(u+\sqrt T)^2\). Differentiating the cost at fixed \(g,T\) gives \(u+\tau(u+\sqrt T)/(g+(u+\sqrt T)^2)=0\). The derivative of the left side is at least \(1-\tau/(8g)>0\), since \((1-z)/(1+z)^2\ge-1/8\) for \(z\ge0\). There is at most one such \(u\), determining the entire matrix.
\end{proof}

\section{Two noise laws with the same covariance}\label{sec:hidden}
Suppose an unobserved fair coin selects \((a,b)=(1/2,3/2)\) or \((3/2,1/2)\) once for the pair of measurements. Conditional on it, the two Gaussian errors are independent with covariances \(aI_d/n\) and \(bI_d/n\). The means are \(\theta,\theta+h\), where \(h\) is the same unknown bias as before. Each source marginal has covariance \(I_d/n\), the cross-covariance is zero, and at zero bias the entire difference law is \(N(0,2I_d/n)\), just as in \eqref{gaussmodel}. Dependence of the two squared error lengths survives this matching of moments and diagnostics.

The scaled Gram cost in regime \((a,b)\) is
\begin{equation}\label{mixedrate}
 I^{a,b}_c(S)=
 \tfrac12\{x/a-\tau-\tau\log[(x-z^2/y)/(a\tau)]\}
       +K_{c/\sqrt b}(y/b).
\end{equation}
This follows by rescaling the two columns in the density calculation. The joint rate \(I\) is the minimum of the two branch rates, since the finite mixture probabilities are fixed and strictly positive. Minimization over bias magnitudes commutes with the finite minimum; at a given matrix one chooses the bias of its witnessing branch. The diagnostic cost at the nominal model is again \(J(t/2)\). The density bounds follow on each branch, the uniform upper bounds from their sum, and the large-bias difference bound still uses \(a+b=2\). Simultaneous strict approximation follows by mixing each matrix with \(\tau\diag(a,b)\) in a branch witnessing its cost; both typical matrices have the same diagnostic \(2\tau\). Compactness follows branchwise as above. Theorem~\ref{th:gram} gives an exact formula at all \(c\), taking the convex hull of the union of the two branch slices at each allowed \(t\).

\begin{cor}\label{cor:mix}
At \(c=0\) the squared constant for the hidden regime is \(q_+/2\). If its value is revealed the squared constant is only \(3q_+/8\). At \(\tau=1,\ c=\infty\), the squared constant for the hidden regime exceeds \(5\), whereas the homoskedastic Gaussian constant is less than \(5\).
\end{cor}
\begin{proof}
With a revealed regime, precision weighting gives a Gaussian error with variance \(ab/(a+b)=3/8\) in units \(1/n\). The weighted average is sufficient for the unrestricted Gaussian translation at zero bias. A centered Gaussian prior of variance tending to infinity makes its posterior covariance tend to this same error covariance, and a centered Euclidean ball maximizes Gaussian posterior mass at fixed radius. This proves sharpness with the joint width requirement at zero bandwidth. If \(c_n\to0\) the scaled mean shift of any fixed affine center is \(o(1)\), giving the same first-order upper bound.

For the hidden regime the midpoint gives squared constant \(q_+/2\) at zero bandwidth in either branch. To match it from below, take \(A=\diag(a,b)\), \(v=(\sqrt a,\sqrt b)^\top/\sqrt{a+b}\), and
\[
 S=A^{1/2}\{\tau I_2+(q_+-\tau)vv^\top\}A^{1/2}.
\]
It has branch cost one and its midpoint squared loss is \(q_+(a+b)/4=q_+/2\). Its diagnostic \(t/2\) is between \(\tau\) and \(q_+\), since \(A^{1/2}(-1,1)^\top/\sqrt2\) has unit length. Interchange the two source indices; the resulting matrix lies in the other branch at the same \(t\). Their average has equal diagonal entries, so its optimal affine weight is the midpoint. Equation~\eqref{dualgram} gives \(q_+/2\). Ignoring the convexification at a fixed diagnostic would give the revealed-regime answer.

For the strict comparison at unbounded bias, take
\(S=(\begin{smallmatrix}5&5\\5&13\end{smallmatrix})\). Its \(t=8\) has \(J(4)=(3-\log4)/2<1\). Its cost in the \((3/2,1/2)\) branch is \((7/3-\log(80/39))/2<1\), and \(g(S)=5\). A small positive addition of \(\one\one^\top\) keeps both constraints satisfied while increasing \(g\). In the homoskedastic Gaussian experiment \(G_1(\infty)<q_+<5\), as \(J(5)>1\). This strict separation uses only the displayed matrices and inequalities.
\end{proof}

\section{Numerical values}

For the actual-bias problem of Theorem~\ref{ap:main}, take \(d/L\to1\). With \(B=n\|b\|^2/L\), the values of the sharp profile are
\[
\begin{array}{c|rrrrrr}
 B &0&1/4&1&4&16&100\\ \hline
 P_1(B) &4.08797&4.12243&4.18319&4.28578&4.39316&4.47479\\
 \sqrt{P_1(B)/q_1}&.95257&.95657&.96360&.97534&.98748&.99661
\end{array}
\]
The trusted squared constant is \(q_1=4.50524\). In the computational supplement, \path{check_all_bias_profiles.py} solves the two scalar stationarity equations and separately solves the matrix program \eqref{cfg:value} after whitening \((Y-X)/\sqrt2\). The two floating-point calculations agree within \(6\cdot10^{-7}\) in squared radius at the six points. It also checks the matrix program under a rotation of two diagnostic coordinates and tests removal of a diagnostic with a diverging bias eigenvalue. With \(p=0,0.5,2,10\), evaluating the critical profile at \(\tau=10^6\) gives the coefficient of \(\sqrt\tau\) in \(P_\tau(\tau p)\) within \(0.0014\) of each second-order coefficient in Theorem~\ref{th:fullstrength}. The expansion and the strict inequalities throughout the continuum follow from the proofs. For the unknown-label example and its separate numerical program see Section~\ref{sec:multisource}.

For the heterogeneous model \eqref{eq:spectralobs} take \(\tau_1=\tau_2=1/2\), \(a_1=0.3,\ a_2=2\). The squared radius is normalized by \(L/n\) in the optimization. The table reports the resulting radius relative to the trusted radius and the two coefficients multiplying the observed discrepancies.
\begin{center}
\begin{tabular}{rccc}
\toprule
Scaled bandwidth \(c\)& Radius/trusted & Weight at \(a=0.3\) & Weight at \(a=2\)\\
\midrule
0 & .85491 & .2752 & .4000\\
0.5 & .86607 & .1946 & .4000\\
1 & .88239 & .1529 & .3389\\
2 & .91771 & .1059 & .2111\\
\(\infty\)& .96640 & .0875 & .0465\\
\bottomrule
\end{tabular}
\end{center}
The two weights multiply discrepancies with different scales. For example, the auxiliary-only estimate in a block with nonzero strength is \(Y_j/a_j\), whose coefficient is \(a_j\lambda_j\). The accompanying Python code solves the problem using exponential and second-order cones. Independently it parameterizes each positive definite Gram matrix by \(g_j,t_j,\lambda_j\) and maximizes under the closed radial rate. The largest difference in squared constants in this table is less than \(2\times10^{-8}\) in these floating-point computations.

The code also evaluates the finite-sample predictive lower bound in Section~\ref{sec:manyproof} and the coverage of the diagnostic rule for \(S=C=I_d\). For the latter, both acceptance and miss probabilities are noncentral chi-square tails. On each interval of bias lengths the product is bounded above by taking the acceptance probability at the left endpoint and the miss probability at the right. Monotonicity of acceptance bounds the remaining tail. At \(L=100,\ d=10^6\), the numerical lower and upper bounds on \((R_0^2-d)/\sqrt{dL}\) are \(4.6948\) and \(4.8324\), respectively. The limiting coefficient \(2+2\sqrt2\) is about \(4.8284\). These numerical evaluations use floating-point distribution functions. The asymptotic equality follows from the proof for all procedures.

The entries are radius ratios \(\sqrt{G_\tau(c)/q_+}\), rounded to four decimals.
\begin{center}
\begin{tabular}{rccccc}
\toprule
\(d/L\to\tau\) & \(c=0\)& \(c=0.5\)& \(c=1\)& \(c=2\)& \(c=\infty\)\\
\midrule
0.5 & .7071 & .7615 & .8372 & .9354 & .9698\\
1   & .7071 & .7414 & .8011 & .8980 & .9526\\
4   & .7071 & .7176 & .7436 & .8095 & .9041\\
\bottomrule
\end{tabular}
\end{center}
For actual Gaussian observations, \texttt{auxiliary\_confidence\_balls.py} computes centers and radii for the two-study norm profile, the correlated unknown-label model, the unrestricted critical configuration, and the high-dimensional setting (Sections~\ref{sec:all-bias-profile}, \ref{sec:multisource}, \ref{sec:allorbits} and~\ref{sec:gramoracle}). In the two-study routine the solver supplies a candidate coefficient. A tangent plane to the convex cost, the observed diagnostic equality, and the coordinate bounds \(x\le Q_{a',u_L}(0)\), \(y\le(\sqrt{x}+\sqrt t)^2\) give an upper bound on the loss at that coefficient. The routine compares the resulting ball with a trusted ball after splitting the failure budget. These implementations use floating-point arithmetic. The finite-sample confidence statements concern the mathematically specified rules.

For computation put \(v=(y-x)/(2t)\). The parameterization \(x=g+t(v-1/2)^2,\ y=g+t(v+1/2)^2,\ z=g+t(v^2-1/4)\) ensures \(\det S=gt>0\). The accompanying Python script maximizes \(g\) subject to the rate constraint, then checks the result by a separate linear program using the tangent plane of the convex rate as an outer bound. The Gaussian squared constants from these two floating-point calculations agree within \(4\times10^{-7}\) at the displayed parameter values. For the hidden regime at \(\tau=1,c=\infty\) the numerical squared constant is about \(5.8902\). The script bounds that value from above by applying tangent cuts separately to each branch, with a common affine center on each diagnostic interval. Corollary~\ref{cor:mix} gives an analytic separation independent of the numerical optimization.

At \(\tau=1,c=\infty\), the script also uses exact rational arithmetic to verify
\[
  0.952564<\sqrt{G_1(\infty)/q_+}<0.952566 .
\]
For reproducibility, take rational \(t=9.0104829,\ g=4.0879668,\ v=0.42150326\) to obtain the feasible lower bound. Let \(S_0\) be that matrix, \(I_r=(x-1-\log(x-z^2/y))/2\), \(D_0=\nabla I_r(S_0)\) in \((x,y,z)\) coordinates, \(b_0=(1,1,-2)\), and let \(l\) have coefficients \((w^2,(1-w)^2,2w(1-w))\) for \(w=1/2+v\). Every feasible \(S\) has \(I_r(S)\le1\), \(b_0\cdot S\le2q_+\), and \(|z|<13\), since \(x<5,t<10,y<30\). Choose \(\gamma,\mu\) so \(l-\gamma D_0-\mu b_0\) has zero first and second entries; both multipliers are positive. Convex support and the bound on \(|z|\) give
\[
 G_1(\infty)\le
 \gamma\{1-I_r(S_0)+D_0\cdot S_0\}+
 2\mu q_++13|(l-\gamma D_0-\mu b_0)_3|.
\]
To enclose every logarithm, the script sums the first 65 terms of \(2\sum_{j\ge0} h^{2j+1}/(2j+1)\), \(h=(z-1)/(z+1)\) for a positive log argument \(z\ge1\), and bounds the rest by \(2 h^{131}/[131(1-h^2)]\). The same procedure brackets \(q_+\) between \(4.50524149\) and \(4.50524150\). This certificate uses the defining constraints directly.

\section{Finite-sample simulations}\label{sec:simulations}
We simulate the finite-sample confidence balls under the Gaussian experiment and under independent original observations across 1,996 configurations (over 40 million Monte Carlo draws). In each configuration the target is zero. We record empirical coverage, joint success (coverage with radius below the stated limiting benchmark, using the upper endpoint when given an enclosure), and quantiles of the squared radius normalized by \(L/n\), or by \(d/n\) in the high-dimensional setting. Binomial intervals are equal-tailed 95\% Clopper--Pearson intervals.

\begin{figure}[htbp]
\centering
\includegraphics[width=.98\linewidth]{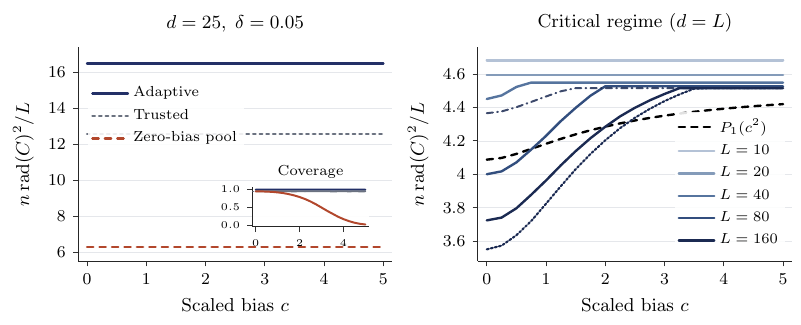}
\caption{One auxiliary study: practical coverage and squared radii at \(d=25,\ \delta=0.05\) (left), and critical-regime (\(d=L\)) behavior (right). In the right panel, the dash-dotted ideal Gram envelopes evaluate the \(1-e^{-L}\) diagnostic guarantee at \(L=10\) and \(L=160\), while solid and dotted curves show simulated 99th percentiles and medians of the reported squared radius.}\label{fig:sim-single-auxiliary}
\end{figure}

\paragraph*{One auxiliary}
We compare the adaptive rule with the exact trusted-only ball and the ball calibrated for pooling two unbiased studies (Figure~\ref{fig:sim-single-auxiliary}). Across the 252 practical settings (\(d\in\{5,10,25,50\}\), \(\delta\in\{0.05,0.01,0.001\}\)), the smallest difference between observed and nominal coverage was \(+0.09\) percentage points, whereas the lowest observed coverage of the zero-bias pool was \(0.00\%\). At \(d=25\) and \(\delta=0.05\), the adaptive median equals the Chernoff-calibrated fallback \(16.49\) across the bias grid (compared with the exact chi-square trusted radius squared \(12.57\)) because finite calibration adds \(O(\log L)\) to the unnormalized Gram cost. In the critical regime \(d=L\), the normalized Gram-cost overhead drops from \(1.279\) at \(L=10\) to \(0.124\) at \(L=160\). Because \(P_1(c^2)\) characterizes the joint \(1-e^{-L}\) upper-tail guarantee rather than a fixed quantile, Figure~\ref{fig:sim-single-auxiliary} (right) separates the two quantities: the dash-dotted ideal Gram envelopes evaluate the finite-sample \(1-e^{-L}\) diagnostic guarantee directly and approach \(P_1(c^2)\) as \(L\) grows, whereas the simulated medians and 99th percentiles summarize typical and fixed-quantile reported radii (which lie below \(P_1(c^2)\) at small \(c\) and saturate at the finite-sample fallback cap at large \(c\)).

\begin{figure}[htbp]
\centering
\includegraphics[width=.98\linewidth]{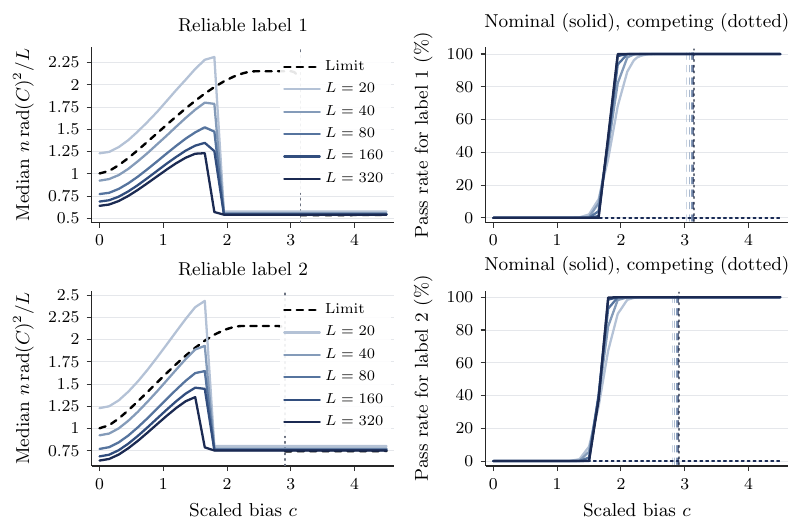}
\caption{Two auxiliaries with an unknown reliable label (\(d=L\)): simulated typical (median) squared radii (left) and label pass rates (right), compared with the asymptotic \(1-e^{-L}\) frontier (dashed black). Vertical dotted lines mark the asymptotic high-confidence contacts; thinner colored dashed lines mark the theoretical transition windows.}\label{fig:sim-label-jump}
\end{figure}

\paragraph*{Unknown reliable label}
For design \eqref{eq:ms-example}, each label is tested by a covariance-calibrated supporting-hyperplane test of the competing label, and the finite rule returns the smallest eligible ball (Figure~\ref{fig:sim-label-jump}). We compare the adaptive procedure against the joint two-label ball without label testing, the three-study single-face ball, and the revealed-label GLS ball under both exact chi-square calibration and the conservative pair cutoff used inside the adaptive rule. Across 12,240,000 draws in the practical study (2A), 9,037 missed the target and the largest pointwise wrong-label pass rate was \(0.28\%\). Across 5,100,000 draws in the critical-regime study (2B, \(L\in\{20,40,80,160,320\}\)) and 2,040,000 draws under covariance perturbations \(\|\Delta\Gamma\|_F\in\{0.005,0.01\}\) (2C), zero draws missed the target and the largest wrong-label pass rate was \(0.00\%\). At \(d=40,\ \delta=0.01,\ c=3.35\), the adaptive median squared radius matched the matched revealed-label GLS benchmark (\(2.17\) on label 1, \(3.03\) on label 2; exact GLS \(1.65\) and \(2.31\); three-study single face \(3.69\) and \(5.05\)). In Figure~\ref{fig:sim-label-jump}, the simulated curves show typical (median) reported radii and label pass rates rather than \(1-e^{-L}\) tail quantiles: because typical observations pass the supporting-hyperplane test well before worst-case \(e^{-L}\) tail observations do, the median radius drops sharply around \(c\approx1.7\)--\(1.9\), earlier than the asymptotic high-confidence contacts \(c_2^*\simeq2.91\) and \(c_1^*\simeq3.15\).

\begin{figure}[htbp]
\centering
\includegraphics[width=.98\linewidth]{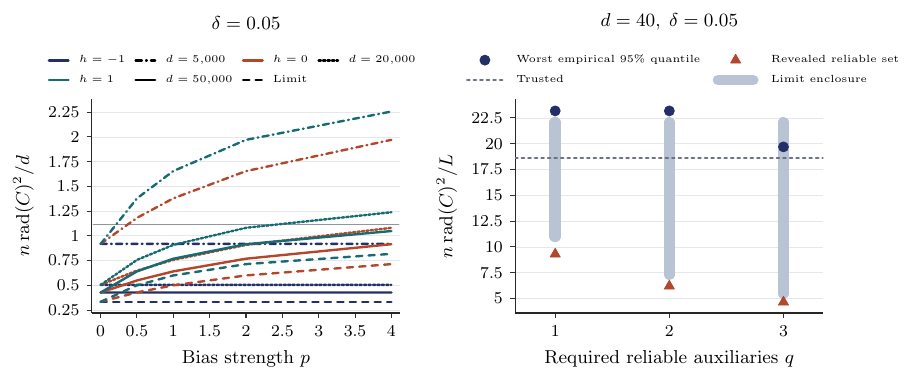}
\caption{High-dimensional bias-angle geometry (left, with gray horizontal line showing the \(d=1{,}000\) fallback) and four-auxiliary reliability faces (right, showing the largest observed 95th percentiles over the simulated bias placements).}\label{fig:sim-multisource-geometry}
\end{figure}

\paragraph*{Several auxiliaries}
In the high-dimensional two-auxiliary experiment (3A), the finite matrix-concentration guard falls back to the trusted ball at \(d=1{,}000\), but permits the adaptive rule at \(d=5{,}000,\ 20{,}000,\ 50{,}000\) (Figure~\ref{fig:sim-multisource-geometry}, left). At \(d=50{,}000,\ p=2,\ \delta=0.05\), median squared radii on the \(n/d\) scale were \(0.427, 0.769, 0.916\) for relative bias cosines \(h=-1,0,1\), approaching the limiting values \(0.333, 0.600, 0.714\) and confirming bias cancellation at \(h=-1\). For four auxiliaries at \(d=40,\ \delta=0.05\) (3B, right), the largest empirical 95th percentiles over aligned, alternating, and orthogonal bias placements for \(q=1,2,3\) reliable auxiliaries were \(23.18, 23.18, 19.69\) (exact trusted squared radius \(18.61\)).

\begin{figure}[htbp]
\centering
\includegraphics[width=.98\linewidth]{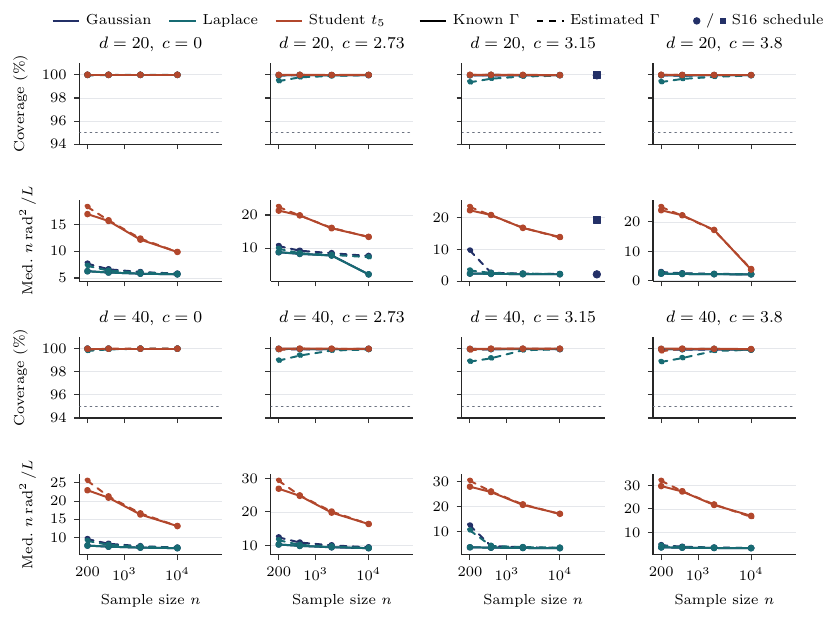}
\caption{Original-observation transfer: empirical coverage and median squared radius across Gaussian, Laplace, and Student \(t_5\) rows for known and estimated covariance, together with the \(n=50{,}000\) Section~\ref{sec:raw} schedule control (circles: known \(\Gamma\); squares: estimated \(\Gamma\) calibrated with effective main-sample size \(N\)).}\label{fig:sim-non-gaussian-transfer}
\end{figure}

\paragraph*{Original observations}
We simulate \(n\in\{200,500,2{,}000,10{,}000\}\) independent rows with repeated-block covariance \eqref{eq:ms-example} under Gaussian, multivariate Laplace, and multivariate Student \(t_5\) laws (Figure~\ref{fig:sim-non-gaussian-transfer}). Laplace and Student rows share a common random scale within each row, inducing cross-coordinate dependence. The practical unknown-covariance procedure uses a pair-difference pilot and calibrates with the effective main-sample size \(N\) and smoothing variance; the Student procedure also estimates an independent preliminary location and truncates in the estimated covariance metric. Across all 96 practical settings, empirical coverage ranged from \(99.91\%\) to \(100.00\%\) with known covariance and from \(98.85\%\) to \(100.00\%\) with estimated covariance. At \(n=50{,}000,\ d=20,\ \delta=0.05,\ c=3.15\) (4S), the exponential-tail Section~\ref{sec:raw} group-size schedule consumed \(30{,}492\) pilot rows, leaving \(N=19{,}508\) main rows: calibrating with the effective main-sample variance \((1+\sigma^2)\widehat\Gamma/N\) yielded \(99.99\%\) coverage (known covariance \(99.96\%\)), whereas naively substituting the asymptotic reference \(\widehat\Gamma/n\) underestimated the variance by \(n/N\simeq2.56\) and reduced coverage to \(54.72\%\) (\(M=10{,}000\)). Representative settings across all studies are summarized in Table~\ref{tab:simulation-summary}.

\begingroup
\small
\begin{longtable}{@{}llrrrrr@{}}
\caption{Selected finite-sample simulation settings. Coverage and joint success are percentages. Radius quantiles use \(n\operatorname{rad}(C)^2/L\), with \(d\) in place of \(L\) in study 3A. Joint success requires coverage together with a radius at most the uninflated asymptotic benchmark, so \(\text{Joint}=0.00\) can occur alongside \(100\%\) coverage whenever finite-sample calibration places the reported radius slightly above the limiting constant. A dash indicates fewer than one expected observation in the requested tail.}\label{tab:simulation-summary} \\
\toprule
Study & Method & Coverage [95\% CI] & Joint & Median & \(q_{.95}\) & \(q_{1-\delta}\) \\
\midrule
\endfirsthead
\toprule
Study & Method & Coverage [95\% CI] & Joint & Median & \(q_{.95}\) & \(q_{1-\delta}\) \\
\midrule
\endhead
\multicolumn{7}{@{}l}{1A: \(d=25,\,L=3.00,\,c=0\) (\(M=50{,}000\))} \\
1A & pooled zero & 95.05 [94.85--95.23] & 95.05 & 6.28 & 6.28 & 6.28 \\
1A & proposed & 99.75 [99.71--99.80] & 0.04 & 16.49 & 16.49 & 16.49 \\
1A & trusted & 95.08 [94.89--95.27] & 0.00 & 12.57 & 12.57 & 12.57 \\
\addlinespace
\multicolumn{7}{@{}l}{1B: \(d=80,\,L=80.00,\,c=0\) (\(M=20{,}000\))} \\
1B & pooled zero & 100.00 [99.98--100.00] & 100.00 & 2.19 & 2.19 & \textemdash \\
1B & proposed & 100.00 [99.98--100.00] & 99.97 & 3.76 & 3.93 & \textemdash \\
1B & trusted & 100.00 [99.98--100.00] & 0.00 & 4.38 & 4.38 & \textemdash \\
\addlinespace
\multicolumn{7}{@{}l}{2A: \(d=40,\,L=3.00,\,c=2.73\), label 1 (\(M=20{,}000\))} \\
2A & joint only & 100.00 [99.98--100.00] & 0.00 & 9.03 & 10.24 & 10.24 \\
2A & proposed & 99.80 [99.73--99.86] & 61.98 & 3.08 & 10.43 & 10.43 \\
2A & three-study single face & 100.00 [99.98--100.00] & 0.00 & 5.30 & 5.43 & 5.43 \\
2A & revealed GLS & 95.17 [94.86--95.46] & 95.17 & 2.22 & 2.22 & 2.22 \\
2A & revealed GLS (matched) & 99.94 [99.90--99.97] & 99.94 & 3.08 & 3.08 & 3.08 \\
2A & trusted & 95.25 [94.95--95.54] & 0.00 & 18.61 & 18.61 & 18.61 \\
\addlinespace
\multicolumn{7}{@{}l}{2A: \(d=40,\,L=4.61,\,c=3.35\), label 1 (\(M=20{,}000\))} \\
2A & joint only & 100.00 [99.98--100.00] & 0.01 & 7.34 & 8.43 & 8.85 \\
2A & proposed & 99.97 [99.93--99.99] & 99.16 & 2.17 & 2.17 & 2.17 \\
2A & three-study single face & 100.00 [99.98--100.00] & 0.07 & 3.69 & 3.75 & 3.77 \\
2A & revealed GLS & 99.00 [98.85--99.13] & 99.00 & 1.65 & 1.65 & 1.65 \\
2A & revealed GLS (matched) & 100.00 [99.97--100.00] & 100.00 & 2.17 & 2.17 & 2.17 \\
2A & trusted & 98.96 [98.81--99.10] & 0.00 & 13.83 & 13.83 & 13.83 \\
\addlinespace
\multicolumn{7}{@{}l}{2B: \(d=80,\,L=80.00,\,c=3.15\), label 1 (\(M=10{,}000\))} \\
2B & joint only & 100.00 [99.96--100.00] & 0.00 & 0.66 & 0.66 & \textemdash \\
2B & proposed & 100.00 [99.96--100.00] & 0.00 & 0.55 & 0.55 & \textemdash \\
2B & three-study single face & 100.00 [99.96--100.00] & 0.00 & 0.66 & 0.66 & \textemdash \\
2B & revealed GLS & 100.00 [99.96--100.00] & 100.00 & 0.52 & 0.52 & \textemdash \\
2B & revealed GLS (matched) & 100.00 [99.96--100.00] & 0.00 & 0.55 & 0.55 & \textemdash \\
2B & trusted & 100.00 [99.96--100.00] & 0.00 & 4.38 & 4.38 & \textemdash \\
\addlinespace
\multicolumn{7}{@{}l}{2C: \(d=80,\,L=80.00,\,c=3.15\), label 1, \(\|\Delta\Gamma\|_F=0.01\) (\(M=10{,}000\))} \\
2C & joint only & 100.00 [99.96--100.00] & 0.00 & 0.68 & 0.68 & \textemdash \\
2C & proposed & 100.00 [99.96--100.00] & 0.00 & 0.56 & 0.56 & \textemdash \\
2C & three-study single face & 100.00 [99.96--100.00] & 0.00 & 0.68 & 0.68 & \textemdash \\
2C & revealed GLS & 100.00 [99.96--100.00] & 100.00 & 0.54 & 0.54 & \textemdash \\
2C & revealed GLS (matched) & 100.00 [99.96--100.00] & 0.00 & 0.56 & 0.56 & \textemdash \\
2C & trusted & 100.00 [99.96--100.00] & 0.00 & 4.40 & 4.40 & \textemdash \\
\addlinespace
\multicolumn{7}{@{}l}{3A: \(d=1{,}000,\,p=2,\,h=0\) (\(M=10{,}000\))} \\
3A & oracle & 95.26 [94.83--95.67] & 95.26 & 0.36 & 0.36 & 0.36 \\
3A & proposed & 99.31 [99.13--99.46] & 0.00 & 1.11 & 1.11 & 1.11 \\
3A & trusted & 95.20 [94.76--95.61] & 0.00 & 1.07 & 1.07 & 1.07 \\
\addlinespace
\multicolumn{7}{@{}l}{3A: \(d=50{,}000,\,p=2,\,h=0\) (\(M=10{,}000\))} \\
3A & oracle & 95.12 [94.68--95.53] & 95.12 & 0.34 & 0.34 & 0.34 \\
3A & proposed & 100.00 [99.96--100.00] & 0.00 & 0.77 & 0.77 & 0.77 \\
3A & trusted & 95.34 [94.91--95.74] & 0.00 & 1.01 & 1.01 & 1.01 \\
\addlinespace
\multicolumn{7}{@{}l}{3B: \(q=2,\,c=3\), aligned (\(M=5{,}000\))} \\
3B & oracle & 94.94 [94.30--95.53] & 94.94 & 6.20 & 6.20 & 6.20 \\
3B & proposed & 99.56 [99.33--99.72] & 0.06 & 23.18 & 23.18 & 23.18 \\
3B & trusted & 95.00 [94.36--95.59] & 95.00 & 18.61 & 18.61 & 18.61 \\
\addlinespace
\multicolumn{7}{@{}l}{4: \(d=20,\,n=10{,}000,\,c=3.15\), Student \(t_5\) (\(M=10{,}000\))} \\
4 & estimated, main \(N\) & 99.95 [99.88--99.98] & 0.11 & 13.77 & 16.83 & 16.83 \\
4 & known & 99.98 [99.93--100.00] & 0.00 & 13.95 & 16.36 & 16.36 \\
4 & oracle Gaussian ref & 95.36 [94.93--95.76] & 95.36 & 1.25 & 1.25 & 1.25 \\
4 & trusted Gaussian ref & 94.85 [94.40--95.28] & 0.00 & 10.49 & 10.49 & 10.49 \\
\addlinespace
\multicolumn{7}{@{}l}{4S: \(d=20,\,n=50{,}000,\,c=3.15\), Gaussian (\(M=10{,}000\))} \\
4S & estimated, main \(N\) & 99.99 [99.94--100.00] & 0.00 & 19.40 & 22.37 & 22.37 \\
4S & estimated, total \(n\) & 54.72 [53.74--55.70] & 46.51 & 2.13 & 9.57 & 9.57 \\
4S & known & 99.96 [99.90--99.99] & 79.83 & 2.15 & 10.17 & 10.17 \\
4S & oracle Gaussian ref & 94.75 [94.29--95.18] & 94.75 & 1.25 & 1.25 & 1.25 \\
4S & trusted Gaussian ref & 95.29 [94.86--95.70] & 0.00 & 10.49 & 10.49 & 10.49 \\
\bottomrule
\end{longtable}
\endgroup

\ifdefined\arxivappendix
  \expandafter 
\fi

\begin{acks}[Acknowledgments]
Lei You is the corresponding author (\href{mailto:lei.you@pm.me}{\mbox{lei.you@pm.me}}).
\end{acks}

\bibliographystyle{spr-ims-number}
\bibliography{references}

\else
\documentclass[aos]{imsart}
\RequirePackage{amsthm,amsmath,amsfonts,amssymb}
\RequirePackage{booktabs,graphicx,longtable}
\RequirePackage[numbers,sort&compress]{natbib}
\RequirePackage[hyphens]{url}
\RequirePackage[hidelinks]{hyperref}
\graphicspath{{figures/}}
\startlocaldefs
\theoremstyle{plain}
\newtheorem{theorem}{Theorem}
\newtheorem{prop}[theorem]{Proposition}
\newtheorem{cor}[theorem]{Corollary}
\newtheorem{lemma}[theorem]{Lemma}
\newcommand{\R}{\mathbb R}
\newcommand{\Prob}{\mathbb P}
\newcommand{\E}{\mathbb E}
\newcommand{\one}{\mathbf 1}
\newcommand{\conv}{\operatorname{conv}}
\newcommand{\rad}{\operatorname{rad}}
\newcommand{\pos}{\mathbb S_{++}}
\newcommand{\diag}{\operatorname{diag}}
\newcommand{\tr}{\operatorname{tr}}
\newcommand{\argmax}{\operatorname*{arg\,max}}
\newcommand{\argmin}{\operatorname*{arg\,min}}
\newcommand{\norm}[1]{\lVert#1\rVert}
\endlocaldefs
\fi

\renewcommand{\thesection}{S\arabic{section}}
\renewcommand{\thetheorem}{S\arabic{theorem}}
\renewcommand{\theequation}{S\arabic{equation}}
\renewcommand{\thefigure}{S\arabic{figure}}
\renewcommand{\thetable}{S\arabic{table}}

\ifdefined%
  \clearpage
  \renewcommand{\contentsname}{Contents of the appendix}%
  \setcounter{section}{0}%
  \setcounter{subsection}{0}%
  \setcounter{theorem}{0}%
  \setcounter{equation}{0}%
  \setcounter{figure}{0}%
  \setcounter{table}{0}%

\section*{Appendix. Proofs and further results}\label{arxiv:proofs}
\addtocontents{toc}{\protect\setcounter{tocdepth}{1}}
\else
\begin{document}
\begin{frontmatter}
\title{Supplement to ``Honest confidence balls with auxiliary data''}
\runtitle{Supplement to honest confidence balls}

\begin{aug}
\author[A,B]{\fnms{Lei}~\snm{You}\corref{cor1}}
\author[B,C]{\fnms{Jinran}~\snm{Yi}}
\author[D]{\fnms{Lele}~\snm{Cao}}
\address[A]{The Maersk Mc-Kinney Moller Institute, University of Southern Denmark}
\address[B]{Technical University of Denmark}
\address[C]{The University of Tokyo}
\address[D]{University College London}
\end{aug}
\runauthor{L. You, J. Yi, and L. Cao}

\begin{abstract}
This supplement gives proofs, finite-sample confidence rules and numerical details for a trusted study combined with possibly biased auxiliary studies. It includes the proof at the point where a reliable label becomes identifiable, and the conditions for transferring the Gaussian results to independent original observations.
\end{abstract}
\end{frontmatter}

\section*{Guide to the proofs}
\fi
Section~\ref{sec:finite} gives a finite-sample criterion for a proposed collection of widths, and Section~\ref{sec:gram} gives the Gaussian reduction used in the proofs. For a single auxiliary study, the sharp profile at each bias length is in Section~\ref{sec:all-bias-profile}. Sections~\ref{sec:multisource} and~\ref{sec:allorbits} treat a guaranteed set of reliable studies and arbitrary configurations of several biases. Section~\ref{sec:labelbias} combines a guaranteed reliable label with a specified bias length. It includes the rational bounds for the example and the proof that the downward jumps persist under covariance perturbations. Sections~\ref{sec:design} and~\ref{sec:raw} give the covariance criterion and the comparison with original observations. For the contact comparison, Proposition~\ref{sup:rawaway}, Lemma~\ref{sup:strongcomparison} and Corollary~\ref{sup:rawat} give the three steps of the proof. Numerical verification and the certificate are supplied in the companion computational supplement, and Section~\ref{sec:simulations} reports finite-sample Monte Carlo experiments.

\setcounter{tocdepth}{1}
\begingroup
\makeatletter
\renewcommand*\l@section{\@dottedtocline{1}{0pt}{2.4em}}
\makeatother
\tableofcontents
\endgroup

\section{Two measurements of equal precision}\label{sec:two-source}
Suppose two studies report independent vectors
\begin{equation}\label{gaussmodel}
 X\sim N_d(\theta,I_d/n),\qquad Y\sim N_d(\theta+b,I_d/n),\qquad
 \norm b\le \rho_n .
\end{equation}
The first study measures the target. The second may have systematic error in any direction. Write \(L=\log(1/\delta)\). A ball \(C\) is honest if
\(\Prob_{\theta,b}(\theta\in C)\ge1-\delta\) for every \(\theta,b\) allowed by \eqref{gaussmodel}. Define \(R_0\) as the infimum of \(r\) for which an honest procedure also satisfies
\[
  \inf_\theta\Prob_{\theta,0}\{\theta\in C,\ \rad(C)\le r\}\ge1-\delta.
\]
We allow external randomization and reporting the whole space. The latter is a convenient convention when a diagnostic rejects. In the Gaussian upper bound it can be replaced by a sufficiently conservative ball about \(X\) using an \(o(\delta)\) share of the error probability.

Let \(L\to\infty\), \(d/L\to\tau\in(0,\infty)\) and \(\rho_n\sqrt{n/L}\to c\in[0,\infty]\). Put
\[
 \begin{aligned}
 J(q)&=\tfrac12\{q-\tau-\tau\log(q/\tau)\},
 &K_c(q)&=\inf_{0\le B\le c^2}J_B(q),\\
 J_B(q)&=\sup_{h<1/2}\{hq+\tfrac{\tau}{2}\log(1-2h)-Bh/(1-2h)\}.
 \end{aligned}
\]
Here \(q>0\), \(J_0=J\), and \(\tau\) is held fixed. Write \(q_-<\tau<q_+\) for the two roots of \(J(q)=1\). For \(S=\left(\begin{smallmatrix}x&z\\z&y\end{smallmatrix}\right)\succ0\) set
\begin{align}
 t&=x+y-2z,& g(S)&=(xy-z^2)/t, \label{tg}\\
 I_c(S)&=\tfrac{x-\tau}{2}-
        \tfrac{\tau}{2}\log\{(x-z^2/y)/\tau\}+K_c(y). \label{rate}
\end{align}
These three entries represent the squared lengths and inner product of the two scaled errors. The experimenter observes \(t=n\norm{Y-X}^2/L\).

\begin{theorem}\label{th:gauss}
In \eqref{gaussmodel} the sharp squared radius is
\begin{equation}\label{front}
 \lim \frac{n R_0^2}{L}=
 G_\tau(c):=
 \max_{\substack{S\succ0,\ I_c(S)\le1\\2q_-\le t\le2q_+}} g(S).
\end{equation}
The maximum is attained. A deterministic procedure attains the limit. On accepting the diagnostic interval it uses one fixed linear combination of \(X,Y\), chosen from the model and confidence level. The lower bound applies to all centers and data-dependent radii.
\end{theorem}

\begin{cor}\label{cor:gains}
For every \(0<\tau<\infty\),
\[
 G_\tau(0)=q_+/2,\qquad
 q_+/2<G_\tau(c)\le G_\tau(\infty)<q_+\quad (0<c\le\infty).
\]
The curve is nondecreasing. Write \(\mathcal M_\infty\) for the maximizers in \eqref{front} at \(c=\infty\). Then \(G_\tau(c)=G_\tau(\infty)\) exactly when \(c\ge c_*(\tau)\), where
\[
 c_*(\tau)=\min_{S\in\mathcal M_\infty}\sqrt{(y-\tau)_+},\qquad
 0<c_*(\tau)\le \sqrt{(1+\sqrt2)^2q_+-\tau}.
\]
\end{cor}

\begin{figure}[htbp]
\centering
\includegraphics[width=\linewidth]{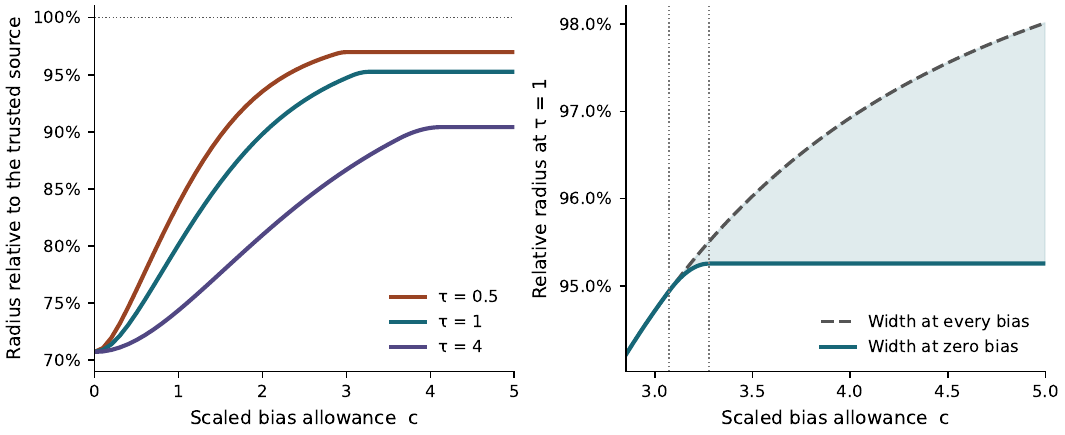}
\caption{Left, the optimal radius at zero bias as the allowance for possible bias increases. Right, the same radius and the band-wide requirement for \(\tau=1\). The dotted lines in the right panel mark \(c_{\mathrm a}\) and \(c_*\), respectively. Both panels divide by the radius from \(X\) alone.}\label{fig:curves}
\end{figure}

The zero-bias and band-wide questions have different answers even within this simple experiment. At \(\tau=1\) their optimal radii coincide until the scaled bias allowance reaches about \(3.072\). The zero-bias radius then continues to increase, stays strictly below the band-wide radius, and reaches its final value at about \(3.277\). Theorem~\ref{th:threshold} determines both thresholds at every \(\tau\). Figure~\ref{fig:curves} shows the change across confidence requirements.

Using \(X\) alone has squared constant \(q_+\). Knowing \(b=0\) gives \(q_+/2\) by averaging. At \(\tau=1\), unrestricted bias gives a radius about \(95.26\%\) of the radius from \(X\) alone. The extra source helps at the nominal model even though the coverage requirement allows its mean to be anywhere. Section~\ref{sec:application} proves the theorem and corollary.

Two earlier results address the same practical concern for scalar parameters. Chen, Li, Zhang and Ye characterize minimax rates for confidence interval length when experimental and observational estimates are combined \cite{chen}. Armstrong and Koles\'ar study inference under local moment misspecification, including efficiency bounds at correct specification; Armstrong, Kline and Sun discuss what this implies for average interval length near zero bias \cite{sensitivity,aks}. Here both the target dimension and the log confidence grow. The criterion is a radius bound achieved on the coverage event. At this scale it is possible to calculate exactly where precision at zero bias first improves on the band-wide precision.

Cai and Low characterize adaptation of expected interval lengths for linear functionals by a between-class modulus, and Armstrong and Koles\'ar derive optimal affine bias--variance choices for scalar regression functionals \cite{cailow,ak}. Juditsky and Nemirovski give near-optimal linear recovery under squared Euclidean risk for Gaussian models with ellitopic parameter sets \cite{jn}. The loss here requires high-probability coverage and puts a separate width constraint on a specified submodel. Baraud constructs finite-sample confidence balls in Gaussian regression \cite{baraud}. Robins and van der Vaart relate adaptive diameters to testing and estimation rates across models \cite{robins}. Diakonikolas, Gao, Kane and Luo study adaptive diameter and computational barriers in the high-dimensional Gaussian Huber contamination model \cite{dgl}. Recentered confidence spheres have also been optimized numerically for expected volume near a specified normal mean \cite{akab}.

\section{States that one ball can cover}\label{sec:finite}
Let \(P_i\), \(i\in\Theta\), be probability laws on a standard Borel observation space dominated by a probability measure \(\nu\). The target in state \(i\) is \(u_i\in\R^d\), \(d\ge1\). Let \(H\subseteq\Theta\) be the submodel on which a small reported radius is required. Fix a trial radius \(r\ge0\). Failure in \(H\) means missing \(u_i\) or exceeding \(r\). Failure outside \(H\) means missing \(u_i\). Let \(e(r)\) be the infimum over randomized balls of the supremum of these failure probabilities.

Take a finite list \(I\) of states with prior probabilities \(\pi_i\). Upon seeing \(y\), assign each state its likelihood weight \(w_i(y)=\pi_i\,dP_i/d\nu(y)\). Mark a group \(F\subseteq I\) whenever
\[
 F\cap H\ne\varnothing,\qquad \rad\{u_i:i\in F\}>r,
\]
where the radius is that of a smallest enclosing Euclidean ball. Any action fails somewhere in a marked group. Let \(h_k(I,r,w)\) be the least total weight of states removed so as to hit every marked group of at most \(k+1\) members. The removed states form an ordinary integral vertex cover of this finite hypergraph. The budget limits the size of each group. The prior can involve arbitrarily many states. Put
\[
 V_k(r)=\sup_{I,\pi}\int h_k(I,r,w(y))\,d\nu(y),
 \qquad s_k(\delta)=\inf\{r\ge0:V_k(r)\le\delta\}.
\]
Write \(k=\infty\) when all groups are used, and \(R_H(\delta)=\inf\{r:e(r)\le\delta\}\). An empty infimum is infinite.

\begin{theorem}\label{th:finite}
For every trial radius, \(e(r)=V_\infty(r)=V_{d+1}(r)\). For every integer \(2\le k\le d+1\), let
\(A_{d,k}=\sqrt{dk/((d+1)(k-1))}\). Then
\begin{align}
 e(A_{d,k}r)&\le V_k(r)\le e(r), \label{test}\\
 s_k(\delta)&\le R_H(\delta)\le A_{d,k}s_k(\delta). \label{radius}
\end{align}
The factor is best possible at each \(d,k\) as a uniform statement over experiments and confidence levels, even with one nominal state and a single observation value.
\end{theorem}
For example, checking groups of at most twelve states gives a factor at most \(\sqrt{11/10}<1.049\) at the original confidence level, regardless of dimension. The optimization over priors and weighted covers still depends on the experiment. Finite states and finite records give a finite linear program.

\begin{proof}
Replace every reported ball of radius at most \(r\) by the concentric ball of radius \(r\), and every wider report by the whole space. This can only improve success. The action space is now \(A=\R^d\cup\{\infty\}\) with its one-point compactification, where \(\infty\) denotes the whole space. For each nominal state the successful centers form a compact ball. For each other state also include \(\infty\). Thus each failure indicator \(\ell_i\) on \(A\) is lower semicontinuous.

We give the minimax argument because the state set may be uncountable. Randomized kernels, modulo \(\nu\)-null sets, form a convex weak-star compact subset of \(L^1(\nu;C(A))^*\). Indeed they correspond to the positive functionals whose value at \(f(y)\one_A\) is \(\int f\,d\nu\) for every \(f\in L^1(\nu)\). These constraints are closed and imply norm one. Conversely evaluation on a countable dense rational vector subspace of \(C(A)\) containing constants gives, by scalar Radon--Nikodym derivatives and positivity, a probability functional on \(C(A)\) for almost every \(y\). Its representing measure gives a measurable kernel. Each risk is lower semicontinuous in this topology by approximating the bounded lower semicontinuous \(\ell_i\) from below with continuous functions on \(A\), weighted by \(dP_i/d\nu\). Finite minimax (or Sion's theorem \cite{sion}) gives the worst finite-prior Bayes risk for any finite list. If all finite minimax risks are at most \(a\), the closed sets of kernels with risk at most \(a\) at each individual state have the finite intersection property. Compactness proves the assertion for the full state class, with attainment at a fixed \(r\).

For a finite prior the successful states of any action contain no marked group. Conversely any surviving list with that property is covered by one admissible action. Use \(\infty\) if it contains no nominal state, and otherwise use an enclosing ball of radius \(r\). A minimum-weight deletion therefore gives exactly the pointwise Bayes loss. A measurable action is obtained by listing the finitely many feasible survivor sets and preselecting one center per set. Integrating gives \(e=V_\infty\).

Consider a finite set of points of radius \(R>0\). Translate its smallest enclosing center to zero. This center belongs to the convex hull of its contact points, since strict separation would give a direction in which moving the center reduces the maximum distance. Some \(j\le d+1\) contacts of norm \(R\) thus have barycenter zero with positive weights. If \(j>k\), remove a contact of least weight \(\lambda\le1/j\). The barycenter of the remaining reweighted contacts has norm \(\lambda R/(1-\lambda)\). Their weighted variance gives a lower bound for their squared radius of at least \(R^2(1-1/(j-1)^2)\). Recompute the enclosing ball of these \(j-1\) retained contacts and repeat with its own contacts. Since these contacts are drawn from the remaining finite list, every deletion reduces its size. The worst product is
\[
 \prod_{l=k}^{d}(1-l^{-2})=\frac{(k-1)(d+1)}{kd}.
\]
Consequently some set of at most \(k\) points has radius at least \(R/A_{d,k}\). With \(k=d+1\) take the original contacts. This is the finite-point circumradius inequality associated with the generalized Jung theorem \cite{henk,cech}.

After deleting a cover of the marked groups of at most \(k+1\) states, suppose a nominal state survives. If the remaining points have radius greater than \(A_{d,k}r\), at most \(k\) of them have radius greater than \(r\). Adjoin that nominal state, if needed, to get an unhit group. This proves \eqref{test} after integration and finite-prior minimax. Taking infima yields \eqref{radius}.

For sharpness let all observations be identical in law. The sole nominal target is zero. The other \(N=d+1\) targets are the unit vertices of a regular simplex centered at zero with mutual inner product \(-1/d\). For \(k\ge2\) the centroid of any \(k\) vertices has squared norm \((N-k)/(dk)\) and their common squared distance from it is \(r_k^2=N(k-1)/(dk)\). This ball also covers zero. Every group containing the nominal state and at most \(k\) vertices fits at \(r_k\), while one such group fails to fit at each \(r<r_k\). A uniform prior on the latter gives \(V_k(r)\ge1/(k+1)\). For \(0<\delta<1/(d+2)\), \(s_k(\delta)=r_k\). To succeed at each of the \(d+2\) states, a procedure must have positive probability of simultaneous success under their common law by the union bound. This requires radius at least one, and one suffices. The resulting ratio is exactly \(A_{d,k}\).

The same factor holds for identifiable smooth distributions with distinct means. Use the nominal law \(P_0=N(0,I_d)\), and \(P_i=(1-\epsilon)P_0+\epsilon N(u_i/\epsilon,I_d)\) for each simplex vertex \(u_i\). For any fixed sample size \(n\), \(P_i^n\ge\alpha P_0^n\) as measures, with \(\alpha=(1-\epsilon)^n\). On the common part, any small marked group costs at least \(\alpha/(k+1)\) under its uniform prior. For \(r<1\) every action fails at one of the \(d+2\) states, so summing risks on the common part forces maximum risk at least \(\alpha/(d+2)\). These inequalities give the same equalities for \(0<\delta<\alpha/(d+2)\).

The limiting dimension-free factor \(\sqrt{k/(k-1)}\) is sharp even if \(0<\delta<1/2\) is held fixed and \(k\) is fixed. Choose \(\alpha\) so \(\delta/\alpha<1/2\). Under \(P_0^n\) each state succeeds with probability at least \(1-\delta/\alpha\). For each vertex, the event of joint success there and at the nominal state has probability at least \(1-2\delta/\alpha\) under this same law. Some nominally successful small report therefore contains at least \(N(1-2\delta/\alpha)\) vertices. The formula for the radius of a simplex face shows \(R_H(\delta)\to1\) as \(d\to\infty\), while \(s_k(\delta)\le r_k\).
\end{proof}
For finite experiments one can also construct the rule in \eqref{test} by listing all survivor sets containing no small marked group. For each record choose a probability vector on these lists. Minimize the maximum statewise probability of deletion by linear programming. Use a preselected enclosing ball at the enlarged radius whenever a nominal state survives. The classical geometric witness bound and statistical minimax duality have separate roles in the result. In particular, replacing weighted deletion by the hardest single small group would discard information about simultaneous errors.

\subsection{Joint attainment of a radius profile}\label{sec:feasibleprofile}
Consider the same dominated experiment, now with a desired radius \(r_i\in[0,\infty]\) specified at each state \(i\). A successful report at \(i\) must cover its target \(u_i\) and have radius at most \(r_i\). Assigning \(r_i=\infty\) imposes ordinary coverage at that state. This formulation permits unequal bounds at overlapping submodels by using the smallest prescribed bound at each state. Write \(e(\boldsymbol r)\) for the least achievable worst failure probability.

\begin{prop}\label{pr:profilefeasible}
For a finite list \(I\) and prior \(\pi\), write \(w_i=\pi_i\,dP_i/d\nu\). Then
\[
 e(\boldsymbol r)=
 \sup_{I,\pi}\int
 \left[\sum_{i\in I}w_i-
 \max_{\substack{J\subseteq I\\
 \rad\{u_j:j\in J\}\le\min_{j\in J}r_j}}\sum_{j\in J}w_j\right]\,d\nu .
\]
The empty list contributes zero to the maximum. Some single randomized procedure attains worst failure at most \(\delta\) exactly when this expression is at most \(\delta\). It suffices in testing a candidate \(J\) to check its sublists of size at most \(d+2\).
\end{prop}
\begin{proof}
Compactify the action space to \((\R^d\cup\{\infty\})\times[0,\infty]\), respectively the proposed center and radius. An infinite radius reports the whole space and succeeds precisely at states with infinite cap. A center at infinity paired with a finite radius fails everywhere; it can subsequently be replaced by any ordinary ball of that radius. For finite \(r_i\) successful actions form a closed set, since both radius and distance of the center from \(u_i\) are bounded. For infinite \(r_i\) every possible limit of successful actions with diverging radius also succeeds. Each statewise risk is therefore lower semicontinuous in the compact kernel space used in Theorem~\ref{th:finite}. The finite-intersection and finite-prior minimax argument gives equality with the supremum of finite-prior risks, with attainment. For a finite prior the greatest weight coverable at an observation is exactly the displayed maximum. A smallest enclosing ball for the selected surviving list achieves it, and finite enumeration yields a measurable choice. If a nonempty list violates its smallest cap, at most \(d+1\) contact points certify its enclosing radius. Adding a state realizing the smallest cap, if necessary, gives the stated witness size.
\end{proof}

In particular this criterion applies at finite sample size to any number of correlated Gaussian studies with any known positive definite covariance on the stacked observations. The likelihoods in the integral are their ordinary multivariate Gaussian densities. It allows promises on unknown reliable subsets, sparse coordinate biases, and simultaneous caps specified by any collection of bias sizes. In a design without replicated coordinates the formula is variational and may require optimization over many finite priors. The replicated designs in Sections~\ref{sec:multisource}--\ref{sec:gramoracle} admit much smaller calculations.

\subsection{An exact formula with observed diagnostics}
A common structure in measurement error and data fusion allows a further reduction at fixed sample size. Observe \(X=\theta+U\) and a diagnostic \(Z\). For a nuisance value \(i\), the joint law of \((U,Z)\) is specified and independent of the unrestricted translation \(\theta\in\R^d\). There is no rotational assumption. Only the diagnostic laws must be dominated by a probability measure \(\nu\). Write \(f_i=dP_i^Z/d\nu\), and
\[
  p_i(a,z)=\Prob_i\{\norm{U+a}\le r\mid Z=z\}.
\]
Take measurable regular conditional distributions on standard Borel spaces. Let \(e_{\rm loc}(r)\) be the worst failure risk minimized over arbitrary procedures, requiring small width at every translation of a specified nuisance submodel \(H\), and coverage everywhere.

\begin{prop}\label{pr:loc}
With the finite priors of Theorem~\ref{th:finite}, \(w_i(z)=\pi_i f_i(z)\) and \(v(z)=\sum_{i\notin H}w_i(z)\), the exact error is
\begin{equation}\label{loc}
 e_{\rm loc}(r)=\sup_{I,\pi}
 \left\{\pi(H)-\int
    \big[\sup_{a\in\R^d}\sum_{i\in I}w_i(z)p_i(a,z)-v(z)\big]_+
    \,d\nu(z)\right\}.
\end{equation}
For a Gaussian bias experiment with independent errors
\(X=\theta+A h+G\), \(Z=B h+W\), \(G\sim N(0,C)\), \(W\sim N(0,V)\), \(V\succ0\), use \(f_h\) from \(N(Bh,V)\) and \(p_h(a,z)=\Prob(\norm{G+Ah+a}\le r)\). Formula \eqref{loc} holds for any bias set, any pair of known maps \(A,B\), and any positive semidefinite \(C\).
\end{prop}
\begin{proof}
Translation invariance is also used to remove the unrestricted scalar target under squared error by Armstrong, Kline and Sun \cite{aks}. For the present coverage and radius loss, first restrict the rule to choosing an offset \(a\) from \(X\), or the wide action, by a kernel given \(Z\). At the wide action the weighted success is \(v(z)\). At a finite offset it is the weighted sum in \eqref{loc}. The best of these two rewards gives the stated Bayes risk upon integration. For a finite prior the conditional small-ball probability is upper semicontinuous in \(a\) by reverse Fatou and tends to zero at infinity. On the compactified action space the success is upper semicontinuous and jointly measurable in \((z,a)\). A measurable maximizer follows from the measurable selection theorem for Borel sets with compact sections, which also covers atomic error laws.

For this restricted problem the compact-kernel argument of Theorem~\ref{th:finite} applies with observation law \(\nu\). For details on lower semicontinuity when the conditional error law depends on \(z\), at fixed \(U=u\) the successful offset set is the closed ball about \(-u\) together with the wide action if \(i\notin H\). Approximate its failure indicator from below by the minimum of one and a growing multiple of the distance to this closed set, using a metric on the compactification. Conditional expectation in \(u\) gives bounded measurable \(C(A)\)-valued approximations, continuous in the offset by dominated convergence. Multiply by \(f_i\) and integrate to get lower semicontinuous risk. Finite-prior minimax and compactness give the full restricted value with attainment.

Conversely, given any original rule succeeding at all translations with worst risk at most \(b\), fix a finite list of nuisances. Replace its anchor input by an independent \(A_0\) uniform on \([-B,B]^d\), keeping the actual diagnostic and returning the resulting offset from \(X\). The risk difference from the original rule averaged over translations in this cube is bounded by the expected total variation distance between \(A_0\) and \(A_0+U\), conditional on \((U,Z)\). This tends to zero at each nuisance as \(B\to\infty\). Thus every finite-list restricted risk is at most \(b\) in the limit. The preceding compactness argument proves \eqref{loc} for the original problem.
\end{proof}
Here the outer prior only concerns the nuisance. In particular \eqref{loc} gives a finite-confidence answer for anisotropic Gaussian experiments without requiring eigenvalues or bias directions to follow any asymptotic pattern. For example, consider the original sample of \(n\) independent measurements with densities \(\varphi_i(x-\theta)\), where each noise law has mean zero. Take \(X=X_1\) as anchor and \(z_j=X_j-X_1\), \(z_1=0\). With Lebesgue measure on the differences the small-report weight in \eqref{loc} has the explicit factor
\[
  f_i(z)p_i(a,z)=\int_{\norm{u+a}\le r}\prod_{j=1}^n \varphi_i(u+z_j)\,du .
\]
The diagnostic density is the same integral without the ball restriction. A positive reference probability density gives the equivalent dominated formulation. Centered mixtures with unknown weights and arbitrary positive definite component covariances fit this expression at their original sample size. Evaluating the least favorable nuisance prior can still be difficult.

\section{Several measurements of a common translation}\label{sec:gram}
The finite-prior formula still requires optimization over all confusing states. For a fixed number of vector measurements a reduction to matrices is possible. Its assumptions describe observable and unobservable error probabilities that can be calculated before optimizing the confidence procedure.

Use units in which the squared radius has a nonzero finite limit. At each index observe a \(d\times m\) matrix \(Z=\xi\one^\top+U\), with columns \(Z_j=\xi+U_j\), unrestricted \(\xi\in\R^d\), fixed \(m\ge2\), and \(d\ge m\) eventually. Let the law of \(U\) range over a family indexed by \(\gamma\), with a specified nominal subfamily. The family and its nominal subfamily are each closed under simultaneous orthogonal transformations of the columns. Individual laws may have a bias in a fixed direction and need not be rotationally invariant. Define \(R\) as in Section~\ref{sec:two-source} with these families, threshold \(\delta=e^{-L}\), and target \(\xi\). The data contain precisely these columns, or an experiment equivalent to observing them for this decision problem.

Let \(D\) have columns \(e_2-e_1,\ldots,e_m-e_1\) and put
\[
 S=U^\top U,\qquad M=ZD=UD,\qquad H=M^\top M=h(S)=D^\top S D .
\]
Thus \(H\) is the Gram matrix of the measured differences. For any affine weights \(\one^\top w=1\), the center \(Zw\) has squared error \(w^\top S w\). Put \(g_m(S)=(\one^\top S^{-1}\one)^{-1}\), the smallest of these errors if \(S\) were known.

We specify the required tail and local probability conditions. They hold, for example, for the explicit Gaussian and hidden-variance laws in Sections~\ref{sec:application} and~\ref{sec:hidden}. Let \(I\) on symmetric \(m\times m\) matrices and \(J_H\) on symmetric \((m-1)\times(m-1)\) matrices be nonnegative lower semicontinuous functions, infinite outside their respective positive definite cones. Write \(K_a=\{I\le a\}\) and \(T_a=\{J_H\le a\}\). For some \(a_0>1\), \(T_{a_0}\) and \(K_{a_0}\cap h^{-1}(T_{a_0})\) are compact, and there is a feasible pair at level one. Assume the following conditions as \(L\to\infty\).

\begin{enumerate}
\item For every sufficiently small fixed \(\epsilon>0\),
\begin{equation}\label{tails}
 \sup_{\rm nominal}\Prob(H\notin T_{1+\epsilon})
 +\sup_{\rm all}\Prob(H\in T_{1+\epsilon},\ S\notin K_{1+2\epsilon})
 =o(e^{-L}).
\end{equation}
\item At each \(H_0\) with \(J_H(H_0)<1\), a sequence of nominal states gives a Lebesgue density for \(H\) bounded below by \(e^{-(1-\eta)L}\) on a neighborhood of \(H_0\), for some \(\eta>0\), eventually. Both the neighborhood and \(\eta\) are fixed in the index, and the bound is Lebesgue-almost everywhere. At each \(S_0\) with \(I(S_0)<1\) a sequence from the full model gives the analogous joint density bound for \(S\) on a neighborhood of \(S_0\). Constants and states may depend on the point. Lebesgue measure is on the independent matrix entries.
\item Whenever finitely many \(S_i\in K_1\) share \(h(S_i)=H_0\in T_1\), there exist sequences of matrices converging to the \(S_i\), with all \(I<1\), sharing a common diagnostic at each step with \(J_H<1\).
\end{enumerate}

\begin{theorem}\label{th:gram}
Under these conditions the squared minimax radius in the chosen units satisfies
\begin{align}
 \lim R^2
 &=\max_{H\in T_1:\,\mathcal F(H)\ne\varnothing}
     \ \min_{\one^\top w=1}\ \max_{S\in\mathcal F(H)}w^\top S w \label{primalgram}\\
 &=\max_{H\in T_1:\,\mathcal F(H)\ne\varnothing}
       \ \max_{S\in\conv\mathcal F(H)} g_m(S),
 &\mathcal F(H)&=K_1\cap h^{-1}(H). \label{dualgram}
\end{align}
A deterministic center attains the upper limit. Convex combinations in \eqref{dualgram} may use at most \(m\) matrices. They must have the same diagnostic \(H\).
\end{theorem}

\begin{proof}
For any nonempty compact fiber the loss is linear in \(S\) and convex differentiable in affine weights \(w\). Its maximum over the fiber equals its maximum over the convex hull. Compactness inside the positive definite cone gives uniform coercivity in \(w\). Sion's theorem interchanges min and max, and minimizing \(w^\top S w\) gives \(g_m(S)\), attained at \(S^{-1}\one/(\one^\top S^{-1}\one)\). To see the support bound, write \(w=e_1+Dv\). At the minimizing \(v\), zero belongs to the convex hull of the gradients of the active quadratic functions of \(v\). Otherwise strict separation supplies a descent direction, by compactness of the fiber and continuity of the gradients. By Carath\'eodory at most \(m\) active matrices suffice to cancel the gradients in \(\R^{m-1}\). Their convex combination has this same minimizing \(v\) and its minimum equals the common active value. Compactness of the finite-product constraint in \eqref{dualgram} now also gives an outer maximum.

For an upper rule accept \(H\in T_{1+\epsilon}\). Use a minimizing, or arbitrarily near-minimizing, weight for the fiber \(K_{1+2\epsilon}\cap h^{-1}(H)\). Report the worst accepted squared loss bound for these choices. Outside acceptance report the whole space. An empty fiber can use any fixed affine weights with the same reported radius. On the nominal event of acceptance with \(S\in K_{1+2\epsilon}\) the ball succeeds and is small. At every other state noncoverage requires acceptance with \(S\notin K_{1+2\epsilon}\). Equation~\eqref{tails} pays for both errors. For measurability, maxima for fixed \(w\) over the compact graph are upper semicontinuous in \(H\), with empty maximum \(-\infty\). Enumerate rational affine weights and choose the first within a fixed positive tolerance of the infimum, treating empty fibers separately. As \(\epsilon\downarrow0\), compactness, the finite support bound and continuity of \(g_m\) show that the worst accepted value decreases to \eqref{dualgram}. Fixed tolerances followed by a diagonal choice give a procedure at level \(e^{-L}\) for all sufficiently large indices. At earlier indices a whole-space report always covers.

For the converse, fix a squared radius \(r^2\) strictly below \eqref{dualgram}. The finite support reduction, the common-diagnostic approximation in condition 3, and continuity give matrices \(S_1,\ldots,S_s\) and their common \(H_0\) with strict costs, and
\begin{equation}\label{strict}
 \inf_{\one^\top w=1}\max_{1\le i\le s} w^\top S_iw > r^2 .
\end{equation}
Let one sequence of nominal laws and \(s\) sequences of alternative laws be supplied by condition 2. They may change with sample size. Suppose a procedure met all the required risk bounds along a subsequence at radius \(r\).

We first reduce its risks at these laws to those of a translation- and rotation-equivariant randomized rule, allowing an additive \(e^{-2L}\). Represent the original rule by a kernel for the center offset from \(Z_1\) and the radius given the anchor \(Z_1\) and the differences \(M\). In this kernel replace the anchor input by an independent uniform vector \(A\) in a cube \([-B,B]^d\). Add the sampled offset back to the actual anchor. Compare this rule to averaging the original rule over translations uniform on the same cube. Conditional on the errors, the two anchor inputs have laws \(A\) and \(A+U_1\). Their total variation distance is at most \(\min(1,\sqrt d\norm{U_1}/(2B))\). At each index the finite list of radial laws of \(U_1\) is tight and rotations preserve norms. Choose \(B\) large enough for the expected distance to be at most \(e^{-2L}\) on every rotation of this list. Uniformity of the original guarantees in \(\xi\) bounds the averaged risks. The resulting rule is exactly translation equivariant. Average it over Haar orthogonal rotations, rotating its output back each time. This gives both equivariances with risks at most \(e^{-L}+e^{-2L}\) at the selected states. Only these states and their rotations enter this reduction.

For \(H\succ0\) project the sampled offset onto the columns of \(M\), obtaining \(Mv\). The conditional law of \(w=e_1+Dv\) and the reported radius depends only on \(H\), because \(M\)'s with the same Gram matrix are related by a rotation. Denote by \(Q_H(dw,\mathrm{small})\) its subprobability measure for reports of radius at most \(r\). A canonical frame obtained from \(H^{1/2}\) gives a measurable version. Any center for a whole-space report can be fixed at the anchor. Reflection of the orthogonal complement of \(\operatorname{span}(M)\) preserves the kernel given \(M\). Thus the off-span offset and its negative have the same conditional law jointly with \(w\) and radius. For each fixed \(U\), if \(w^\top S w>r^2\), at least one of the two reflected small balls misses the target: the average of their squared center errors is \(w^\top S w\) plus the squared off-span offset. Consequently the conditional noncoverage probability is at least
\[
 \tfrac12\int \one_{\{w^\top S w>r^2\}}Q_{h(S)}(dw,\mathrm{small}).
\]
The reflection here acts on the reporting kernel. It does not impose a symmetry assumption on a particular alternative's error distribution.

Use linear coordinates \((H,B')\) on symmetric matrices extending the surjection \(S\mapsto h(S)\). Take a common open box \(A_0\) about \(H_0\) and boxes \(A_i\) about the remaining coordinates of \(S_i\). Shrink them so the density bounds apply, and so that for each \(w\) at least one \(i\) satisfies \(w^\top S w>r^2\) throughout \(A_0\times A_i\). Indeed, all matrices in sufficiently small boxes have a common positive lower eigenvalue, which handles large \(\norm w\). For the remaining compact weight set use the strict margin in \eqref{strict} and uniform continuity. The coordinate Jacobian is a fixed positive constant.

The nominal density and the width guarantee give
\[
  \int_{A_0}[1-Q_H(\R^m,\mathrm{small})]\,dH=o(1).
\]
Integrate the reflection inequality on each alternative's box using its density lower bound. Sum the noncoverage probabilities. For each \(H,w\), at least one entire \(A_i\) contributes. The sum is at least a constant times
\(e^{-(1-\eta)L}\int_{A_0}Q_H(\R^m,\mathrm{small})\,dH\)
for a common \(\eta>0\). This contradicts the upper bound \(s(e^{-L}+e^{-2L})\) along the subsequence. This proves \eqref{primalgram} for unrestricted procedures.
\end{proof}
If the entire accepted matrix set \(K_a\cap h^{-1}(T_b)\) is convex, one can use one weight over the whole diagnostic acceptance region. Apply the same minimax interchange to this compact convex set before slicing it. Its maximum of \(g_m\) equals the maximum over its individual fibers. In general, taking the convex hull before fixing \(H\) can bring together constraints that the data distinguish.

\section{The radius at every bias magnitude under unrestricted coverage}
\label{sec:all-bias-profile}

Let
\[
 X=\theta+n^{-1/2}g_1,\qquad Y=\theta+b+n^{-1/2}g_2,
 \qquad g_1,g_2\ \text{independent }N_d(0,I_d).
\]
Both \(\theta\) and \(b\) range over \(\mathbb R^d\). A possibly randomized ball must cover
\(\theta\) with probability at least \(1-\delta\) throughout this experiment. For a set
\(H\) of biases and a procedure \(C\), define its joint width by
\[
 W(C,H)=\inf\{w\ge0:\ \inf_{\theta\in\R^d,\,b\in H}
  \mathbb P_{\theta,b}(\theta\in C,\ \operatorname{rad}(C)\le w)\ge1-\delta\}.
\]
Write \(R^{=}(r)\) and \(R^{\le}(r)\) for the infima of this width over honest
procedures when \(H\) is the sphere \(\|b\|=r\) or the ball \(\|b\|\le r\).
In taking either infimum the procedure may know \(r\). Coverage is always required
outside \(H\) as well. The same procedure below attains both profiles at every
radius without knowing \(r\). Write \(L=\log(1/\delta)\).

For \(a>0,k\ge0,w>0\), introduce the radial cost
\[
 \begin{aligned}
 J_{a,k}(w)&=\sup_{h<1/2}\{hw+(a/2)\log(1-2h)-kh/(1-2h)\},\\
 J_a(w)&=J_{a,0}(w)=\tfrac12\{w-a-a\log(w/a)\}.
 \end{aligned}
\]
For \(u>0\) let \(Q_{a,u}(k)\) be the unique upper root of \(J_{a,k}(w)=u\).
To compute it, solve
\begin{equation}\label{ap:root}
 a(v-1-\log v)+k(v-1)^2=2u,\qquad v>1.
 \quad\text{Then}\quad Q_{a,u}(k)=av+kv^2 .
\end{equation}
These identities follow by putting \(v=(1-2h)^{-1}\) at the optimizing tilt.
The derivative in \(k\) of the upper root is \(v\), by implicit differentiation.
Set \(K_a(y)=J_a(y)\) for \(0<y<a\) and \(K_a(y)=0\) for \(y\ge a\).
Indeed, \(K_a(y)=\min_{k\ge0}J_{a,k}(y)\), attained at \((y-a)_+\),
because the derivative in \(k\) of the cost is \((1-v)/2\), where \(y=av+kv^2\).

For a positive definite matrix \(S=\left(\begin{smallmatrix}x&z\\z&y\end{smallmatrix}\right)\)
define
\begin{align}
 t(S)&=x+y-2z,& g(S)&=x-\frac{(x-z)^2}{t(S)}=\frac{\det S}{t(S)},\label{ap:geometry}\\
 I_a(S)&=\frac{x-a}{2}-\frac a2\log\frac{x-z^2/y}{a}+K_a(y),
 &h_a(t)&=\max_{I_a(S)\le1,\ t(S)=t}g(S).\label{ap:fibre}
\end{align}
Use value zero for an empty fiber. With \(q_a=Q_{a,1}(0)\) put
\begin{equation}\label{ap:profile}
 T_a(B)=2Q_{a,1}(B/2),\qquad
 P_a(B)=h_a(T_a(B)),\qquad P_a(\infty)=q_a .
\end{equation}

\begin{theorem}\label{ap:main}
If \(L\to\infty\) and \(d/L\to\tau\in(0,\infty)\), then
\[
 \sup_{r\ge0}\left|\frac{n R^{=}(r)^2}{L}-
           P_\tau(nr^2/L)\right|\longrightarrow0 .
\]
The same statement holds for \(R^{\le}\), and for both joint widths of the
single finite-sample procedure defined below. The profile is continuous and
strictly increasing in the scaled squared bias \(B\). At its endpoints
\[
 q_\tau/2<P_\tau(0)<P_\tau(B)<q_\tau\quad(0<B<\infty),
 \qquad \lim_{B\to\infty}P_\tau(B)=q_\tau .
\]
Thus the squared radius at zero bias includes the cost of allowing all other
biases in the coverage requirement.
\end{theorem}

\paragraph*{A rule with finite-sample coverage}
For \(d\ge2\), put \(a=d/L,\ a'=(d-1)/L,\ h=L/(1+L)\) and
\[
 \begin{aligned}
 u_L&=\frac{L+\log 2+3\log[2(1+L)]}{hL},\qquad v_L=1+\frac{\log2}{L},\\
 \widetilde I(S)&=\frac{x-a'}2-\frac{a'}2\log\frac{x-z^2/y}{a'}+K_a(y).
 \end{aligned}
\]
Observe \(t=n\|Y-X\|^2/L\). In its fiber maximize \(g(S)\) subject to
\(\widetilde I(S)\le u_L\). Call the value \(H_L(t)\) and take a maximizing
matrix \(S^*\). Report the ball with center and squared radius
\begin{equation}\label{ap:rule}
 X+\lambda(Y-X),\qquad (L/n)H_L(t),
 \qquad \lambda=(x^*-z^*)/t .
\end{equation}
For an empty fiber or \(t=0\), set \(H_L(t)=0\) and report the point \(X\).
When \(d=1\) the trusted Gaussian ball can be used. The inputs to
\eqref{ap:rule} are \(n,d,\delta,X,Y\).

For the proof put \(U=\sqrt{n/L}(X-\theta)\) and \(V=\sqrt{n/L}(Y-\theta)\).
Their Gram matrix has entries \(x=\|U\|^2,z=U^\top V,y=\|V\|^2\).
Conditional on \(V\), the variable \(z/\sqrt y\) is \(N(0,1/L)\) and
\(x-z^2/y\) is an independent \(\chi^2_{d-1}/L\). These two laws do not
depend on \(V\). Also \(Ly\) is noncentral chi-square with \(d\) degrees of
freedom and noncentrality \(LB\), where \(B=n\|b\|^2/L\).
Consequently \(L\widetilde I(S)\) is bounded by the sum of three independent costs
\[
 L J_{a'}(x-z^2/y),\qquad Lz^2/(2y),\qquad L J_{a,B}(y).
\]
Each has upper tail at most \(2e^{-s}\) at \(s\ge0\), by optimizing the
Gaussian or chi-square exponential bound on each side of its mean. Its
exponential moment at \(h\) is therefore at most \(2/(1-h)\).
Markov's inequality gives
\begin{equation}\label{ap:pivot}
 \sup_{\theta,b}\mathbb P_{\theta,b}\{\widetilde I(S)>u_L\}\le\delta/2.
\end{equation}

The cost in \eqref{ap:fibre} and its finite-sample counterpart are convex.
Indeed, \(x-z^2/y\) is concave, the negative logarithm is convex and decreasing,
and \(K_a\) is convex. On bounded cost and bounded \(t\), \(x\) is bounded by
its central radial cost, \(y\le(\sqrt x+\sqrt t)^2\), and the cost bounds
\(y\) and \(x-z^2/y\) away from zero. The nonempty fibers are compact.
Their maximizing matrices admit a Borel selection by the measurable maximum
theorem (the graph is closed over compact diagnostic intervals).
At a fixed \(S\), \(g(S)\) is the minimum over \(\lambda\in\mathbb R\) of the affine
loss \(x+2\lambda(z-x)+\lambda^2t\). Its differential in \(S\) is this affine
loss evaluated on the matrix increment at the minimizing coefficient.
The first-order inequality for a maximizer on a convex fiber shows that the
coefficient chosen in \eqref{ap:rule} has loss at most \(H_L(t)\) everywhere
on that fiber. Equation \eqref{ap:pivot} proves coverage.

Increasing \(y\) while holding \(x,z\) fixed increases \(t\), decreases the
cost weakly, and increases \(g=x-(x-z)^2/t\) weakly. Thus both fiber values
are nondecreasing. At every \(r\), put \(B_r=nr^2/L\) and
\(T_L(B_r)=2Q_{a,v_L}(B_r/2)\). For a bias of squared size \(B\le B_r\),
\(Lt/2\) has the noncentral chi-square distribution with noncentrality
\(LB/2\). Its upper exponential bound and the monotonicity of the upper root
give \(\mathbb P_b(t>T_L(B_r))\le\delta/2\).
Together with \eqref{ap:pivot} this proves, simultaneously as a collection
of finite-sample guarantees,
\begin{equation}\label{ap:uniform-finite}
 \inf_{\theta,\,\|b\|\le r}\mathbb P_{\theta,b}
 \{\theta\in C,\ n\operatorname{rad}(C)^2/L\le H_L(T_L(B_r))\}
 \ge1-\delta\qquad\text{for every }r\ge0 .
\end{equation}
There is a single reported ball per record. The bound at the true bias uses
one diagnostic probability and one Gram probability, independently of how
many radii are of interest.

\paragraph*{The converse for arbitrary procedures}
Fix a sequence of target spheres with \(B_r\to B<\infty\) and \(d/L\to\tau>0\).
On bounded positive definite sets the finite-sample costs converge locally
uniformly to \(I_\tau\), and \(T_L(B_r)\to T_\tau(B)\).
The compactness bounds above are uniform on this sequence, so
\(\limsup H_L(T_L(B_r))\le P_\tau(B)\). It remains to rule out smaller widths
on the sphere itself.

For a fixed limiting squared bias \(k\), the Gram matrix has Lebesgue density
at least \(e^{-(I(S,k)+\epsilon)L}\) on a neighborhood of any given positive
definite \(S\), eventually, where
\[
 I(S,k)=J_\tau(x-z^2/y)+z^2/(2y)+J_{\tau,k}(y).
\]
Here the neighborhood can depend on \(\epsilon>0\), and the claim applies to
any sequence of actual squared biases tending to \(k\). To see the radial
part, rotate the mean of \(V\) into the first coordinate and write
\(y=s^2+p\), with \(s\) Gaussian of mean tending to \(\sqrt k\) and variance
\(1/L\), and independent \(p\sim\chi^2_{d-1}/L\). Stirling's formula gives
log density divided by \(L\) tending to \(-J_\tau(p)\) locally uniformly at
positive \(p\). Integrate the density of \((s,y-s^2)\) on a small interval
around \(s=v\sqrt k\), with \(v>0\) solving \(y=\tau v+kv^2\).
Here \(y-s^2=\tau v>0\) and the total cost is \(J_{\tau,k}(y)\), by the
optimizing tilt. The conditional Gaussian decomposition above and the
Jacobian \(1/\sqrt y\) give the asserted Gram bound. The same argument for
\((V-U)/\sqrt2\) gives diagnostic density bounded below on a neighborhood
of \(t\) with exponent arbitrarily close to \(J_{\tau,B/2}(t/2)\).

For any \(w<P_\tau(B)\) there exists a positive definite \(S\) with
\[
 g(S)>w,\quad I_\tau(S)<1,\quad J_{\tau,B/2}(t(S)/2)<1 .
\]
Indeed start with a maximizing matrix at \(T_\tau(B)\) and mix it with a
small proportion of \(\operatorname{diag}(\tau,\tau+B)\), where both costs
are zero. Convexity yields the strict inequalities. Choose the alternative
squared bias \(k=(y-\tau)_+\) so that \(I(S,k)=I_\tau(S)\). The true bias
in this alternative may differ from the target bias. On a product box
\(E\times A\) in the coordinates \((x,z,t)\), \(g>w\) and the joint
alternative density exceeds \(e^{-(1-\eta)L}\) for some \(\eta>0\).
The target-sphere diagnostic density has the same lower bound on the same
interval \(A\), after shrinking the box. The transformation from
\((x,z,y)\) to \((x,z,t)\) has unit Jacobian.

For any randomized rule, take the offset of its center from the first
observation in scaled coordinates, and retain the indicator of a report
of squared radius at most \(w\). Assign an arbitrary offset to a report
of the entire space. Replace the first observation supplied to the offset rule by an
independent uniform point in a cube, and supply the actual difference
\(D=V-U\). Relative to the original risk averaged over translations in that
cube, the change in either risk is at most the expected total variation
distance between a uniform cube point and its translate by \(U\). The cube
may be taken so large, at each index, that this is \(o(e^{-L})\). The
marginal law of \(U\) is common to all biases. Next average over a
simultaneous Haar rotation of the observations, rotating the resulting
offset back. Uniform coverage and the entire target sphere preserve the
risk bounds. The kernel for the offset and small-report indicator now
depends on \(D\) equivariantly. In particular its small-report probability
is a function \(p(t)\).

Reflection through the line spanned by \(D\) preserves this kernel and flips
the perpendicular offset. The squared losses of a reflected pair average
to the squared loss of its projected offset plus the squared length of
the discarded offset. The projected loss, for an offset \(\lambda D\), is
at least \(g(S)\) for every \(\lambda\). Thus on the joint box at least one
member of each reflected pair of small reports misses, with conditional
probability of a miss at least \(p(t)/2\). Under the target sphere the
wide-report probability is at most \(\delta+o(\delta)\), hence the target
density gives \(\int_A(1-p(t))\,dt=o(1)\). Under the alternative the
miss probability is therefore at least
\[
 \tfrac12 |E| e^{-(1-\eta)L}(|A|-o(1))>\delta+o(\delta).
\]
This proves the lower limit for the sphere, hence also for the ball.

\paragraph*{Shape of the profile and large biases}
Write \(q=q_\tau\), \(h=h_\tau\), and consider \(t\ge 2q\).
The matrix \(\operatorname{diag}(\tau,t-\tau)\) has zero cost and gives
\(g_0=\tau(1-\tau/t)\). Adding a small positive multiple of
\((1,1)^\top(1,1)\) preserves \(t\), so \(h(t)>g_0\). In the coordinates
\(g,t,\lambda=(x-z)/t\),
\[
 x=g+t\lambda^2,\quad y=g+t(1-\lambda)^2,\quad
 z=g-t\lambda(1-\lambda).
\]
One can minimize the cost at fixed \(g,t\) with \(\lambda\le1/2\).
If \(x>y\), swapping \(x,y\) decreases cost weakly, since
\(J_\tau-K_\tau\) is nondecreasing. For \(g\ge g_0\) and \(\lambda\le1/2\)
we have \(y\ge g_0+t/4>\tau\). Thus it suffices to minimize
\[
 F(g,t,\lambda)=\tfrac12\{g+t\lambda^2-\tau
              -\tau\log[gt/(\tau y)]\}.
\]
Its unique minimizer on this half-line solves
\begin{equation}\label{ap:weight}
 0<\lambda<1/2,\qquad
 \frac{\lambda y}{1-\lambda}
 =\frac{g\lambda}{1-\lambda}+t\lambda(1-\lambda)=\tau .
\end{equation}
The derivative of \(F\) has the sign of \(\lambda-\tau(1-\lambda)/y\).
It is negative for \(\lambda\le0\), and the middle expression in
\eqref{ap:weight} increases strictly on \([0,1/2]\). At \(g_0\) the
solution is \(\tau/t\). It decreases in \(g\). At \(g>g_0\),
\[
 g-\tau(1-\lambda)=(1-\lambda)^2(\tau/\lambda-t)>0.
\]
After minimization the partial derivatives with respect to \(g,t\) are
\(\{1/(1-\lambda)-\tau/g\}/2>0\) and \((\lambda-\tau/t)/2\).
The upper solution of \(F=1\) is \(g=h(t)\), with \(\lambda\) from
\eqref{ap:weight}. This gives a scalar computation and
\begin{equation}\label{ap:derivative}
 h'(t)=\frac{\tau h(t)}{t\{h(t)+t(1-\lambda)^2\}}>0 .
\end{equation}
The one-sided derivative at \(2q\) suffices here.

For every finite \(t\), \(g\le x\le q\) on the cost set. Equality
\(x=q\) would force \(z=0\), since \(I_\tau\ge J_\tau(x)\) with strict
inequality for \(z\ne0\). Then \(g=x-x^2/t<x\). On the other hand
\(S=\operatorname{diag}(q,t-q)\) is feasible at all sufficiently large
\(t\), giving \(h(t)\ge q-q^2/t\). Thus \(h(t)\to q\).
For the lower inequality at zero bias, take
\(S_0=\tau I_2+(q-\tau)(1,1)^\top(1,1)/2\).
Its cost at actual zero bias is \(J_\tau(q)=1\), its diagnostic is \(2\tau\),
and \(g(S_0)=q/2\). Since \(y=(q+\tau)/2>\tau\), optimizing the bias
strictly reduces the radial cost. Add a sufficiently small positive
multiple of \((1,1)^\top(1,1)\) to increase \(g\) with cost below one.
Monotonicity then gives \(h(2q)>q/2\).

More precisely, if \(y_0\) is the value of \(y\) from \eqref{ap:weight}
at \(t=2q,g=P_\tau(0)\), equation \eqref{ap:derivative} and
\(T_\tau'(0)=q/\tau\) give
\[
 P_\tau(B)=P_\tau(0)+\frac{P_\tau(0)}{2y_0}B+o(B)
 \quad(B\downarrow0).
\]
For \(t\to\infty\), \eqref{ap:weight} gives \(\lambda=O(1/t)\).
Hence \(y=t+O(1)\), \(h=q+O(1/t)\), and
\(h'(t)=\tau q/t^2+O(t^{-3})\).
Equation \eqref{ap:root} gives \(T_\tau(B)=B+O(\sqrt B)\), whence
\[
 P_\tau(B)=q-\frac{\tau q}{B}+O(B^{-3/2})\quad(B\to\infty).
\]
These expansions concern the limiting profile.

For an arbitrary diverging sequence \(B_r\), \eqref{ap:rule} has normalized
squared radius at most \(Q_{a',u_L}(0)\to q\) at every record, since
\(g\le x\) and \(\widetilde I\ge J_{a'}(x)\).
For the converse fix any finite \(B_0\). Add to a \((d-1)\)-dimensional
experiment an independent coordinate with known target zero and known
bias \(\sqrt{(B_r-B_0)L/n}\). Every bias on the smaller sphere of scaled
squared radius \(B_0\) then belongs to the original sphere.
Other biases are covered by unrestricted honesty. Projecting the reported
ball back to the first \(d-1\) coordinates proves the lower bound
\(P_\tau(B_0)\). Send \(B_0\to\infty\). We have proved convergence for every
sequence \(B_r\) converging in \([0,\infty]\). Compactness of this extended
interval and continuity of \(P_\tau\) give the uniform assertions of
Theorem~\ref{ap:main}.

\paragraph*{Dimensions below and above the confidence exponent}
The same observations also give the leading profiles when \(d/L\) has a
boundary limit. For \(d=o(L)\), with \(d\ge1\), both optimal squared widths
are \((2+o(1))L/n\) uniformly in \(r\). The trusted Gaussian ball gives the
upper bound by the central chi-square exponential inequality. For a lower
bound choose any single target bias \(b_0\) on the sphere and subtract it
from \(Y\). At the resulting null choose \(\theta=b=0\). The two alternatives
\(\theta=\pm A e_1/\sqrt n, b=-\theta\) leave the law of \(Y\) unchanged.
On \(|\sqrt n X_1|\le1\) both likelihood ratios relative to the null are at
least \(\exp(-A^2/2-A)\). A ball of radius strictly less than \(A/\sqrt n\)
cannot contain both targets. Under the null it must be small on a subset
of this event of probability bounded away from zero. With
\(A^2=(2-\epsilon)L\) one alternative therefore violates honesty.
Rule \eqref{ap:rule} also attains this bound throughout \(d=o(L)\).
For \(d\ge2\) its normalized squared radius is at most \(Q_{a',u_L}(0)\to2\)
by the central upper-root equation. For \(d=1\) it uses the trusted ball.

For \(L=o(d)\), let \(A=nr^2/d\) and \(p(A)=(1+A)/(2+A)\), with
\(p(\infty)=1\). Then both optimal normalized squared widths
\(nR^2/d\), and both widths of \eqref{ap:rule} in the same normalization,
equal \(p(A)+o(1)\) uniformly over \(r\ge0\).
To see the upper bound along \(A\to A_0<\infty\), take a diagnostic
threshold equal to the exact \(1-\delta/2\) upper quantile at \(B=nr^2/L\)
in \eqref{ap:uniform-finite}. Divided by \(a=d/L\), this threshold tends
to \(2+A_0\). Indeed the noncentral chi-square upper bound for
\(Z\sim\chi^2_d(m)\) is
\(\mathbb P(Z>d+m+2\sqrt{(d+2m)s}+2s)\le e^{-s}\), obtained from its
Gaussian moment generating function. Ordinary concentration around
\(d+m\) gives the other inequality for this quantile. On every feasible
fiber \(x/a\to1\) uniformly by the central radial cost. For bounded
\(t/a\), \(y=O(a)\) and \(z^2/y\le2u_L\), so \(z/a\to0\). Evaluating
\eqref{ap:geometry} at the threshold gives the upper limit
\(1-1/(2+A_0)\). The bound on \(x/a\) alone handles \(A\to\infty\).

For the converse use translation averaging and rotation as in the
common-fiber proof, this time under the target sphere itself. Under its
law \(x/a\to1\), \(y/[a(1+A)]\to1\), and
\(z/\sqrt{xy}\to0\) in probability, by independence and the uniform
direction of the centered Gaussian \(U\). Equation \eqref{ap:geometry}
gives \(g(S)/a\to p(A_0)\) for finite \(A_0\), and \(g(S)/a\to1\) for
\(A\to\infty\) since then \(y/x\to\infty\).
The small-report probability tends to one, so reflection rules out any
width strictly below this limit. Compactification gives uniformity in
\(r\) as before. This leading normalization does not resolve terms
of order \(\sqrt{dL}/n\) at small biases.

\paragraph*{What a pointwise guarantee specifies}
At a preassigned vector \(b_0\), the optimal width equals the optimal
zero-bias width exactly at every sample size, since subtracting \(b_0\) from
\(Y\) gives the equivalence in both directions. The spherical problem
requires joint width uniformly over all directions with the stated norm.
Since \(P_\tau(B)>P_\tau(0)\) for \(B>0\), the individual oracle values
cannot be attained uniformly on such a sphere. The rule
\eqref{ap:rule} supplies valid widths for sparse biases as well. A
smaller class of directions has its own minimax problem, for which the
full orthogonal averaging in the spherical converse requires the
corresponding symmetry.

\section{Several studies with an unknown set of unbiased sources}
\label{sec:multisource}

Study \(0\) measures the target without bias. Among \(K\) additional studies, the identities of the unbiased ones may be unknown. For example, an investigator may know that at least one of two registries is unbiased and want a radius guarantee whenever the first registry is unbiased, regardless of the error in the second. We give the optimal radius for every such guarantee. The studies may have different precisions and correlated errors.

Write \(V=\{0,\ldots,K\}\). For each of the \(d\) coordinates, the vector of study errors has law \(N(0,\Gamma/n)\), independently across coordinates, with known \(\Gamma\succ0\). Study \(i\) has mean \(\theta+b_i\), with \(\theta\in\R^d\) unrestricted. A nonempty finite collection \(\mathcal A\) lists the allowed sets of unbiased studies. Each \(A\in\mathcal A\) contains \(0\). The model is the union of the faces
\[
  \Theta_A=\{(\theta,b): b_i=0\text{ for every }i\in A\}.
\]
Biases outside \(A\) are arbitrary vectors, including zero. To allow every auxiliary configuration take \(\mathcal A=\{\{0\}\}\). To require at least \(s\) unbiased auxiliary studies take all sets consisting of the anchor and \(s\) auxiliaries. The data reveal the study identities and \(\Gamma\). Membership in a face is unknown. An interpretation specifying the exact unbiased set gives the same uniform bounds. At each finite index, perturbing the remaining zero biases to arbitrarily small nonzero values gives convergence of the data laws in total variation, at fixed target. Hence both risk inequalities on an exact set extend to its closed face.

Fix \(J\subseteq V\) containing at least one member of \(\mathcal A\). Let \(R_J\) be the infimum of \(r\) for which a possibly randomized ball covers \(\theta\) with probability at least \(1-\delta\) throughout \(\bigcup_{A\in\mathcal A}\Theta_A\), and both covers \(\theta\) and has radius at most \(r\) with probability at least \(1-\delta\) throughout \(\Theta_J\). The quantifiers include all orientations and magnitudes of the other biases, which may depend on \(n,d,\delta\). We take \(L=\log(1/\delta)\to\infty\), \(d/L\to\tau\in(0,\infty)\), with \(K\) fixed.

An anchor guarantees identifiability even if every auxiliary is biased. If there is no anchor and the only promise on \(m\) studies is that at least \(q\) have the right mean, \(2q\le m\) precludes any finite uniform width for \(\delta<1/2\). Set the means of two disjoint groups of \(q\) studies to \(u\) and \(v\), respectively. The same joint observation law admits both targets. Under this law the two joint successes have intersection probability at least \(1-2\delta>0\), which requires radius at least \(\|u-v\|/2\). The separation is arbitrary.

\subsection{Computing the cost of a possible Gram matrix}

For a positive definite \(k\times k\) covariance \(G\), define
\[
 \mathcal W_G(T)=\tfrac12\{\tr(G^{-1}T)-k\tau
       -\tau\log\det(G^{-1/2}TG^{-1/2}/\tau)\},\qquad T\succ0 .
\]
For a set \(A\) of column indices, put
\begin{equation}\label{eq:ms-profile}
 \mathcal I_{G,A}(S)
 =\min_{0\prec T\preceq S}
 \left\{\mathcal W_G(T)
       +\tfrac12\tr\big[G_{AA}^{-1}(S-T)_{AA}\big]\right\},
 \qquad S\succ0 .
\end{equation}
The trace term is zero for \(A=\varnothing\). The cost is infinite outside the positive definite cone. In dimension zero the unique empty matrix has cost zero. With every mean known to be zero, the minimum is attained at \(T=S\), giving the central Wishart cost \(\mathcal W_G(S)\).

\begin{lemma}\label{lem:ms-profile}
Let \(U\) have \(k\) columns, deterministic mean with columns in \(A\) equal to zero, and independent Gaussian rows of covariance \(G/L\) about that mean. On compact sets of positive definite matrices, \(\mathcal I_{G,A}\) is the exponential cost, at speed \(L\), of observing \(S=U^\top U\) when the remaining column means are unrestricted. More precisely, for a compact set \(C\) the upper exponent of \(\sup_{\Theta_A}\Prob(S\in C)\) is at most \(-\inf_C\mathcal I_{G,A}\). At any \(S_0\succ0\) and any \(a>\mathcal I_{G,A}(S_0)\), there is a sequence of admissible means for which the density of \(S\) is at least \(e^{-aL}\) on a fixed neighborhood of \(S_0\), eventually. The cost is convex and continuous on the positive definite cone. On bounded sets it diverges as the smallest eigenvalue tends to zero.
\end{lemma}

\begin{proof}
Rotate the rows so all mean columns are supported on the first \(k\) coordinates, possible eventually since \(d\ge 2k\). Write \(M\) and \(Y\) for the mean and the observations on those coordinates. The remaining rows give an independent central Wishart matrix \(T\), and \(S=Y^\top Y+T\). The density of \(Y\), up to a factor whose logarithm is \(o(L)\), is
\(\exp[-L\norm{(Y-M)G^{-1/2}}_F^2/2]\).
The central density for \(T\) is proportional to
\(\det(T)^{(d-2k-1)/2}\exp[-L\tr(G^{-1}T)/2]\).
Stirling's formula for its normalizing constant gives \(L^{-1}\log f_T(T)=-\mathcal W_G(T)+o(1)\) uniformly on positive definite compact sets. On a bounded set where \(\lambda_{\min}(T)\downarrow0\), the determinant factor gives an arbitrarily large decay exponent by taking the eigenvalue cutoff small. Here \((d-2k-1)/(2L)\to\tau/2>0\).

The density of \(S\) is the integral over \(Y^\top Y\prec S\) of these two densities at \(Y\) and \(S-Y^\top Y\). This domain in \(Y\) has bounded volume on bounded sets of \(S\). For each \(Y\), minimizing \(\norm{(Y-M)G^{-1/2}}_F^2\) over \(M_A=0\) gives \(\tr(G_{AA}^{-1}Y_A^\top Y_A)\), by minimizing the Gaussian quadratic form row by row with its coordinates in \(A\) fixed. Every positive semidefinite \(S-T\) has the form \(Y^\top Y\). These facts give the stated uniform upper estimate, including means of arbitrarily large norm. For the lower estimate choose such a factor \(Y_0\) at a minimizer \(T_0\succ0\), and a corresponding minimizing \(M\). Integrate over a fixed small open ball about \(Y_0\). For \(S\) close to \(S_0\), \(S-Y^\top Y\) stays positive definite there and the sum of the two costs stays below its value at the minimizer plus the required tolerance. Embedding this \(M\) in the first \(k\) rows gives an admissible sequence.

The minimum exists since \(-\log\det T\) diverges at a bounded singular boundary. Partial minimization of the jointly convex objective proves convexity. Taking \(T=S\) gives finiteness, hence continuity on the open cone. Finally \(T\preceq S\) implies \(\lambda_{\min}(T)\le\lambda_{\min}(S)\). This proves the claimed divergence. The integral bound above gives an arbitrarily large decay exponent on a sufficiently thin singular-boundary region of any bounded set.
\end{proof}

\subsection{Sharp radius on each face}

Let \(\phi_\tau(q)=(q-\tau-\tau\log(q/\tau))/2\), and write \(q_\tau(a)>\tau\) for the upper root of \(\phi_\tau(q)=a\) when \(a>0\). Put \(v_j=\Gamma_{jj}+\Gamma_{00}-2\Gamma_{0j}\). Fix any \(T_*>0\) with
\begin{equation}\label{eq:ms-cut}
 T_*^2>q_\tau(3)\max_{1\le j\le K}v_j .
\end{equation}
For a retained set \(I\) with \(J\subseteq I\subseteq V\), write \(k=|I|\), \(G=\Gamma_{II}\), and let \(D\) have columns \(e_j-e_0\) for \(j\in I\setminus\{0\}\), in coordinates indexed by \(I\). Use
\[
 h_I(S)=D^\top S D,\qquad
 N_{I,J}(H)=\mathcal I_{D^\top GD,\,J\setminus\{0\}}(H),
 \qquad g_I(S)=(\one^\top S^{-1}\one)^{-1}.
\]
The labels of the difference columns are \(I\setminus\{0\}\). With \(U_i=\sqrt{n/L}(X_i-\theta)\), \(S=U_I^\top U_I\) is unobserved, but \(H=h_I(S)\) is the observed Gram matrix of \(\sqrt{n/L}(X_j-X_0)\). The cost \(N_{I,J}\) follows by applying Lemma~\ref{lem:ms-profile} to these differences. For \(H\succ0\), form the union
\[
 \mathcal F_I(H)=
 \bigcup_{\substack{A\in\mathcal A\\ A\subseteq I}}
 \{S\succ0:h_I(S)=H,\ \mathcal I_{G,A}(S)\le1\}.
\]

\begin{theorem}\label{th:ms-front}
For each \(J\) as above, the exact leading squared radius is
\begin{equation}\label{eq:ms-front}
 \lim\frac{n R_J^2}{L}=\mathcal G_J:=
 \max_{J\subseteq I\subseteq V}
 \ \max_{\substack{N_{I,J}(H)\le1,\ H_{jj}\le T_*^2\ \forall j\\
                   \mathcal F_I(H)\ne\varnothing}}
 \ \max_{\bar S\in\conv\mathcal F_I(H)}g_I(\bar S).
\end{equation}
The maximum is attained and is independent of the choice in \eqref{eq:ms-cut}. At each \(H\), at most \(|I|\) matrices are needed in the mixture. One deterministic procedure attains all the face constants simultaneously. The lower bound includes all measurable randomized centers and radii. For \(I=\{0\}\), \(H\) is empty and the contribution is \(\Gamma_{00}q_\tau(1)\).
\end{theorem}

\begin{proof}
For a fixed \(H\), any affine weight \(w\) on \(I\) gives squared error \(w^\top S w\) in the scaled units. The minimax interchange in \eqref{primalgram}--\eqref{dualgram} gives
\[
 \min_{\one^\top w=1}\max_{S\in\mathcal F_I(H)}w^\top S w
   =\max_{\bar S\in\conv\mathcal F_I(H)}g_I(\bar S)
\]
and its support bound. To check compactness, every cost constraint \(\mathcal I_{G,A}(S)\le a\) in this union implies \(\phi_\tau(S_{00}/G_{00})\le a\). Indeed the anchor marginal has that central cost, and the density lower bound of Lemma~\ref{lem:ms-profile} applied at \(S\) gives the inequality by projection to its anchor entry. The Gram triangle inequality gives
\(\sqrt{S_{jj}}\le\sqrt{S_{00}}+\sqrt{H_{jj}}\).
The cost bound now keeps \(\lambda_{\min}(S)\) away from zero by the lemma. These estimates also give compactness for costs slightly above one. The feasible set is nonempty at \(S=\tau G\), \(H=\tau D^\top GD\). Compactness, the finite support bound, and continuity give attainment.

For the upper bound keep the anchor and every \(j\) with \(\sqrt{n/L}\norm{X_j-X_0}\le T_*\), obtaining \(I\). Deleting any unbiased column has probability \(o(e^{-L})\) uniformly, by \eqref{eq:ms-cut} and a central chi-square tail. At the observed Gram \(H\), minimize over weights summing to one the worst squared loss over the union fiber, using joint cost cutoff \(1+2\epsilon\). Use the resulting weighted center and report the square root of that worst loss at the \emph{observed} \(I,H\), in physical units. An empty fiber may return the whole space. The weight may be chosen measurably to arbitrary positive tolerance by enumerating rational weights, as in the proof of Theorem~\ref{th:gram}. This construction uses the list of allowed faces and never receives the particular face on which width is evaluated.

On a full-model face \(\Theta_A\), apart from deleting an unbiased column the true \(S\) belongs to that union unless \(\mathcal I_{\Gamma_{II},A}(S)>1+2\epsilon\) for some retained \(I\supseteq A\). On \(\Theta_J\), outside those same failures, \(I\) contains \(J\) and the observed fiber is nonempty. If \(N_{I,J}(H)\le1+\epsilon\), the reported value is bounded by the maximum in \eqref{eq:ms-front} with the two enlarged cutoffs. For all considered sets the retained \(H_{jj}\le T_*^2\). The anchor norm exceeds any sufficiently large fixed bound with probability \(o(e^{-L})\), uniformly in the biases. The Gram triangle inequality then bounds all entries of \(S\). Lemma~\ref{lem:ms-profile} on these bounded sets, including its singular-boundary estimate, gives \(o(e^{-L})\) for each cost violation, uniformly on its face. Away from the boundary the closure of a strict violation has cost at least its threshold by continuity. The same argument for the difference matrix gives the nominal probability bound. Taking the finite union does not require independence from the rule selecting \(I\). Compactness of the enlarged fibers and the finite support bound give convergence of the worst accepted squared bound from above to \(\mathcal G_J\) as \(\epsilon\downarrow0\). A slow diagonal sequence works for every one of the finitely many faces.

For the lower bound fix \(I\supseteq J\). Full-model procedures also yield procedures based on \(I\) alone for the reduced family \(\bigcup_{A\subseteq I,\,A\in\mathcal A}\Theta_A\) with width required on \(\Theta_J\). Here is the precise risk comparison, needed when errors across studies are correlated. In scaled units independently draw each population mean outside \(I\) uniformly on a cube \([-B,B]^d\). These means are allowed for all the reduced states, even if they depend on \(\theta\) through the resulting biases. The errors inside and outside \(I\) have their original joint law. Conditional on all those errors, each padded observation has a translated uniform law. Replacing it by an independent unshifted uniform vector changes the full joint law in total variation by at most
\[
  \sum_{j\notin I}\E\min\{1,\sqrt d\,\norm{\varepsilon_j}/(2B)\},
\]
where \(\varepsilon_j\) is its scaled Gaussian noise. This follows by the volume of overlap of two cubes and a product coupling given the noises. Choose \(B\) at each index so this is at most \(e^{-2L}\). Uniform coverage and width for the original rule therefore pass to the independently padded rule, with an additive \(e^{-2L}\), for all reduced parameters. The padded rule can be run on the reduced observations.

Now take a value strictly below the right side for this \(I\). Choose finitely many matrices realizing a strict minimax loss margin above that value at one diagnostic. Simultaneously interpolate each \(S_i\) toward \(\tau G\), and \(H\) toward \(\tau D^\top GD\). Convexity of the individual branch costs and the nominal cost makes all the costs strictly below one, preserving the common diagnostic and, for sufficiently little interpolation, the loss margin. Lemma~\ref{lem:ms-profile} supplies one reduced nominal law with density at least \(e^{-(1-\eta)L}\) on a neighborhood of this \(H\) and a reduced alternative for each \(S_i\) with the same density bound there in full Gram coordinates, for a common \(\eta>0\).

The local converse of Theorem~\ref{th:gram} now applies. Its translation averaging and Haar rotation give an equivariant randomized rule at this finite list with a further additive \(e^{-2L}\). At a common observed \(H\), the projected affine weight and the indicator of a small report have one conditional distribution. Reflection of the center offset orthogonal to the difference span yields conditional miss probability at least half the probability of a small report whose projected affine loss exceeds the claimed squared radius. The nominal density forces small reports on a set of positive Lebesgue measure in a common diagnostic box. The strict loss margin and the alternative densities force the sum of their miss probabilities to be at least a constant times \(e^{-(1-\eta)L}\), a contradiction. This argument uses only the displayed finite list and common neighborhoods, so the unrestricted nuisance biases require no global compactness assumption in the converse. For the one-column case the same reflection has an empty difference span, and the diagnostic space is a singleton of mass one. Maximizing over \(I\) proves the lower limit. Since the limit defines \(R_J\) without a cutoff, its value is the same for every \(T_*\) satisfying \eqref{eq:ms-cut}.

The realized-fiber rule in the upper bound therefore attains all the face constants simultaneously.
\end{proof}

\paragraph*{Finite-sample calibration}
The cost thresholds of the attaining rule can also be chosen directly from \(d,\delta,\Gamma\). Use \(\tau_L=d/L\) in the costs and assume \(d\ge2(K+1)\). For a profile with \(k\) columns, \(a\) of them known unbiased on the face being tested, let \(W\) be a central \(k\times k\) Wishart matrix with \(d-k\) degrees of freedom and identity scale. Independently let \(P\sim\chi^2_{ka}\), taking \(P=0\) for \(a=0\). Define
\[
 Z_{k,a}=\tfrac12\{\tr(W)/L-k\tau_L
                    -\tau_L\log\det(W/(L\tau_L))\}+P/(2L).
\]
The true Gram cost is bounded in distribution by \(Z_{k,a}\), uniformly in the unrestricted column means. Indeed, use the actual \(T\) from the rotation in Lemma~\ref{lem:ms-profile} as a feasible choice in \eqref{eq:ms-profile}. Its central cost is the first term, since \(LG^{-1/2}TG^{-1/2}\) has law \(W\). The penalty evaluated there is \(\tr(G_{AA}^{-1}Y_A^\top Y_A)/2\), independently distributed as \(P/(2L)\). This comparison also applies to the observed differences with \(k=|I|-1\), \(a=|J|-1\). An empty diagnostic always passes.

Allocate equal positive shares \(\epsilon\) of the error budget to the finitely many joint face tests, nominal diagnostic tests, and unbiased-column deletion events, with the shares summing to at most \(\delta\). Use the \(1-\epsilon\) quantile of \(Z_{k,a}\) for the corresponding cost cutoff, and use \((\max_j v_j)\max\{q_{\tau_L}(4),\chi^2_{d,1-\epsilon}/L\}\) as the squared deletion cutoff. The same rule now reports the maximum loss of its chosen weights on the realized union fiber with these joint cost cutoffs. The probability of a miss or of exceeding the nominal enlarged-program bound is at most \(\delta\) by a union bound. The nominal diagnostic cutoffs are needed only to compute or prove that bound. For \(d<2(K+1)\) the trusted Gaussian ball suffices. For fixed \(k\ge1,a\) the pivot quantile tends to one. The central density in Lemma~\ref{lem:ms-profile} and the fixed-dimensional chi-square density give joint cost \(\mathcal W_{I_k}(T)+c\) at \(T=W/L\succ0\) and \(P/(2L)=c\ge0\), restricted to \(c=0\) if \(a=0\). The central trace upper tail and the determinant bound at the singular boundary make the cost sublevels compact. Cost values just below and above one give the quantile limit by integration. The squared deletion cutoff tends to \((\max_j v_j)q_\tau(4)\), which satisfies \eqref{eq:ms-cut}. Compactness of the accepted sets again gives \eqref{eq:ms-front}.

\subsection{Evaluation and a three-study example}

At fixed \(H\), each individual face gives a convex set of \(S\), so several matrices from that face can be replaced by their average. To evaluate \eqref{eq:ms-front}, enumerate \(I\) and lists of at most \(|I|\) distinct faces in \(\mathcal A\) contained in \(I\). Fix mixture proportions \(p_a\) on such a list. Maximize \(s\) over \(H\) and one \(S_a\) per listed face, subject to the constraints in \eqref{eq:ms-front} and
\begin{equation}\label{eq:ms-lmi}
 \sum_a p_a S_a \succeq s\one\one^\top,\qquad h_I(S_a)=H .
\end{equation}
This matrix inequality is equivalent to \(s\le g_I(\sum_a p_a S_a)\). Exposing \(T\) in each cost constraint in \eqref{eq:ms-profile} gives a convex program with linear matrix inequalities and log determinants. Taking the maximum over the simplex of proportions gives the exact answer. Faces with zero proportion may be omitted by using a shorter list.

Computing the report from a given data set is simpler than computing its worst value over a nominal face. The observed \(H\) is fixed. Introduce \(\widetilde S_a=p_aS_a,\ \widetilde T_a=p_aT_a\) and \(\sum_a p_a=1,\ p_a\ge0\). The common-diagnostic equations become \(D^\top\widetilde S_aD=p_aH\), which are linear. Each joint cost bound becomes the convex perspective constraint \(p_a\mathcal I_{G,A_a}(\widetilde S_a/p_a)\le p_a u_a\) with the appropriate finite cutoff \(u_a\); one may expose \(\widetilde T_a\) as in \eqref{eq:ms-profile}. At \(p_a=0\) the closure allows only \(\widetilde S_a=0\): the bounded anchor norm and Gram triangle inequality bound every original fiber at fixed \(H\). Maximize \(s\) subject to these constraints and \(\sum_a\widetilde S_a\succeq s\one\one^\top\). A maximizing sum determines the weights by generalized least squares with that sum as covariance. Thus one convex program computes the realized center and radius, even with several competing labels.

The numerical implementation checks the loss of the selected weight on each face. Let \(P_A\) embed \(G_{AA}^{-1}\) into its indexed block, with zeros elsewhere. For any \(\alpha>0\) and symmetric matrix \(Y\) such that
\[
 V=DYD^\top-ww^\top,\qquad V+\alpha P_A/2\succeq0,\qquad
 M=G^{-1}+2V/\alpha\succ0,
\]
the squared loss on that face is bounded above by
\[
        \alpha u_a+\tr(YH)-(\alpha v/2)\log\det(MG).
\]
Here \(v\) is the dimension parameter in the finite cost. To obtain the inequality, add \(\alpha\) times the cost slack and the multiplier for \(D^\top SD=H\) to \(w^\top S w\). Maximization in \(S\succeq T\) gives the upper value at \(S=T\). The remaining central-cost maximum occurs at \(T=vM^{-1}\). Feasible multipliers thus bound the loss independently of the accuracy of the primal optimizer.

One convenient explicit calibration uses \(h_0=2(K+1)\) rows for the mean factor, \(N=d-h_0\) central rows, and \(v=N/L\). For \(j\) retained columns with \(a\) valid, the joint cost is bounded by the parameter-free pivot \(\mathcal W_{v,I_j}(W/L)+\chi^2_{h_0 a}/(2L)\), with \(W\) independent central Wishart of \(N\) degrees of freedom. This follows by the same rotation used above. With \(0<h<1-(j-1)/N\), the log moment of the pivot multiplied by \(hL\) is
\[
\begin{aligned}
 \log M_h={}&\tfrac{Nj}{2}\big[h\{\log(N/2)-1\}-(1-h)\log(1-h)\big]\\
 &+\log\Gamma_j((1-h)N/2)-\log\Gamma_j(N/2)
          -(h_0a/2)\log(1-h).
\end{aligned}
\]
Integration of the central Wishart and chi-square densities gives this expression, with \(\Gamma_j\) the multivariate gamma function. A level-\(\epsilon\) cutoff is \(\{\log(1/\epsilon)+\log M_h\}/(hL)\). Taking \(1-h=\max(N^{-1/2},(j+1)/N)\) for sufficiently large \(N\) gives \(\log M_h=O_j(\log N)\) at fixed \(K\) by Stirling's formula. With a fixed share of \(e^{-L}\) allocated to each test the cutoff tends to one. The routine uses the trusted study for small \(N\). Under unrestricted coverage the configuration rule in Section~\ref{sec:allorbits} keeps all the diagnostic columns so that large individual biases can cancel.

The simplex search admits an explicit approximation bound. For a list of \(b\) faces and any \(p\), set \(u_a=\lceil Np_a\rceil\), \(m=\sum_a u_a\) and \(p'_a=u_a/m\). Then \(N\le m\le N+b\) and
\(\sum p_a S_a\preceq(m/N)\sum p'_a S_a\).
The feasible \(H,S_a\) for the list do not depend on the proportions. Monotonicity and homogeneity of \(g_I\) show that the maximum over the finite grids with denominators \(N,\ldots,N+b\) lies within a multiplicative factor \(1+b/N\) of the exact maximum. This gives a prescribed accuracy for the outer search, independent of the dimension of \(H\).

Consider two auxiliaries, with \(\mathcal A=\{A_1,A_2\}\), \(A_i=\{0,i\}\), \(\tau=1\), and
\begin{equation}\label{eq:ms-example}
 \Gamma=\begin{pmatrix}
  1&1/20&0\\ 1/20&1/8&1/40\\ 0&1/40&1/5
 \end{pmatrix}.
\end{equation}
At least one auxiliary has the right mean. The following entries are squared radii in units \(L/n\). The right column is the benchmark when the indicated face is given to the analyst, with the remaining means unrestricted.
\[
 \begin{array}{c|c|c}
 \text{face requiring small reports}&\mathcal G_J\ \text{(numerical)}
       &\text{revealed face (exact)}\\ \hline
 A_1&2.153&q_1(1)\,49/410\\
 A_2&2.153&q_1(1)/6\\
 \{0,1,2\}&1.004&q_1(1)\,191/2235
 \end{array}
\]
Here \(q_1(1)=4.5052415\ldots\). For clarity about the benchmark, the generalized least-squares estimator based on a known unbiased subset \(J\) has covariance \((\one^\top\Gamma_{JJ}^{-1}\one)^{-1} I_d/n\). The other observations can be removed by the independent padding argument in the proof. Within \(J\), the Gaussian residuals about this estimate are independent of it and of the target. Thus its central norm quantile is sharp for the revealed-face model.

The companion script \texttt{check\_multisource\_frontier.py} evaluates the middle column. Take \(T_*=4\). For \(I=V\) and a two-face list take \(p\) on \(A_1\) and \(1-p\) on \(A_2\). Solve \eqref{eq:ms-lmi} with the two joint profile constraints, the nominal diagnostic constraint \(N_{V,J}(H)\le1\), and \(H_{11},H_{22}\le16\). In the third row the nominal constraint is \(\mathcal W_{D^\top\Gamma D}(H)\le1\). For an interval \([l,u]\subset[0,1]\), evaluate this convex program at \(p'=u/(1+u-l)\). Its value times \(1+u-l\) bounds the maximum over the interval, by the same matrix inequality as in the grid argument. Bisect the interval with the largest bound until its excess over the largest value evaluated is at most \(0.00015\). Floating-point log-determinant solves give respectively lower and upper search values \(2.153178,\,2.153325\) for either \(A_i\), and \(1.004205,\,1.004349\) for the all-unbiased face (rounded). The maximizing proportions are approximately \(0.4961\) and \(0.4759\). Single-face lists and two-column subsets give at most \(\max(49/410,1/6)q_1(1)<0.751\), using the estimator for the one face in the list. The numerical values describe the optimization. The following analytic argument establishes the gap caused by hiding the unbiased label.

Let \(v=\operatorname{Var}(\varepsilon_0\mid\varepsilon_1,\varepsilon_2)=191/195\) for one row of noise with covariance \(\Gamma\). In two states, set the two auxiliary population means to \(a e_1\) and \(-a e_1\) respectively, in the original measurement units, and let the trusted target be either \(a e_1\) or \(-a e_1\). These states belong to \(A_1\) and \(A_2\). Conditional on the auxiliary observations the relevant residual is one Gaussian coordinate with variance \(v/n\) and means differing by \(2a\). The equal-prior testing error is \(\Phi(-a\sqrt{n/v})\). Take \(a^2=2v(1-\eta)L/n\) for fixed \(0<\eta<1\). This error exceeds \(e^{-L}\) eventually. If the nominal radius on either face were smaller than \(a\), joint success there excludes the other target from the ball, since the targets are distance \(2a\) apart. Testing by inclusion of the other target would have both errors at most \(e^{-L}\), by the other face's coverage guarantee. Letting \(\eta\downarrow0\) proves
\(\mathcal G_{A_i}\ge 382/195\) for both \(i\), strictly above both revealed-face constants. Their equality to each other in this example also follows analytically. A two-face list with both faces present automatically satisfies either single-face nominal constraint, since each feasible joint Gram cost contracts to its diagnostic cost. A list containing only one face falls below the testing bound.

There is a strict oracle gap on the all-unbiased face as well. Put \(v_*=(\one^\top\Gamma^{-1}\one)^{-1}\), \(q=q_\tau(1)\), and \(S_0=\tau\Gamma+(q-\tau)v_*\one\one^\top\). Then \(g_V(S_0)=qv_*\), \(\mathcal W_\Gamma(S_0)=1\), and \(h_V(S_0)=\tau D^\top\Gamma D\) has zero cost when all studies are unbiased. On a permitted face omitting \(j\), choose \(T=S_0-h e_je_j^\top\) in \eqref{eq:ms-profile} for small \(h>0\). Its trace penalty is zero. At \(h=0\),
\[
 \frac{d}{dh}\mathcal W_\Gamma(S_0-h e_j e_j^\top)
   =-\frac{(q-\tau)v_*}{2q}\{(\Gamma^{-1}\one)_j\}^2<0
\]
whenever the omitted study has nonzero generalized least-squares weight. Both auxiliary weights in \eqref{eq:ms-example} are nonzero. The joint face cost at \(S_0\) is therefore strictly below one. By continuity \(S_0+\epsilon\one\one^\top\) is feasible for small \(\epsilon>0\), has the same nominal diagnostic, and increases \(g_V\) by \(\epsilon\). This proves the strict third-row gap analytically.

For this very same covariance design the low-, critical- and high-dimensional results give the following limiting ratios of radii to the trusted-study radius. At least one of the two auxiliaries is valid throughout, and its identity is hidden. In each column the other bias is unrestricted.
\[
 \begin{array}{c|cc}
     & A_1\text{ valid} & A_2\text{ valid}\\ \hline
 d/L\to0 &1&1\\
 d/L\to1 &0.6913&0.6913\\
 d/L\to\infty &0.3457&0.4082
 \end{array}
\]
The first row follows from the disjoint-label construction in Theorem~\ref{th:lowsources}; the last row follows from \eqref{eq:oracleface}. Revealing the label gives \(7/\sqrt{410}\) and \(1/\sqrt6\), respectively, in every row. Thus exactly the same two registries can give no first-order radius gain when confidence is extremely demanding relative to dimension, a partial gain at \(d/L\to1\), and the entire revealed-label gain when \(d/L\to\infty\).

\subsection{Different covariance shapes across target directions}

The same calculation permits a fixed number of independent coordinate blocks. Within a block one may also observe a fixed number of correlated coordinates per replicate. This allows study covariance shapes whose eigenvectors differ from one another. In block \(r\), each study observes \(d_r\) rows of \(p_r\) coordinates, where \(p_r\) is fixed and \(d_r/L\to\tau_r>0\). The joint Gaussian noise in a row of all studies has known positive definite covariance \(\Gamma_r/n\) of size \((K+1)p_r\). Rows and blocks are independent. The target and biases are arbitrary arrays of these shapes. The same study label \(A\) is unbiased across all blocks. The squared target norm sums the squared entries over all blocks.

\begin{cor}\label{cor:ms-blocks}
In \eqref{eq:ms-front} replace \(S,H\) by tuples \((S_r)_r,(H_r)_r\). For retained \(I\), let \(G_r\) be the principal matrix of \(\Gamma_r\) on \(I\) and all its coordinates, and set
\(D_r=D\otimes I_{p_r}\), \(B_r=\one_k\otimes I_{p_r}\).
The common diagnostic is \(H_r=D_r^\top S_rD_r\) in each block. The joint cost of a face \(A\) and its nominal diagnostic cost are respectively
\[
  \sum_r \mathcal I_{G_r,\, A\times[p_r]}(S_r),
  \qquad
  \sum_r\mathcal I_{D_r^\top G_rD_r,\, (J\setminus\{0\})\times[p_r]}(H_r),
\]
using \(\tau_r\) in the \(r\)th cost, where \([p]=\{1,\ldots,p\}\). Cap each diagonal entry \(H_{r,jt,jt}\) by any fixed number strictly greater than
\(q_{\tau_r}(3)(D_r^\top G_rD_r)_{jt,jt}\), consistently across retained sets. For a convex combination of tuples \(\bar S_r=\sum_a p_a S_{a,r}\), the objective is
\begin{equation}\label{eq:ms-blockg}
   \sum_r \tr\!\left[(B_r^\top\bar S_r^{-1}B_r)^{-1}\right].
\end{equation}
At most \(1+(|I|-1)\sum_r p_r^2\) tuples of matrices are needed, with one common set of mixture proportions across blocks. The resulting maximum is the exact leading squared radius on each face, simultaneously attainable as in Theorem~\ref{th:ms-front}.
\end{cor}

\begin{proof}
Independence gives product Gram densities. Rotate the \(d_r\) rows separately in each block and use Lemma~\ref{lem:ms-profile} with \(kp_r\) columns. For a fixed label \(A\), the free mean vectors in different blocks can be chosen independently, giving exactly the sum of its costs. Delete a study when any of its difference columns exceeds its cap. The finite union of central bounds for an unbiased study again gives \(o(e^{-L})\). Bounds on each anchor column and all the retained differences give the compactness used above.

In block \(r\) an affine center has matrix weight \(W_r\) with \(B_r^\top W_r=I_{p_r}\). Its squared loss is \(\tr(W_r^\top S_rW_r)\). Minimization over \(W_r\) gives the \(r\)th term of \eqref{eq:ms-blockg} at \(S_r\). The minimax interchange uses the sum of these losses on the common tuple fiber. The affine weights have \((k-1)\sum_r p_r^2\) free scalar entries, giving the support bound by the gradient argument of Theorem~\ref{th:gram}. For fixed proportions the semidefinite inequalities are \(\bar S_r\succeq B_r Q_r B_r^\top\) with symmetric \(Q_r\), and the objective is to maximize \(\sum_r\tr Q_r\).

For the converse, average over translations of the whole target and the product of the orthogonal groups acting on the replicate rows in each block. Project each column of the sampled center offset onto that block's span of differences. These projections give exactly the affine weights above, with a joint conditional law depending only on the tuple of diagnostics. In all blocks simultaneously reflect the orthogonal complements of those spans. The two reflected squared errors average to the sum of the projected losses plus the sum of the squared off-span offsets. Thus at least one reflected report misses whenever the projected loss exceeds the claimed squared radius. The product-density argument on common diagnostic boxes and the independent padding of discarded studies now give the same unrestricted lower bound. Simultaneous interpolation uses \(S_r=\tau_rG_r\) in every block.
\end{proof}

Additional studies can give exactly the anchor radius even as \(K\) grows. Suppose in the first model that \(\Gamma_{0j}=\Gamma_{00}\) for every \(j\). The entire vector of contrasts \(X_j-X_0\) is then independent of \(X_0\). On the all-unbiased face its law is independent of \(\theta\). At every finite \(d,n,K\) and on every eligible face the exact minimax squared radius is
\(\Gamma_{00}\chi^2_{d,1-\delta}/n\), where \(\chi^2_{d,1-\delta}\) is the central quantile. The anchor attains this. For the lower bound put a \(N(0,t^2I_d)\) prior on the common target on the all-unbiased face. Given all observations its posterior covariance is \((t^{-2}+n/\Gamma_{00})^{-1}I_d\). For any reported ball of radius at most \(r\), its posterior mass is at most the mass of the radius-\(r\) ball about the posterior mean, by radial monotonicity. Letting \(t\to\infty\) gives the stated bound. For example, \(\Gamma_{00}=1\), \(\Gamma_{01}=\Gamma_{02}=1\), \(\Gamma_{11}=2\), \(\Gamma_{12}=3/2\), \(\Gamma_{22}=4\) give two correlated auxiliaries of different variances with this exact behavior. The general optimizations above assume a fixed number of studies and coordinate types.

\section{The complete configuration of several biases}\label{sec:allorbits}
With three or more studies, replacing the list of biases by their separate lengths can discard information about how they can be combined. We now compute the radius at every configuration, including sequences of arbitrarily large, possibly nearly canceling biases. Coverage is required at every bias configuration, with an always trusted anchor. In the critical regime this yields a single procedure for the continuum of configurations. Theorem~\ref{th:ms-front} handles the different experiment in which a promise about the number or identities of valid sources can restrict the \emph{coverage} obligation.

Subtract the anchor from the other studies and whiten their joint diagnostic noise. In units \(\sqrt{n/L}\), the centered errors are \(U=(U_0,U_D)\) with \(a\) anchor columns, \(k\) diagnostic columns, and independent Gaussian rows of covariance \(\Gamma/L\), where \(\Gamma_{DD}=I_k,\ \Gamma\succ0\). There are \(d\) rows and \(d/L\to\tau\in(0,\infty)\); \(a,k\) are fixed. The target is an unrestricted \(d\times a\) matrix with Frobenius loss, equivalently a Euclidean vector. The anchor errors have zero mean; the diagnostic mean matrix \(M\) is arbitrary. In the ordinary \(K\)-study application \(a=1,k=K\). Allowing groups of \(a>1\) correlated features per row includes study covariances acting in different directions. Set \(B=M^\top M\); if desired, the whitening can be undone by congruence to express \(B\) in the original bias coordinates.

Write \(\mathcal W_{v,G}\) for the central cost in Section~\ref{sec:multisource} with dimension parameter \(v\). For \(S\succ0\) put \(H=S_{DD}\),
\[
 I_{v,\Gamma}(S)=\min_{0\prec T\preceq S}
 \left\{\mathcal W_{v,\Gamma}(T)
       +\tfrac12\tr[\Gamma_{00}^{-1}(S-T)_{00}]\right\},
 \qquad
 g(S)=\tr(S_{00}-S_{0D}H^{-1}S_{D0}).
\]
Here \(0\) denotes the entire anchor block. Define the cost for an observed diagnostic Gram at a specified true bias Gram by
\begin{equation}\label{cfg:noncentral}
 N_{v,B}(H)=\min_{\substack{T\succ0,\,Y^\top Y+T=H\\M_1^\top M_1=B}}
       \left\{\mathcal W_{v,I}(T)+\tfrac12\|Y-M_1\|_F^2\right\}.
\end{equation}
One may take \(2k\) rows for \(Y,M_1\). This is a convex matrix optimization: replace the pair by its joint positive semidefinite Gram with diagonal blocks \(H-T,B\), and use half the trace of the sum of those blocks minus both off-diagonal blocks. Every such Gram is realizable in \(2k\) rows. In particular \(N\) is jointly convex in \(H,B\). On \(H\succ0,\ B\succeq0\) it is continuous, also as \(v>0\) varies locally. Indeed by row rotations fix \(M_1\) to be the principal square root of \(B\) padded by zero rows; the optimizing \(Y\) are bounded on compacts and \(T=H-Y^\top Y\) stays away from singularity on bounded costs. Fixed feasible choices of \(Y\) give the reverse continuity inequality. The same compactness argument gives continuity of \(I\) for nonsingular \(S,\Gamma\).

There is also a direct evaluation of the nominal cost. Its dual is
\[
 N_{v,B}(H)=\sup_{A\prec I/2}
 \{\tr(AH)+(v/2)\log\det(I-2A)-\tr[B A(I-2A)^{-1}]\}.
\]
In fact, writing \(Q=(I-2A)^{-1}\), the unique optimum solves \(H=vQ+QBQ\). It is
\[
 Q=2H^{1/2}\bigl[vI+(v^2I+4H^{1/2}BH^{1/2})^{1/2}\bigr]^{-1}H^{1/2}.
\]
The equation follows by substituting this expression and using the spectral decomposition of \(H^{1/2}BH^{1/2}\). To verify equality in the dual, subtract \(\tr[A(T+Y^\top Y-H)]\) from the objective of \eqref{cfg:noncentral} and minimize separately in \(T,Y\) for any fixed \(M_1\) of Gram \(B\). The minimizers \(T=vQ,\ Y=M_1Q\) satisfy the Gram constraint at the displayed \(Q\); thus both bounds coincide even when \(B\) is singular.

\begin{theorem}\label{th:allorbits}
Let \(R(B)\) be the smallest width bound for joint coverage and width on the entire orbit \(M^\top M=B\), among procedures honest for all \(M\). Define
\begin{equation}\label{cfg:value}
 \Phi_{\tau,\Gamma}(B)=
 \max_{S\succ0}\{g(S):I_{\tau,\Gamma}(S)\le1,\
                           N_{\tau,B}(S_{DD})\le1\}.
\end{equation}
The objective is concave and the constraints are convex. Uniformly over every positive semidefinite \(k\times k\) matrix \(B\),
\[
   \frac{n R(B)^2}{L}=\Phi_{\tau,\Gamma}(B)+o(1).
\]
One fully honest procedure attains this uniform bound without receiving \(B\). For any class that is a union of these orbits, the sharp value is the supremum of \(\Phi\) over that class, with the same uniform additive error. These conclusions also hold when the physical bandwidths and Gram eigenvalues diverge at arbitrary speeds. In the computation, a divergent eigenvalue removes its diagnostic \emph{linear combination}; other, bounded combinations of the same original sources can still contribute.
\end{theorem}

\begin{proof}
Here is a finite-sample confidence region for all means. Write \(m=a+k,\ h_0=2m,\ v=(d-h_0)/L\), taking \(d\ge h_0+m\). Rotate the rows so all diagnostic means are supported on the first \(h_0\) rows. The Gram \(S=U^\top U\) splits as \(Y^\top Y+T\) with \(T\) an independent central Wishart Gram from \(d-h_0\) rows. For the true means the cost \(I_{v,\Gamma}(S)\) is bounded by the sum of \(\mathcal W_{v,\Gamma}(T)\) and half the squared Frobenius norm of the whitened noise on the first rows. The bound follows from the quadratic minimization with the anchor coordinates fixed, exactly as in Lemma~\ref{lem:ms-profile}. The same assertion holds for \(N_{v,B}(H)\) on the diagnostic alone, with the true \(M\) a candidate in \eqref{cfg:noncentral}. Thus each cost is bounded in distribution by the following parameter-free pivot, with \(j=m\) or \(j=k\):
\[
 \mathcal W_{v,I_j}(W^\top W/L)+\chi^2_{h_0 j}/(2L),
\]
where \(W\) has \(d-h_0\) rows with independent standard normal entries and the two terms are independent. Let \(u_L\) be the maximum of one and the \(1-e^{-L}/2\) quantiles of these pivots for \(1\le j\le m\). Then \(u_L\to1\). For each fixed \(0<h<1\), the log moment of the exponential of \(hL\) times a pivot is \(o(L)\). To check the Wishart term, its density before exponentiation is proportional to \((\det T)^{-(j+1)/2}\exp[-L\mathcal W_{v,I_j}(T)]\). The moment is the ratio of the two normalizing integrals with \(L\) replaced in the exponent by \((1-h)L\) and \(L\), respectively. The Wishart gamma integral and Stirling's formula give logarithm \(O_{h,j}(\log L)\), as \(v\to\tau>0\). The chi-square factor contributes a constant. Markov's inequality and then \(h\uparrow1\) prove the assertion.

At the observed \(H\) maximize \(g(S)\) over the fiber \(I_{v,\Gamma}(S)\le u_L,\ S_{DD}=H\). Report its square root in physical units. Use the anchor plus a linear combination of diagnostic columns; the coefficient matrix on the diagnostics is \(-H^{-1}S^*_{D0}\) at a maximizer. The minimum linear loss at fixed \(S\) is the displayed Schur complement trace. Its supporting differential at \(S^*\) gives the upper bound on the loss across this convex fiber. An empty fiber may return radius zero, and singular \(H\) is a null event. On each bounded diagnostic region the fibers are compact: the anchor trace stays bounded by the central anchor marginal cost, and then the whole Gram is bounded, with the cost excluding singular limits. The marginal bound follows either by projection in Lemma~\ref{lem:ms-profile} or by minimizing the central Gaussian cost over the omitted covariance blocks. A measurable selection follows as in Section~\ref{sec:all-bias-profile}. A miss costs at most \(e^{-L}/2\), uniformly in \(M\). On the orbit \(B\), width is also bounded by maximizing over \(N_{v,B}(H)\le u_L\), whose complement costs at most \(e^{-L}/2\).

First let \(B_n\to B\) be bounded. The nominal-cost sublevels have uniformly bounded \(H\): in \eqref{cfg:noncentral} bounded cost bounds \(\|T\|\) and \(\|Y-M_1\|_F\), and \(B_n\) bounds \(\|M_1\|_F\). Compactness gives the upper limit \eqref{cfg:value}. For the lower limit interpolate any maximizing matrix toward \(S^\circ=\tau\Gamma+\operatorname{diag}(0,B)\), where both costs vanish. This produces a common diagnostic with both costs strictly below one and the objective arbitrarily close to its maximum. The joint lower density at such a matrix comes from Lemma~\ref{lem:ms-profile}. The nominal diagnostic lower density follows from the same Gaussian integration, now fixing the mean factor to the padded square root of \(B_n\). Integrate about an optimizing \(Y\) from \eqref{cfg:noncentral}; the remaining \(T\) is positive definite and its local Wishart density gives the central term. Uniformity on a sufficiently small fixed neighborhood follows by continuity. Translation averaging, simultaneous row rotations and reflection through the observed diagnostic span now rule out any smaller width, exactly as for \eqref{ap:main}. Reflection acts on all anchor columns at once and uses the Frobenius parallelogram identity. This proof also gives bounded-parameter continuity of \(\Phi\) as \(\Gamma,\tau,B\) vary locally: compactness gives the upper limit and the strict interpolation gives the lower. It applies along converging sequences of positive definite designs.

We detail the unbounded case to avoid imposing any condition on the logarithm of the bias norm. Rotate the whitened diagnostics to diagonalize \(B_n\); the transformation preserves the loss and both the procedure's fiber value and the program by congruence. Along a subsequence the rotations converge. Split the diagnostic coordinates into \(F\), whose eigenvalues converge to finite limits \(B_F\), and \(H'\), whose eigenvalues tend to infinity. In this paragraph \(H'\) denotes an index set. The limit on this subsequence is the value \(\Phi_F(B_F)\) for the reduced experiment keeping the anchor and only the diagnostic coordinates \(F\), with the corresponding limiting covariance. An empty \(F\) gives the sharp trusted Gaussian value.

For the upper bound the full fiber value never exceeds the reduced value at the retained diagnostic Gram, evaluated at the same \(v,u_L\). Indeed \(g\) can be bounded by using only the retained regressors, and the full joint cost dominates its marginal cost. For the latter, project a feasible \(T\) and use contraction of its central cost under taking a principal block. To see the contraction, extend any prescribed marginal covariance by taking the conditional regression and conditional covariance of the reference Gaussian; this minimizes the full Gaussian covariance cost at the marginal cost. Equivalently, diagonal block Schur decomposition gives the same inequality directly. The nominal cost also contracts by projection in \eqref{cfg:noncentral}. The reduced target Gram is bounded, giving the desired upper bound both for the realized procedure and for the deterministic program.

For the reverse inequality fix \(b>0\) and replace all divergent eigenvalues by \(b\). Denote the resulting bounded matrix by \(B_n'\preceq B_n\), eventually. Any procedure for the full orbit gives a procedure on \(d-k\) rows with nominal Gram \(B_n'\): append \(k\) independent rows with known zero target and known diagnostic mean having Gram \(B_n-B_n'\), jointly simulating their noises. Project the reported center back onto the original rows, with the same radius. All off-orbit states are covered by unrestricted honesty. The dimension ratio of the smaller experiment still tends to \(\tau\). Thus the limiting lower bound is the full program for \(\operatorname{diag}(B_F,bI)\) at the limiting rotated covariance. The deterministic program itself is nondecreasing in \(B\) under Loewner order: append the same positive semidefinite increment to the diagnostic block of \(S\), which can only increase \(g(S)\) and leaves the bound on the full joint cost unchanged. For the nominal cost append the same increment to the two diagonal blocks and both cross blocks of the joint Gram of \(Y,M_1\) in \eqref{cfg:noncentral}. This preserves the quadratic noise cost and positive semidefiniteness. It consequently suffices to send \(b\to\infty\).

Take a strictly feasible reduced matrix \(S_r\) with \(r\) indexing all retained columns, including the anchor. Use a central optimizer \(T_r\) in its joint cost. With \(P=\Gamma_{rr}^{-1}\Gamma_{rH'}\) and \(\Lambda=\Gamma_{H'H'}-\Gamma_{H'r}P\), set
\[
 T_{\rm full}=
 \begin{pmatrix}T_r&T_rP\\P^\top T_r&\tau\Lambda+P^\top T_rP\end{pmatrix},
 \qquad S_{\rm full}=T_{\rm full}+\operatorname{diag}(S_r-T_r,bI).
\]
The central cost is unchanged by this conditional extension, as is the anchor penalty. The Schur complement loss converges to \(g(S_r)\), since the extra cross blocks are bounded and the new diagnostic corner is \(bI+O(1)\). It remains to realize its nominal diagnostic cost at the specified full Gram. Start from minimizing factors \(Y_F,M_F\) and \(T_0\succ0\) for the retained diagnostic block. On new, orthogonal rows put \(M_{H'}=\sqrt b I\) and \(Y_{H'}=(H_{H'H'}-\tau I)^{1/2}=\sqrt b I+O(b^{-1/2})\), where \(H\) is the diagnostic block of \(S_{\rm full}\). Extend \(Y_F\) on these new rows by \(E=Y_{H'}^{-\top}H_{H'F}=O(b^{-1/2})\), and extend \(M_F\) by zero. Use \(\operatorname{diag}(T_0-E^\top E,\tau I)\) for the central diagnostic Gram. It is positive definite for large \(b\), all the observed and mean Gram constraints now hold exactly, and the central diagnostic cost changes by \(o(1)\) because the whitened diagnostic covariance is the identity. The added squared noise cost is also \(o(1)\). The construction uses at most \(2k\) factor rows and works with empty \(F\). The full tuple is therefore feasible for all sufficiently large \(b\). The same construction accommodates unequal divergence rates directly. Replace \(bI\) by the actual strong block \(B_{H',n}\) and \(\sqrt b I\) by its principal square root. For a bounded symmetric perturbation \(E_0\),
\[
 \|(B_{H',n}+E_0)^{1/2}-B_{H',n}^{1/2}\|_F
 \le\frac{\|E_0\|_F}
 {\sqrt{\lambda_{\min}(B_{H',n}+E_0)}+\sqrt{\lambda_{\min}(B_{H',n})}}
 =o(1).
\]
This follows by solving the Sylvester equation for the difference of the two square roots. The reduced covariance and bounded eigenvalues converge along the chosen subsequence, so strict feasibility persists by continuity. Thus the deterministic limit also holds for the actual strong block irrespective of its condition number. Approaching the reduced optimum proves the claimed deletion limit. The bounded and unbounded arguments cover a further subsequence of every sequence of Gram matrices, proving uniformity.
\end{proof}

The natural bounded coordinate for the entire parameter space is \(C=(I+B)^{-1}\). At a singular limit \(C_*\), the retained diagnostic space is \(\operatorname{range}C_*\); its finite bias Gram there is \((C_*|_{\operatorname{range}C_*})^{-1}-I\). The deletion proof therefore gives a continuous extension of the value function to \(0\preceq C\preceq I\), jointly in \(\tau\) and positive definite \(\Gamma\) locally. Indeed every subsequence of eigenbases has a convergent subsequence, and any two limiting bases differ only by orthogonal transformations within repeated eigenspaces; congruence leaves the reduced value invariant. In particular a congruence \(B\mapsto P^\top B P\) with \(P\to I\) changes the critical constant by \(o(1)\) uniformly in \(B\succeq0\). The identity
\[
 (I+P^\top B P)^{-1}
 =P^{-1}(P^{-\top}P^{-1}+B)^{-1}P^{-\top}
\]
and the resolvent identity bound the change in \(C\) by \(O(\|P-I\|_{\rm op})\) independently of \(\|B\|_{\rm op}\).

For two scalar-column studies of unequal variances or with correlated errors this theorem gives the entire norm profile at \(d/L\to\tau\) after rescaling the diagnostic norm by its known variance. For multiple studies with a guarantee of unrestricted coverage, optimizing \eqref{cfg:value} over the allowable true Gram matrices describes classes specified by lengths, by a subset of exactly unbiased columns, or by constraints on relative angles.

Several independent groups of replicated features are also possible. Suppose there are fixed numbers of groups and anchor and diagnostic columns per group, with \(d_j/L\to\tau_j>0\). Whiten diagnostics within each group. Replace the objective by \(\sum_j g(S_j)\), the two cost constraints by sums of the corresponding costs with parameter \(\tau_j\), and \(B\) by the tuple of true diagnostic Grams. The proof uses the sum of independent pivots with the same log moment bound, and one simultaneous reflection in all row groups. The typical strictifying tuple is \(S_j^\circ=\tau_j\Gamma_j+\operatorname{diag}(0,B_j)\). In the unbounded case diagonalize and pad within each group and sum the unchanged costs. Thus the same uniform conclusion holds with arbitrary relative study eigenspaces in each replicated group.

\section{The bias length at which the reliable source is identified}
\label{sec:labelbias}

Suppose one of two registries is reliable. Theorem~\ref{th:ms-front}
takes the worst bias of the other registry. We now hold its actual
length fixed while continuing to require coverage whichever registry
is reliable. At a particular bias length, the two explanations for the
data cease to overlap at the prescribed confidence level. The radius can
drop discontinuously there. Even keeping the scaled bias length fixed,
two sequences with the same limiting dimension-to-confidence ratio can
then have different minimax radii.

Use the three-study Gaussian experiment of Section~\ref{sec:multisource}
with any fixed \(\Gamma\succ0\) and faces \(A_i=\{0,i\}\), \(i=1,2\).
On face \(i\), write \(f=3-i\) for the other registry and
\(B=n\|b_f\|^2/L\). Let \(W_{i,n}(B)=nR_{i,n}(B)^2/L\), where the
joint width and coverage requirement is imposed at every translation and
orientation on this exact sphere, and coverage is imposed throughout
\(\Theta_{A_1}\cup\Theta_{A_2}\). The separate infimum at each sphere
allows its designer to know \(i,B\). Our attaining procedure receives
neither. Throughout this section \(v>0\) is a dimension parameter and
\(\tau\) denotes its limiting value. The formulas use squared radii.

\subsection{The radius on either side of the change in labels}

Let \(D=(e_1-e_0,e_2-e_0)\), \(C=D^\top\Gamma D\), and let \(H\) be
the observed Gram of the two differences in units \(\sqrt{n/L}\).
For a symmetric matrix \(A\), put \(K=C^{1/2}AC^{1/2}\).
The log moment generating function divided by \(L\) of
\(L\mathop{\rm tr}(AH)\), on a sphere with bias in column \(f\), is
\[
 \Lambda_v(A;B,f)=-\tfrac v2\log\det(I-2K)
 +B e_f^\top C^{-1/2}K(I-2K)^{-1}C^{-1/2}e_f,\qquad K\prec I/2,
\]
with \(v=d/L\). Denote its convex conjugate in \(A\) by \(N_{v,i}(H,B)\).
It is the whitened cost in \eqref{cfg:noncentral}. In particular it is
jointly convex in \(H,B\). Write \(J_{v,i}(H)=\min_{B\ge0}N_{v,i}(H,B)\).
This is the diagnostic cost \eqref{eq:ms-profile} for face \(i\).
Its sublevel consists of observations that some bias on that face can
produce at the specified exponential cost.

The largest squared bias on face \(i\) still compatible with the
other label at unit cost is the convex optimization
\begin{equation}\label{lb:contact}
 B_i^*(v)=\max\{B:\ N_{v,i}(H,B)\le1,\ J_{v,f}(H)\le1
                         \text{ for some }H\succ0\}.
\end{equation}
For fixed \(H\), call \(\mathcal F_{v,j}(H)\) the full three-column slice
in \eqref{eq:ms-front} for the single face \(A_j\), without column
deletion. Its projection is exactly \(J_{v,j}(H)\le1\). This follows by
extending the diagnostic Gaussian by its conditional Gaussian law at
its typical residual mean and covariance. Equivalently, transform the
first observation to the all-study generalized least-squares estimate,
whose noise is independent of the differences. Extend the central Gram
by its independent typical variance and the mean factor by the true
mean of that estimate. These extensions preserve the diagnostic cost.

Let \(F_{v,i}(B)\) be the sharp value if label \(i\) is revealed and
coverage is required on its whole face. It equals the maximum of
\(g(S)=(\one^\top S^{-1}\one)^{-1}\) over
\(S\in\mathcal F_{v,i}(H)\), \(N_{v,i}(H,B)\le1\).
This also follows by the single-face version of the proof below.
For lengths for which both explanations remain possible define
\begin{equation}\label{lb:mixed}
 M_{v,i}(B)=
 \max_{\substack{N_{v,i}(H,B)\le1,\ 0\le p\le1\\
                  S_1\in\mathcal F_{v,1}(H),\ S_2\in\mathcal F_{v,2}(H)}}
 g\{pS_1+(1-p)S_2\}.
\end{equation}
An empty maximum has value \(-\infty\). For fixed \(p\) this is a convex
optimization of fixed dimension. The one-dimensional outer maximization
admits the interval bounds of Section~\ref{sec:multisource}.

\begin{theorem}\label{th:labelbias}
For every positive definite design and \(0<\tau<\infty\),
\(0<B_i^*(\tau)<\infty\). On sequences \(d/L\to\tau\), \(B_n\to B\)
away from the contact, the limit of \(W_{i,n}(B_n)\) is
\begin{equation}\label{lb:curve}
 \begin{cases}
 \max\{F_{\tau,i}(B),M_{\tau,i}(B)\}, & 0\le B<B_i^*(\tau),\\
 F_{\tau,i}(B), & B>B_i^*(\tau).
 \end{cases}
\end{equation}
At \(B=\infty\) the second line means \(q_\tau(1)s_i\), with
\(s_i=(\one^\top\Gamma_{A_i A_i}^{-1}\one)^{-1}\).
At \(B=B_i^*(\tau)\) the second line holds if
\(|d-\tau L|+L|B_n-B_i^*(\tau)|=O(1)\).
One honest ball attains these statements on both faces. Convergence is
uniform on compact subsets separated from the contacts and extends to
arbitrarily large biases. The left limit at contact is the maximum of
the two closed optimizations there.
\end{theorem}

\begin{proof}
For finite \(B\), a bounded nominal cost keeps \(H\) in a compact subset
of the positive definite cone. In the Gaussian mean-factor representation
of \eqref{cfg:noncentral}, bounded cost bounds the central matrix \(T\)
above and away from zero and bounds the noise in the factor \(Y\).
For \(B\) on a compact set this also bounds its mean \(M\).
The full Gram slices above a bounded \(H\) are compact by the anchor
marginal bound in the proof of Theorem~\ref{th:ms-front}.
The infimum in \(J\) is attained and is continuous on positive definite
compact sets. In fact for the rank-one mean it has the explicit formula
given below in \eqref{lb:radial}. The same formula, or the differential
of the strictly convex Gaussian log moment, shows that \(N(\cdot,B)\)
is strictly convex and differentiable. Its optimizing tilt is unique
and interior by the equation \(H'=vQ+QB'Q\) in whitened coordinates
from Section~\ref{sec:allorbits}.

In \eqref{lb:contact} the nominal bias column is an unbiased
diagnostic under the competing label. Its observed length is at most
\(\sqrt{C_{ff}q_v(1)}\) under that cost constraint.
Under the nominal cost constraint its distance from its mean is at most
the same number in the factor representation. To verify the latter bound
in any direction \(u\), put \(t=u^\top Tu/(u^\top Cu)\) and
\(z=\|(Y-M)u\|^2/(u^\top Cu)\).
The cost dominates \(\phi_v(t)+z/2\ge\phi_v(t+z)\).
Thus \(B_i^*(v)\le4C_{ff}q_v(1)\). A strictly feasible pair exists
for small \(B\), using \(H=vC\) and continuity. Compactness gives a
maximizer. Joint convexity and interpolation toward \((vC,0)\) show
that every \(B<B_i^*(v)\) is feasible with both costs strictly below
one, including \(B=0\). At the greatest \(B\) both costs equal one.
If one were slack, a small interpolation in \(H\) toward the zero of
the other cost would make both strict, allowing a larger \(B\).
Strict convexity of \(N(\cdot,B)\) then implies a unique contact \(H_*\).

For \(B<B_i^*(\tau)\), choose a strictly feasible common diagnostic
at this same \(B\). Lift it on both faces to joint Grams with costs
strictly below one, using the cost-preserving extension above. Interpolate
any optimizing pair in \eqref{lb:mixed} toward these lifts. This keeps the
diagnostic common, makes all three inequalities strict, and changes the
loss continuously. The lower density in Lemma~\ref{lem:ms-profile}
therefore holds on a fixed joint neighborhood on each alternative face.
On the nominal sphere the diagnostic density has the same local lower
bound at its own cost. Fix its mean factor at a padded square root of
the prescribed Gram for \(B_n\) and integrate the Gaussian factor and
central Wishart density over a small neighborhood of a minimizing
factor as in Theorem~\ref{th:allorbits}. The translation averaging,
row rotation and reflection in the proof of Theorem~\ref{th:ms-front}
give the lower bound \(M_{\tau,i}(B)\) for every randomized ball.
Restricting coverage to face \(i\) gives the separate lower bound \(F\).
For the single-face optimization strict interpolation always works at
the nominal typical Gram. All these arguments apply along convergent
sequences. At contact, interpolation of all the Grams toward the central
typical ones, now scaling \(B\) by the same proportion, proves the
asserted left limit. Compactness gives the reverse inequality.

For the upper bound, retain all three columns. At the observed \(H\)
choose weights minimizing the largest loss over the union of the two
joint slices, using the calibrated cutoffs of
Theorems~\ref{th:ms-front} and~\ref{th:allorbits}. On a fixed sphere
add the nominal event \(N(H,B_n)\le1+o(1)\) when bounding its width.
The nominal cutoff is a proof device, so the procedure does not take
the bias length as input. Each joint or nominal test uses a fixed
fraction of the failure budget. The mean-factor pivot in
Section~\ref{sec:allorbits} controls the nominal test uniformly in
\(B_n\). On the event where the true joint and nominal costs pass, the
true branch is present. If both branches are present, convexity within
each branch groups every mixture into the two matrices of
\eqref{lb:mixed}. If only the true branch is present the value is
bounded by the single-face optimization. Compactness gives the upper
bound in the first line and, in the absence of overlap, the second.
Empty slices may return the whole space.

The boundary itself requires using the actual confidence level. The
two diagnostic sublevels in \eqref{lb:contact} have disjoint interiors
at \(B=B_i^*(\tau)\). Separate them by a supporting hyperplane at \(H_*\).
The normal cone rule for a convex sublevel with strictly feasible
points supplies the two opposing normals
\[
 A=\nabla_H N_{\tau,i}(H_*,B_i^*),\qquad -tA\in\partial J_{\tau,f}(H_*),
 \qquad t>0 .
\]
They are nonzero. Put \(h=\tr(AH_*)\). Identify \(i\) as reliable
on the side \(\tr(AH)\le h\). On the nominal sphere the Chernoff tilt
for failure to identify \(i\) is \(A\), with exponent
\(h-\Lambda_\tau(A;B_i^*,f)=1\). On the competing face the tilt is
\(-tA\). Since \(J_{\tau,f}\) is the infimum of the fixed-length
costs, its conjugate is \(\sup_{b\ge0}\Lambda_\tau(-tA;b,i)\).
The supporting equality bounds the cumulant for every competing
length and gives error exponent at least one. Both tilts are in the
interior of their Gaussian moment domains. Moreover the coefficient
of \(B\) in \(\Lambda_\tau(A;B,f)\) is strictly negative. The central
mean \(H=\tau C\) is interior to the competing sublevel and
\(\tr(A\tau C)>h\), while \(\Lambda_\tau(A;0,f)\ge\tr(A\tau C)\).

Both tail bounds have a prefactor \(O(L^{-1/2})\), uniformly in the
competing mean. Under the tilted Gaussian law rotate the mean onto the
first row. In the other \(d-1\) rows one nonzero eigenvalue of the
tilted quadratic form supplies a constant times \(\chi^2_{d-1}\)
independent of the other summands. Its density has supremum
\(O(d^{-1/2})\) by Stirling's formula. Convolution preserves that bound
for the tilted density of \(L\tr(AH)\), or of \(L\tr(-tAH)\).
Integration against \(e^{-x}\) over \(x\ge0\) proves the prefactor.
Changes \(d-\tau L=O(1)\) and \(L(B_n-B_i^*)=O(1)\) introduce only
bounded factors. Hence the error of the comparison at contact is
\(o(e^{-L})\) on either side, also at larger nominal biases.

For a rule depending only on the data and the design, compute the
contact and supports at \(v=d/L\). Compactness and strict interpolation
give continuity of the contact,
and uniqueness gives continuity of \(H_*\). The competing cost is
differentiable by \eqref{lb:radial}, so both nonzero gradients and their
ratio are consequently continuous. The tilted density bounds are
uniform over nearby \(v\). To see local Lipschitz continuity of the
contacts, observe that on compact positive definite sets the costs change by \(O(|\Delta v|)\)
by the Gaussian formulas. Mixing with the central pair gives a margin
proportional to the proportion mixed, at a proportional cost in \(B\).
Applying this comparison in both directions gives the claim.
Thus the data-dependent-dimension calibration retains the contact
conclusion under the stated \(O(1)\) perturbations.

Run this comparison for each label. When it selects a label, its
single-face honest ball is eligible. The union-slice ball is always
eligible. Use the eligible ball of smallest radius. A union bound over
the original balls and false selections gives full coverage and the
claimed joint widths after allocating fixed shares of \(\delta\).
For finite-sample calibration multiply the Chernoff bound by the
supremum of the scaled central chi-square density in the tilt argument,
capped at one. Use the threshold giving the allocated false-selection
probability under this bound. This shifts \(h\) by
\((\log L)/(2tL)+O(1/L)\) towards the competing region, improving
power while preserving coverage. For the single-face
rule, reduce \(X_0,X_i\) to their generalized least-squares estimate
and their centered difference. Residualizing the remaining diagnostic
on this difference leaves a scalar diagnostic Gaussian column with
mean \(b_f\), independent of the discarded difference. Theorem
~\ref{th:allorbits} gives the claimed values along unbounded sequences,
and the lower bound by revealing the label applies as before.
The numerical implementation also makes this pair estimate's usual
Gaussian ball eligible when its label is selected. An additional
selection test compares the norm of the other registry's difference
from the trusted study with its central chi-square quantile. All
reports and comparisons share a fixed total failure budget.
Subsequence compactness establishes the uniform assertions away from
the contacts.
\end{proof}

\begin{cor}\label{cor:labels-nested}
If the width guarantee on face \(i\) is required for all
\(n\|b_f\|^2/L\le B\), its sharp normalized squared radius, uniformly
for \(0\le B<\infty\) whenever \(d/L\to\tau\), is
\[
 E_{\tau,i}(B)+o(1),\qquad
 E_{\tau,i}(B)=\sup_{0\le b\le B}
                  \max\{F_{\tau,i}(b),M_{\tau,i}(b)\}.
\]
The same ball attains both nested profiles. The closed value of \(M\)
can be included at contact in this formula.
\end{cor}

\begin{proof}
For the upper bound take any sequence of squared allowances converging
in \([0,\infty]\) and any sequence of true squared lengths below them.
At bounded lengths the joint and nominal pivot bounds with closed
constraints give, by compactness, at most the displayed supremum,
also for a subsequence approaching contact at any speed. At divergent
lengths the label selection and the revealed-face rule give \(q_\tau(1)s_i\).
These bounds hold for the joint failure after the fixed budget
allocations in Theorem~\ref{th:labelbias}. For the lower bound a nested
class contains any fixed smaller sphere eventually. Every value of
the closed optimization at a positive right endpoint can be approached
from below: mix the diagnostics and joint matrices with their central
typical values and scale the squared bias by the same proportion.
Use continuity for the revealed branch and include zero separately.
Compactness gives the reverse semicontinuity of the running supremum.
It is consequently continuous on the compactified interval, including
infinity by boundedness and monotonicity. The subsequence argument
proves uniformity for the minimax and the attaining procedure.
\end{proof}

\subsection{Least favorable bias lengths}

In the three-study example, the maximum occurs over an interval of
bias lengths. The rule has to protect against two different targets
on the same observed differences, and a range of true bias lengths can
produce the observations giving that maximum.

Two scalars suffice to recover the maximizing bias lengths. Put
\[
 h_f=e_f^\top C^{-1}e_f,\qquad z_f=e_f^\top C^{-1}HC^{-1}e_f .
\]
Define
\[
 A_v(x)=\max_{-1<t<1}\{xt+(v/2)\log(1-t^2)\},\qquad
 J_v^+(y)=\phi_v(y)\one_{\{y>v\}}.
\]
Then
\begin{equation}\label{lb:radial}
\begin{split}
 N_{v,i}(H,B)&=\mathcal W_{v,C}(H)+Bh_f/2-A_v(\sqrt{Bz_f}),\\
 J_{v,i}(H)&=\mathcal W_{v,C}(H)-J_v^+(z_f/h_f).
\end{split}
\end{equation}
To compute the density relative to the central Gram law, rotate the
mean uniformly on its orbit. For a uniform spherical direction \(U\)
the likelihood ratio becomes
\[
 e^{-LBh_f/2}\mathbb E\exp(L\sqrt{Bz_f}\,U_1).
\]
The density of \(U_1\) is proportional to \((1-t^2)^{(d-3)/2}\).
Integration gives the stated log limit, also at zero. Optimizing first
over \(\sqrt B\) and then over \(t\) gives the second line.
The minimizing squared bias is \((z_f-vh_f)_+/h_f^2\).

Let \(\mathcal H_{\max}\) be the maximizing diagnostics in
\eqref{lb:mixed} with the nominal constraint deleted, retaining both
faces, and denote the maximum by \(m\). Compactness follows because
each difference column is unbiased on one of the two faces, so its
diagonal is bounded by \(C_{jj}q_v(1)\). The full Gram bounds used
above then apply. If \(m>\max_j s_jq_v(1)\), single-face values lie
strictly below \(m\). Each \(H\in\mathcal H_{\max}\) gives the closed
interval
\begin{equation}\label{lb:peakset}
 \mathcal B_i(H)=\{B\ge0:\ \mathcal W_{v,C}(H)+Bh_f/2
                            -A_v(\sqrt{Bz_f})\le1\}.
\end{equation}
On the canonical sequence \(d=vL+O(1)\), the exact set of global
maximizers, whenever this union has a member below contact, is
\(\bigcup_{H\in\mathcal H_{\max}}\mathcal B_i(H)\cap[0,B_i^*(v))\).
This follows by attainment in \eqref{lb:mixed} in both directions.
The scalar interval endpoints can be found by root finding on either
side of the minimizing squared bias. This description keeps distinct
the worst face value, the set of bias lengths that attain it, and the
contact where the competing label becomes statistically identifiable.

\begin{cor}\label{cor:labels-shape}
For \eqref{eq:ms-example} and \(v=1\), the sharp curve on either face
is nondecreasing up to one closed interval of global maxima, then
nonincreasing up to its left limit at contact. Its maximum lies in
\([2.153172433,2.153209613]\). The following intervals enclose the
two ends of the plateau and the contact, in units of \(c=\sqrt B\).
\[
 \begin{array}{c|cc|c}
 \text{reliable registry}&\text{left endpoint}&\text{right endpoint}
             &\sqrt{B_i^*(1)}\\ \hline
 1 &[2.4516,2.4816]&[2.9830,3.0002]&[3.14935336,3.14935337]\\
 2 &[2.2247,2.2513]&[2.8092,2.8235]&[2.91066820,2.91066821]
 \end{array}
\]
The two plateaus overlap. Requiring the width bound on either label
at the same bias length gives the maximum of the two curves, with
one global maximizing interval. This common bound has a single jump,
at \(\sqrt{B_1^*(1)}\). Its value there is \(F_{1,2}(B_1^*(1))\).
The nested-class radius on each face
follows its increasing part and stays at the peak thereafter.
\end{cor}

\begin{proof}
Change coordinates to the anchor and its two differences, of covariance
\(G\). A joint Gram has anchor diagonal \(x\), cross column \(z\), and
diagnostic block \(H\), with \(g=x-z^\top H^{-1}z\). For any pair
at a common \(H\), \(g(pS_1+(1-p)S_2)\) is quadratic in \(p\) with
quadratic coefficient \(-\Delta=-(z_1-z_2)^\top H^{-1}(z_1-z_2)\).
The anchor constraint gives \(\Delta\le4q_1(1)<19\). Every global
maximizing weight is interior because the pure values are at most
\(q_1(1)\max_i s_i<0.752\). Moving a globally maximizing pair to the
midpoint of its weight cell of length \(1/400\) costs at most
\(19/(4\cdot400^2)\).

Here are the rational certificates used in this proof. For a proposed
weight vector \(w=(1,w_D)\) and symmetric matrix \(E\), upper bound
the midpoint value plus \(\tr(EH)\) by splitting \(E=E_1+E_2\), with
\(p_1=p,p_2=1-p\). Let \(P_j\) be half the inverse of the clean
principal block of \(G\), padded by zeros. Put
\[
 U_j=(p_jww^\top+\operatorname{diag}(0,E_j)-e_jI)/\lambda_j,
 \qquad e_j\ge0,\quad\lambda_j>0 .
\]
If \(U_j\preceq P_j\) and \(G^{-1}-2U_j\succ0\), an upper bound is
\[
 \sum_{j=1}^2\{\lambda_j[1-\tfrac12\log\det(G(G^{-1}-2U_j))]+15e_j\}.
\]
Indeed \(\tr S_j\le q_1(1)(1+C_{11}+C_{22})<15\) by the clean
marginals, and \(\tr(U_j(S_j-T_j))\le\tr(P_j(S_j-T_j))\).
Maximization of the remaining central Gaussian conjugate gives the
display. A rational primal witness supplies the lower bound on the peak.
Taking \(E=0\) excludes all but one weight cell. Both signs of each
diagnostic coordinate functional on that cell enclose \emph{every}
globally maximizing \(H\) in
\[
 \begin{aligned}
 H_{11}&\in[2.933814,2.958333],& H_{22}&\in[3.303556,3.334844],\\
 H_{12}&\in[-0.924374,-0.901094].
 \end{aligned}
\]
At \(c_1^0=2.73\) on face 1 and \(c_2^0=2.53\) on face 2, the nominal
cost at all eight vertices is strictly below one. Convexity extends the
bound to the box. All the intervals \eqref{lb:peakset} on a given face
therefore contain the same interior length. Their union is an interval.
Compactness makes it closed. Vertex bounds and supporting planes at
the box center give the endpoint enclosures above. Strict diagnostic
witnesses at \(c=3.10,2.87\) place both plateaus below contact.
For contact itself, rational candidate diagnostics and positive normal
multipliers give upper bounds on \(B\) by summing the two supporting
inequalities. Mixing with the central pair gives the lower bounds.

To establish monotonicity on the entire overlap interval, first fix
\(p=1/2\) in \eqref{lb:mixed}. The optimum is concave in \(B\).
A primal witness at zero gives a value greater than \(0.98\). At
contact, the two typical full Gram lifts already give more than \(1.7\)
at this same weight. To verify the latter bound, use the contact box
from the supporting inequalities. The central cost has Hessian at
least \(1/(2\cdot11^2)\) in squared Frobenius norm when \(\tr H<11\),
and the angular contribution to \(N\) is convex in \(H\). Thus the slack
and gradient residual of the summed supporting inequalities also
bound the distance to the true contact diagnostic. In a typical lift
with mean length \(\sqrt b\) in column \(j\), the projection of that
mean on the observed diagnostic plane is
\[
 \frac{2b}{1+\sqrt{1+4b z_j}}\,ZC^{-1}e_j,\qquad Z^\top Z=H.
\]
This follows by maximizing the spherical tilt in \eqref{lb:radial}.
Conditional on its axial coordinate all remaining directions are
uniform, giving zero projection on the other fixed diagnostic
direction in the limit. The squared perpendicular norm tends to \(b\)
minus the squared norm of the displayed projection. The independent
all-study noise contributes \(s=(\one^\top\Gamma^{-1}\one)^{-1}\)
to the squared loss. Equivalently these same lifts follow from the
minimizing noncentral factors in \eqref{cfg:noncentral}. Use
\(b=B_i^*\) for the actual label and \(b=(z_j-h_j)_+/h_j^2\) for the
competing label. Projecting the difference of the two fitted centers
on the observed external difference gives the stated lower bound,
verified with rational intervals.

Concavity now gives \(M_{1,i}(B)>0.98\) throughout the overlap.
This exceeds the pure values. For any optimizing pair put
\(a=g(S_1)<0.539,\ b=g(S_2)<0.751\), and write \(m_0\) for its
value at its maximizing weight. The quadratic identity gives
\(m_0=a+(1-p)^2\Delta=b+p^2\Delta\), so
\(p/(1-p)=\sqrt{(m_0-b)/(m_0-a)}\). Thus every active weight is in
\([0.30,0.62]\). For each such \(p\), the separate certificate encloses
all maximizing diagnostics of the free program at that weight and
checks \(N_{1,i}(H,(c_i^0)^2)<1\) on the box. It uses 32 weight
intervals. On each cell \([l,r]\), the objective at an intermediate
weight is bounded above by linear interpolation of the endpoint
upper bounds plus \(19(r-l)^2/4\). A common primal tuple gives a
concave quadratic lower bound on the same cell. The six coordinate
perturbations then enclose the maximizers as above. The verified
upper bounds on the nominal costs are \(0.914305\) and \(0.860109\).
For fixed \(p\) the constrained value is concave in \(B\) and achieves
its free maximum at \((c_i^0)^2\). It is nondecreasing before this
point and nonincreasing afterwards. Maximizing over the active
weights preserves both inequalities. The claims for a hidden nominal
label and for nested classes follow by simultaneous attainment and
Corollary~\ref{cor:labels-nested}. The second contact falls strictly
inside the first registry's plateau. Between the two contacts the first
curve exceeds \(0.98\) and the second is below \(0.752\).
At and beyond the first contact the second revealed curve is the larger
one. To verify this, use its unwhitened pair estimate and residual
diagnostic, of covariance \(\left(\begin{smallmatrix}s_2&k\\k&V
\end{smallmatrix}\right)\), with \(s_2=1/6,\ k=-11/80\), \(V>0\). Put
\(q=q_1(1)\). A central Gram at anchor diagonal \(q s_2\) and typical
conditional regression has cross entry \(qk\), diagnostic diagonal
\(V+(q-1)k^2/s_2\), and cost one. Increase only its diagnostic diagonal
to \(V+B\). The joint cost remains at most one, and the diagnostic is
typical on the prescribed sphere. For \(B\ge8\) this gives
\[
 F_{1,2}(B)\ \ge\ q s_2-\frac{q^2 k^2}{V+B}
 >0.70>0.539>F_{1,1}(B).
\]
Continuity between the contacts follows from convex interpolation
at a strictly feasible common diagnostic. Thus the first face's jump
is the only discontinuity of the common bound.
\end{proof}

At one numerically maximizing diagnostic the feasible length intervals have endpoints near \(2.47,2.99\) and \(2.24,2.82\). The certified enclosures above cover the endpoints over all maximizing diagnostics. At the two contacts the left limits are numerically
about \(1.95,2.02\), and the values at contact on \(d=L+O(1)\) are
about \(0.536,0.745\), respectively. The normalized squared radii tend to
\(0.5384313\ldots\) and \(0.7508736\ldots\) at infinite bias.
For a width required under either label, the single jump goes from
about \(1.95153\) to \(0.74525\), followed by an increase to
\(0.7508736\ldots\).

The script \nolinkurl{label_bias_frontier.py} computes the numerical
curves. Run \nolinkurl{verify_label_bias.py} with the accompanying
\nolinkurl{label-bias-certificate.json} to check the stated bounds.
The verifier uses principal minors in rational arithmetic and
brackets logarithms by a power series with its remainder.

\subsection{Discontinuity in the three-study example}

\begin{cor}\label{cor:labels-jump}
In \eqref{eq:ms-example} with \(v=1\), on each face the left limit
at contact strictly exceeds \(s_iq_1(1)\), while the value at contact
on \(d=L+O(1)\) lies strictly below \(s_iq_1(1)\). Beyond contact the
sharp squared radius increases strictly to \(s_iq_1(1)\).
There is no function of the limiting dimension ratio and the scaled
bias length giving a sharp first-order constant on all sequences
\(d/L\to1\), even when the scaled bias length is fixed. Even on
\(d=L\) there is no function of the scaled length that approximates
all the separate shell benchmarks with uniformly vanishing error.
\end{cor}

\begin{proof}
Write \(q=q_1(1)\in(4.5052,4.5053)\). Set \(s=(\one^\top\Gamma^{-1}\one)^{-1}\) and \(\alpha=s\Gamma^{-1}\one\).
The all-study generalized least-squares observation has independent
noise of variance \(s/n\) per coordinate after taking the differences.
All three weights are positive in this design.

First \(B_i^*(v)\ge8C_{ff}\) for any design. Put the nominal mean
and a competing mean on the same row direction. Choose the free
competing coefficient to minimize their squared whitened distance,
which is \(B/C_{ff}\) by Gaussian marginal projection. Set \(Y\) to
the midpoint of the two mean factors and use central Gram \(T=vC\).
Both costs are at most \(B/(8C_{ff})\).

At contact take factor realizations of the two diagnostic inequalities,
one at the nominal squared length \(B_i^*\) and one at an optimizing
competing length. Represent their data by stacking \(Y\) above a square
root of \(T\). By rotating the realizations, the resulting two-column
data matrix \(Z\) can be taken to be the same on both faces since its
Gram is \(H_*\). Let \(P\) project on its span. Write \(b,b'\) for the
two bias vectors in these scaled factor coordinates. Projecting
\(ZC^{-1}e_f/h_f\), an estimate with mean \(b\) under the first
realization, gives
\[
 \|Pb\|\ge\sqrt{B_i^*-q/h_f}.
\]
This follows from the directional bound in the proof of
Theorem~\ref{th:labelbias}. The external difference in the two
realizations has means \(b\) and \(-b'\), up to a common sign.
Thus \(\|P(b+b')\|\le2\sqrt{q\,v_{12}}\), where
\(v_{12}=\Gamma_{11}+\Gamma_{22}-2\Gamma_{12}\).
Extend both realizations by the typical independent central Gram \(s\)
of the all-study estimate and its respective mean \(\alpha_f b\)
or \(\alpha_i b'\). Both full Gram costs stay within one. Averaging
the two squared losses at any common choice of weights gives at least
\[
 s+\tfrac14\|\alpha_f Pb-\alpha_i Pb'\|^2
 \ \ge\
 s+\tfrac14\left[
  (\alpha_i+\alpha_f)\sqrt{8C_{ff}-q/h_f}
                 -2\alpha_i\sqrt{qv_{12}}\right]_+^2 .
\]
Here the square root is real for both choices in \eqref{eq:ms-example}.
This bounds the closed mixed value and hence its left limit.
Substituting \(s=191/2235\), \(v_{12}=11/40\),
\((\alpha_1,\alpha_2)=(1320,790)/2235\), and
\((h_1,h_2)=(640,1640/3)/149\) gives lower bounds greater than
\(0.58,0.83\) respectively. The corresponding trusted-pair limits
are \(q(49/410)<0.539\) and \(q/6<0.752\).

For completeness, a known valid pair can still gain from any finite
bias length here. In its reduced model write \(T\) for the pair
estimate, \(Y\) for the residualized remaining difference of variance
one in whitened units, \(s_i\) for the anchor variance and \(k_i\)
for the anchor--diagnostic covariance. Before rescaling the diagnostic
these cross-covariances are \(-79/820\) and \(-11/80\).
In the program of Theorem~\ref{th:allorbits} write the entries of the
two-column Gram as \(x,z,y\). Its loss is \(x-z^2/y\), and all feasible
points have \(x\le q s_i\). Equality in this last bound requires that
the central anchor Gram equal \(x\) and that its cross Gram be
\(k_i x/s_i\). Indeed, for central anchor entry \(t\le x\) the joint
cost dominates \(\phi_1(t/s_i)+(x-t)/(2s_i)\), with equality at the
anchor boundary forcing \(t=x\) and the typical conditional regression.
A positive semidefinite residual with zero anchor diagonal has zero
cross entry. Thus \(z=k_i q\ne0\). At every finite \(B\), compactness
gives \(F_{1,i}(B)<q s_i\). Concavity of \(F\) in \(B\) follows since
its hypograph is the projection of the convex constraints for a single
face and a concave loss. It tends to \(q s_i\) by the large-bias limit.
Concavity together with the strict inequality at each finite point
implies strict increase.

Finally \(B_i^*(v)\) is strictly increasing in \(v\). In whitened
coordinates translate a feasible diagnostic \(H'\) to \(H'+aI\) when
increasing \(v\) by \(a>0\). At any nonzero tilt \(K\) the conjugate
objective changes by \(a\{\tr K+\tfrac12\log\det(I-2K)\}<0\).
Evaluating at the attained new tilt shows that every positive
fixed-mean cost decreases strictly. A zero new tilt gives zero cost.
Choosing an optimizing nuisance gives the same strict decrease for
the competing positive cost. At contact both costs consequently become
strict, permitting a further positive increase in \(B\).
Continuity follows from the compactness and interpolation used above.
Fix \(B=B_i^*(1)\). At fixed \(v<1\) close to one the revealed value
applies. At fixed \(v>1\) close to one, translate the contact diagnostic
and each joint Gram by \((v-1)C\) and \((v-1)\Gamma\), respectively.
The diagnostic constraints persist, the joint costs decrease by the
same conjugate argument at any fixed compatible mean, and \(g\) cannot
decrease under a positive semidefinite increment. Hence the lower
bound just obtained persists. Let these two choices of \(v\) tend
slowly to one, choosing \(d,L\) along a diagonal sequence using the
already proved away-from-contact limits. This proves nonuniqueness at
the same fixed bias. With \(d=L\), the points \(B_n=B_i^*(1)-1/L\)
have the revealed limit by the calibrated contact comparison.
The pointwise curve evaluated at these points tends instead to the
strictly larger left limit. This proves the failure of uniform
approximation even by a discontinuous limiting curve.
\end{proof}

\subsection{Bias lengths changing with the sample size}

For \(d=\tau L+O(1)\) the two values in Theorem~\ref{th:labelbias}
also describe approaches to contact from the left on two different
scales. Let \(\Delta_n=B_i^*(\tau)-B_n\downarrow0\).
If \(L\Delta_n=o(\log L)\), the revealed value applies. The change in
the logarithm of the tilted tail bound is \(O(1+L\Delta_n)\), absorbed
by its factor \(L^{-1/2}\). If \(L\Delta_n/\log L\to\infty\), the
closed left limit applies. To see the lower bound, interpolate a
maximizing contact tuple with the central tuple in proportion
\(\Delta_n/B_i^*(\tau)\). The three costs acquire margins of at least
this proportion. On compact sets bounded away from singularity the
central Wishart density with a fixed number of columns has logarithm
\(-L\mathcal W_{\tau,C}(T)+O(\log L)\) uniformly. Integrating the mean
factor over a ball of radius \(1/L\) gives the same error bound for the
lower densities at the optimized costs. All mean factors and the
central matrices used in this interpolation can be kept in compact
sets with positive minimum central eigenvalue. The common diagnostic
box and joint boxes of side proportional to \(1/L\) have polynomial
volumes, so the loss margin and the reflection argument survive.
The same calculation applies with a single maximizing face. The
upper limit follows from compactness with the closed costs.

For the design in \eqref{eq:ms-example} one can locate the change to
within \(O(1/L)\) in squared bias. To include a changing dimension
ratio put \(v=d/L\) and define
\[
 \rho_{v,i}(B)=\min_H\max\{N_{v,i}(H,B),J_{v,f}(H)\},\qquad
 z_n=L[1-\rho_{v,i}(B_n)]-\tfrac12\log L .
\]
When \(v\to1\), \(B_n\to B_i^*(1)\), the limit is the revealed value
if \(z_n\to-\infty\), and the closed left value if \(z_n\to+\infty\).
In particular, at \(d=L+O(1)\) the center of the transition is
\[
 B_i^*(1)-\beta_i\,\frac{\log L}{L},\qquad
 \beta_i=\frac{1}{2\rho_{1,i}'(B_i^*(1))}.
\]
The two coefficients are approximately \(4.805\) and \(4.104\).

Here is a proof retaining the polynomial probability factor. Near
the contact of either face, the optimizing competing squared length
\((z_i-vh_i)/h_i^2\) is positive, as can also be checked in the
contact enclosures above. Both costs are smooth there. At their
common minimum they have opposing nonzero gradients. Write
\(\nabla_H N+w\nabla_H J=0\), \(w>0\). The minimizing \(H_B\) and
the multiplier vary smoothly near contact, also with \(v\).
Indeed, in the equations for stationarity and \(N=J\) the weighted
Hessian in \(H\) is positive definite by strict curvature of the
central cost in \(N\). The border is the nonzero gradient of \(N-J\)
when the two objective weights are normalized to sum to one.
The bordered system is invertible. Convexity identifies the local
solution as the unique global optimizer. In particular
\(\rho'=\partial_B N/(1+w)>0\) at contact, with \(w=1/t\) for the
two tilts above. The upper bound follows from the calibrated contact
test. Writing \(\Delta=B_i^*(v)-B_n\), its nominal rejection probability
divided by \(\delta\) is bounded by a fixed constant times
\[
 \exp\{L\Delta\,\partial_B N-\tfrac12(1+w)\log L\}.
\]
For nonnegative \(\Delta\) with \(z_n\to-\infty\) one has
\(\Delta=O((\log L)/L)\), so the Taylor expansion of \(\rho\) has error
\(O(L\Delta^2)=o(1)\) in the exponent. Negative \(\Delta\) only
improves the test.

For the converse use the nominal orbit and the competing orbit of
the minimizing length at \(H_B\), with a uniform direction on each
orbit. Uniformly on compact positive definite sets, their diagnostic
densities are bounded above and below by constant multiples of
\(L^{3/2}\exp(-L N_{v,j}(H,b))\) for the respective lengths \(b\).
The central density has this prefactor by Stirling's formula and the
three-dimensional Wishart density. In the spherical likelihood ratio
the maximizer stays strictly between \(-1\) and \(1\), with curvature
bounded away from zero. Integration over an interval of width
\(L^{-1/2}\), and the corresponding Gaussian upper bound, cancel
the normalization of the spherical coordinate density.
Around \(H_B\) take a box of width \(1/L\) in the common normal and
\(1/\sqrt L\) in each of the two tangent directions. Both orbit costs
equal \(\rho\) at its center and have collinear gradients there.
Their variation on the box is \(O(1/L)\). Each density times the
volume of the box is therefore uniformly comparable to
\(L^{-1/2}e^{-\rho L}\), which exceeds \(\delta\) by a diverging
factor in the asserted lower regime.

At the limiting contact the competing joint slice has exactly one
Gram \(S_f^*\). All its cost is spent on the diagnostic and the
minimizing length is unique by \eqref{lb:radial}. For this fixed
length, the full-mean-factor contraction at the optimizing diagnostic
tilt has unique central Gram \(vQ\) and tilted factor \(MQ\) in
whitened coordinates, by strictness of the Gaussian quadratic and
central log-determinant minimizations in \eqref{cfg:noncentral}.
Indeed, for the whitened tilt \(K\), put \(Q=(I-2K)^{-1}\).
Subtracting \(\tr[K(T+Y^\top Y)]\) from the whitened cost separates
the two minimizations. Their first-order equations are
\(vT^{-1}=I-2K\) and \(Y(I-2K)=M\). Each objective is strictly convex.
Extending to the independent all-study estimate at zero additional
cost fixes its typical central variance, regression and mean factor.
These equalities determine the entire Gram. Conditional on \(H\)
in the shrinking box the competing full Gram concentrates at this
lift. More explicitly, the tilted spherical coordinate concentrates
at its unique maximizing value, its projection on a further fixed
unit vector is \(o_P(1)\), and the independent all-study Gaussian
noise has typical norm and \(o_P(1)\) projection on each of finitely
many bounded factor columns. These conclusions hold uniformly on the
box by the same curvature bound and Gaussian concentration.

On the true face \(J_{1,i}(H_*)<1\). Otherwise \(J_{1,i}\le N_{1,i}\)
and differentiability at equality would give the same gradient.
Both profiled costs vanish at \(H=C\), which is strictly inside
their sublevels. Their gradients at \(H_*\) could not then be
opposite. Hence any optimizing true-face matrix at contact can be
perturbed, at this same diagnostic, to a strictly feasible \(S_i\)
while preserving any strict loss margin below the closed optimum.
If the revealed value already supplies this lower bound, no mixture
is needed. Otherwise fix a width below the closed optimum and pick
this \(S_i\), \(S_f^*\) and a mixture with a positive loss margin.
The nominal width guarantee forces small reports on a fraction
\(1-o(1)\) of the box in normalized Lebesgue measure. The strict
true-face alternative has joint density at least \(e^{-(1-\eta)L}\)
on a fixed neighborhood of \(S_i\), also over this shrinking diagnostic
box. Honesty and reflection force the fraction of small reports whose
projected loss at \(S_i\) exceeds the trial width by a fixed squared
margin to vanish. For the other reports the projected loss at
\(S_f^*\) exceeds the width by a fixed margin, by the mixture
inequality. Neighborhoods of these two positive definite matrices
can be chosen to dominate \(1-\epsilon\) times each matrix, so this
comparison is uniform even over unbounded proposed weights. Competing
conditional concentration and reflection now force misses on at least
\(1/2-o(1)\) of the remaining reports on the box. Its probability
lower bound contradicts honesty. This gives the entire closed left
value, with the reverse bound from compactness.

The finite-sample question in the intervening window has an exact
answer that retains the confidence budget itself. Here is a reduction
whose integration dimensions stay fixed even when \(d\) grows.
Use the scaled all-study estimate and whitened difference data \(Z\).
Writing \(a_f=C^{-1/2}e_f\), on a state \(\ell=(i,B)\) their means
are the scaled target plus \(\alpha_f\sqrt B\,u\) and
\(\sqrt B\,u a_f^\top\), respectively. The former has independent
noise of covariance \(sI/L\), and the noise in \(Z\) has independent
\(N(0,1/L)\) entries. In this paragraph put \(H=Z^\top Z\) and
\(\psi_d(t)=\mathbb E\exp(tU_1)\) for uniform \(U\) on the unit sphere.
Relative to the central law \(P_0^H\), the density of this Gram is
\[
 f_\ell(H)=e^{-LB\|a_f\|^2/2}
       \psi_d\!\left(L\sqrt{B a_f^\top H a_f}\right).
\]
Choose the two columns of \(ZH^{-1/2}\) as the first coordinate axes.
For \(d\ge4\), the first three coordinates \(z\) of the uniform
direction have density proportional to
\((1-\|z\|^2)^{(d-5)/2}\) on the open unit ball in \(\mathbb R^3\).
Given the data, the conditional density is obtained by multiplying by
\[
 \frac{\exp(L\sqrt B\,z_{1:2}^\top H^{1/2}a_f)}
 {\psi_d(L\sqrt{Ba_f^\top Ha_f})}.
\]
For a center offset with first coordinates \(x\in\mathbb R^2\) and
perpendicular length \(l\ge0\), let \(p_\ell(t,x,l,H)\) be the
expectation under this tilted density of
\[
 \Pr\{\chi_d^2(\lambda)\le Lt^2/s\},\qquad
 \lambda=\tfrac Ls\{\|x\|^2+l^2+\alpha_f^2B+
               2\alpha_f\sqrt B(x^\top z_{1:2}+lz_3)\}.
\]
Thus \(p_\ell\) is the conditional coverage of a ball of scaled
radius \(t\). To prescribe any collection of caps \(w_\ell\) in these
units take \(w_\ell=\infty\) wherever only coverage is required. At
the common zero-bias state use the smaller prescribed cap. For a finite
prior \(\pi\) on labels and nonnegative squared lengths put
\(W_\ell=\pi_\ell f_\ell(H)\) and let \(\mathcal T_\pi\) be the
distinct finite cap values on its support. Define
\begin{align}
 S(\pi,w)=\int\max\bigg\{&
    \sum_{w_\ell=\infty}W_\ell,\notag\\[-2pt]
 &\max_{t\in\mathcal T_\pi}\
    \sup_{x\in\mathbb R^2,\ l\ge0}
    \sum_{\ell:w_\ell\ge t} W_\ell p_\ell(t,x,l,H)
                         \bigg\}\,dP_0^H .\label{lb:finite}
\end{align}
Omit the finite maximum if \(\mathcal T_\pi\) is empty. Then
\(1-\inf_\pi S(\pi,w)\) is the exact minimax joint failure probability.
Taking just one finite cap and inverting at \(e^{-L}\) gives the
individual sharp radius at any moving shell. Taking all the caps at
once gives a necessary and sufficient condition for joint attainment
at that sample size. The finite prior is optimized over a scalar
length and a binary label. The data integral and the direction
integral each have dimension three.

To prove the assertion, translation averaging as in
Proposition~\ref{pr:loc} removes dependence of the offset rule on the
all-study location. It suffices first to do this on each finite list
of orbits, since rotations of the bounded means on that list give uniform
cube-translation errors tending to zero. Haar averaging then makes
the direction uniform on each orbit and the rule equivariant. The
stabilizer of \(Z\) is transitive on perpendicular vectors of any
fixed length, giving the coordinates \((x,l)\) above. For a finite
prior the optimum at a fixed data record uses the whole space or one
of the prescribed finite radii, since increasing a radius to the
next cap can only improve coverage among its eligible states. This
gives \eqref{lb:finite}. The compact randomized-kernel minimax and
finite-intersection argument of Propositions~\ref{pr:loc}
and~\ref{pr:profilefeasible}, applied to the orbit states, gives the
assertion for arbitrary cap collections, including attainment. This
formula also distinguishes two different assertions about uniformity.
Corollary~\ref{cor:labels-jump} rules out a limiting one-variable curve.
Comparison to a separate, sample-size-dependent optimum at each shell
is a different decision problem, for which \eqref{lb:finite} retains
the full joint feasibility constraint.

\subsection{Perturbing the study covariance}\label{sup:perturb}
The jump in the three-study example persists if the precisions and correlations are changed slightly. We give the argument for the common width as well as for the two label-specific widths. In this subsection \(v=1\); the continuity assertions below also hold locally for \(v>0\).

\begin{cor}\label{sup:open}
There exists an open set of positive definite study covariances containing \eqref{eq:ms-example} such that on \(d=L+O(1)\) both label-specific limiting curves have a downward jump at their own contact. The common curve has a downward jump at the larger contact and increases strictly after it.
\end{cor}
\begin{proof}
Write \(C=D^\top\Gamma D\). On a compact neighborhood in \((\Gamma,v)\) all relevant covariance matrices are bounded and bounded away from singularity. Formula \eqref{lb:radial} gives continuity of both diagnostic costs in \((H,B,\Gamma,v)\), including at zero length. At contact the covariance-marginal bounds in Theorem~\ref{th:labelbias} bound \(B,H\) uniformly. A bounded nominal cost excludes singular \(H\) uniformly by the central factor representation. Therefore any limit of contact tuples is feasible for the limiting design. For the reverse inequality interpolate a limiting contact tuple toward \((vC,0)\), taking any fixed small positive interpolation proportion. Both costs are now strictly below one, and strict feasibility persists for nearby designs. Letting the proportion decrease to zero proves continuity of \(B_i^*\). Uniqueness of the optimizing \(H_*\) then gives its continuity. In fact the contact lengths are locally Lipschitz. On the compact positive definite sets just obtained the costs are locally Lipschitz in covariance and \(v\), by \eqref{lb:radial}. A change of size \(\epsilon\) therefore raises each cost by at most \(c\epsilon\). Interpolation with the central pair for the new parameters in proportion \(2c\epsilon\) restores feasibility, at a loss \(O(\epsilon)\) in \(B\). Interchange the two designs to get the opposite inequality.

At contact consider the typical extension of the diagnostic on each of the two orbits used in the proof of Corollary~\ref{cor:labels-shape}. The nominal squared length is \(B_i^*\). On the competitor it is \((z_j-vh_j)_+/h_j^2\), which is continuous. For clarity write \(Z=H_*^{1/2}\) with columns representing the unwhitened differences. At squared length \(b\) in column \(j\), the projection of the mean onto this plane is
\[
  m_\parallel=\frac{2b}{v+\sqrt{v^2+4bz_j}}\,
                    Z C^{-1} e_j .
\]
This follows by maximizing the spherical tilt. In coordinates consisting of the all-study GLS observation and the differences, the typical full Gram has upper diagonal \(sv+\alpha_j^2b\), cross row \(\alpha_j m_\parallel^\top Z\), and diagnostic block \(H_*\). The GLS variance \(s\) and weights \(\alpha\) are smooth in \(\Gamma\). Returning to the original study coordinates is an invertible, continuously varying congruence. This constructs continuous feasible Grams on the two faces, even though a full slice can have more than one element.

At \eqref{eq:ms-example} the rational lower bounds for \(g\) at the equal mixture of these two Grams exceed \(1.73\) on each nominal label. They persist above, for example, \(1.5\) in a neighborhood. The two revealed values never exceed \(q_1\max_j s_j\), which is below \(0.752\) at the original design and below \(0.9\) nearby. Theorem~\ref{th:labelbias} therefore separates the left limit from the value at each contact. The contacts are distinct and remain in the same order locally. At the larger contact, both labels have their revealed values, whereas the common left limit is at least the left limit on the label reaching its contact. This gives the common jump. Finally the two reduced anchor--diagnostic cross-covariances are nonzero at \eqref{eq:ms-example} and remain nonzero locally. The strict-increase proof of Corollary~\ref{cor:labels-jump} used only this nonzero covariance, concavity and the infinite-bias limit. Both revealed curves increase strictly, hence so does their maximum above the larger contact.
\end{proof}

\section{The radius at every bias in high dimension}\label{sec:strength}
Keep the two independent measurements \eqref{gaussmodel} and require coverage for every \(b\in\R^d\), irrespective of its norm. Let \(R(r)\) be the smallest width bound for which the joint event of coverage and small width has probability at least \(1-e^{-L}\) for all translations and all \(\|b\|=r\). It is permissible to use a different procedure when taking each individual infimum. Attainment of their entire curve by one procedure is a stronger assertion. In this section \(d/L\to\infty\).

\begin{theorem}\label{th:fullstrength}
Write \(p=nr^2/d\), and define
\[
 a(p)=\frac{1+p}{2+p},\qquad
 c(p)=\frac{4\sqrt{1+p}}{(2+p)^2}
       +\frac{2\sqrt{p^2+2p+2}}{2+p}.
\]
Uniformly for \(0\le r<\infty\),
\begin{equation}\label{eq:fullstrength}
 nR(r)^2=d\,a(p)+\sqrt{dL}\{c(p)+o(1)\}.
\end{equation}
A single confidence ball, using neither \(r\) nor an upper bound on \(r\), attains this expansion simultaneously on all spheres. Replacing the sphere by \(\|b\|\le r\) gives the same expansion. Coverage throughout is over the unrestricted bias class.
\end{theorem}

At \(p=0\) the coefficient is \(1+\sqrt2\); as \(p\to\infty\) it tends to \(2\). The leading term retains the dependence on \(p\), including when it diverges slowly. For example, at \(nr^2=z\sqrt{dL}\) with fixed \(z\ge0\), the squared radius in units \(1/n\) is \(d/2+(1+\sqrt2+z/4+o(1))\sqrt{dL}\). This is a profile in the \emph{actual} bias under unrestricted honesty. A procedure informed of a binding upper bound on bias can satisfy a different coverage requirement, as in Theorem~\ref{th:diffuse}.

\begin{proof}
Use noise units (\(n=1\)), and normalize Gram entries by \(d\) in this proof only. Write \(U=X-\theta,\ V=Y-\theta,\ x=\|U\|^2/d,\ y=\|V\|^2/d,\ z=U^\top V/d,\ t=\|Y-X\|^2/d\). Put \(e=\sqrt{L/d}\) and
\[
 q=x-z^2/y,\qquad v=z/\sqrt y .
\]
Then \(dq\sim\chi^2_{d-1},\ \sqrt d\,v\sim N(0,1)\); the two are independent of each other and of \(y\). Further \(t=q+(\sqrt y-v)^2\). A zero \(y\) has probability zero.

Here is a finite-sample implementable rule for \(d\ge2\). Let \(u_0=(d-1)/d\), \(J_u(q)=(q-u-u\log(q/u))/2\), \(h=L/(1+L)\) and \(k_L=\{L+\log4+2\log[2(1+L)]\}/h\). Use the region
\[
 d\{J_{u_0}(q)+v^2/2\}\le k_L .
\]
It contains the true \(q,v\) with probability at least \(1-e^{-L}/4\), uniformly in \(b\). Indeed the two summands times \(d\) have tails bounded by \(2e^{-x}\) individually by central chi-square or normal Chernoff inequalities. Independence gives the bound by exponential Markov at \(h\) as in Proposition~\ref{pr:finitegauss}. At an observed \(t\), use center \(X+\lambda(Y-X)\), \(\lambda=1/\max(1,t)\). The squared radius divided by \(d\) is the maximum of
\[
 x+2\lambda(z-x)+\lambda^2t,\qquad
 x=q+v^2,\quad z=v\sqrt y
\]
over this region and \(y\ge0\) satisfying \(t=q+(\sqrt y-v)^2\). An empty set can use radius zero. This optimization is compact at every fixed \(t\); the existential constraints, or direct maximization over the two possible square roots, give a Borel rule. The coverage conclusion holds at every bias.

For the width bound, put \(T=2+p,\ A=1+p\), and introduce local coordinates
\[
 U_1=(q-1)/e,\qquad U_2=v/e,\qquad H=(t-T)/(e\sqrt A).
\]
Throughout the accepted \(q,v\) region, \(U_1^2/4+U_2^2/2\le1+o(1)\) uniformly. This follows by the scalar Taylor expansion of \(J_{u_0}\) on \(q=1+O(e)\); \(1/d=o(e)\). At the true shell \(t\sim 2\chi^2_d(dp/2)/d\), where the parameter in parentheses is the noncentrality. The Gaussian squared-norm bounds \eqref{eq:twogausstails} at \(L+\log 8\) give \(|H|\le4+o(1)\), except on probability \(e^{-L}/4\), uniformly in \(p\). On this event \(t>1\) eventually. For bounded \(U_1,U_2,H\) the positive square root is uniquely \(\sqrt y=v+\sqrt{t-q}\) and \(y=A+O(e\sqrt A)\) in relative-noise units, uniformly in \(p\ge0\). The minimum over all affine weights and the loss at the prescribed weight both have the expansion
\begin{equation}\label{eq:fibertaylor}
 a(p)+e\left\{\frac{p}{T}U_1+\frac{2\sqrt A}{T}U_2+
                       \frac{\sqrt A}{T^2}H\right\}+O(e^2).
\end{equation}
Indeed the minimum is \(g=x-(x-z)^2/t\). The excess at \(1/t\) is \((1-x+z)^2/t=O(e^2)\). Expanding \(x=1+eU_1+O(e^2),\ z=e\sqrt A\,U_2+O(e^2)\) and \(1/t\) gives the formula; \(\sqrt A/T\) and \(A/T\) are bounded uniformly. Maximizing the first two linear terms over the ellipse gives \(2\sqrt{p^2+2p+2}/T\). The last term supplies \(4\sqrt A/T^2\). Combining the coverage and shell events proves the uniform upper bound.

For completeness we give a local density bound without requiring \(\log d=o(L)\) or bounding \(p\). If \(N\sim\chi^2_d(dB)\), the density of
\[
 H_B=\frac{N-d(1+B)}{\sqrt{d(1+2B)L}}
\]
on every fixed compact set of values \(h_0\) is at least \(\exp\{-[h_0^2/4+o(1)]L\}\), uniformly in \(B\ge0\). To prove this, tilt \(N\) by \(\exp(sN)\) so its mean is the desired argument. The exact cumulant is \(-d\log(1-2s)/2+dBs/(1-2s)\). Its second derivative at zero is \(2d(1+2B)\); its third derivative for \(|s|\le1/8\) is \(O(d(1+2B))\). Inverting its first derivative gives \(s=O(\sqrt{L/[d(1+2B)]})\) and the tilt cost \((h_0^2/4+o(1))L\), uniformly. Under the tilt the variable is a scaled noncentral chi-square with scale \(1+o(1)\) and new noncentrality \(dB/(1-2s)\). At its mean a \(\chi^2_d(dB')\) density is at least \(c/\sqrt{d(1+B')}\), uniformly. For \(B'\le1\) decompose it as \(\chi^2_{d-1}+(Z+\sqrt{dB'})^2\) and integrate over \(|Z|\le1\); the central density is bounded below by \(c/\sqrt d\) within a fixed number of standard deviations of its mean by Stirling's formula. For \(B'\ge1\) instead keep the central summand within \(\sqrt d\) of its mean, an event of constant probability. The density of the shifted normal square at the remaining argument is at least \(c/\sqrt{dB'}\) by its positive square root. The Jacobian to \(H_B\) now leaves a factor of order \(\sqrt L\), whose logarithm is \(o(L)\). This proves the claimed bound. It also gives the corresponding bound for \(U_1\) with cost \(U_1^2/4\); \(U_2\) has the exact Gaussian local cost \(U_2^2/2\).

Consider any sequence \(p\ge0\), possibly diverging. For a small fixed \(\eta>0\) take \(H_*=4(1-\eta)\) and choose \(u_*,v_*\ge0\) achieving \(1-\eta\) times the maximum of the first two terms of \eqref{eq:fibertaylor} on the unit ellipse. Thus \(u_*^2/4+v_*^2/2=(1-\eta)^2\). Put
\[
  t_*=T+e\sqrt A H_*,\quad q_*=1+eu_*,
  \quad y_*=(ev_*+\sqrt{t_*-q_*})^2 .
\]
For \(\eta<1/4\) and large indices, \(y_*\ge1\) since \(u_*\le2\). Use an alternative bias of squared length \(d(y_*-1)\), which is allowed by unrestricted honesty. Near the tuple, the coordinate transformation
\[
 (U_1,U_2,H)\longmapsto
 (U_1,U_2,(y-y_*)/(e\sqrt{1+2(y_*-1)}))
\]
has Jacobian bounded above and below by positive constants uniform in \(p\); this follows by differentiating \(y=(eU_2+\sqrt{t-q})^2\), using \(y_*\asymp A\). More explicitly put \(w=\sqrt{t-q}\), \(\ell=\sqrt{2y_*-1}\). Its derivatives in the order \(H,U_1,U_2\) are
\[
  \frac{\sqrt{Ay}}{w\ell},\qquad -\frac{\sqrt y}{w\ell},\qquad
  \frac{2\sqrt y}{\ell}.
\]
They are bounded on a fixed small box, and the first stays bounded away from zero. Under the alternative the last component has its mean at zero. The preceding local density bounds and independence give joint density at least \(e^{-(1-\eta')L}\) on such a box, for some \(\eta'>0\), by choosing the box small enough depending on \(\eta\). At the target shell the marginal density of \(H\) on the same interval also exceeds \(e^{-(1-\eta')L}\), since \(H=2H_{p/2}\) in law. These bounds use dimensionless coordinates throughout.

Average a putative rule over translations and rotations as in Theorem~\ref{th:gram}, using the target and alternative shell orbits at each index. Given the difference, the projected center uses some coefficient on \(Y-X\); the probability of a report within the proposed radius depends only on \(H\). Its complement has integral \(o(1)\) over the common \(H\) interval by the target-shell density. On the alternative box every projected-center loss is at least \(g\); reflection through the observed difference gives a miss on at least half the small reports if \(g\) exceeds the proposed squared radius. Formula \eqref{eq:fibertaylor} puts \(g\) within \(O(\eta)e+o(e)\) below the upper coefficient there, with an absolute constant independent of \(p\). The joint density bound forces a miss probability larger than \(e^{-L}\) for any smaller proposed coefficient with a fixed strict margin. Since \(\eta\) is arbitrary this proves the lower bound along every sequence, hence uniformly.

For a closed ball of target biases the sphere is included. For the upper bound maximize \(a(v)+e c(v)\) over \(0\le v\le p\). This differs from \(a(p)+e c(p)\) by \(o(e)\) uniformly: along any sequences with \(a(p)-a(v)=O(e)\), both arguments converge along a further subsequence to the same point of the compactified interval \([0,\infty]\), since \(a\) is continuous and strictly increasing there. The function \(c\) is continuous on that interval, so \(c(v)-c(p)=o(1)\). Larger differences in \(a\) cannot increase the maximum. This gives the stated ball assertion.
\end{proof}

\section{Arbitrarily large biases on an unknown set of coordinates}\label{sec:sparsebias}
The radius on a norm sphere is a worst case over its directions. If large distortions occur on only a few coordinates, the same honest procedure can often promise more. We retain the coverage requirement for \emph{all} biases, including dense biases. A basis is specified in which the number of biased coordinates is measured; their locations, magnitudes and signs are unknown. Write \(R_s(r)\) for the minimax joint width on \(\{\|b\|_0\le s,\|b\|=r\}\) in \eqref{gaussmodel} with unrestricted honesty. For nonempty shells take \(1\le s\le d\). All assertions below are uniform in \(r\), including arbitrarily fast divergence.

\begin{theorem}\label{th:sparsebias}
If \(d/L\to\tau\in(0,\infty)\) and \(s=o(d)\), then
\[
           \sup_{r\ge0}\left|\frac{n R_s(r)^2}{L}-G_\tau(\infty)\right|\to0 .
\]
If \(d/L\to\infty\) and \(s=o(d)\), then \(n R_s(r)^2/d\to1/2\). Under \(s\log(ed/s)=o(L)\) in this latter regime the sharp expansion is, uniformly,
\[
 n R_s(r)^2=d/2+(1+\sqrt2+o(1))\sqrt{dL}.
\]
In each assertion the width bound holds even on the union of the shells over all \(r\). One procedure attains these sparse bounds together with the dense norm profiles, without knowing \(r\), \(s\), or the support.
\end{theorem}

For instance, in the critical regime an arbitrarily large error in a single unidentified coordinate costs no additional first-order radius relative to zero bias. For unrestricted directions the radius at very large bias tends to the trusted radius. The two guarantees can be achieved by the same reported ball. Earlier sparse confidence-set problems include adaptation to sparsity of the \emph{target} in regression \cite{nicklsparse}; here the target is unrestricted and it is an auxiliary bias which can be sparse.

\begin{proof}
For any specified vector \(b_0\), the width optimum at that single vector under full honesty equals the zero-bias optimum exactly: translate \(Y\) by \(-b_0\), or reverse the translation. Every nonempty shell therefore has the lower bound \(R_0(L)\) of the unrestricted honest problem. Theorems~\ref{th:gauss} and~\ref{th:diffuse} give all three required lower bounds.

First fix a candidate support \(J\), \(a=|J|\ge1\). Ignore the auxiliary observation on \(J\), using \(X_J\) there. Write \(u=n\|(X-\theta)_J\|^2/L\). On its complement let \(S\) be the two-column error Gram in units \(L/n\), with \(t,g\) as in \eqref{tg}. Write \(\tau_b=(d-a)/L,\ \tau_b'=(d-a-1)/L,\ \tau_a=a/L\). A finite Gaussian construction for \(d-a\ge2\) uses the diagnostic and joint cutoffs in Proposition~\ref{pr:finitegauss}, with the following changes. Use \(\tau_b\) in the diagnostic and radial costs and \(\tau_b'\) in the perpendicular cost. Add \(J_{\tau_a}(u)\) to the joint cost \(\widetilde I_\infty(S)\), and use four instead of three independent costs in the exponential moment cutoff. Thus, for \(h=L/(1+L)\), maximize \(u+g(S)\) subject to
\[
 LJ_{\tau_b}(t/2)\le L+\log4,\qquad
 L\{J_{\tau_a}(u)+\widetilde I_\infty(S)\}
       \le \{L+\log2+4\log[2(1+L)]\}/h .
\]
Upon accepting the first inequality use the maximizer's supporting weights on the complement, and use the square root of the maximized value in physical units as radius. Otherwise report the whole space. The additional central cost is independent of the other three and has the same two-sided Chernoff bound. The supporting hyperplane for \(u+g\) has linear \(u\) coefficient one. This proves coverage uniformly over every bias, including ones outside the putative support. If the true support is contained in \(J\), the central diagnostic and joint-cost bounds also give the nominal joint-width guarantee. At \(a=0\) use the original two-source rule. At \(d-a<2\) one may use the trusted ball.

In the critical regime \(a=o(L)\), all feasible \(u\) stay bounded, and for \(u_L\to u\ge0\), \(\liminf J_{\tau_a}(u_L)\ge u/2\) (use its formula for \(u>0\) and nonnegativity at zero). The bulk Gram matrices stay in a compact subset of the positive definite cone by the argument for Proposition~\ref{pr:finitegauss}. Each limit therefore satisfies \(I_\infty(S)+u/2\le1,\ J_\tau(t/2)\le1\). To compare to the zero-bias problem form \(S'=S+u\one\one^\top\). This preserves \(t\), and \(g(S')=g(S)+u\). Its perpendicular term \(x-z^2/y=\min_h (1,h)S(1,h)^\top\) can only increase, while \(K_\infty(y)\) is nonincreasing. Hence \(I_\infty(S')\le I_\infty(S)+u/2\). The definition \eqref{front} bounds every limit objective by \(G_\tau(\infty)\), as needed. This use of a shared error budget is important when \(d\) and \(L\) have comparable sizes.

For \(d/L\to\infty\), another candidate at each \(J\) uses a trusted Gaussian ball on \(J\) and a globally honest two-source ball on the complement. Center the full ball at the concatenation of the two centers, and add their squared radii, splitting the allowed error between them. Once the candidate's log error level \(L'\) is fixed, the trusted coordinates use squared radius \(O((a+L')/n)\) by \eqref{eq:twogausstails}. If \(J\) contains all biases and \(a+L'=o(d)\), the complement has zero bias and contributes \((1+o(1))(d-a)/(2n)\) by Theorem~\ref{th:fullstrength}. If \(a=o(L)\), \(L'=L+o(L)\), this same theorem gives the second-order expansion, since \(a+L'=o(\sqrt{dL})\).

To cover unknown supports, assign a total weight proportional to \(1/(a+1)^2\) to each size \(a\), divided uniformly among the \(\binom da\) supports. Reserve fixed positive shares for the unrestricted norm-profile rules and the trusted rule. Split each support's share between the two candidates just described. Run each candidate at a fixed fraction of its weighted error level and select a ball with smallest reported radius, using deterministic ties. With total probability at least \(1-e^{-L}/2\) every candidate covers, by a union bound. The remaining half pays for the chosen benchmark candidate's own width event, for each class separately. The effective log error for a support of size \(a\) is
\[
 L'=L+\log\binom da+2\log(a+1)+O(1).
\]
In the critical regime \(a\le s=o(d)\) makes \(L'=L+o(L)\), and in the high-dimensional regime it gives \(a+L'=o(d)\); the stronger entropy condition gives \(L'=L+o(L)\) there as well. Dense candidates incur only an \(O(1)\) change in \(L\), which preserves each displayed sharp limit and expansion. This proves simultaneous attainment. For \(d=o(L)\), Theorem~\ref{th:trace} and the single-vector lower bound already make the trusted radius first-order sharp for every nonempty bias class.
\end{proof}

\section{Several studies below the confidence exponent}\label{sec:lowsources}
If the total observation dimension is small relative to \(L\), the Gaussian noise at the confidence boundary is described by one ellipsoid. This yields a different sharp formula for the unknown-label problem. It also permits arbitrary correlations among \emph{all} target coordinates and studies in a single experiment.

Observe \(Z\sim N_p(\mu,\Omega/n)\) with known covariance \(\Omega\succeq0\). There is an always trusted study measuring \(\theta\in\R^d\), so the target is identifiable from \(\mu\). The full class \(\mathcal M\) of allowed population means is the union of the prescribed validity faces; \(\mathcal M_J\subseteq\mathcal M\) is the class on which width is required, with sources in \(J\) valid. Both classes are homogeneous and the target \(\theta(\mu)\) is linear. Write \(|x|_\Omega^2=x^\top\Omega^\dagger x\) for \(x\in\operatorname{range}\Omega\) and \(|x|_\Omega=\infty\) otherwise. For \(z\in\R^p\), define
\begin{align}
 U_t(z)&=\{\theta(\mu):\mu\in\mathcal M,\ |z-\mu|_\Omega\le t\},\notag\\
 D_J(t)&=\sup_{z:\ \exists\mu\in\mathcal M_J,\ |z-\mu|_\Omega\le t}
              \rad U_t(z).
 \label{eq:low-source-geom}
\end{align}
The radius of \(U_t(z)\) is that of its smallest enclosing ball. Homogeneity gives \(D_J(t)=tD_J(1)\) for \(t>0\). Each set is a finite union of compact, possibly degenerate ellipsoids. It is contained in the trusted marginal ellipsoid with shape \(\Omega_{00}\). In particular its affine dimension is at most \(a=\operatorname{rank}\Omega_{00}\).

\begin{theorem}\label{th:lowsources}
Put \(k=\operatorname{rank}\Omega\). At every sample size,
\[
 \bigl[\Phi^{-1}(1-\delta)-\Phi^{-1}(1-1/[2(a+2)])\bigr]_+D_J(1)
 \ \le\ \sqrt n\,R_J
 \ \le\ \chi_{k,1-\delta}\,D_J(1),
\]
where \(\chi_{k,1-\delta}\) is the central chi norm quantile (zero if \(k=0\)). Consequently if \(L\to\infty\) and \(k=o(L)\), then
\[
 R_J=(1+o(1))\sqrt{2L/n}\,D_J(1)
\]
uniformly over nominal faces and covariance designs. One ball attains all the upper bounds without knowing any label. The number of studies may grow subject to the condition on \(k\). If honesty allows all biases outside the trusted study, the sharp first-order radius at every individual bias vector, and on every nonempty class of bias vectors, is \(\sqrt{2L\|\Omega_{00}\|_{\rm op}/n}\).
\end{theorem}
\begin{proof}
Work first in noise units (\(n=1\)). Take \(t_+\) to be the \(1-e^{-L}\) quantile of \(\chi_k\). At the observed \(z\) report the smallest enclosing ball of \(U_{t_+}(z)\), using any fixed report if the set is empty. Existence and measurability follow by enumerating the finitely many faces, projecting each ellipsoid, and minimizing the maximum over its nonempty images. Equivalently, on each of the finitely many Borel sets specifying which faces meet the ellipsoid, this is a continuous coercive minimization in the center with Borel dependence on \(z\) and a unique Euclidean enclosing center. On the event \(|Z-\mu|_\Omega\le t_+\) the ball covers and its radius is at most \(D_J(t_+)\) for every \(J\) containing this state. The central chi-square exponential bound gives \(t_+\le(1+o(1))\sqrt{2L}\).

For the converse let \(t_-\) be the positive part of the difference of normal quantiles in the statement. A zero value is immediate. Otherwise choose any \(w<D_J(t_-)\) and a witness \(z\) in \eqref{eq:low-source-geom}. At most \(a+1\) full-model states with means within distance \(t_-\) of \(z\) have targets whose enclosing radius exceeds \(w\). Indeed the radius-\(w\) balls centered at all targets have empty intersection in their common affine subspace. Compactness gives a finite sublist, and the contact-point argument in Theorem~\ref{th:finite} gives the stated size. Add one nominal state whose mean is within \(t_-\) of \(z\). Put \(Q=N(z,\Omega)\), which can have a mean outside the model. For any chosen state \(P=N(\mu,\Omega)\), the two measures are equivalent on their common affine support. The Gaussian likelihood ratio is monotone in the one-dimensional projection along the whitened displacement \(\Delta=|z-\mu|_\Omega\). Among events \(E\) of \(P\)-probability at most \(\delta\), a threshold on this projection maximizes \(Q(E)\), with value \(\Phi(\Phi^{-1}(\delta)+\Delta)\). This also holds with independent randomization and at \(\Delta=0\). By the choice of \(t_-\) the bound is at most \(1/[2(a+2)]\). Apply it to each miss and to the one nominal joint failure. With positive \(Q\)-probability a putative ball of width \(w\) would cover all the selected targets, a contradiction. This proves \(R_J\ge D_J(t_-)\) in noise units. If \(k=o(L)\), the central chi upper bound and the normal quantile asymptotic squeeze the two factors between \((1-o(1))\sqrt{2L}\) and \((1+o(1))\sqrt{2L}\), since \(a\le k\). If \(k=0\) the target is observed precisely. Restoring \(n\) gives the theorem.

Under unrestricted auxiliary bias the projection of the full ellipsoid on the target is the trusted marginal ellipsoid, with radius \(t\sqrt{\|\Omega_{00}\|_{\rm op}}\) for every \(z\). For an arbitrary nonempty nominal bias class select any one of its states and use its own mean as \(z\) in the preceding lower argument. This does not require the nominal class to be homogeneous. The trusted Gaussian ball gives the same upper bound for every state.
\end{proof}

The low-dimensional formula gives a simple threshold for unknown reliability. Suppose there is an allowed full-model face \(A\) whose intersection with the nominal \(J\) consists only of the trusted study. Then
\[
                D_J(1)=\sqrt{\|\Omega_{00}\|_{\rm op}}.
\]
To see this, project the unit noise ellipsoid onto the trusted coordinates. Choose a displacement \(h\) in the full ellipsoid whose trusted component is a longest radius of that projection. Construct one mean in \(\mathcal M_J\) and one on face \(A\) differing by \(2h\), with targets differing by \(2h_0\). On each non-anchor column at least one of the two means is unrestricted, so this is possible column by column. Their midpoint is at distance at most one from either state and its possible targets include both ends. The trusted marginal radius bounds the enclosing radius above. In particular, if at least \(q\) among \(K\) external studies are guaranteed valid and \(2q\le K\), every nominal face specifying just \(q\) valid auxiliaries has the trusted-study radius to first order. This holds even for strongly correlated studies. For the same promise in sufficiently high dimension, \eqref{eq:oracleface} gives the precision of the \(q\) reliable auxiliaries together with the anchor.

For an arbitrary positive definite \(\Omega\), let \(E_A\) replicate a target into the studies in \(A\), let \(W_A=(E_A^\top\Omega_{AA}^{-1}E_A)^{-1}\), and put \(\widehat\theta_A=W_A E_A^\top\Omega_{AA}^{-1}z_A\), \(h_A=|z_A-E_A\widehat\theta_A|_{\Omega_{AA}}^2\). The contribution of \(A\) to \(U_1(z)\) is the ellipsoid \(|\theta-\widehat\theta_A|_{W_A}^2\le1-h_A\), empty when \(h_A>1\), by marginal projection and completion of squares. In \eqref{eq:low-source-geom} one may set \(z_0=0\) by translation. If a column \(j\) belongs to some feasible face, its norm is then bounded by \(\|(P_j-P_0)\Omega^{1/2}\|_{\rm op}\), where \(P_j\) extracts that study: its difference from the anchor is the corresponding projection of a feasible unit noise. Setting columns outside all feasible faces to zero preserves every original feasible ellipsoid and the nominal feasibility; any new faces can only enlarge the radius. Thus the outer supremum may be restricted to an explicitly bounded closed box. Feasibility on \(J\) is closed and the radius of the union is upper semicontinuous there, by compactness of the face ellipsoids, so the supremum is attained.

In the replicated model with positive definite covariance \(\Gamma\) across sources, write \(z_A\) for the matrix of \(d\)-vectors with study labels \(A\). Let \(c_A=\one^\top\Gamma_{AA}^{-1}\one\), \(\widehat\theta_A=z_A\Gamma_{AA}^{-1}\one/c_A\), and \(h_A=\|(z_A-\widehat\theta_A\one^\top)\Gamma_{AA}^{-1/2}\|_F^2\). Profiling the unused columns and completing the quadratic in the target gives
\[
 U_1(z)=\bigcup_{\substack{A\in\mathcal A\\h_A\le1}}
      \bigl\{\theta:\|\theta-\widehat\theta_A\|^2\le(1-h_A)/c_A\bigr\}.
\]
Thus the expression \eqref{eq:low-source-geom} has a direct evaluation: over \(z\) with \(h_J\le1\), maximize the enclosing radius of this union. At fixed \(z\) that radius equals \(\min_u\max_{A:h_A\le1}\{\|u-\widehat\theta_A\|+\sqrt{(1-h_A)/c_A}\}\). All formulas use the given known covariance, without a lower bound on its smallest eigenvalue uniform in the design. Proposition~\ref{pr:profilefeasible} also gives an exact, generally larger, optimization for arbitrary finite dimension and confidence.

\section{The high-dimensional radius for many studies}\label{sec:gramoracle}
The identities of the unbiased studies do not describe the whole fusion problem. Two biased studies may drift in the same direction or in opposite directions. A single observed matrix of differences determines how much precision can be retained when enough target coordinates are observed. This section allows the number of studies to grow.

Write \(m=K+1\), including study \(0\) as the always valid source. Let \(Z=[X_0,\ldots,X_K]\) have means \(\theta+b_i,\ b_0=0\), with \(\theta\) unrestricted. In a block of \(d\) coordinates the rows of the Gaussian noise are independent, with known positive definite \(m\times m\) covariance \(\Gamma/n\). The covariance may vary with the experiment and includes arbitrary correlations between studies in the block. The joint shape of the biases is \(G=M^\top M/d\), with \(M=\sqrt n[b_0,\ldots,b_K]\); its zero row and column correspond to the trusted source. The class at \(G\) includes every orientation with this Gram matrix. All biases, including configurations with no valid external studies, are allowed by the coverage obligation.

Let \(D\) denote the \(m\times K\) matrix with columns \(e_j-e_0,\ 1\le j\le K\), and let \(P\) drop coordinate zero. Define
\[
 \begin{aligned}
 A_\Gamma&=\|\Gamma^{-1/2}P^\top(D^\top\Gamma D)P\Gamma^{-1/2}\|_{\rm op},
 & x&=L+\log2+m\log9,\\
 \epsilon&=4\{\sqrt{x/d}+x/d\},
 & \zeta&=\epsilon\max(1,A_\Gamma).
 \end{aligned}
\]
For \(V\succ0\) put \(v(V)=(\one^\top V^{-1}\one)^{-1}\). This is the least value of \(w^\top Vw\) over weights with \(\one^\top w=1\).

\begin{theorem}\label{th:gramoracle}
If \(\zeta<1\) and \(e^{-L}<1/3\), the squared width optimum on each feasible Gram orbit is bracketed by
\[
 \frac dn(1-\epsilon)v(\Gamma+G)\quad\hbox{and}\quad
 \frac dn\frac{(1+\epsilon)(1+\zeta)}{1-\zeta}\,v(\Gamma+G).
\]
One fully honest procedure attains all the upper bounds simultaneously. Thus when \(\zeta\to0\) the exact first-order radius squared is \(d\,v(\Gamma+G)/n\), with uniform relative error over all Gram matrices, including diverging ones. For \(\Gamma=I_m\) it suffices that \(m^2(m+L)=o(d)\). For fixed \(K,\Gamma\) it suffices that \(K+L=o(d)\).
\end{theorem}
\begin{proof}
Let \(S=(n/d)(Z-\theta\one^\top)^\top(Z-\theta\one^\top)\) and \(V=\Gamma+G\). For any fixed \(w\), \(dw^\top Sw\) is a squared Gaussian norm with covariance \(w^\top\Gamma w\,I_d\) and squared displacement \(d\,w^\top Gw\). Formula \eqref{eq:twogausstails} shows that the difference from \(dw^\top Vw\), relative to this mean, is at most \(2\sqrt{x/d}+2x/d\) outside probability \(2e^{-x}\). Take a \(1/4\)-net in the unit sphere of \(V\)-coordinates, of size at most \(9^m\). The net bound for the operator norm of a symmetric quadratic form gives, with probability \(1-e^{-L}\) or greater,
\[
              (1-\epsilon)V\preceq S\preceq(1+\epsilon)V.
\]
Only the proof uses the unknown \(V\) in choosing this net.

The observable difference Gram is \(H=(n/d)(ZD)^\top(ZD)=D^\top SD\). Set \(\widehat V=\Gamma+P^\top(H-D^\top\Gamma D)P\). Since \(G\) has a zero first row and column, \(P^\top D^\top GDP=G\). On the same event
\[
 |w^\top(\widehat V-V)w|\le
  \epsilon\,w^\top\{G+P^\top D^\top\Gamma DP\}w\le\zeta w^\top Vw .
\]
If \(\widehat V\succ0\), use center \(Z\widehat w\), where \(\widehat w=\widehat V^{-1}\one/(\one^\top\widehat V^{-1}\one)\), and report radius squared \((d/n)(1+\epsilon)v(\widehat V)/(1-\zeta)\). Otherwise report the whole space. The two displayed matrix comparisons imply both coverage and the asserted width for every \(G\) on this same event. When \(\Gamma=I_m\) the design factor is \(m\).

For the converse, average over translations and over rotations of an arbitrary bias configuration with the specified \(G\), as in Theorem~\ref{th:gram}. Equivalently, use the Haar mixture of those rotations as a single invariant noise law and then a growing translation cube. An equivariant reporting kernel, conditional on \(ZD\), has an offset from \(X_0\) invariant under reflection through the span of \(ZD\). Projecting the offset onto this span gives an affine weighted center. For the two reflected offsets, at least one squared error is at least the projected squared error, by the parallelogram identity. On the displayed matrix event the latter is at least \((d/n)(1-\epsilon)v(V)\) regardless of weights. A smaller joint-width threshold would therefore give success probability at most \(1-(1-e^{-L})/2<1-e^{-L}\), even allowing non-affine randomized rules. Translation averaging errors can be made arbitrarily small at each index, preserving this strict inequality. This proves the lower bound.
\end{proof}

If only a particular subset \(J\) of sources (including \(0\)) is correct and the others have arbitrary biases, the worst sharp squared radius on this face is
\begin{equation}\label{eq:oracleface}
                (1+o(1))\frac dn\,(\one_J^\top\Gamma_{JJ}^{-1}\one_J)^{-1}.
\end{equation}
Using only weights supported on \(J\) bounds \(v(\Gamma+G)\) above by the displayed variance. For the reverse bound take \(G\) equal to \(tI\) on \(J^c\) and zero elsewhere, then send \(t\) to infinity at each index. The dimension condition permits these orthogonal biases. The same procedure works on every face without knowing its identity. If the only known fact is that at least \(q\) external sources are correct, maximize \eqref{eq:oracleface} over subsets of \(q\) external sources together with the anchor. For independent studies of equal precision the worst radius squared is asymptotic to \(d/[n(q+1)]\). The lower proof used only each individual orbit, so knowledge of the promise does not improve this first-order result.

For two external studies of unit independent noise, let their squared bias norms both equal \(p d/n\) and their angle have cosine \(h\). Direct minimization in the common external weight gives
\[
             v(I+G)=\frac{1+p(1+h)}{3+p(1+h)} .
\]
At \(p=2\) the squared constants are \(5/7\) for parallel biases and \(1/3\) for opposite biases, although both external studies are biased in both cases. In a single external study the formula reduces to \(v(I+G)=(1+p)/(2+p)\), the leading term of Theorem~\ref{th:fullstrength}.

The result also permits \(J_0\) independent known feature blocks, of dimensions \(d_j\), with unrelated study covariance matrices \(\Gamma_j/n\). The \(\Gamma_j\) need not have common eigenspaces. Use \(x=L+\log(2J_0)+m\log9\) and form \(\epsilon_j,\zeta_j,G_j\) separately in each block. Stack the block centers and add their squared radii. If \(\max_j\zeta_j\to0\), the joint sharp width squared on every orbit is
\[
       (1+o(1))\,\frac1n\sum_{j=1}^{J_0}d_j
               (\one^\top(\Gamma_j+G_j)^{-1}\one)^{-1}.
\]
The upper comparison holds simultaneously in all blocks by a union bound. For the lower bound reflect the perpendicular components in all blocks at once under the product rotation group, and use their joint matrix event. The factor \(1/2\) in the reflection argument is unchanged. For a class specified by norm or support constraints on the block Gram matrices one takes the supremum of this expression over the feasible tuples. This deduction uses the uniform relative error and that the class contains the corresponding rotations.

\section{A design criterion for borrowing with unrestricted bias}\label{sec:design}
A trial may measure some coordinates precisely and others poorly. An auxiliary study with an unrestricted systematic error can be used to reduce the radius at zero error only if it reveals enough of the noise in the trusted study. The relevant amount is a trace that can be calculated before observing either study.

In units absorbing the standard \(1/\sqrt n\) scale, observe a trusted vector \(T\) and a diagnostic \(D\) with Gaussian law, means \((\theta,b)\), and covariance
\begin{equation}\label{eq:designcov}
 \begin{pmatrix}\Sigma&K\\K^\top&I_m\end{pmatrix}\succeq0,\qquad
 \theta\in\R^d,\quad b\in\R^m .
\end{equation}
Here and below the asymptotic statements concern sequences of experiments. An auxiliary vector with a known linear dependence on \(\theta\) becomes a diagnostic by subtracting that linear function of \(T\). Any known nonsingular diagnostic covariance can then be whitened. We allow \(\Sigma\ne0\) to be singular. Write \(R_0(L)\) for the minimax radius with uniform coverage and joint width at \(b=0\) at error probability \(\delta=e^{-L}\). More precisely, we minimize \(r\) over all randomized balls \(\mathcal C\) satisfying
\[
 \inf_{\theta,b}\Prob_{\theta,b}(\theta\in\mathcal C)\ge1-\delta,\qquad
 \inf_{\theta}\Prob_{\theta,0}(\theta\in\mathcal C,\ \rad(\mathcal C)\le r)\ge1-\delta.
\]
Write \(R_{\rm all}\) when the second guarantee is also required throughout the allowed bias set. Let \(q_L(S)\) be the \(1-e^{-L}\) quantile of \(\norm{N(0,S)}\). If zero bias were known, regressing out \(D\) would remove \(K K^\top\) from the covariance of \(T\).

\begin{theorem}\label{th:trace}
Let \(L\to\infty\). The target and diagnostic dimensions, covariance eigenvalues and eigenspaces may vary arbitrarily with the index. Then
\begin{equation}\label{eq:traceiff}
 \limsup\frac{R_0(L)}{q_L(\Sigma)}<1
 \quad\Longleftrightarrow\quad
 \liminf\frac{\tr(KK^\top)}{\tr\Sigma+L\norm{\Sigma}_{\rm op}}>0 .
\end{equation}
If the trace ratio tends to zero, the radius ratio tends to one. The improvement in the forward construction is uniform given any fixed positive lower bound on the trace ratio. Requiring small width at every \(b\) gives the trusted radius \(q_L(\Sigma)\) exactly. No simultaneous diagonalization or lower eigenvalue bound is needed.
\end{theorem}

For two independent coefficient vectors with noise covariances \(S_1,S_2\), the numerator is \(\tr\{S_1(S_1+S_2)^\dagger S_1\}\), obtained by using their difference on the range of \(S_1+S_2\) as the diagnostic. The dagger denotes the Moore--Penrose inverse. A deterministic component of that difference can be checked exactly. For a trusted isotropic measurement and independent auxiliary moment with mean \(F\theta+b\) and identity noise, it is \(\sum_j a_j^2/(1+a_j^2)\), where \(a_j\) are the singular values of \(F\). A direction measured very accurately in the auxiliary moment contributes nearly one. A weakly measured direction contributes about \(a_j^2\). Theorem~\ref{th:trace} determines whether the aggregate is large enough for a fixed proportional reduction. Section~\ref{sec:spectral} calculates how the gain varies with the measurement strengths.

A single precisely measured direction illustrates the lower bound. Let
\(\Sigma=e_1e_1^\top,\ T=\theta+e_1 g,\ D=b+g\) with \(g\sim N(0,1)\).
Knowing \(b=0\) recovers \(\theta\) exactly. A rule covering every \(b\) still needs \((1+o(1))\Phi^{-1}(1-e^{-L}/2)\) at zero bias. Adding independent variance \(L^{-2}\) in each of \(O(L)\) perpendicular directions makes the trusted covariance nonsingular and retains the separation.

\section{The cost of checking for bias in many directions}\label{sec:many}
Two covariance matrices play different roles in \eqref{eq:designcov}. Put \(S=KK^\top\) and \(C=\Sigma-S\). The error in the center \(T-KD\) has covariance \(C\) and bias \(-Kb\). The observable \(KD\) measures this bias with covariance \(S\). These covariances govern both the uncertainty remaining after correction and the cost of deciding when to make that correction.

For unrestricted bias we have the following bound with an absolute constant, uniformly over dimensions and shapes at \(L\ge1\):
\begin{equation}\label{eq:traceenvelope}
 \left|R_0^2-\tr C\right|\ \le\
 c\left\{\sqrt{\tr\Sigma\,\norm{\Sigma}_{\rm op}L}
                    +\norm{\Sigma}_{\rm op} L\right\}.
\end{equation}
Thus if \(\tr\Sigma/(L\norm{\Sigma}_{\rm op})\to\infty\), the fraction of trusted squared radius saved at zero bias is \(\tr S/\tr\Sigma+o(1)\). When almost all the noise can be corrected, this first-order comparison can leave the entire remaining radius undetermined. The next theorem resolves that case when the fluctuations of squared lengths are spread across sufficiently many directions.

The zero-noise experiment has both radii zero. Otherwise let \(f_S=\norm S_{\rm F}=\sqrt{\tr(S^2)}\), \(f_C=\norm C_{\rm F}\), \(f=(f_S^2+f_C^2)^{1/2}>0\). Consider the condition
\begin{equation}\label{eq:diffuse}
      \sqrt L\max(\norm S_{\rm op},\norm C_{\rm op})=o(f).
\end{equation}
It controls the largest direction relative to the fluctuations of a squared error. The matrices may have different eigenspaces. When a bias bound is supplied in this section it is on \(\norm{K b}\), the actual displacement of the corrected center in the target metric.

\begin{theorem}\label{th:diffuse}
Under \eqref{eq:diffuse} and \(L\to\infty\), with unrestricted bias the sharp expansion is
\begin{equation}\label{eq:secondorder}
 R_0^2=\tr C+2\sqrt L\{f_S+\sqrt{f_S^2+f_C^2}\}+o(f\sqrt L).
\end{equation}
For a known band \(\norm{Kb}^2\le w_n\), suppose \(w_n/(f\sqrt L)\to B\in[0,\infty]\), \(f_S/f\to\alpha\in[0,1]\), and set \(\gamma=\sqrt{1-\alpha^2}\). For the band-wide result also take \(\tr S/(f\sqrt L)\to p\in[0,\infty]\). Then
\begin{equation}\label{eq:diffuseband}
 \frac{R_{\rm all}^2-\tr C}{f\sqrt L}\ \longrightarrow\
       2\gamma+\frac{Bp}{B+p}.
\end{equation}
The fraction is zero if either argument is zero, equals the finite argument if the other is infinite, and is infinite if both are infinite. A positive \(\alpha\) entails \(p=\infty\).

The nominal radius at every \(B\) satisfies \(R_0^2=\tr C+s(B)f\sqrt L+o(f\sqrt L)\). If \(\alpha=0\) then \(s(B)=2\). For \(\alpha>0\),
\begin{equation}\label{eq:diffuseprofile}
 s(B)=\max_{\substack{0\le z\le B\\j(z)\le1}}
         \{z+2\gamma\sqrt{1-j(z)}\},\qquad
 j(z)=\frac{(z-2\alpha)_+^2}{4\alpha^2}.
\end{equation}
If \(\gamma>0\), the two second-order constants first separate beyond \(B=2\alpha\). The nominal constant grows strictly until \(B=2\alpha+2\alpha^2\), and equals \(2\alpha+2\) afterwards. If \(\gamma=0\), \(s(B)=\min(B,4)\); separation and saturation occur at the same bandwidth.
\end{theorem}

\begin{figure}[htbp]
 \centering
 \includegraphics[width=.94\linewidth]{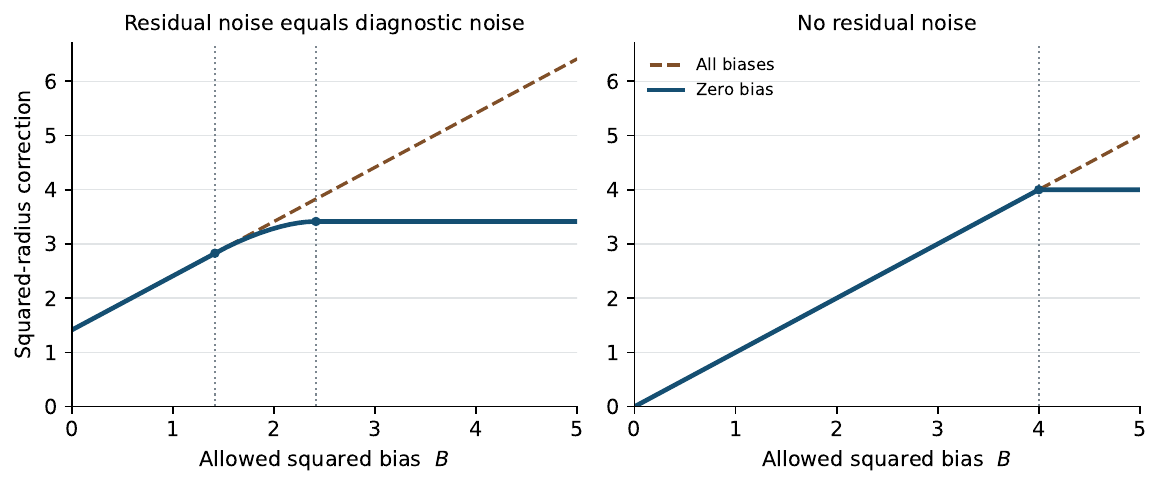}
 \caption{Sharp squared-radius corrections after subtracting \(\tr C\) and dividing by \(f\sqrt L\). On the left \(S=C=I\); separation starts at \(B=\sqrt2\) and saturation at \(B=\sqrt2+1\). On the right \(S=I,C=0\) and both thresholds are \(4\). In both panels \(d/L\to\infty\).}\label{fig:many}
\end{figure}

For example, consider the ideal diagnostic \(T=\theta+g,\ D=b+g,\ g\sim N(0,I_d)\). Knowing that \(b=0\) would give the target exactly. If \(d/L\to\infty\) and the bias is unrestricted, the smallest honest radius at zero bias is instead \((2+o(1))(dL)^{1/4}\). In this example a loss of precision comes entirely from the need to check the second measurement. If the independent corrected-center noise has covariance \(\sigma^2 I_d\) and \(S=I_d\), its nominal squared radius is
\[
 \sigma^2d+\big\{2+2\sqrt{1+\sigma^4}+o(1)\big\}\sqrt{dL}
\]
for fixed \(\sigma\ge0\). The correction term includes both the diagnostic and the error of the corrected center. Figure~\ref{fig:many} shows how residual noise splits a single threshold into two.

For two independent studies of equal precision \(I_d/n\) with means \(\theta,\theta+h\), take \(D=\sqrt{n/2}(X-Y)\). Then \(S=C=I_d/(2n)\), \(\norm{K b}^2=\norm h^2/4\). In the original measurement units, at \(d/L\to\infty\),
\begin{equation}\label{eq:twostudysecond}
 R_0^2=\frac{d}{2n}+(1+\sqrt2)\frac{\sqrt{dL}}{n}
                    +o\big(\sqrt{dL}/n\big)
\end{equation}
for unrestricted bias. Knowing \(h=0\) gives coefficient \(1\) on \(\sqrt{dL}/n\). Thus the extra squared radius required by honesty is \((\sqrt2+o(1))\sqrt{dL}/n\). With a bound \(\norm h\le\rho_n\), write \(a=n\rho_n^2/\sqrt{dL}\). The two thresholds on this scale are \(4\) and \(4+2\sqrt2\). Equation~\eqref{eq:twostudysecond} also gives an expansion of the critical-dimension function from Section~\ref{sec:two-source}: \(G_\tau(\infty)=\tau/2+(1+\sqrt2+o(1))\sqrt\tau\) as \(\tau\to\infty\). Indeed for any diverging sequence of fixed ratios, choose \(L\) sufficiently large at each ratio to approximate its defining limit to within \(o(\sqrt\tau)\), then apply \eqref{eq:twostudysecond} to this diagonal sequence.

For the orthogonal regression submodel, Baraud's finite-sample confidence ball uses a chi-square test and bounds the joint probability of accepting the model and missing the target by multiplying two independent tail probabilities \cite[Lemma~2.1]{baraud}. That construction already gives the upper-bound mechanism in the projection case. Our lower bound allows every data-dependent center and radius. It gives the same constants across the bias band for \(C,S\) with arbitrary relative eigenspaces.

The role of \(\sqrt{\sum_i\lambda_i(S)^2}\) in testing against a dense Gaussian signal is classical. Laurent, Loub\`es and Marteau develop separation rates for testing with heterogeneous variances \cite{het}. Cai and Low give minimax lower bounds and constructions for the expected squared radius of adaptive confidence balls \cite{clballs}. Here the nominal requirement puts radius and coverage on the same event at error \(e^{-L}\). In the proof the cost of accepting a biased diagnostic and the cost of missing the target after acceptance enter with their respective error exponents. This gives both constants in the transition in \eqref{eq:diffuseprofile}.

\section{An explicit radius for low-rank moment misspecification}\label{sec:rank}
In a model with many moment restrictions, the directions in which misspecification affects the estimator can be far fewer than the number of restrictions. One scalar optimization determines the entire bias curve in that case, even when the covariance and the moment maps have unrelated eigenspaces.

Observe the independent anchor and diagnostic
\begin{equation}\label{eq:indep-canonical}
 Y=\theta+A u+G,\qquad D=B u+Z,\qquad
 G\sim N(0,C),\quad Z\sim N(0,I_m),\quad G\perp Z .
\end{equation}
Here \(u\in\R^k,\ \norm u\le M\), with finite \(M\ge0\). The matrices \(A,B\) can be rectangular and rank deficient; \(C\succeq0\). Put \(P_s=I-2C/s,\ k_C(h)=-\frac12\log\det(I-2hC)\). Write \(R_{\rm all}\) for the minimax radius with the width requirement at every \(u\), and \(r_A=\operatorname{rank}A\). Define
\begin{align}
 H(s)&=s\{L+k_C(1/s)\},&
 E(s)&=\big[\lambda_{\max}\{A^\top P_s^{-1}A-\tfrac s2 B^\top B\}\big]_+,\notag\\
 V(M,L)&=\inf_{s>2\norm C_{\rm op}}\{H(s)+M^2 E(s)\}. \label{eq:lowrank}
\end{align}
Thus the optimization uses the spectrum of the known noise and a largest eigenvalue, both in the original loss metric.

\begin{theorem}\label{th:lowrank}
Uniformly over such designs and bandwidths, as \(L\to\infty\),
\[
 (1-o(1))V(M,L)\ \le\ R_0^2\ \le\ R_{\rm all}^2\
 \le (1+\eta)\left\{1+\frac{r_A}{2L}\log(1+1/\eta)\right\}V(M,L)
 \qquad(\eta>0).
\]
The right inequality holds at finite confidence and uses a fixed affine center. In particular for \(r_A=o(L)\), both squared radii equal \((1+o(1))V(M,L)\) for every sequence of bandwidths. There is no dimension bound in this Gaussian theorem.
\end{theorem}
The proof in Section~\ref{sec:designproof} constructs the affine correction and identifies a single pair of opposed biases that gives the lower bound.

\subsection{Thresholds for low-rank misspecification}
For \(C\ne0\) and \(\ker B\subseteq\ker A\), let \(T_f=AB^\dagger\), \(s_f=2\norm{C+T_fT_f^\top}_{\rm op}\), and let \(s_0\) minimize \(H\). There is a direct decision from these two numbers. If \(s_0\ge s_f\), \(V(M,L)=H(s_0)\) for all bandwidths. If \(s_0<s_f\), it increases strictly in \(M^2\) up to
\begin{equation}\label{eq:lostgate}
 M_*^2=\frac{H'(s_f)}{-E'_-(s_f)}
\end{equation}
and equals \(H(s_f)\) from then on. These are exact statements about the finite-\(L\) proxy in \eqref{eq:lowrank}; a change in that proxy is visible in the first-order radius when its relative size persists in the limit.

Indeed \(E(s)=0\) exactly when \(A^\top P_s^{-1}A\preceq (s/2)B^\top B\). Since \(A=T_fB\) and \(T_f\) vanishes on the complement of \(\operatorname{range} B\), this means \(C+T_fT_f^\top\preceq(s/2)I\). The function \(H\) is strictly convex, and \(E\) is convex and nonincreasing. Restricting the nuisance to \((\ker B)^\perp\) removes shared zero directions; on this space the active derivative from the left at \(s_f>2\norm C\) is strictly negative since \(B^\top B\succ0\) and \((P_s^{-1})'\preceq0\). The one-sided derivatives at \(s_f\) give \eqref{eq:lostgate}. Before this value every minimizer has \(E(s)>0\); the infimum of the affine objectives is concave in \(M^2\), so it increases strictly up to its plateau. If a direction in \(\ker B\) has nonzero image under \(A\), the term \(M^2E(s)\) is bounded below by \(M^2\norm{A v}^2\) for a fixed unit \(v\in\ker B\), and there is no finite plateau as \(M\) increases. Under \(\ker B\subseteq\ker A\) the low-rank equality also holds for unrestricted \(u\): apply the lower bound at arbitrarily large finite \(M\), and use \(Y-T_fD\) and the same determinant bound at any \(s\ge s_f,\ s>2\norm C_{\rm op}\) for the upper bound.

For example, take \(C=I_d,\ A=e_1,\ B=1\). If \(d/L\to\tau\in(0,\infty)\) then \(s_f=4\) and \(H'(4)=L-d(1-\log2)/2\). For \(\tau<2/(1-\log2)\) the nominal and band-wide curves rise together and saturate together; their limiting squared values at zero and at infinity, divided by \(L\), are \(q_+(\tau)\) and \(4+2\tau\log2\). Here \(q_+(\tau)\) solves \(q-\tau-\tau\log(q/\tau)=2\) with \(q>\tau\). The saturation bandwidth satisfies \(M_*^2/L\to1-\tau(1-\log2)/2\). For \(\tau\ge2/(1-\log2)\) all bandwidths have the same first-order radius (at equality use continuity of the objectives). Replacing \(e_1\) by the identity and allowing a bias in every coordinate gives exactly the equal-noise two-source experiment of Section~\ref{sec:two-source} after taking its orthogonal sum and difference, up to scale. Its two distinct thresholds occur at rank comparable to \(L\). Thus the order \(o(L)\) in Theorem~\ref{th:lowrank} is sharp as a uniform condition precluding a separation. High rank alone does not ensure a gain; Theorem~\ref{th:trace} uses the strength of the directions as well.

\subsection{Reading the matrices from a moment design}
Take independent observations with mean \(F\theta+H_0\eta\) and known covariance \(\Omega\succ0\), with \(F\) of full column rank. A row of \(H_0\) which is zero represents an exactly specified moment. In units \(\sqrt n\) take \(U=\Omega^{-1/2}F,\ H_1=\Omega^{-1/2}H_0\), \(C=(U^\top U)^{-1}\), \(A=CU^\top H_1\), \(B=Q_\perp^\top H_1\), where \(Q_\perp\) has orthonormal columns spanning \(\operatorname{range}(U)^\perp\). Apply \((CU^\top,Q_\perp^\top)\) to \(\sqrt n\,\Omega^{-1/2}\overline W\), stacking the two maps vertically. The resulting anchor and diagnostic have \eqref{eq:indep-canonical} exactly for Gaussian rows, with parameter \(\sqrt n\,\theta\) and \(u=\sqrt n\,\eta\). The transformation is invertible on the sample mean and the raw Gaussian residuals are ancillary. Divide the resulting radii by \(\sqrt n\) for \(\theta\). An ellipsoidal bound on \(\eta\) can be incorporated in \(H_0\) by a change of nuisance coordinates. Section~\ref{sec:raw} gives the same answer uniformly for a raw-sample class including non-Gaussian rows. Thus the relevant rank bound can be checked on \(F^\top\Omega^{-1}H_0\) in the original design.

\section{Borrowing at different measurement strengths}\label{sec:spectral}
The trace criterion answers whether a fixed gain is possible. Its size depends on where the auxiliary information lies. To compute it, consider independent Gaussian measurements
\begin{equation}\label{eq:spectralobs}
 X\sim N(\theta,I_d/n),\qquad Y\sim N(F\theta+b,I_d/n),\qquad
 \norm b\le\rho_n .
\end{equation}
Here \(F\) is a known square matrix, with unrestricted singular vectors. Orthogonal changes of coordinates in the two studies preserve both norms. We may thus take \(F\) diagonal with its singular values on the diagonal. Set \(c_n=\sqrt{n/L}\rho_n\to c\in[0,\infty]\). First suppose there are \(J\) blocks, with \(J\) fixed, singular value \(a_{j,n}\to a_j\ge0\), and size \(d_j/L\to\tau_j>0\). The strengths and block sizes need not be equal.

Write \(J_{\tau,B}(y)\) for the radial rate from \eqref{nb}, and \(J_\tau=J_{\tau,0}\). In block \(j\), let \(S_j=\left(\begin{smallmatrix}x_j&z_j\\z_j&y_j\end{smallmatrix}\right)\) be the Gram matrix of \(\sqrt{n/L}(X-\theta)_j,\sqrt{n/L}(Y-F\theta)_j\). Put
\begin{align*}
 t_j&=a_j^2x_j+y_j-2a_jz_j,\qquad
 g_j=x_j-(z_j-a_jx_j)^2/t_j=\det(S_j)/t_j,\\
 I_\tau(S,B)&=\tfrac12\{x-\tau-\tau\log[(x-z^2/y)/\tau]\}+J_{\tau,B}(y),\\
 D(\mathbf t)&=\sum_{j=1}^J J_{\tau_j}(t_j/(1+a_j^2)).
\end{align*}
At finite \(n\), use \(a_{j,n}\) in the observed diagnostic \(t_j=(n/L)\|(Y-FX)_j\|^2\). For any confidence exponent multiplier \(u>0\) define the following convex optimization problem (the normalization of the bandwidth stays fixed):
\begin{equation}\label{eq:blockprogram}
 \mathcal G(u,c)=\max\left\{\sum_jg_j:
 \begin{array}{l}
  S_j\succ0,\ B_j\ge0,\ \sum_j B_j\le c^2,\\[-1pt]
  \sum_jI_{\tau_j}(S_j,B_j)\le u,\quad D(\mathbf t)\le u
 \end{array}\right\}.
\end{equation}
When \(c=\infty\), omit the constraint on the sum of the \(B_j\). The objective is concave, and all displayed inequality constraints are convex. In particular a common bias budget allows the least favorable bias to choose its own allocation across strengths.

\begin{theorem}\label{th:blocks}
Under \eqref{eq:spectralobs}, \(n R_0^2/L\to\mathcal G(1,c)\). For finite \(c\), the band-wide squared radius has the same formula with the diagnostic constraint deleted. For \(c=\infty\) the band-wide limit is \(q_+(\sum_j\tau_j)\), the upper root of \(J_{\sum_j\tau_j}(q)=1\). Both limits at confidence \(1-e^{-uL}\) use thresholds \(u\) in the same normalization, with the corresponding upper root for the unrestricted band-wide value.
\end{theorem}
\begin{proof}
A center on an accepted diagnostic uses \(X_j+\lambda_j(Y_j-a_{j,n}X_j)\) in block \(j\). Its scaled squared error is the sum of \(x_j+2(z_j-a_{j,n}x_j)\lambda_j+t_j\lambda_j^2\). Minimizing at a fixed tuple gives \(g_j\) with \(\lambda_j=(a_{j,n}x_j-z_j)/t_j\). This establishes concavity of \(g_j\). The derivative of \(\sum g_j\) at any positive definite tuple is the linear loss at that tuple's minimizing weights. Hence the weights taken at a maximizer support the entire convex feasible set: their loss never exceeds the maximum there. Convexity of the rates follows from the radial dual representation and concavity of \(x-z^2/y\). For fixed cost and bounded diagnostic, each \(x_j\) is bounded by the central radial cost and \(y_j\le(a_j\sqrt{x_j}+\sqrt{t_j})^2\). Bounded cost also bounds \(y_j\) and \(x_j-z_j^2/y_j\) away from zero. The radial rate bounds \(B_j\) on this compact range of \(y_j\), for example by evaluating its dual at a fixed negative tilt. These bounds give a maximizer. For a finite bias band they also give compactness without conditioning on the diagnostic.

Here is a finite-sample upper procedure when \(d_j\ge2\). For the proof take \(u=1\); replacing the target exponent by \(uL\) in the probability bounds gives the assertion at any fixed \(u>0\). Use \(\tau_{j,L}=d_j/L\) in the radial and diagnostic rates, and \(\tau'_{j,L}=(d_j-1)/L\) in the first term of \(I\). Use the actual \(a_{j,n},c_n\) throughout. With \(h=L/(1+L)\) set
\[
  w_m=\{L+\log2+m\log[2(1+L)]\}/h .
\]
Use the program with \(D\le w_J/L\) and total joint cost at most \(w_{3J}/L\). The tuple \(S_j=\tau_{j,L}I_2,\ B_j=0\) lies in it: its diagnostic cost is zero and its joint cost times \(L\) is less than \(J/2\). On acceptance of the diagnostic constraint use the supporting center and radius \(\sqrt{L\sum g_j^*/n}\). Otherwise report the trusted ball about \(X\) at error probability \(e^{-L}/2\). For fixed bias the joint cost times \(L\), evaluated at the true bias allocation, is the sum of \(3J\) independent nonnegative variables, those in the proof of Proposition~\ref{pr:finitegauss} for each block. Each has upper tail at most \(2e^{-v}\) at \(v\ge0\). The diagnostic cost at zero bias similarly uses \(J\) independent central radial costs. Their exponential moments at \(h\) are at most \(2/(1-h)\), proving both failure bounds. The nominal joint failure is contained in the union of diagnostic rejection and joint-cost failure. A miss at other states is contained in the union of joint-cost failure and trusted-ball failure. Without a diagnostic constraint a fixed-radius center suffices at finite bandwidth. As \(L\to\infty\), the thresholds divided by \(L\) tend to one and the rates converge locally on positive definite tuples. The preceding compactness bounds hold uniformly, including for diverging \(c_n\) when the diagnostic is retained. They give the claimed upper limits.

For the converse, select a tuple with both rate inequalities strict and \(\sum g_j>r^2\). Such tuples approach a maximum by interpolation with \(S_j=\tau_jI_2,\ B_j=0\). At the selected tuple choose a sequence of bias vectors with block lengths approaching the prescribed scaled lengths \(\sqrt{B_j}\); if necessary multiply them all by \(\min(1,c_n/\sqrt{\sum B_j})\), taking the multiplier one when all are zero. Independence and the density calculation in Section~\ref{sec:application} give joint Gram density at least \(e^{-(1-\eta)L}\) on a neighborhood for some \(\eta>0\). The nominal diagnostic has a similar lower bound on a neighborhood in the \(J\) diagnostic coordinates. These remain true after replacing each limiting \(a_j\) by \(a_{j,n}\), by the invertible coordinate map \((x_j,z_j,y_j)\mapsto(x_j,z_j,t_j)\) and its unit Jacobian. Compactly contained product boxes can be used uniformly.

Average a putative rule over translations and the product of the orthogonal groups of the blocks as in the proof of Theorem~\ref{th:gram}. Translations use \((X,Y)\mapsto(X+h,Y+Fh)\). Given the observed difference vectors, project the center's offset from \(X\) onto their respective spans. The law of the resulting coefficients and the small-report flag depends only on the vector of their squared lengths. Reflection through those spans in every block simultaneously changes the signs of the perpendicular parts of the offset and preserves its conditional law. For at least one of the two reflected offsets, the squared loss on a small report is at least the loss of the projected center, by the parallelogram identity. For every choice of its coefficients this last loss is at least \(\sum g_j\). Thus throughout an open joint box where \(\sum g_j>r^2\), the conditional miss bound after averaging over offsets is at least half the conditional probability of a small report. In the common diagnostic box the integral of the conditional wide-report probability is \(o(1)\) by the nominal density bound. Integrating the joint lower bound there gives a miss probability strictly larger than \(e^{-L}\) for all large indices. Translation averaging may be performed at each index with error \(o(e^{-L})\) for the finitely many laws used. For a band-wide rule replace all reports by radius-\(r\) balls first; the same reflection then needs only the joint lower density. In the unbounded-band limit use increasing finite scaled bandwidths for the lower bound. On the full cost sublevel take \(z_j=0\) and let \(y_j\to\infty,\ B_j=y_j-\tau_j\), keeping \(\sum J_{\tau_j}(x_j)=1\) and choosing \(x_j\) proportional to \(\tau_j\) to reach \(\sum x_j=q_+(\sum\tau_j)\). The trusted ball gives the reverse inequality.
\end{proof}

\subsection{Approximation for a continuum of strengths}
Suppose every singular value of every \(F_n\) belongs to a fixed interval \([0,A]\), \(A>0\), and the finite measures \(L^{-1}\sum_{i=1}^{d}\delta_{a_{i,n}}\) converge weakly to a nonzero measure \(\mu\) with support \([0,A]\). Partition that interval into finitely many bins of mesh \(\Delta\), with no interior bin endpoint an atom. Give each bin one representative strength and dimension parameter equal to its \(\mu\)-mass. Write \(\mathcal G_\Delta\) for \eqref{eq:blockprogram} with these inputs.
\begin{cor}\label{cor:continuous}
Under these assumptions the sharp limit \(nR_0^2/L\) exists and equals \(\lim_{\Delta\downarrow0}\mathcal G_\Delta(1,c)\) for any such partitions. For sufficiently small fixed mesh its lower and upper limits are bounded by \((1-C\Delta)\mathcal G_\Delta(1,c)\) and \((1+C\Delta)\mathcal G_\Delta(1,c)\), respectively, with \(C\) independent of the number of bins.
\end{cor}
\begin{proof}
In singular coordinates replace \(F\) by the binned \(F'\). The observable invertible transformation \(Y'=Y+(F'-F)X\) preserves the new mean \(F'\theta+b\) exactly, including the physical bias band. The two centered standardized joint Gaussian densities, after transformation and in the coordinates of the binned experiment, differ in log by at most \(C_K(\Delta+\Delta^2)L\) on \(\norm u^2+\norm v^2\le KL\). Indeed the determinant of the shear is one and its Gaussian cross term has magnitude at most \(\Delta\norm u\norm v\). Outside this ball both probabilities are at most \(e^{-3L}\) for fixed sufficiently large \(K\), uniformly in the means, because \(d=O(L)\). The same comparison holds for every failure event in either direction, including one involving a randomized decision. Thus for small fixed \(\Delta\) one can compare to the binned radii at exponents \((1\pm C\Delta)L\), keeping the normalization \(L\) in \(c_n\) and the dimension parameters. Enlarge \(C\) slightly to absorb the tail. Each bin has strictly positive \(\mu\)-mass and its realized count divided by \(L\) tends to this mass. Apply Theorem~\ref{th:blocks} for this fixed partition. The value in \eqref{eq:blockprogram} is nonnegative, nondecreasing and concave in the common cost threshold by convexity of its hypograph after projection, with a feasible tuple at zero. Consequently its values at \(1\pm e\) are bracketed on the respective sides by \((1\pm e)\mathcal G_\Delta(1,c)\). The trusted bound \(q_+(\mu([0,A]))\) is uniform in the partition. Sending \(\Delta\) to zero proves existence and the formula.
\end{proof}
The spectral support assumption excludes a genuine difficulty. For \(d/L\to1,\ c=0\), take \(F=10I\), then replace one of its singular values by zero. The empirical measures have the same limit. In the first design the sharp squared constant is \(q_+(1)/101\); in the second it is at least \(2\) by restricting attention to the unmeasured direction. Exceptional directions can therefore affect the numerical radius even when they disappear from the limiting empirical measure. The unrestricted-bias gain criterion in Theorem~\ref{th:trace} allows such directions.

\subsection{The two thresholds for bias in a known subspace}
Suppose \(F=I\) and bias acts in a known \(r\)-dimensional subspace. The other \(d-r\) coordinates are measured without bias by both sources and can be averaged. The number of potentially biased coordinates determines whether the two radius criteria separate. In this example the full-band benchmark pools the unbiased coordinates at every bandwidth.

\begin{cor}\label{cor:partialrank}
Let \(r/L\to\kappa>0,\ (d-r)/L\to\nu>0\). Write \(G(c),B(c)\) for the limiting nominal and band-wide squared constants in units \(L/n\). There are two thresholds \(0<c_{\mathrm a}<c_*<\infty\). Up to \(c_{\mathrm a}\) the two constants coincide. Beyond \(c_{\mathrm a}\) the nominal one is strictly smaller. It is strictly increasing up to \(c_*\) and constant thereafter. Precisely,
\[
 G(c)=\max_{u>0,\,S\succ0}
 \{u+g(S):J_\nu(2u)+I_{\kappa,c}(S)\le1,\
                      J_\kappa(t/2)\le1\},
\]
where \(t=x+y-2z\), \(g=\det(S)/t\), and here \(I_{\kappa,c}(S)=\min_{0\le b\le c^2}I_{\kappa}(S,b)\). For finite \(c\), deleting the diagnostic constraint gives \(B(c)\). The second threshold is \(\min\sqrt{y-\kappa}\) over the unrestricted nominal maximizers. The first is the unique solution of
\[
  \lambda(c_{\mathrm a})=\kappa/(2q_+(\kappa)),
\]
where \(\lambda(c)\) is the optimal band-wide weight on the second source in the possibly biased subspace.
If \(r=o(L)\), there is no first-order separation at any bandwidth. If \(r/L\to\kappa>0,\ (d-r)/L\to0\), the two constants are those of the fully biased model of dimension ratio \(\kappa\).
\end{cor}
\begin{proof}
The pooled vector on the unaffected coordinates is sufficient there. Its scaled squared error \(u\) is independent of the active block's Gram matrix and has local cost \(J_\nu(2u)\). Its own difference is ancillary. In the block proof one now includes this independent coordinate in the cost and averages over the unaffected orthogonal group: simultaneous reflection sends the perpendicular offset on the active block and the entire offset on the unaffected block to their negatives. The projected-center loss is \(u+g\) at its minimizing weight. This gives the two formulas, including the converse for arbitrary procedures. For the upper tail bound the additional cost is one independent central radial cost; use \(w_4\) for the joint cutoff and the one-block diagnostic cutoff. The typical strict tuple is \(u=\nu/2,S=\kappa I_2\).

For finite \(c>0\) all band-wide maximizers give a common unique minimizing weight \(\lambda=\lambda(c)\). Indeed the maximum affine loss over the compact band-wide cost set is strongly convex in \(\lambda\), since \(t\) has a positive minimum there, and at each maximizer of \(u+g\) the supporting weight minimizes that maximum. For fixed \(\lambda\) the error covariance in scaled Gaussian coordinates has variances \(1/2\) and \(a=(1-\lambda)^2+\lambda^2\), with total squared scaled displacement \(\lambda^2 c^2\) in the active block at worst bias. The maximum affine loss on the cost set equals its first-order upper quantile, by the density argument or direct contraction onto this loss. Put \(v=(1-2ha)^{-1},\ v_0=(1-h)^{-1},\ k=\lambda^2 c^2/a\). Its upper quantile is
\(\nu v_0/2+\kappa a v+\lambda^2 c^2 v^2\); the unique upper tilt \(h\) solves
\[
  \nu(v_0-1-\log v_0)+\kappa(v-1-\log v)+k(v-1)^2=2.
\]
Differentiating the Chernoff optimum in \(\lambda\) at fixed optimal \(h\), then dividing by \(2v\), gives
\[
   \lambda c^2-(1-2\lambda)\{\kappa+k(v-1)\}.
\]
It is negative at zero and positive at \(1/2\). At fixed \(0<\lambda<1/2\), \(v\) decreases with \(c^2\) by the tilt equation. Dividing the derivative expression by \(c^2\) makes it strictly increasing in \(c^2\). Strong convexity and continuity now show that \(\lambda(c)\) decreases continuously from \(1/2\) at zero to zero at infinity; any weight bounded away from zero has diverging squared bias. The band-wide value is strictly increasing for finite positive \(c\), since at its optimal positive weight increasing squared bias strictly increases its upper quantile (the envelope derivative is \(\lambda^2 v\)).

At a band-wide maximizer the total rate equals one; increasing the active Gram by \(\epsilon\one\one^\top\) keeps \(t\) fixed and increases \(g\) by \(\epsilon\). Holding \(u,g\) fixed, the active cost is minimized in the two free variables \(t,\lambda=(x-z)/t\). The derivative equations from Theorem~\ref{th:threshold}, now with \(\kappa\), give \(t=\kappa/\lambda(c)\). The diagnostic thus leaves the central interval precisely at the asserted \(c_{\mathrm a}\). At equality all nominal maximizers are band-wide maximizers and have \(t=2q_+(\kappa)\). Beyond equality compactness gives strict separation. Mixing any nominal maximizer with a small amount of a band-wide maximizer shows that the upper diagnostic endpoint must be active there too.

At \(c=c_{\mathrm a}\) the active block satisfies \(y>\kappa+c^2\). Indeed \(y\le\kappa\) would make this point feasible at zero bandwidth, contradicting strict increase of \(B\). For \(\kappa<y\le\kappa+c^2\), the radial cost and its derivative vanish. The active first-order equations then give \(x=\kappa,z=0\); the entire active cost and its gradient vanish. Therefore \(J_\nu(2u)=1\) at its upper root (moving upwards excludes the lower root). Increasing the active Gram by \(\epsilon\one\one^\top\) costs \(o(\epsilon)\), payable by decreasing \(u\) by \(o(\epsilon)\) since \(J_\nu'(2u)>0\). The objective increases, a contradiction. Removing the bandwidth at \(c_{\mathrm a}\) therefore frees strictly positive cost, so \(G(\infty)>G(c_{\mathrm a})\).

Finally the accepted unrestricted set is compact and every maximizing point has total cost one. Any maximizer with \(y\le\kappa\) would be feasible at \(c=0\), also impossible. At all such points the unrestricted cost is reproduced at a finite bandwidth exactly when \(c^2\ge y-\kappa\). This proves the claimed finite \(c_*>c_{\mathrm a}\). The feasible hypograph is convex in \(c^2\), so the nondecreasing value grows strictly before its first plateau. At unrestricted bias the full-band radius is the Gaussian trusted radius after pooling the unaffected coordinates, and Theorem~\ref{th:trace} gives a strict nominal gain, since the removable trace from the active block is \(r/2\) in noise units. The same full-band benchmark is the limit for \(c_n\to\infty\), by letting finite bandwidths increase (or taking \(y\to\infty,z=0\) in the active cost set). This proves the strict separation also at infinity.

For \(r=o(L)\), the independent sum and difference representation on the active block has a bias map of rank at most \(r\), and Theorem~\ref{th:lowrank} applies to the whole vector. For \((d-r)/L\to0\) sandwich the experiment between the fully biased \(d\)-dimensional problem and the fully biased \(r\)-dimensional one: for the latter restriction hold the remaining target coordinates at zero, simulate their independent observations, then project the reported ball. Both comparison models have the same limits by Theorems~\ref{th:gauss} and~\ref{th:threshold}.
\end{proof}

\section{Inference from the original observations}\label{sec:raw}
A Gaussian approximation at a fixed probability does not control failure at probability \(e^{-L}\). We give a comparison at this smaller scale. The Gaussian upper procedure may use any measurable function of its observation, including a discontinuous diagnostic. The lower bound comes from the Gaussian members of the raw-data model.

Let \(W_i\in\R^p\) be independent and identically distributed with mean \(\mu\) and covariance \(\Omega\succ0\). Write \(Z_i=\Omega^{-1/2}(W_i-\mu)\). Assume \(p\le D_1L,\ L\to\infty,\ L=o(n)\). Use either one of the following classes, with fixed known bounds large enough to include the Gaussian law:
\begin{align}
 &\sup_{\norm v=1}\E\exp(|v^\top Z_i|/K)\le2 ;
       \label{eq:exp-mom}\\
 &\sup_{\norm v=1}\E|v^\top Z_i|^{2+\nu}\le K,\quad
       \nu>0,\quad \frac{L\,p^{\,1+1/\nu}}{n}\longrightarrow0 .
       \label{eq:poly-mom}
\end{align}
Arbitrary dependence among coordinates is allowed. At \(p\asymp L\) a sufficient sample size for the fourth-moment case is \(L^{5/2}=o(n)\).

\begin{theorem}\label{th:raw}
There is a randomized statistic \(M_n\) and a deterministic \(\epsilon_n\downarrow0\) such that uniformly over the indicated class, for every measurable \(E\subseteq\R^p\),
\begin{equation}\label{eq:raw}
 \Prob_\mu(M_n\in E)\le e^{\epsilon_n L}
           \Prob\{N(\mu,\Omega/n)\in E\}+e^{-2L}.
\end{equation}
For an unknown covariance there is a pilot estimate \(\widehat\Omega\) such that, except on probability \(e^{-3L}\), the same comparison holds conditionally on the pilots with reference \(N(\mu,\widehat\Omega/n)\), and \((1-o(1))\Omega\preceq\widehat\Omega\preceq(1+o(1))\Omega\). The unconditional comparison with the true covariance holds as well, with a possibly larger \(\epsilon_n\).
\end{theorem}

Consequently, consider any known family of admissible means, a Euclidean target function of the state, and a nominal subset. The Gaussian and original-sample minimax radii at fixed covariance obey
\begin{equation}\label{eq:rawdecision}
 R_G(L;\Omega)\ \le\ R_{\rm raw}(L;\Omega)\
 \le R_G((1+o(1))L;\Omega),
\end{equation}
where the upper bound also allows one procedure to work simultaneously over unknown positive definite covariances, assessing the radius at each covariance. In this interpretation the whole state family, including its mean map, target map and nominal subset, is specified independently of the unknown covariance. For each state the raw class includes the Gaussian sample with that same mean, covariance and target. For multiply indexed states the same \(\mu\) may occur at several target or nuisance values. The upper conclusion concerns Gaussian procedures based on the single summary, with covariance supplied. In the lower comparison the fixed-covariance Gaussian sample mean is sufficient. The radii may be defined by infima; either inequality is understood by taking arbitrarily small tolerances. The theorem does not require the two sides at distinct error exponents to coincide in every decision problem.

\subsection{Comparison for light tails}
First assume \(\Omega\) is known and use standard coordinates. Put \(x=L/n,\ v=x^{1/2},\ r=x^{1/8}\) and smooth \(S=n^{-1/2}\sum_iZ_i\) by adding an independent \(\sqrt v\,G\), \(G\sim N(0,I_p)\). Fix \(A>0\). On \(\norm z\le A\sqrt L\) the resulting density is at most \(e^{o(L)}\) times the standard normal density, uniformly. We prove this pointwise claim.

Tilt the smoothed sum by the linear functional \(h^\top(S+\sqrt v G)\), \(h=z\). The log normalizer is at most \((1+v+O_{A,K}(\sqrt x))\norm h^2/2\). This follows by the scalar third-order expansion of the row moment generating function at \(h/\sqrt n\) using \eqref{eq:exp-mom}. Under the tilt the rows remain independent, at tilt \(a=h/\sqrt n\), and the smoothing noise has the same covariance. In every direction the tilted row variance is \(1+O_K(\norm a)\) and its centered third absolute moment is bounded uniformly. For the variance bound apply Hölder's inequality to \((u^\top Z)^j(e^{a^\top Z}-1)\) for \(j=1,2\), using \(|e^t-1|\le |t|e^{|t|}\). The exponential assumption controls each factor with dimension-free constants. Expanding the tilted characteristic function, or its squared modulus using an independent row difference, gives
\[
 |\phi_a(u)|\le \exp\{-(1-O_K(\norm a+r))\norm u^2/2\}
                       \qquad(\norm u\le r).
\]
Fourier inversion bounds the supremum of the tilted density by \((2\pi)^{-p}\) times the integral of the absolute characteristic function. On \(\norm t\le r\sqrt n\) the integral is at most \((2\pi)^{p/2}e^{O_K(p(r+\norm a))}\) by the preceding inequality to power \(n\). On the complement, splitting the smoothing factor in half gives at most
\[
 (4\pi/v)^{p/2}\exp(-v n r^2/4).
\]
Here \(vnr^2/L=x^{-1/4}\) dominates \(\log(1/v)\). Undoing the tilt at \(z\) proves the stated density bound. For sufficiently large fixed \(A=A(D_1,K)\), the probability outside \(\norm z\le A\sqrt L\) is at most \(e^{-5L}\), by the directional moment bound and a \(1/2\)-net of size at most \(5^p\). This proves \eqref{eq:raw} after translating and rescaling. The essential comparison is one-sided and at logarithmic precision; smoothing allows the original observations to be lattice-valued. For related local limit and quadratic-form comparisons see \cite{smoothed,quadratic}.

Two uniform variants of the argument will be used. If the covariance of the centered row is within \(1\pm o(1)\) of the identity, the same proof changes the log-density bound by \(o(L)\). A standardized deterministic displacement \(o(\sqrt L)\) changes the Gaussian log density on the central ball by \(o(L)\) as well. If the centered rows instead have norm at most \(C R\), covariance \(I+o(1)\), and \(y=R^2L/n\to0\) with \(R\ge1\), use \(v=y^{1/2}\) and the Fourier cutoff \(\norm t\le y^{1/8}\sqrt n/R\). On the row tilt \(\|a\|\le A\sqrt{L/n}\), all likelihood weights differ from one by \(o(1)\) uniformly since \(\|a\|R=o(1)\), and the variance changes by \(o(1)\) in operator norm. The centered third absolute moment of a projection in direction \(u\) is \(O(R\norm u^3)\) by its bounded range and variance. Thus every local expansion above has an \(o(1)\) relative error in its quadratic term. The far-frequency exponent divided by \(L\) is now \(y^{-1/4}/4\). The scalar net bound outside the central ball works at the same tilts. These estimates give the same one-sided comparison in this bounded-row case.

\subsection{Polynomial tails and unknown covariance}
First consider the covariance estimate. The following construction gives relative error with the confidence needed here; it does not require the mean. It is included to specify what information the procedure uses. Robust covariance estimation with fourth moments is studied, for example, in \cite{robustcov}. Form independent pair differences divided by \(\sqrt2\) and divide them into \(k_0=\lceil c(p+L)\rceil\) groups of length \(m_0\to\infty\), taking \(k_0m_0=o(n)\). One can take \(m_0=\lfloor\sqrt{n/(p+L)}\rfloor\) up to an absolute sample-splitting factor. Let \(S_j\) be the mean outer product of the differences in group \(j\). Set \(\beta=\min(1,\nu/2)\) in \eqref{eq:poly-mom}, and \(\beta=1\) in \eqref{eq:exp-mom}. For each \(u\ne0\),
\[
 \E\left|u^\top S_j u/(u^\top\Omega u)-1\right|^{1+\beta}
       \le C_K m_0^{-\beta}.
\]
Indeed symmetrize the sum of centered squared projections by an independent copy. Conditional Rademacher signs give a \(1+\beta\) moment bounded by the sum of the \(1+\beta\) moments of the differences, since \(1+\beta\le2\). Hence for \(\zeta=m_0^{-\beta/[2(1+\beta)]}\) each relative upper and lower violation has small probability.

This statement holds simultaneously for the median in every direction except on probability \(e^{-5L}\). For each sign separately the class of violating sets in the observed matrix \(S_j\) has VC dimension \(O(p)\): on any list of \(N\ge p\) matrices the signs are those of quadratic polynomials in the \(p\) real coordinates of \(u\). Warren's sign count bounds their number by \((cN/p)^{O(p)}\) \cite{warren}. For weak boundary signs one can perturb all polynomials downwards by a sufficiently small common constant on a finite set of representatives of the realized strict-positive patterns. The usual independent ghost sample and sign symmetrization then bound the probability of a uniform deviation larger than \(1/4\) by \(8(c k_0/p)^{O(p)}\exp(-c' k_0)\), at most \(e^{-5L}\) for a sufficiently large choice of the splitting constant. On the good event the directional medians \(m(u)=\operatorname{median}_j u^\top S_j u\) lie in \((1\pm\zeta)u^\top\Omega u\). Choose a positive definite rational matrix whose quadratic forms lie between \((1-3\zeta)m(u)\) and \((1+3\zeta)m(u)\) whenever \(\zeta<1/10\). A countable dense list of unit directions suffices by continuity of the median, and a rational approximation to \(\Omega\) with strict slack exists there. Choose the first such matrix in an enumeration, with the identity as default if there is none. This is a measurable construction. It gives relative error \(O(\zeta)\); its role here is statistical, and efficient computation of this pilot is not assumed.

For exponential tails, whiten the remaining observations with this pilot. Conditionally on the good pilot their covariance is \(I+o(1)\) and their projections satisfy the same exponential bound with a fixed change of \(K\). Apply the first variant above to the normalized centered sum, adding independent Gaussian smoothing in these pilot coordinates. This calculation analyzes the error about the unknown mean; the actual statistic smooths the sample mean and does not use \(\mu\).

For polynomial tails take an additional independent preliminary estimate \(a_0\) with \(\norm{\widehat\Omega^{-1/2}(a_0-\mu)}\le1\) except on probability \(e^{-5L}\) on the good covariance event. Use the geometric median, in the pilot metric, of \(cL\) group means from groups of \(c'(p+1)\) rows each. Markov's inequality for the squared norm makes each mean within \(1/4\) with probability at least \(0.9\) for large \(c'\), since the standardized trace is at most \(2p\). The binomial tail bounds the event that more than \(1/4\) of the groups fail. Comparing the median's sum of distances to that at \(\mu\) gives distance at most one if at least \(3/4\) of the groups are good. The pilot uses \(O((1+p)L)=o(n)\) rows.

Let \(N\sim n\) be the main sample size and choose \(R\) so
\[
 \sqrt p\,(N/L)^{1/[2(1+\nu)]}\ll R\ll\sqrt{N/L}.
\]
The geometric mean of the two ends suffices by \eqref{eq:poly-mom}. Replace a row outside the ball of radius \(R\) about \(a_0\) in the pilot metric by \(a_0\). Conditionally on good pilots the probability of replacement is \(O((\sqrt p/R)^{2+\nu})\). Indeed the standardized norm has \(2+\nu\) moment \(O(p^{1+\nu/2})\) by convexity applied to its coordinate squares. Hölder's inequality in each unit direction, followed by a supremum in the direction, bounds the norm of the resulting bias by \(O((\sqrt p/R)^{1+\nu})=o(\sqrt{L/N})\) in pilot coordinates. The change in covariance in operator norm is \(O((\sqrt p/R)^\nu)=o(1)\), by the same calculation with a squared projection. The centered clipped row has norm \(O(R)\). Smooth the clipped average in pilot coordinates by the bounded-row variance specified above on the standardized-sum scale. Its centered covariance, deterministic bias and range meet all three requirements of that comparison.

Finally \(N/n=1-o(1)\); changing the reference covariance from \(\widehat\Omega/N\) to \(\widehat\Omega/n\), or to \(\Omega/n\) on a good pilot, changes the centered log density by \(o(L)\) on a Mahalanobis ball of radius \(O(\sqrt L)\). The outer Gaussian tails and all pilot failures can be made at most \(e^{-5L}\) individually. This proves Theorem~\ref{th:raw}.

For \eqref{eq:rawdecision}, take a Gaussian procedure calibrated at \(L_1=L+\epsilon_n L+2\sqrt L\), increasing \(\epsilon_n\to0\) to dominate the uniform conditional comparison slack. Apply it to \(M_n\), also averaging over its own independent seed. Both an ordinary miss and a nominal joint failure are measurable events to which \eqref{eq:raw} applies. With unknown shape use the rule for the pilot covariance. On the good pilot the two Gaussian covariances compare in either direction at a cost \(e^{o(L)}\) on the central ball, with \(e^{-5L}\) tails, uniformly over means. In particular a true-covariance rule calibrated at \(L_2=L_1+\eta_n L+2\sqrt L\), where \(\eta_n=o(1)\) dominates this second comparison slack, is feasible under the pilot covariance at \(L_1\). Thus the pilot's optimal Gaussian radius is at most the true-covariance optimum at \(L_2\). One may preselect near-minimizing rules on the countable set of possible pilot matrices, ensuring measurability. This proves the upper comparison simultaneously in shape. The lower comparison follows by restricting the raw laws to Gaussians of the given shape. For small initial sample sizes one can always use the whole-space report; the comparison and its finite error probability apply for all sufficiently large indices.

In particular \eqref{eq:traceiff} holds under \eqref{eq:exp-mom} or \eqref{eq:poly-mom} for raw pairs of total dimension \(p=d+m=O(L)\) with mean \((\theta,b)\) and known or unknown positive definite covariance. The numerator becomes \(\tr(K V^{-1}K^\top)\) if the diagnostic covariance is \(V\). For the upper implication use the Gaussian construction with slightly increased \(L\); the positive trace margin survives. For the lower implication use the Gaussian submodel. The trusted Gaussian benchmark divided by \(\sqrt n\) is first-order attainable by the same comparison and Lemma~\ref{lem:displaced}. For the linear moment experiment in Section~\ref{sec:rank}, \eqref{eq:lowrank} is stable since \(V(M,(1+\epsilon)L)\le(1+\epsilon)V(M,L)\) at a fixed design and \(M\). For a single unconstrained mean with no auxiliary data this also gives, under the stated moment and sample-size conditions, the sharp Gaussian norm quantile for the uniform minimax error of point estimation. With unknown shape one uses the smoothed statistic as the point estimate and the pilot to calibrate its radius. These deductions use the actual observations and permit covariance estimation. In the hidden-regime example of Section~\ref{sec:hidden} the common regime is drawn once for the pair of summary vectors. Independent sampling of rows with the stated moment bounds is a different observation model.

\begin{cor}\label{cor:rawprofiles}
For fixed numbers of studies and feature groups, suppose each row of the original iid sample is the stacked vector of all study summaries before averaging. Its mean satisfies the corresponding Gaussian model and its covariance has that model's replicated structure. Under \eqref{eq:exp-mom} or \eqref{eq:poly-mom} with the dimension and sample-size conditions of Theorem~\ref{th:raw}, the sharp critical-regime norm, sparse-bias, unknown-label and joint-configuration profiles in Theorems~\ref{ap:main}, \ref{th:sparsebias}, \ref{th:ms-front} and~\ref{th:allorbits} hold for the original observations. Each simultaneous Gaussian guarantee transfers to one procedure on these observations. The repeated-block covariance matrices may be unknown in a fixed compact subset of the positive definite cone when the grouping and the covariance structure are given. For \(p=o(L)\), Theorem~\ref{th:lowsources} transfers with arbitrary unknown positive definite \(\Omega\).
\end{cor}
\begin{proof}
Use the statistic \(M_n\) of Theorem~\ref{th:raw}, followed by the corresponding single Gaussian rule at \(L'=L+o(L)\) with enough slack as in \eqref{eq:rawdecision}. Comparison applies to the joint failure for each fixed mean and width bound, uniformly in that state, including any external randomization used by the rule. The procedures do not receive the nominal submodel on which their width is being evaluated. In the Gaussian formulas \(d/L'\to\tau\); the bias Grams in \(L'\)-units are multiplied by \(L/L'\to1\). On bounded Grams the constants are continuous along these sequences by strict interpolation toward the typical Gram. In unbounded configurations the divergent eigenvalues remain divergent, their eigenvectors are unchanged, and the same reduced finite configuration survives by the deletion limit in Theorem~\ref{th:allorbits}. The scalar version follows by continuity at infinity. The finite face formulas have the same limits by their compact cutoff and interpolation argument. The critical sparse guarantee has a constant independent of all amplitudes. Finally restrict the raw class to Gaussian observations: their sample mean is sufficient at fixed covariance and their residuals can be generated independently of the mean. Every Gaussian lower bound therefore applies to the original experiment.

For unknown repeated-block covariance, average the pilot from Theorem~\ref{th:raw} over simultaneous orthogonal transformations of the row index within each known feature group, independently across groups. Equivalently set cross-group covariances to zero and repeat the average of each group's diagonal feature blocks. In the equal-precision isotropic model average also over its stipulated source symmetries to obtain a scalar covariance. These averages preserve the true covariance and both relative Loewner bounds on the good pilot event. Invertible fixed changes of variables, including subtracting the anchor, preserve these bounds as well. Conditional on the pilots, the new structured Gaussian reference and the original reference in Theorem~\ref{th:raw} compare at log-density cost \(o(L)\) on a Mahalanobis ball of radius \(O(\sqrt L)\), with \(e^{-5L}\) outer tails by the argument for \eqref{eq:rawdecision}. Use the structured estimate to calibrate one Gaussian procedure at the enlarged exponent. Its target and full-model mean constraints are expressed in the original coordinates and require no estimated labels.

On a good pilot sequence the estimated feature blocks and their true values converge to the same subsequential limits. For the finite face program the compact upper and strict-interpolation lower proof of Theorem~\ref{th:ms-front} applies along these convergent designs. For the configuration program the estimated whitening and the change from \(L\) to \(L'\) take the true diagnostic Gram to \(P^\top BP\) with \(P\to I\). The bounded-coordinate argument following Theorem~\ref{th:allorbits} makes this change uniform even for arbitrarily large physical biases. On the compact covariance family the resulting error in the reported sharp constant is uniformly \(o(1)\) on the good pilot event. For the norm and sparse assertions the corresponding scalar rescaling preserves all constants in their physical units. In the low-dimensional case use the full positive definite pilot directly. A relative Loewner error at most \(\eta=o(1)\) puts the pilot noise ellipsoid between the true ellipsoids at radii \(\sqrt{1-\eta}\) and \(\sqrt{1+\eta}\). This applies to both the full and nominal feasible sets in \eqref{eq:low-source-geom}. Homogeneity puts the pilot's \(D_J(1)\) between those same factors times the true value, simultaneously over \(J\). The Gaussian submodel with the covariance revealed still supplies all lower bounds.
\end{proof}

\subsection{Two regressions with different designs}\label{sec:regression}
In two independent studies observe \(n\) original pairs in each study,
\[
 y_{si}=x_{si}^\top\beta_s+\varepsilon_{si},\quad
 \beta_1=\theta,\quad \beta_2=\theta+b,\quad s=1,2 .
\]
Rows are iid within each study and the law of the designs is independent of the coefficients. Suppose \(\E x_{si}x_{si}^\top=Q_s\succ0\); standardized design projections are uniformly sub-Gaussian. Errors are independent of their own design, centered, have variance \(\sigma_s^2>0\), and have uniformly sub-Gaussian standardized tails. The class permits Gaussian errors. Take \(d=O(L),\ L=o(n)\). For this regression result take the design second moments and error variances supplied. With \(S_s=\sigma_s^2 Q_s^{-1}\), the sharp test for a fixed proportional reduction relative to the first study is
\begin{equation}\label{eq:olsindex}
 \liminf\frac{\tr\{S_1(S_1+S_2)^{-1}S_1\}}{L\norm{S_1}_{\rm op}}>0 .
\end{equation}
The criterion concerns procedures using the original designs and responses. Coverage is uniform in \(\theta,b\), while the small-width requirement is uniform in \(\theta\) at \(b=0\). Its benchmark is \(q_L(S_1)/\sqrt n\). The matrices may be ill conditioned and need not commute.

For the upper comparison, in coordinates standardized by \(S_s\), the \(\sqrt n\)-scaled least-squares error is \(\widehat G_s^{-1}Z_s\), where
\[
 \widehat G_s=\frac1n\sum_i Q_s^{-1/2}x_{si}x_{si}^\top Q_s^{-1/2},
 \qquad Z_s=n^{-1/2}\sum_i Q_s^{-1/2}x_{si}\varepsilon_{si}/\sigma_s .
\]
A \(1/4\)-net and scalar exponential bounds for squared sub-Gaussian projections give \(\|\widehat G_s-I\|_{\rm op}\le C\sqrt{L/n}\), except on probability \(e^{-5L}\) with a large fixed \(C\). Score directions have uniform exponential moments since they are products of sub-Gaussian variables. Thus \(\norm{Z_s}\le C'\sqrt L\) except on \(e^{-5L}\), and replacing \(Z_s\) by the full least-squares error costs \(O(\sqrt{L/n}\sqrt L)\) in Euclidean norm on that event. A singular sample design can return the whole space. To transfer an arbitrary Gaussian confidence rule despite this dependent remainder, compare the smoothing kernels: for \(\alpha>0\) and covariance \(vI\),
\[
 \phi_v(z-S-r)\le(1+\alpha)^{p/2}
      \exp\{\norm r^2/(2\alpha v)\}\,\phi_{(1+\alpha)v}(z-S).
\]
This follows by completing squares. Apply it in the stacked standardized coordinates with \(v=\sqrt{L/n},\ \alpha=(L/n)^{1/4}\), integrating on the good event and paying the bad-event probability separately. The factor is \(e^{o(L)}\), so the light-tail proof applies to the scores and gives the upper comparison for the smoothed regressions.

For the lower comparison fix one admissible design law, common to all coefficients, and use independent Gaussian errors of the supplied variances for every coefficient pair. Given the designs, the two least-squares estimators are sufficient, with conditional standardized covariances \(\widehat G_s^{-1}\). Simulate an independent pair of designs and, from candidate Gaussian coefficient observations, produce the responses as \(y_s=X_s\widetilde\beta_s+\sigma_s(I-P_{X_s})g_s\), where \(g_s\) are independent standard Gaussian vectors and \(P_{X_s}\) projects onto each design column space. Under the Gaussian conditional coefficient distribution this exactly reproduces the data on full-rank designs. Compare this kernel using instead coefficients with covariances \(S_s/n\), independent of the designs. On the good-design event the conditional density ratios in either direction are at most \(e^{o(L)}\) on a centered standardized ball of radius \(C\sqrt L\); its complements cost at most \(e^{-5L}\) under both laws for sufficiently large \(C\). Thus every raw rule with error \(e^{-L}\) yields a fixed-covariance Gaussian rule with error \(e^{-(1-o(1))L}\). This applies to joint width and coverage as well. Theorem~\ref{th:trace} and Gaussian level stability now prove \eqref{eq:olsindex} in both directions. The independence of the errors and the design is used in this argument. Ordinary convergence in probability of a fitted Jacobian would not justify an exponentially small failure guarantee.

\subsection{The label profile for original observations, including contact}\label{sup:rawcontact}
The comparison in Theorem~\ref{th:raw} has a logarithmic error \(o(L)\). We first specify exactly what it yields for the label experiment. We then refine the same construction at a larger sample size. All constants in this subsection can depend on the fixed moment bounds and on an upper bound for \(p/L\). Supplied covariances are fixed. Statements uniform in a varying supplied or estimated design take \(\Gamma\) in a fixed compact positive definite family and use the contact for the true design. Width at a given true covariance is minimax over all row laws in the selected moment class at that covariance. For unknown covariance, coverage is required over the whole design family. The upper procedure may use an independent seed.

\begin{prop}\label{sup:rawaway}
Under the assumptions of Corollary~\ref{cor:rawprofiles} for three studies, the exact-sphere conclusions of Theorem~\ref{th:labelbias} transfer uniformly on closed sets of squared lengths separated by a positive distance from contact, including divergent lengths. The nested-class conclusion of Corollary~\ref{cor:labels-nested} transfers uniformly on the whole half-line.
\end{prop}
\begin{proof}
Run the Gaussian rule on the statistic of Theorem~\ref{th:raw}, with its structured pilot if needed, at exponent \(L'=L+o(L)\) chosen as in \eqref{eq:rawdecision}. Conditional on a good pilot, a Gaussian joint failure bound at that exponent gives raw failure at most \(e^{-L}\) after including the pilot failures. The dimensions and physical squared lengths in the reference experiment are \(d/L'\) and \(B'=BL/L'\). For a sequence of bounded \(B\) away from contact take any subsequence on which the design and nominal length converge. Both costs and all joint costs converge locally uniformly on positive definite compact sets, by \eqref{eq:ms-profile} and \eqref{lb:radial}. On the overlap an interior common diagnostic at that same limiting length exists. Interpolating toward its strictly feasible lifts gives continuity from below of the constrained value; compactness gives continuity from above. Outside the overlap the single-face argument applies. The locally continuous contacts in Corollary~\ref{sup:open}'s proof ensure that a fixed separation is preserved by the pilot and \(L'\).

For divergent \(B\), the additional marginal selection test in Theorem~\ref{th:labelbias} identifies the reliable label except on \(o(e^{-L'})\) uniformly along convergent designs. Project the biased difference onto its mean direction: its scaled noise has variance \(C_{ff}/L'\), its mean length tends to infinity, and the central rejection cutoff stays bounded. A one-dimensional Gaussian tail proves the assertion. The revealed-face limit follows from Theorem~\ref{th:allorbits} along the same converging designs. For nested classes take any sequence of allowances and then a sequence of actual squared lengths below them. At bounded contact lengths the closed joint constraints bound every upper limit by the running supremum. At other lengths the preceding bounds apply. Strict interpolation from below, including in the allowance, proves the continuity of that supremum as in Corollary~\ref{cor:labels-nested}. A Gaussian subclass gives the matching lower bounds in the three cases: once the covariance is supplied its sample mean is sufficient. Given the mean observation \(\bar W\), draw independent standard Gaussian \(g_j\) and return \(\bar W+\Omega^{1/2}(g_j-\bar g)\) to simulate the full sample. These arguments apply to subsequences of all possible good pilots and hence give the required uniform upper bounds.
\end{proof}

We next prove a comparison with multiplicative error tending to one on the part of the sample space relevant to confidence balls. Assume \(p=O(L)\). For exponential moments impose \(L^9=o(n)\). For the polynomial moment with exponent \(2+\nu\) impose \(L^{10+11/\nu}=o(n)\). These sufficient powers let us keep an explicit bound throughout the Fourier calculation.

\begin{lemma}\label{sup:strongcomparison}
In either class there is a statistic \(M_n\) such that, on a pilot event of probability at least \(1-O(e^{-5L})\), for every measurable \(E\),
\[
 \Prob_\mu(M_n\in E\mid \text{pilots})
 \le e^{o(1)}\,\Prob\{N(\mu,\widehat\Omega/n)\in E\}
          +O(e^{-5L}) .
\]
Here the \(o(1)\) and the tail constant are uniform, and the good pilot satisfies
\(\|\Omega^{-1/2}\widehat\Omega\Omega^{-1/2}-I\|_{\rm op}=o(1/L)\).
With supplied covariance take \(\widehat\Omega=\Omega\). The bound remains valid for independently randomized rules by integration.
\end{lemma}
\begin{proof}
For the covariance pilot take \(k_0=\lceil C(p+L)\rceil\) groups of independent pair differences as in the proof of Theorem~\ref{th:raw}. In the exponential case take each group of size \(m_0=\lceil L^5\rceil\). In the polynomial case put \(\beta=\min(1,\nu/2)\) and use
\(m_0=\lceil L^{3(1+\beta)/\beta}\rceil\). The uniform median-of-quadratic-forms bound proved there gives relative error \(O(m_0^{-\beta/[2(1+\beta)]})=o(1/L)\), using \(\beta=1\) in the exponential case. Its exceptional probability is at most \(e^{-5L}\). Averaging the estimate over the known covariance symmetries preserves both Loewner bounds. For polynomial tails use also the independent preliminary center \(a_0\) from Theorem~\ref{th:raw}, with pilot-metric distance at most one from the true mean outside probability \(e^{-5L}\). It costs \(O((1+p)L)\) rows. If \(N\) rows remain, the assumptions imply \(L(n-N)/n=o(1)\): the covariance pilot costs \(O(L^6)\) rows in the first case and \(O(L^{1+3(1+\beta)/\beta})\) in the second.

Condition on good pilots and whiten their covariance. With exponential moments, use the empirical mean of the remaining rows with independent Gaussian smoothing in these coordinates. For the centered normalized sum let \(x=L/N,\ a_*=1,\ r=x^{1/8},\ v=x^{1/2}\), where \(vI\) is the added covariance on the standardized sum scale. Write \(\eta=o(1/L)\) for the operator error of a row covariance from \(I\) in these coordinates. The row exponential moment bound is uniform after this whitening.

For polynomial moments replace a row beyond pilot distance \(R\) from \(a_0\) by \(a_0\). Choose \(R\) by taking \(R^2\) to be the geometric mean of
\[
  p(NL)^{1/(1+\nu)}\quad\hbox{and}\quad N/L^9 .
\]
The ratio of the first quantity to the second tends to zero: its \((1+\nu)\)-th power is \(p^{1+\nu}L^{10+9\nu}/N^\nu\), and \(p=O(L)\). The directional clipping bounds in Theorem~\ref{th:raw} give a standardized row bias \(\Delta\) and covariance error bounded by
\[
 \sqrt{NL}\|\Delta\|=o(1),\qquad
 \eta\le o(1/L)+O((\sqrt p/R)^\nu)=o(1/L).
\]
For the second assertion \(R^2/p\gg(NL)^{1/(1+\nu)}\), and the sample-size condition gives \((NL)^{\nu/[2(1+\nu)]}\gg L\). A centered clipped row has norm at most a fixed multiple of \(R\). In this case take \(a_*=R,\ x=R^2L/N,\ r=x^{1/8},\ v=x^{1/2}\). In both constructions \(Lr=o(1)\). Polynomial clipping and the extra mean pilot can be used also with a supplied covariance.

For precision we record the density estimate. Let \(S=N^{-1/2}\sum_{\ell=1}^N Z_\ell+\sqrt v\,G\), where the \(Z_\ell\) are the centered main-sample rows in pilot coordinates (clipped in the polynomial case) and \(G\sim N(0,I_p)\) independently. At \(\|z\|\le A\sqrt L\) tilt the whole sum by \(h=z\). The row tilt is \(h/\sqrt N\). Uniformly over these tilts, a centered row projection has third absolute moment at most \(C a_*\|u\|^3\) and tilted variance between \((1\pm C(\eta+\sqrt x))\|u\|^2\). For exponential tails these follow by the directional exponential moment bounds and Hölder's inequality, as in Theorem~\ref{th:raw}. For clipped rows, the density multiplier changes by \(O(R\|h\|/\sqrt N)=O(\sqrt x)\) uniformly; boundedness times the variance bounds the third moment. Integrating the directional variance twice along the tilt gives
\[
 \log \E e^{h^\top S}\le \tfrac12\|h\|^2[1+C(\eta+\sqrt x+v)] .
\]
For \(\|t\|\le r\sqrt N/a_*\), Taylor expansion applied to the difference of two independent tilted rows bounds the modulus of the row characteristic function raised to power \(N\) by
\(\exp[-(1-C(\eta+\sqrt x+r))\|t\|^2/2]\).
Here the third-order remainder relative to the quadratic term is at most \(Ca_*\|t\|/\sqrt N\le Cr\). The integral over this region is at most
\((2\pi)^{p/2}\exp[O(p(\eta+\sqrt x+r))]\).
On its complement the smoothing factor alone bounds the integral by
\[
 (4\pi/v)^{p/2}\exp[-vNr^2/(4a_*^2)] .
\]
After division by \((2\pi)^{p/2}\) this is \(o(1)\), since the negative exponent is \(Lx^{-1/4}/4\), dominating \(O(p\log(2/v))\). Fourier inversion for the tilted density followed by the inverse tilt therefore gives
\[
  f_S(z)\le(2\pi)^{-p/2}e^{-\|z\|^2/2}
          \exp[O(L(\eta+\sqrt x+r+v))+o(1)] .
\]
The exponent error tends to zero. A \(1/2\)-net and a one-dimensional Chernoff bound at tilts of order \(\sqrt L\) give tail at most \(e^{-5L}\) outside \(A\sqrt L\) for a sufficiently large fixed \(A\), since \(p=O(L)\). Adding back the clipping displacement \(\sqrt N\,\Delta=o(1/\sqrt L)\) changes the Gaussian log density there by \(o(1)\); the density bound can first be used at a slightly larger fixed \(A\). Finally replacing \(N\) by \(n\) in the Gaussian reference changes that log density by \(O((p+L)|n-N|/n)=o(1)\). Integration proves the lemma.
\end{proof}

\begin{cor}\label{sup:rawat}
Under Lemma~\ref{sup:strongcomparison}, the revealed value in Theorem~\ref{th:labelbias} holds for original observations at \(B=B_i^*(\tau)\) whenever \(|d-\tau L|+L|B_n-B_i^*(\tau)|=O(1)\). In the three-study example, the two moving-window limits for \(z_n\to-\infty\) and \(z_n\to+\infty\) hold as well.
\end{cor}
\begin{proof}
Apply the Gaussian procedure at \(L'=L+\log4\) to \(M_n\). On good pilots, its conditional probability of joint failure transfers with factor \(e^{o(1)}\) and additive \(O(e^{-5L})\). The unused fraction of \(e^{-L}\) absorbs the pilot tails. The physical change of exponent replaces \(v=d/L,\ B_n\) by \(v'=d/L',\ B'=B_nL/L'\). At bounded \(B_n\) both move by \(O(1/L)\). The structured pilot changes each positive definite study covariance block by \(o(1/L)\), uniformly on a compact design family. By the local Lipschitz bound in the proof of Corollary~\ref{sup:open}, \(L'|B'-B_i^*(v';\widehat\Gamma)|=O(1)\) on the stipulated contact sequence. The two supporting tilts and the unique contact diagnostic converge; their nonzero density factors stay uniformly bounded, as in Theorem~\ref{th:labelbias}. This gives the revealed upper value along every good pilot sequence. Revealed-face constants are continuous at these bounded lengths by single-face strict interpolation. The Gaussian submodel gives the converse.

For the specified example the transition coordinate computed at \((L',v',B',\widehat\Gamma)\) differs from its true value by \(O(1)\). Indeed the minimized maximum of the two costs is locally Lipschitz in all these parameters, by their compact positive definite minimizing diagnostics and locally bounded partial derivatives in \eqref{lb:radial}. Near these contacts the competing optimal length is strictly positive and the Hessian and gradients in the moving-window proof remain nondegenerate under sufficiently small perturbations. On the negative-divergence side the same calibrated test therefore supplies the revealed upper value uniformly. On the positive-divergence side the closed upper bound follows from compactness, including for varying pilot designs. In both cases the corresponding Gaussian lower bound at the true design applies. This proves the claimed limits.
\end{proof}

\section{Proofs for general Gaussian designs}\label{sec:designproof}
\subsection{Gaussian radii at exponential confidence}\label{sec:quantile-tool}
For \(C\succeq0,\ C\ne0\), set \(k_C(h)=-\frac12\log\det(I-2hC)\) and, for \(s>2\norm C_{\rm op}\), put \(P_s=I-2C/s\).
\begin{lemma}\label{lem:displaced}
Let \(m_0\) be any displacement. As \(\ell\to\infty\), the squared upper quantile of \(\norm{N(m_0,C)}\) at error \(e^{-\ell}\) is \((1+o(1))U(C,m_0,\ell)\), uniformly over dimensions, covariances and displacements. Here
\[
 U(C,m_0,\ell)=\inf_{s>2\norm C_{\rm op}}
       \{s[\ell+k_C(1/s)]+m_0^\top P_s^{-1}m_0\}.
\]
It is at most \(U\) at every \(\ell>0\). In particular changing \(\ell\) to \((1+o(1))\ell\) preserves the first-order quantile.
\end{lemma}
\begin{proof}
The log moment generating function of \(Y=\norm{N(m_0,C)}^2\) is
\[
 K_0(h)=\log\E e^{hY}=k_C(h)+h m_0^\top(I-2hC)^{-1}m_0 .
\] There is a unique \(h\) satisfying \(hK_0'(h)-K_0(h)=\ell\), since the left side increases from zero to infinity. Exponential Markov gives the upper bound \(x=K_0'(h)=U\), with \(hx\ge\ell\). Under exponential tilting by \(hY\), \(h(Y-x)\) has the distribution of
\(\sum_i [a_i(Z_i^2-1)/2+b_i Z_i]\) for independent standard normal variables. In the eigenbasis of \(C\), \(a_i=2h\lambda_i/(1-2h\lambda_i)\); put \(\ell_i=h m_{0,i}^2 a_i(1+a_i)\). Direct Gaussian completion of squares gives
\[
 \ell=\tfrac12\sum_i[a_i-\log(1+a_i)]+\sum_i\ell_i,\qquad
 b_i^2=2(1+a_i)\ell_i .
\]
On \(a_i\le\sqrt\ell\), the variance of the sum is \(O(\ell^{3/2})\), using \(a^2\le2(1+a)[a-\log(1+a)]\). On the remaining set the count is \(O(\sqrt\ell)\), \(\sum a_i=O(\ell)\), and \(\sum|b_i|=O(\ell)\) by Cauchy--Schwarz. For each such \(i\), keep \(Z_i\) within \(\ell^{-1/2}\) of a zero in \([-1,1]\) of its quadratic summand (existence follows at the endpoints and zero). This costs at most \(O(\sqrt\ell\log\ell)\) in negative log probability and makes the sum there \(O(\sqrt\ell)\). Independently the remaining sum has absolute value \(O(\ell^{3/4})\) with probability at least \(3/4\). Changing measure back yields
\(\Prob(Y\ge(1-O(\ell^{-1/4}))x)\ge e^{-\ell-O(\ell^{3/4})}\).
Apply this bound first at \(\ell'=\ell-2c\ell^{3/4}\) for a sufficiently large absolute \(c\). Since \(U(C,m_0,\ell')\ge(\ell'/\ell)U(C,m_0,\ell)\) for \(\ell'\le\ell\), this proves the quantile statement. The same comparison and its reverse for an increased exponent give level stability.
\end{proof}

\subsection{When a small number of diagnostic directions can be hidden}
Here is a lower bound for all reporting rules. In the model \eqref{eq:indep-canonical}, suppose the admissible set of \(u\) contains zero and the two specified alternatives \(\pm v\).
If \(r\) is feasible at the nominal state, then, uniformly for \(\norm{Bv}\le4\sqrt L\),
\begin{equation}\label{eq:reflect}
 e^{-\norm{Bv}^2/2}\Prob\{\norm{G+Av}>r\}
       \le \exp\{-L+O(\sqrt L+1)\}.
\end{equation}
To see this, average the anchor input of the reporting rule over a growing translation cube as in Proposition~\ref{pr:loc}. For the three states this gives a kernel for the offset from \(Y\) and the radius given \(D\), with risks at most \(e^{-L}+o(e^{-L})\) by choosing the cube sufficiently large at each index. Under \(D\sim N(0,I_m)\), the event \(|(Bv)^\top D|\le2\norm{Bv}\) has probability at least \(2\Phi(2)-1\), also when \(Bv=0\). Both alternative diagnostic likelihoods there are at least \(\exp(-\norm{Bv}^2/2-2\norm{Bv})\) relative to nominal. Couple the two alternative errors as \(G+Av\) and \(-G-Av\), using the same sampled offset. On a small report their separation exceeds \(2r\) with probability \(\Prob(\norm{G+Av}>r)\), independent of the diagnostic and kernel. The baseline wide-report probability is at most \(e^{-L}+o(e^{-L})\). Summing the two alternative miss probabilities gives \eqref{eq:reflect}. This argument also applies when \(C=0\).

\begin{proof}[Proof of Theorem~\ref{th:trace}, necessity]
Rescale the target so \(\norm{\Sigma}_{\rm op}=1\). There is a contraction \(W\) with \(K=\Sigma^{1/2}W\); choose its columns in the range of \(\Sigma\) by taking a pseudoinverse. We may represent the noises in \((T,D)\) as \((\Sigma^{1/2}g,W^\top g+H)\), with \(g\) standard Gaussian and \(H\) independent Gaussian of covariance \(I-W^\top W\). For the band-wide claim take the submodel \(b=K^\top\Sigma^\dagger\theta\). The residual \(D-K^\top\Sigma^\dagger T\) is independent and parameter-free. The Gaussian translation radius for fixed-radius balls is \(q_L(\Sigma)\), by translation averaging and maximal Gaussian mass of a ball centered at zero. With width required everywhere, one can replace all reports by radius-\(r\) balls without increasing the failure probability.

First consider subsequences with \(\tr\Sigma\le D_0 L\) in these units. A vanishing trace ratio then entails \(\tr(KK^\top)=o(L)\). Choose \(\eta=\sqrt{\tr(KK^\top)/L}+L^{-1/2}\), and project onto the right singular vectors with squared singular values greater than \(\eta\), using a projection \(P\) of rank \(k=o(L)\). Restrict the unknown bias to these directions. The canonical anchor \(Y=T-KD\) is independent of \(D\), with covariance \(C=\Sigma-KK^\top\) and mean \(\theta-Kb\). The other diagnostic directions are ancillary in this restricted problem. In \eqref{eq:reflect}, integrate over \(\norm v\le4\sqrt L\) in \(\operatorname{range}(P)\) against \((2\pi)^{-k/2}\,dv\), using \(Av=-Kv,\ Bv=v\). The volume factor is at most \(\exp\{O(k[1+\log(L/k)])\}=e^{o(L)}\). The standard Gaussian mass outside the ball is at most \(e^{-2L}\) for all large indices by its squared-norm moment generating function. For \(k=0\) just use \(v=0\). We obtain
\[
 \Prob\{\norm{N(0,\Sigma')}>r\}\le e^{-L+o(L)},\qquad
 \Sigma'=C+KPK^\top=\Sigma-K(I-P)K^\top .
\]
The deleted covariance has trace \(o(L)\) and operator norm \(o(1)\). Its \(1-e^{-L}\) Gaussian radius is \(o(\sqrt L)\), by the Gaussian norm bound \(\sqrt{\tr S}+\sqrt{2L\norm S_{\rm op}}\) (also obtained from the central quadratic moment generating function). Independent Gaussian addition, the triangle inequality at error \(e^{-L}/2\) and Lemma~\ref{lem:displaced} imply \(q_L(\Sigma')/q_L(\Sigma)\to1\), since \(q_L(\Sigma)\gtrsim\sqrt L\). This proves the necessary direction on every subsequence of bounded \(\tr\Sigma/L\). If \(\tr\Sigma/L\to\infty\), the bound in \eqref{eq:traceenvelope} below gives the same conclusion for a vanishing trace ratio, since \(q_L^2(\Sigma)\sim\tr\Sigma\). Every subsequence has a further subsequence of one of these two types. A zero lower limit of the trace ratio therefore precludes a fixed proportional gain.
\end{proof}

\begin{proof}[Proof of Theorem~\ref{th:trace}, sufficiency]
Take \(\norm{\Sigma}_{\rm op}=1\) and a positive lower bound \(\alpha\) on the trace ratio. First suppose \(\tr\Sigma\le D_0L\), so \(\tr(KK^\top)\ge\alpha L\). Take the central tilt \(h\) of Lemma~\ref{lem:displaced} and \(x=k_\Sigma'(h)=U(\Sigma,0,L)\). Evaluating the infimum at \(s=4\) gives \(x\le C_x L\), \(C_x=4+2D_0\log2\), since \(-\log(1-\lambda/2)\le(\log2)\lambda\) on \([0,1]\), and \(1/C_x\le h<1/2\). Under this tilt of \(\|T-\theta\|^2\), \(g\) has covariance \(V=(I-2h\Sigma)^{-1}\), while \(H\) retains its original law. Exclude eigenvectors of \(V\) with eigenvalues greater than \(M\), for a constant \(M\) to be chosen. Their number is at most \(2hx/(M-1)\) since \(\tr(V-I)=2hx\). In the row space of \(W\) take the projection \(Q\) onto the orthogonal complement there of the image of these excluded vectors under \(W^\top\). This costs at most \(C_xL/(M-1)\) units of \(\tr(KK^\top)\), as \(\norm K_{\rm op}\le1\). Choose \(M\) so \(\tr(KQK^\top)\ge\alpha L/2\).

Accept if \(\norm{KQD}\le C_0\sqrt L\), with \(C_0\) large enough for the nominal rejection probability to be at most \(e^{-3L}\) because its noise has trace at most \(D_0L\) and largest eigenvalue at most one. On acceptance use \(T-\epsilon KQD\). On rejection use the trusted ball about \(T\) at error \(e^{-L}/4\). If \(\norm{KQb}>C_1\sqrt L\) with \(C_1>C_0+\sqrt6\), the acceptance probability is at most \(e^{-3L}\) by a one-dimensional projection. Otherwise under the tilt the cross term
\[
 Z_*=(T-\theta)^\top KQD,\qquad
 \E_h Z_*=\tr(V KQK^\top)\ge\alpha L/2
\]
is below \(\alpha L/4\) with probability at most \(e^{-\kappa L}\) for a constant \(\kappa>0\). Indeed \(WQ\) has zero component on every excluded vector, and \(\Sigma\) preserves this decomposition. After expressing \(g,H\) in independent standard coordinates, the symmetric quadratic matrix of \(Z_*\) has operator norm \(O(M+1)\) and Frobenius norm \(O((M+1)\norm{KQ}_{\rm F})=O(\sqrt L)\). For the \(g,g\) block use \(V^{1/2}\Sigma^{1/2}KQW^\top V^{1/2}\), on which both outer factors can be restricted to the retained eigenspaces. For the \(g,H\) block the second outer factor is a covariance square root of norm at most one. Its linear part has squared coefficient norm at most \(MC_1^2L\). For a centered Gaussian quadratic plus linear form with these bounds, completing squares or expanding its log determinant gives \(\log\E_h e^{-u(Z_*-\E_h Z_*)}\le C u^2L\) for all sufficiently small \(u>0\). Choosing a fixed such \(u\) proves the stated tail.

Write \(Y_*=\norm{T-\theta}^2\). Changing measure back gives
\(\Prob(Y_*\ge x-aL,\ Z_*<\alpha L/4)\le e^{-L+(ha-\kappa)L}\).
Also \(\Prob(Y_*>x+sL)\le e^{-L-hsL}\). Take a fixed \(a>0\) with \(ha<\kappa/2\) and \(a<1\). On acceptance with \(Y_*<x-aL\), the squared error is at most \(x+(-a+2\epsilon C_0\sqrt{C_x}+\epsilon^2 C_0^2)L\). Choose \(\epsilon>0\) so this is at most \(x-aL/2\) and \(\epsilon C_0^2\le\alpha/8\). In the remaining good region \(Y_*\le x+sL,\ Z_*\ge\alpha L/4\), the squared error is at most \(x+(s-\epsilon\alpha/2+\epsilon^2 C_0^2)L\). Choose \(s=\epsilon\alpha/8\). Consequently one may use squared radius \(x-cL\) on acceptance, for a fixed \(c>0\) sufficiently small. Acceptance with a miss has probability \(o(e^{-L})\) uniformly in \(b\), and rejection at the nominal state has the same bound. Since \(q_L^2(\Sigma)\sim x\le C_xL\), this is a fixed proportional gain. For \(\tr\Sigma>D_0L\) the bound \eqref{eq:traceenvelope} gives \(R_0^2\le\tr\Sigma-\tr(KK^\top)+O((D_0^{-1/2}+D_0^{-1})\tr\Sigma)\), while \(q_L^2(\Sigma)\ge\tr\Sigma-O(\sqrt{\tr\Sigma})\). Choose \(D_0\) sufficiently large depending on \(\alpha\). The two constructions give a common fixed improvement, completing the proof.
\end{proof}

\subsection{Proof of Theorem~\ref{th:lowrank}}
\begin{proof}
Assume first that \(C\ne0\). For \(q\in\R^k\) let
\[
 f(s,q)=H(s)+q^\top\{A^\top P_s^{-1}A-\tfrac s2 B^\top B\}q .
\]
This is convex and differentiable in \(s\) (use the perspective of \(k_C\) and convexity of \(s/(s-2\lambda)\)). Its maximum over \(\norm q\le M\) is the objective in \eqref{eq:lowrank}, which diverges at both ends since \(C\ne0\). At an interior minimizing \(s_*\) one can choose a maximizing \(q_*\) whose \(s\)-derivative is zero. Indeed the left and right derivatives of the maximum are the minimum and maximum of the active derivatives, by compactness and difference quotients. If the largest eigenvalue is positive, the active vectors form the radius-\(M\) sphere in its top eigenspace. The derivative quadratic form on this sphere takes an interval of values, including in dimension one where it is constant. At a zero eigenvalue use the whole ball in the nullspace. With a negative largest eigenvalue, or \(M=0\), use \(q=0\). This proves \(V=\inf_s f(s,q_*)\) with a single nuisance direction. In particular \(\norm{Bq_*}^2/2\le L\), by letting \(s\to\infty\).

Take \(q=\sqrt{1-\gamma}\,q_*\) with \(\gamma=L^{-1/4}\) for large \(L\). Then \(\ell=L-\norm{Bq}^2/2\ge\gamma L\) and \(\inf_s f(s,q)\ge(1-\gamma)V\) by affinity in \(qq^\top\). The lower bound \eqref{eq:reflect} forces the radius to dominate the displaced Gaussian quantile with exponent \(\ell-O(\sqrt L+1)\). Lemma~\ref{lem:displaced} therefore gives \(R_0^2\ge(1-o(1))\inf_s f(s,q)\) uniformly, proving the lower bound.

For attainment fix \(s>2\norm C_{\rm op}\), \(t=s/2\), \(b_0=\sqrt{E(s)}\) and \(A_0=P_s^{-1/2}A\). Since \(A_0^\top A_0\preceq t B^\top B+b_0^2 I\), there is a contraction \(J=(J_1,J_2)\) such that
\[
     A_0=\sqrt t\,J_1 B+b_0 J_2,\qquad J_1J_1^\top+J_2J_2^\top\preceq I .
\]
Define it on the range of the stacked map \(u\mapsto(\sqrt t B u,b_0u)\) by sending its image to \(A_0u\), and set it to zero on the orthogonal complement. Its range lies in that of \(A_0\); this also gives an implementation using a pseudoinverse. Use the center \(Y-TD\) with \(T=\sqrt t\,P_s^{1/2}J_1\), of rank at most \(r_A\). Its covariance is \(C'=C+TT^\top\), and its residual bias map \(A-TB\) satisfies
\[
 (A-TB)(A-TB)^\top\preceq b_0^2 (I-2C'/s).
\]
At \(s'=(1+\eta)s\) the matrix \(I-2C'/s'\) is positive definite, and the displaced term in the upper quantile bound is at most \(M^2 b_0^2\). The matrix determinant lemma increases \(k_C(1/s')\) by at most \((r_A/2)\log(1+1/\eta)\) on replacing \(C\) by \(C'\); the eigenvalues of \(2T^\top P_{s'}^{-1}T/s'\) are at most \(1/(1+\eta)\). Since \(H(s)\ge s L\), exponential Markov proves the upper inequality by taking \(s=s_*\). For the limit one can take \(\eta=\max\{1/L,r_A/L\}\).

If \(C=0\), the lower objective at fixed \(q\) is \(\|Aq\|^2+s(L-\|Bq\|^2/2)\). Extend it to \(s=0\) by continuity. At a positive minimizer the same active-derivative argument gives \(q_*\) with zero slope. At a boundary minimizer the largest active slope is nonnegative, so take an active \(q_*\) with \(\|Bq_*\|^2/2\le L\). In both cases \(V=\|Aq_*\|^2\). At \(q=\sqrt{1-L^{-1/4}}q_*\), the deterministic tail in \eqref{eq:reflect} forces \(r\ge\|Aq\|\) for all sufficiently large \(L\). The upper argument applies at every \(s>0\); if the infimum is at zero, \(Y\) itself has deterministic error at most \(M\norm A_{\rm op}=\sqrt V\).
\end{proof}

\section{Proof of the many-direction expansion}\label{sec:manyproof}
For \(H\succeq0\) and \(V=\norm{N(m,H)}^2\), set \(v_0=\tr(H^2)+2m^\top Hm\) and \(s_H=\norm H_{\rm op}\). For \(x>0\),
\begin{align}
 \Prob\{V>\tr H+\norm m^2+2\sqrt{v_0 x}+2s_Hx\}&\le e^{-x},\notag\\
 \Prob\{V<\tr H+\norm m^2-2\sqrt{v_0 x}\}&\le e^{-x}. \label{eq:twogausstails}
\end{align}
Indeed the centered log moment generating function is at most \(h^2 v_0/(1-2s_Hh)\) for \(0<h<1/(2s_H)\), and at most \(h^2v_0\) for \(h<0\), by diagonalizing the exact Gaussian formula. Exponential Markov bounds with the optimizing tilt give the inequalities. Deterministic cases can be read directly.

To prove \eqref{eq:traceenvelope} set \(x=L+\log4,\ M_1=f_S\sqrt x,\ M_2=\norm S_{\rm op}x\). Accept when
\begin{equation}\label{eq:energytest}
 \norm{KD}^2\le\tr S+2M_1+2M_2 .
\end{equation}
This has rejection probability at most \(e^{-x}\) at \(b=0\). Write \(m=Kb,\ w=\norm m^2\). By the second bound in \eqref{eq:twogausstails}, if
\(w-2\sqrt{M_1^2+2M_2w}>2M_1+2M_2\), then acceptance has probability at most \(e^{-x}\). This condition holds when \(w>w_*=8M_1+12M_2\), by \(2\sqrt{2M_2w}\le w/2+4M_2\). When \(w\le w_*\), the independent center \(T-KD\) has squared error with upper quantile at most
\[
 \tr C+w_*+2\sqrt{(\tr C^2+2\norm C_{\rm op}w_*)x}
             +2\norm C_{\rm op} x .
\]
Use that radius squared on acceptance and the whole space on rejection. The acceptance and coverage bounds prove feasibility, including the nominal joint event. Since \(S,C\preceq\Sigma\) this upper bound differs from \(\tr C\) by at most the right side of \eqref{eq:traceenvelope}. The \(b=0\) Gaussian translation model alone requires \(q_L^2(C)\). By Chebyshev's inequality this is at least \(\tr C-2\sqrt{2\tr C^2}\) at \(L\ge1\), also when \(C=0\). This proves the envelope.

To calculate the relevant Gaussian tails, take \(H\succeq0\). Assume that \(\sqrt L\norm H_{\rm op}=o(f)\) and that \(\norm H_{\rm F}/f\) tends to \(a>0\). For \(V=\norm{N(0,H)}^2\), a deviation \(y f\sqrt L\) above or below \(\tr H\), with fixed \(y>0\), has log probability \(-[y^2/(4a^2)+o(1)]L\) on the corresponding outer side. Indeed
\[
 L^{-1}\log\E\exp\{h\sqrt L(V-\tr H)/f\}\ \longrightarrow\ h^2a^2
\]
for each fixed real \(h\) by expanding the log determinant. Derivatives of orders one and two converge as well by the same convergent power series. For the lower probability bound on a short open interval tilt so the limiting mean is in its interior: the variance of \((V-\tr H)/(f\sqrt L)\) under this tilt is \(O(1/L)\). Change measure back and let the interval shrink to the target deviation. The upper probability bound follows from exponential Markov. The same argument brackets drifting thresholds with the same positive limit, and at thresholds \(o(f\sqrt L)\) on either side of the mean the one-sided probability has log scale \(o(L)\). In particular the \(1-e^{-L}\) quantile is \(\tr H+(2a+o(1))f\sqrt L\). When \(\norm H_{\rm F}=o(f)\), direct Chernoff bounds at any fixed real \(h\) instead give arbitrarily large decay exponents for every nonzero fixed deviation on this scale.

\begin{proof}[Proof of Theorem~\ref{th:diffuse}]
\emph{Nominal upper bound.}
Use \eqref{eq:energytest}, with center \(T-KD\) on acceptance and the whole space on rejection. The band-wide criterion is treated below. Consider a subsequence on which \(f_S/f\to\alpha,\ f_C/f\to\gamma\), first allowing either to be zero. Biases with \(w/(f\sqrt L)\) above a sufficiently large constant can be handled by the diagnostic alone with acceptance \(o(e^{-L})\): use the preceding bound for \(w_*\) with \(x=2L+\log4\), which only enlarges the diagnostic cutoff. For the remaining biases take any further subsequence where \(w/(f\sqrt L)\to z\ge0\).

For a squared radius \(\tr C+s f\sqrt L\), the upper exponential costs (lower bounds on negative log probabilities divided by \(L\)) for diagnostic acceptance and for an error of the corrected center greater than the radius have respective lower limits
\[
 j_\alpha(z)=\frac{(z-2\alpha)_+^2}{4\alpha^2},
 \qquad k_\gamma(s,z)=\frac{(s-z)_+^2}{4\gamma^2}.
\]
Interpret a zero denominator as \(+\infty\) for a positive numerator and zero otherwise. To see the bounds, centered noncentral squared norms have the same log moment limits at fixed tilts as their central counterparts: the additional term after centering is bounded by \(O(h^2 L\,\norm H_{\rm op}w/f^2)=o(L)\) for \(H=C,S\). The threshold in \eqref{eq:energytest} is \(\tr S+(2\alpha+o(1))f\sqrt L\). Apply exponential Markov with the optimal sign, using arbitrarily large fixed tilts when the limiting variance coefficient is zero.

The diagnostic and corrected-center errors are independent for each fixed bias. Their costs therefore add. For \(\alpha>0\) and \(s>s(B)\), every \(0\le z\le B\) has \(j_\alpha(z)+k_\gamma(s,z)>1\), including points with \(j_\alpha(z)=1\). This is uniform on the bounded range of \(z\) by compactness, lower semicontinuity and the subsequence argument. Hence an accepted miss has probability \(o(e^{-L})\) uniformly over the band. Nominal rejection costs at most \(e^{-L}/4\). In the case \(\alpha=0\), each fixed \(z>0\) is rejected with arbitrarily large exponential cost, and \(s>2\) pays for a miss at \(z=0\). Each fixed strict \(s\) is feasible at the prescribed error for all sufficiently large indices. Letting \(s\) decrease to the limiting coefficient gives the upper bound on the minimax radius.

\smallskip\noindent\emph{Lower bounds.}
An arbitrary center can use both observations, and a bias-dependent direction of its offset cannot be fixed in advance. We use priors to obtain a bound for all centers. Let \(R=K^\top K\) and introduce a translation \(\xi\sim N(0,\lambda I_d)\). At the nominal prior set \(b=0,\ \theta=\xi\). At the alternative take independently \(b\sim N(0,tR)\), \(\theta=\xi+Kb\). The observations can be written as \(Y=T-KD=\xi+G_C,\ D=b+Z\) with independent noises. Consequently the marginal law of \(Y\) is identical under the two priors and is independent of \(D\). The variance \(\lambda\) can be taken arbitrarily large at each index.

First assume \(\alpha>0\). Fix \(z>0\), with \(z<B\) for a finite band. Put \(t=z f\sqrt L/f_S^2\). Then \(t\norm S_{\rm op}=o(1)\), and under the alternative prior \(Kb\sim N(0,tS^2)\), with mean squared length \(z f\sqrt L\). If the band is finite with \(z<B\), its violation probability is \(e^{-\omega(L)}\). Indeed \(\tr S^2/\norm S_{\rm op}^2\gg L\), and \eqref{eq:twogausstails} at any fixed multiple of \(L\) bounds fluctuations of \(\norm{Kb}^2\) by \(o(f\sqrt L)\) with that tail probability. For \(B=\infty\) the same argument applies to a diverging finite normalized band. Averages of the prescribed risks under this prior can exceed \(e^{-L}\) by at most this negligible violation probability.

Let \(\mathcal A\) be the event of reporting a radius at most the proposed one. Under the nominal predictive law \(P_0(\mathcal A)\ge1-e^{-L}\). The alternative predictive law \(P_t\) has diagnostic covariance \(I+tR\). Its likelihood ratio relative to \(P_0\) increases in
\[
     Q=D^\top R(I+tR)^{-1}D .
\]
The independent anchor and any external random seed are ancillary for this comparison. By the Neyman--Pearson inequality \(P_t(\mathcal A)\) is at least the probability under \(P_t\) that \(Q\) is below its \(1-e^{-L}\) nominal quantile. Under \(P_0\) this quadratic has weights given by \(R'=R(I+tR)^{-1}\); under \(P_t\) they are the eigenvalues of \(R\). Both have Frobenius norm \((\alpha+o(1))f\), and
\[
 \tr R-\tr R'=\tr\{t S^2(I+tS)^{-1}\}=(z+o(1))f\sqrt L .
\]
The moderate-deviation calculation therefore yields \(P_t(\mathcal A)\ge\exp\{-[j_\alpha(z)+o(1)]L\}\). This also holds at \(z=0\) by taking the nominal prior itself.

Given the observations, the alternative target has a Gaussian posterior with deterministic covariance
\[
       H=C(I+C/\lambda)^{-1}+tS^2(I+tS)^{-1}.
\]
This follows from the independent posteriors of \(\xi\) given \(Y\) and \(b\) given \(D\), including singular prior or noise matrices by restricting to their ranges. Choose \(\lambda\) so the change from \(C\) in its first summand has trace \(o(f\sqrt L)\) and Frobenius norm \(o(f)\). The second has Frobenius norm at most \(t\norm S_{\rm op} f_S=o(f)\) and operator norm \(o(f/\sqrt L)\). Thus \(\tr H=\tr C+(z+o(1))f\sqrt L,\ \norm H_{\rm F}/f\to\gamma\), and \(\sqrt L\norm H_{\rm op}/f\to0\). For any reported center, Gaussian ball mass is maximized at the posterior mean. On a small report the conditional miss probability is at least the upper tail of \(\norm{N(0,H)}^2\) at \(\tr C+s f\sqrt L\), independently of the observed values. If \(\gamma>0\) this is at least \(\exp\{-[k_\gamma(s,z)+o(1)]L\}\) by the moderate-deviation lower bound (below the mean the exponential cost is zero). If \(\gamma=0\) and \(s<z\), Chebyshev's inequality gives a conditional miss probability tending to one.

For \(\gamma>0,\ s<s(B)\), one can choose \(z\) with \(j_\alpha(z)+k_\gamma(s,z)<1\), taking \(z<B\) when \(B>0\) is finite. To verify the endpoints, a maximizing \(z\) at \(j_\alpha=1\) and \(s<z\) can be moved slightly towards zero, and continuity permits the same inward perturbation at the band boundary whenever the exponent inequality is strict. At \(B=0\) take \(z=0\). Multiplying the predictive small-report and posterior miss bounds now violates honesty. For \(\gamma=0\), use \(s<z<\min(B,4)\), or \(z=0\) and the known nominal mean-length lower bound if \(s<0\). In the latter case the prior's squared norm concentrates to within \(o(f\sqrt L)\) of \(\tr C\) by Chebyshev, unless the negative proposed squared radius is already impossible. This proves the nominal lower bound. If \(\alpha=0,\ \gamma=1\), the translation problem at \(b=0\) already needs \(q_L^2(C)=\tr C+(2+o(1))f\sqrt L\) for every bandwidth.

A finite-sample consequence of the same lower proof is useful for computations at unrestricted bandwidth. Let \(q_R\) be the \(1-e^{-L}\) nominal quantile of \(D^\top R(I+tR)^{-1}D\), for \(t>0,\ R\ne0\). Let \(\pi_t\) be the probability that a central Gaussian quadratic with weights given by \(R\) is at most \(q_R\). Every feasible small radius \(r\) must satisfy
\[
  \pi_t\Pr\{\norm{N(0,C+tS^2(I+tS)^{-1})}>r\}\le e^{-L}.
\]
Indeed the predictive small-report bound and posterior Gaussian mass bound above are exact at finite sample size, and \(\lambda\) can be sent to infinity. In the nontrivial case \(R\ne0,\ t>0\) the limiting norm law is continuous.

\smallskip\noindent\emph{Band-wide widths.}
Write \(p_n=\tr S/(f\sqrt L)\) for the diagnostic trace on the fluctuation scale, and \(B_n=w_n/(f\sqrt L)\) for the bias budget on that scale. The inequality \(f_S^2\le\norm S_{\rm op}\tr S\) implies \(p_n\to\infty\) whenever \(\alpha>0\). At bounded \(B_n\) use the center \(Y+\ell KD\), where \(Y=T-KD\) and \(\ell=B_n/(p_n+B_n)\) (take zero when both vanish). Its covariance is \(C+\ell^2 S\) and its squared bias is at most \((1-\ell)^2w_n\). The extra trace and squared bias together contribute at most \(f\sqrt L\,B_n p_n/(B_n+p_n)\). Its covariance has Frobenius norm \((\gamma+o(1))f\): when \(p_n\to\infty\), \(\ell\to0\), and when \(p_n\) stays bounded we have \(f_S=o(f)\). The bounded-bias noncentral moment bound above therefore adds at most \((2\gamma+o(1))f\sqrt L\) to the worst mean squared error for coverage. As before, use a fixed positive tolerance on the coefficient before taking the limit.

For the converse, first take \(p>0,\ B>0\) with \(B\) finite, and \(0<z<B\). Use the same diffuse translation prior but put \(b\sim N(0,t P)\), \(P\) the projection onto \(\operatorname{range}(K^\top)\), and \(t=z/p_n\). Its induced target bias has covariance \(tS\) and mean squared length \(z f\sqrt L\). Since \(\tr S/\norm S_{\rm op}=p_n f\sqrt L/\norm S_{\rm op}\gg L\), the probability of violating the band is \(e^{-\omega(L)}\) by \eqref{eq:twogausstails}. The posterior contribution of \(Kb\) to the target covariance is \(tS/(1+t)\), with normalized trace \(zp_n/(p_n+z)\) and Frobenius norm \(o(f)\) by the same two cases as for \(\ell\). Replace all reports by fixed-radius balls first; every pointwise failure bound is preserved. The posterior central Gaussian upper tail therefore has to be at most \(e^{-L}+e^{-\omega(L)}\). Its quantile expansion gives the lower coefficient \(2\gamma+zp/(p+z)\), taking \(z\) for the fraction at \(p=\infty\). If \(\gamma=0\), use Chebyshev at any fixed distance below its mean on scale \(f\sqrt L\). Let \(z\uparrow B\). When \(p=0\) or \(B=0\) the known nominal Gaussian translation bound already gives \(2\gamma\), interpreted with this same Chebyshev convention when \(\gamma=0\).

For \(B=\infty\), the finite-band lower bounds apply at every fixed \(B'\) eventually. Let \(B'\uparrow\infty\). If \(p<\infty\), then \(\alpha=0\) and the trusted center \(T\) has covariance \(\Sigma=C+S\) of Frobenius norm \((1+o(1))f\) and trace \(\tr C+(p+o(1))f\sqrt L\). Its upper quantile matches. If \(p=\infty\), the lower bounds already diverge on this scale. This proves \eqref{eq:diffuseband} in all cases.

Finally maximize the one-variable expression. Up to \(z=2\alpha\) its value is \(z+2\gamma\). Above that point put \(h=(z-2\alpha)/(2\alpha)\in[0,1]\); the expression becomes \(2\alpha+2\{\alpha h+\gamma\sqrt{1-h^2}\}\), maximized at \(h=\alpha\). This gives both thresholds and the unrestricted value \(2\alpha+2\). With \(\gamma=0\) the eligible range ends at four. Every sequence of designs has a subsequence on which the Frobenius ratios converge. The same unrestricted expansion on every such subsequence gives \eqref{eq:secondorder} without a limit assumption on those ratios.
\end{proof}

\section{Evaluation for two Gaussian measurements}\label{sec:application}
Use \(U_1=\sqrt{n/L}(X-\theta)\) and \(U_2=\sqrt{n/L}(Y-\theta)\) as the two columns. Their entries have noise variance \(1/L\) and their mean difference has norm \(\beta\le c_n=\rho_n\sqrt{n/L}\). In this section \(S=U^\top U\) and \(t=h(S)\) is scalar.

\subsection{Local densities and uniform tail bounds}
The rate of \(y=\norm{U_2}^2\) at \(\beta^2=B\) is \(J_B(y)\). More precisely if \(\beta_n\to\sqrt B<\infty\), its log density divided by \(L\) converges locally uniformly on \((0,\infty)\) to \(-J_B(y)\). Rotate the bias onto the first coordinate and write
\[
 y=s^2+Q,\quad s\sim N(\beta_n,1/L),\quad Q\sim\chi^2_{d-1}/L,\quad s\perp Q.
\]
The density of \(y\) is the integral, over \(|s|<\sqrt y\), of the product of the Gaussian density and the density of \(Q\) at \(y-s^2\). Stirling's formula gives the latter log density divided by \(L\) as \(-J(y-s^2)+o(1)\) on compact positive arguments. On \(0<Q<\eta<\tau/2\) this density is bounded by its value at \(\eta\) for large \(L\), since its mode tends to \(\tau\). Sending \(\eta\downarrow0\) gives arbitrary exponential suppression there. On the remainder the integral has logarithmic cost
\[
 \inf_{s^2<y}\{\tfrac12(s-\sqrt B)^2+J(y-s^2)\}.
\]
For \(y\) in a compact positive interval the minimizers stay uniformly away from \(Q=0\). Integrating on a small interval around a minimizer bounds the density below, and bounding by the maximum times the integration length bounds it above. The same bounds along every convergent sequence \(y_n\to y>0\) give local uniformity. The minimizing \(s\) solves \(\tau s/(y-s^2)=\sqrt B\); the ratio on the left is strictly increasing on this interval. Write \(s=v\sqrt B\), \(y-s^2=\tau v\), including \(B=0\) by continuity. Then
\begin{equation}\label{nb}
 v=\frac{2y}{\tau+\sqrt{\tau^2+4By}},\qquad
 J_B(y)=\tfrac12\{(1-v^{-1})y-\tau\log v-B(v-1)\}.
\end{equation}
This evaluation also follows from the dual expression in Section~\ref{sec:two-source} with \(v=(1-2h)^{-1}\). The minimizing \(B\) for \(K_c(y)\) is zero below \(\tau\), \(y-\tau\) on \([\tau,\tau+c^2]\), and \(c^2\) above that interval. One way to check is to differentiate \(J_B(y)\) in \(B\), obtaining \((1-v)/2\); \(v=1\) at \(y=\tau+B\). Hence \(K_c(y)\) is respectively \(J(y),0,J_{c^2}(y)\) on these ranges. For \(c=\infty\) the last range is empty.

Conditional on \(U_2\), the projection \(z/\sqrt y\) is \(N(0,1/L)\), and \(x-z^2/y\) is an independent \(\chi^2_{d-1}/L\). The conditional distribution of this pair is constant in \(U_2\). The density in \((x,y,z)\) thus has locally uniform log cost
\[
 I(S,B)=J(x-z^2/y)+z^2/(2y)+J_B(y)
\]
for each convergent sequence of bias magnitudes. The Jacobian \(1/\sqrt y\) costs \(o(L)\) on these compacts. Minimizing over \(0\le B\le c^2\) gives \eqref{rate}. Each minimizing \(B\) is finite, including at \(c=\infty\); one may take \(\beta_n=\min(\sqrt B,c_n)\). At zero bias \(t/2\sim\chi_d^2/L\). These facts give the lower density condition of Theorem~\ref{th:gram}, with a distinct positive margin on a neighborhood at every strict-cost point.

The function \(I(S,B)\) is jointly convex. Indeed \(x-z^2/y\) is concave, the negative logarithm is convex and decreasing, and \(J_B(y)\) is a supremum of affine functions of \((y,B)\). Partial minimization preserves convexity of \(I_c\). Its extension by \(+\infty\) to singular matrices is lower semicontinuous. To check compactness on bounded cost and bounded \(t\), use \(I_c\ge J(x)+K_c(y)\), \(y\le(\sqrt x+\sqrt t)^2\), the divergence of \(K_c(y)\) at zero, and the term \(-\log(x-z^2/y)\). The corresponding extended \(J(t/2)\) has compact positive sublevels. Interpolating any \(S\) with \(\tau I_2\) makes both costs strict, and matrices on the same fiber move to the same diagnostic. This verifies simultaneous strict approximation.

For clarity, we verify the uniform upper bounds as well. If \(\beta_n\) stays bounded, \(x,y\) are exponentially tight at speed \(L\) with arbitrarily large cost outside sufficiently large intervals, by the Gaussian squared-norm moment generating function at a fixed positive tilt below \(1/2\). The probability of \(y\le\eta\) is bounded by the central \(\chi^2_{d-1}/L\) lower tail from the decomposition \(y=s^2+Q\). The same central lower tail controls \(x-z^2/y\le\eta\). These costs diverge as \(\eta\downarrow0\). On the resulting compact positive definite region the uniform density estimate applies along every subsequence on which \(\beta_n\) converges. Every such limiting rate \(I(S,B)\) dominates \(I_c(S)\). On the accepted diagnostic interval outside \(K_{1+2\epsilon}\) the infimum limiting cost is at least \(1+2\epsilon\) by continuity on that compact set. This bounds the second term in \eqref{tails} by \(o(e^{-L})\) for bounded bias subsequences. For a sequence \(\beta_n\to\infty\), the projection of \(U_2-U_1\) onto the bias direction gives
\[
  \Prob_{\beta_n}(t\le T)\le
   \exp[-L(\beta_n-\sqrt T)_+^2/4]
\]
for each fixed \(T\). The subsequence criterion now gives uniformity over the entire allowed band. The central chi-square density and tail bounds just established for its law give the first term of \eqref{tails} at cost at least \(1+\epsilon\).

\subsection{The optimal ball and the price of bias}
Theorem~\ref{th:gram} now gives \eqref{front} because the fibers of \(I_c\le1\) are convex and \(g_2=g\). The whole accepted set is also convex, so a single fixed weight attains the upper bound as described after that theorem. More explicitly, on the slightly enlarged accepted set find a maximizer \(S^*=(\begin{smallmatrix}x&z\\z&y\end{smallmatrix})\) of \(g\). Then use weights \(w_X=(y-z)/t,\ w_Y=(x-z)/t\), with entries and \(t\) evaluated at \(S^*\). These minimize \(w^\top S^*w\), and the derivative of \(g\) at \(S^*\) in a direction \(T\) is \(w^\top T w\). Optimality on a convex set gives \(w^\top(S-S^*)w\le0\) throughout the set. This proves directly that the prescribed weights attain the desired bound. Enlarging the cost thresholds handles the desired finite error level for all large indices. This proves Theorem~\ref{th:gauss}.

At \(c=0\), \(I_0(S)=(\tr S-2\tau-\tau\log(\det S/\tau^2))/2\). Write \(a=(1,1)^\top/\sqrt2\) and \(S_*=\tau I_2+(q_+-\tau)aa^\top\). Then \(t=2\tau\), \(I_0=1\), and \(g(S_*)=q_+/2\). Averaging \(X,Y\) gives the matching upper bound. The radial quantile of a single source is \(q_+\) in squared scaled units by the central density and tails. For \(c>0\), \(y_*=(q_++\tau)/2>\tau\) gives \(K_c(y_*)<J(y_*)\). Add a small positive multiple of \(\one\one^\top\) to \(S_*\); this preserves \(t\) and increases \(g\) while the matrix stays feasible. This proves \(G_\tau(c)>q_+/2\).

Since \(g\le x\) and \(I_\infty\ge J(x)\), \(G_\tau(\infty)\le q_+\). Equality requires both \(x=q_+\) and \(g=x\), the latter forcing \(z=x\). But at \(x=q_+\),
\[
 I_\infty=J(x)+\tfrac{\tau}{2}\log\{x/(x-z^2/y)\}+K_\infty(y)
\]
can be at most one only if \(z=0\). Compactness proves the strict upper inequality. Each unrestricted maximizer has \(I_\infty=1\), since adding a small multiple of \(\one\one^\top\) increases \(g\) at fixed \(t\). If at such a maximizer \(y\le\tau\), it would already be feasible at \(c=0\), contradicting the strict gain above the pooled value. Thus \(y>\tau\) there. The maximizing set is compact and equality of costs at one of its members holds exactly for \(c^2\ge y-\tau\). This gives \(c_*(\tau)\); the bound follows from \(x\le q_+,t\le2q_+\) and \(y\le(\sqrt x+\sqrt t)^2\). This proves Corollary~\ref{cor:gains}.

\begin{prop}\label{pr:curve}
As a function of \(u=c^2\), \(G_\tau(\sqrt u)\) is concave, strictly increasing up to \(c_*^2\), and has right derivative \(q_+/(4\tau)\) at zero. Every unrestricted maximizer has \(t=2q_+\).
\end{prop}
\begin{proof}
The feasible set in the variables \(S,B,u\) is convex because \(I(S,B)\le1\), \(0\le B\le u\) and the diagnostic interval are convex constraints. The objective \(g\) is concave as an infimum of linear functions. Projection of the hypograph gives concavity in \(u\). A nondecreasing concave function which has equal values at two arguments is constant thereafter. Corollary~\ref{cor:gains} determines the first value of \(u\) at which this occurs.

At \((S_*,0)\) the derivative of \(I\) in \(B\) is \(-(q_+-\tau)/(4\tau)\). Its matrix gradient is \((1-\tau/q_+)aa^\top/2\) in the trace inner product, while \(\nabla g=aa^\top/2\). The convex supporting plane for \(I\) and the concave supporting plane for \(g\) give
\(G_\tau(\sqrt u)\le q_+/2+u q_+/(4\tau)\).
For the opposite derivative take \(S=S_*+saa^\top,\ B=u\); this keeps the diagnostic fixed. The derivative in \(s\) of \(I(S,0)\) at zero is \((1-\tau/q_+)/2>0\), so the equation \(I(S,u)=1\) has a local solution \(s=u q_+/(2\tau)+o(u)\) by \eqref{nb} and implicit differentiation. Here \(g(S)=(q_++s)/2\). Finally, \(\diag(q_+,M')\) for \(M'\ge\tau\) has \(I_\infty=1\) and its \(g\) tends to \(q_+\) as \(M'\to\infty\). If an unrestricted maximizer had \(t<2q_+\), mixing in a small amount of this matrix with sufficiently large \(M'\) would keep \(t\) admissible and increase \(g\) by concavity.
\end{proof}

\subsection{A finite-sample choice of the ball}
The preceding large-deviation argument identifies the optimal constant. In the Gaussian model every input to an honest attaining rule can also be chosen directly from \(n,d,\rho_n,\delta\), without an asymptotic tolerance or a search over true bias values. In this paragraph subscripts on \(J_{\tau,B},J_{\tau},K_{\tau,c}\) show the dimension parameter used in Section~\ref{sec:two-source}.

\begin{prop}\label{pr:finitegauss}
Let \(d\ge2,\ L=\log(1/\delta)>0,\ \tau_L=d/L,\ \tau'_L=(d-1)/L,\ c_n=\sqrt{n/L}\rho_n\) (possibly infinite). Set
\[
 a_L=L+\log4,\qquad h_L=L/(1+L),\qquad
 b_L=\{L+\log2+3\log[2(1+L)]\}/h_L .
\]
Define the convex set \(\mathcal A_L\) of positive definite Gram matrices by
\begin{align*}
 L J_{\tau_L}(t/2)&\le a_L,\\
 L\widetilde I(S)&\le b_L,\qquad
 \widetilde I(S)=\tfrac12\{x-\tau'_L-\tau'_L\log[(x-z^2/y)/\tau'_L]\}
                 +K_{\tau_L,c_n}(y).
\end{align*}
Choose \(S^*\) maximizing \(g\) on this set and the weights \(w_X,w_Y\) obtained from it in Section~\ref{sec:application}. If the observed \(t\) passes the first inequality, use the ball about \(w_XX+w_YY\) of radius \(\sqrt{Lg(S^*)/n}\). Otherwise report the ball about \(X\) with radius \(\sqrt{\chi^2_{d,1-\delta/2}/n}\), where the symbol under the square root denotes a chi-square quantile. The procedure is honest for every allowed bias at every sample size. At zero bias it covers and reports radius at most \(\sqrt{Lg(S^*)/n}\) with probability at least \(1-\delta\). It attains \eqref{front} along every sequence in Theorem~\ref{th:gauss}.
\end{prop}
\begin{proof}
The diagonal choice \(x=y=\tau_L,z=0\) is feasible: the second cost times \(L\) is \(\{1-(d-1)\log(d/(d-1))\}/2<1/2\). Compactness inside the positive definite cone and convexity follow as in the limiting program. For the true \(B=n\norm b^2/L\), the three variables
\[
 W_1=L J_{\tau'_L}(x-z^2/y),\qquad
 W_2=L z^2/(2y),\qquad W_3=L J_{\tau_L,B}(y)
\]
are independent by the orthogonal Gaussian decomposition above. Each satisfies \(\Prob(W_i>v)\le2e^{-v}\) for \(v\ge0\). For the central and noncentral squared norms, apply the exact exponential-moment bound separately above and below their mean, optimizing the tilt on each side. Their exact log moment generating functions divided by \(L\) give the displayed rates. For the projected scalar use the two Gaussian tail bounds. Hence \(\E e^{hW_i}\le1+2h/(1-h)\le2/(1-h)\) for \(0<h<1\). Since \(L\widetilde I\le W_1+W_2+W_3\), independence and Markov's inequality at \(h=h_L\) give \(\Prob(L\widetilde I>b_L)\le\delta/2\) uniformly in \(b\). At zero bias \(t/2\sim\chi^2_d/L\) gives \(\Prob(LJ_{\tau_L}(t/2)>a_L)\le\delta/2\). On acceptance with \(S\in\mathcal A_L\), the supporting weight inequality ensures coverage by the small ball. The trusted-source fallback can miss with probability at most \(\delta/2\) under any bias. Union bounds prove both guarantees.

In the limiting regime \(a_L/L,b_L/L\to1\), both dimension parameters tend to \(\tau\), and the rates converge locally uniformly on positive definite matrices, including when \(c_n\to\infty\). Feasible matrices lie in a common compact subset of that cone for all large indices by the bounds on \(x,t,y,x-z^2/y\) from Section~\ref{sec:application}. Every limit point of maximizers is feasible in \eqref{front}, yielding the desired upper limit. Theorem~\ref{th:gauss} supplies the matching lower limit.
\end{proof}

\begin{cor}\label{cor:width}
Let \(B_\tau(c)\) denote the sharp squared-radius constant when the joint width and coverage guarantee is required for \emph{every} allowed bias. For finite \(c\),
\[
 B_\tau(c)=\max_{S\succ0:\,I_c(S)\le1} g(S).
\]
For each \(\tau\), \(G_\tau(c)=B_\tau(c)\) on a neighborhood of zero. For all sufficiently large finite \(c\), \(G_\tau(c)<B_\tau(c)\), and \(B_\tau(\infty)=q_+\). Moreover, in the iterated limits of the critical-dimension family,
\[
 \lim_{\tau\downarrow0}\sqrt{G_\tau(\infty)/q_+}=1,\qquad
 \lim_{\tau\to\infty}\sqrt{G_\tau(\infty)/q_+}=1/\sqrt2.
\]
\end{cor}
\begin{proof}
When width is required throughout the model, every wide report can be replaced by an arbitrary radius-\(r\) report, and smaller reports enlarged to \(r\). For finite \(c\) the unrestricted cost sublevels are compact, since \(K_c(y)\to\infty\) as \(y\to\infty\). The uniform tail proof applies on the whole space for bounded bias. A constant affine weight optimized over the whole cost sublevel therefore attains the claimed limit from above. For the converse fix any \(S\) of strict cost with \(g(S)>r^2\); throughout a neighborhood \(\min_w w^\top S'w>r^2\). The translation averaging and reflection in the proof of Theorem~\ref{th:gram} give conditional miss probability at least \(1/2\) there for fixed-radius rules, and the density lower bound gives probability greater than \(2e^{-L}\) by an exponential factor. Boundary points follow by interpolation with \(\tau I_2\).

At \(c=0\) the unconstrained maximum is achieved uniquely at \(S_*\). Indeed \(g(S)\le a^\top S a/2\); in the orthogonal basis \(a,(1,-1)^\top/\sqrt2\), the rate \(I_0\) is at least the sum of \(J\) of the two diagonal entries, with strict inequality for a nonzero off-diagonal entry. Equality at \(g=q_+/2\) forces those diagonal entries to be \(q_+,\tau\) and the off-diagonal to vanish. Compactness of bounded-band sublevels and joint continuity imply that all maximizers converge to \(S_*\) as \(c\downarrow0\). Its diagnostic \(2\tau\) is strictly inside the acceptance interval. For large finite \(c\), diagonal matrices \(\diag(q_+,M')\) with \(M'\ge\tau,\ c^2\ge M'-\tau\) give \(B_\tau(c)\ge q_+M'/(q_++M')\), tending to \(q_+\). The trusted-source rule bounds \(B_\tau\) by \(q_+\) at every bandwidth, proving the comparison and the unbounded case.

As \(\tau\downarrow0,\ q_+\to2\). For any fixed \(0<\epsilon<1\) set \(x=z=(1-\epsilon)q_+\) and \(y=x+2q_+\). Then \(g=x,\ t=2q_+\), and \(I_\infty=J(x)+(\tau/2)\log(y/(2q_+))\to1-\epsilon\). This proves the first limit. As \(\tau\to\infty,\ q_\pm/\tau\to1\), by their defining equation. For all feasible matrices \(x/\tau\to1,\ t/\tau\to2\) uniformly. Also \(y=O(\tau)\) and \(z^2/(xy)\le1-e^{-2/\tau}\) by the positive correlation penalty in \(I_\infty\). Hence \(z/\tau\to0,\ y/\tau\to1\), and \(g/\tau\to1/2\). These are limits of \eqref{front} after taking \(d/L\to\tau\).
\end{proof}

\subsection{Separation of the zero-bias and band-wide radii}
The two criteria agree for small bias limits. One can identify the exact point where they separate. For \(k\ge0\), let \(s(k)>1\) be the unique root of
\[
 \tau\{s-1-\log s\}+k(s-1)^2=2,\qquad
 Q(k)=\tau s(k)+k s(k)^2.
\]
Thus \(Q(k)\) is the upper radius-squared quantile constant of a unit-variance Gaussian vector with squared scaled bias \(k\); \eqref{nb} gives \(J_k(Q(k))=1\). Put \(a_\lambda=(1-\lambda)^2+\lambda^2\).

\begin{theorem}\label{th:threshold}
For \(0<c<\infty\), the band-wide optimal weight \(\lambda(c)\) on \(Y\) is the unique minimizer of
\[
 B_\tau(c)=\min_{0\le\lambda\le1/2} a_\lambda Q(\lambda^2c^2/a_\lambda).
\]
It decreases continuously from \(1/2\) to \(0\) as \(c\) goes from zero to infinity. There is a unique \(c_{\mathrm a}\in(0,c_*)\) with
\[
               \lambda(c_{\mathrm a})=\tau/(2q_+).
\]
For \(0\le c\le c_{\mathrm a}\), \(G_\tau(c)=B_\tau(c)\). For \(c_{\mathrm a}<c<c_*\), \(G_\tau(c)<B_\tau(c)\) and \(G_\tau\) is strictly increasing. For \(c\ge c_*\), \(G_\tau(c)=G_\tau(\infty)<B_\tau(c)\). At every finite \(c\ge c_{\mathrm a}\) the extremal diagnostic in \eqref{front} is \(t=2q_+\). The unrestricted maximizing matrix is unique.
\end{theorem}
\begin{proof}
For a fixed \(\lambda\), the scaled error of the affine center has noise variance \(a_\lambda/L\) and squared bias at most \(\lambda^2c_n^2\). Its worst upper quantile constant is \(a_\lambda Q(k)\) with \(k=\lambda^2c^2/a_\lambda\), by the radial density calculation and monotonicity of the radial upper quantile in the bias. Equivalently this constant is the maximum of \(w^\top S w\), \(w=(1-\lambda,\lambda)^\top\), over the unrestricted cost sublevel \(I_c\le1\): the joint density upper and lower bounds applied to this continuous linear functional give that quantile, with strict points obtained by interpolation with \(\tau I_2\). The affine minimax interchange proves the first formula. On this compact sublevel the diagnostics have a positive common lower bound, so the maximum of the quadratics is strongly convex in \(\lambda\).

Differentiating \(J_k(Q(k))=1\) gives \(Q'(k)=s(k)\) by the envelope derivatives of \(J_k\). For \(B=c^2>0\) the derivative of \(a_\lambda Q(k)\), divided by \(2s(k)\), is
\[
 \lambda B-(1-2\lambda)\{\tau+k(s(k)-1)\}.
\]
It is negative at zero and positive at \(1/2\); strong convexity gives an interior minimizer. For fixed \(0<\lambda<1/2\), the derivative divided by \(2s(k)B\) is strictly increasing in \(B\), since \(s(k)\) is strictly decreasing and \(k/B\) is fixed. Uniqueness, continuity and the signs of the derivative now give strictly decreasing \(\lambda(c)\). Continuity at zero follows by uniqueness at \(c=0\). Its limit at infinity is zero because any weight bounded away from zero has diverging squared bias and the trusted-source bound stays finite.

At any unconstrained maximizer of \(g\) for \(c>0\), write \(v=(y-x)/(2t)\), \(\lambda=1/2-v\), so \(x=g+t\lambda^2,\ y=g+t(1-\lambda)^2\). The gradient supporting-plane argument gives this same unique optimal weight. The maximizer has \(y>\tau\), since otherwise its cost would also make it feasible at zero bandwidth. At fixed \(g\) the cost is minimized in \(v,t\) at this point; a smaller cost would permit a larger \(g\). It equals
\[
  \frac{g+t\lambda^2-\tau}{2}
    -\frac{\tau}{2}\log\{gt/(\tau y)\}+K_c(y).
\]
All variables are interior and \(K_c\) is differentiable at both joins. Setting the derivatives in \(v,t\) to zero gives
\[
 \frac{\lambda}{1-\lambda}=\frac{\tau}{y}+2K'_c(y),\qquad
 \frac{\tau}{t}=\lambda^2+(1-\lambda)^2\{\tau/y+2K'_c(y)\}=\lambda .
\]
Thus \emph{every} band-wide maximizer has \(t=\tau/\lambda(c)\). This diagnostic increases from \(2\tau\) to infinity. It is acceptable exactly until \(c=c_{\mathrm a}\). At equality every accepted maximizer also maximizes the band-wide objective, hence has \(t=2q_+\). For \(c>c_{\mathrm a}\) all band-wide optimizers are excluded, so compactness gives strict separation. In this range, if an accepted maximizer had \(t<2q_+\), mixing in a small amount of a band-wide maximizer would keep it feasible and increase \(g\). This proves the claimed diagnostic at and above the threshold.

At \(c=c_{\mathrm a}\) one has \(y>\tau+c^2\). Otherwise \(K'_c(y)=0\), and the last two equations give \(y=t-\tau,\ g=\tau(1-\lambda),\ x=\tau,\ z=0\). Its cost is zero, contradicting optimality on the cost-one boundary. Thus replacing \(K_c\) by \(K_\infty\) creates strict slack at this point. Adding a small multiple of \(\one\one^\top\) increases \(g\) at the same diagnostic. This proves \(c_{\mathrm a}<c_*\), and Proposition~\ref{pr:curve} yields the remaining assertions about the curve.

For uniqueness at infinity fix \(T=2q_+,\ g=G_\tau(\infty)>q_+/2\). At each maximizer \(y>\tau\); locally \(K_\infty=0\). Set \(u=(v-1/2)\sqrt T\), so \(y=g+(u+\sqrt T)^2\). Differentiating the cost at fixed \(g,T\) gives \(u+\tau(u+\sqrt T)/(g+(u+\sqrt T)^2)=0\). The derivative of the left side is at least \(1-\tau/(8g)>0\), since \((1-z)/(1+z)^2\ge-1/8\) for \(z\ge0\). There is at most one such \(u\), determining the entire matrix.
\end{proof}

\section{Two noise laws with the same covariance}\label{sec:hidden}
Suppose an unobserved fair coin selects \((a,b)=(1/2,3/2)\) or \((3/2,1/2)\) once for the pair of measurements. Conditional on it, the two Gaussian errors are independent with covariances \(aI_d/n\) and \(bI_d/n\). The means are \(\theta,\theta+h\), where \(h\) is the same unknown bias as before. Each source marginal has covariance \(I_d/n\), the cross-covariance is zero, and at zero bias the entire difference law is \(N(0,2I_d/n)\), just as in \eqref{gaussmodel}. Dependence of the two squared error lengths survives this matching of moments and diagnostics.

The scaled Gram cost in regime \((a,b)\) is
\begin{equation}\label{mixedrate}
 I^{a,b}_c(S)=
 \tfrac12\{x/a-\tau-\tau\log[(x-z^2/y)/(a\tau)]\}
       +K_{c/\sqrt b}(y/b).
\end{equation}
This follows by rescaling the two columns in the density calculation. The joint rate \(I\) is the minimum of the two branch rates, since the finite mixture probabilities are fixed and strictly positive. Minimization over bias magnitudes commutes with the finite minimum; at a given matrix one chooses the bias of its witnessing branch. The diagnostic cost at the nominal model is again \(J(t/2)\). The density bounds follow on each branch, the uniform upper bounds from their sum, and the large-bias difference bound still uses \(a+b=2\). Simultaneous strict approximation follows by mixing each matrix with \(\tau\diag(a,b)\) in a branch witnessing its cost; both typical matrices have the same diagnostic \(2\tau\). Compactness follows branchwise as above. Theorem~\ref{th:gram} gives an exact formula at all \(c\), taking the convex hull of the union of the two branch slices at each allowed \(t\).

\begin{cor}\label{cor:mix}
At \(c=0\) the squared constant for the hidden regime is \(q_+/2\). If its value is revealed the squared constant is only \(3q_+/8\). At \(\tau=1,\ c=\infty\), the squared constant for the hidden regime exceeds \(5\), whereas the homoskedastic Gaussian constant is less than \(5\).
\end{cor}
\begin{proof}
With a revealed regime, precision weighting gives a Gaussian error with variance \(ab/(a+b)=3/8\) in units \(1/n\). The weighted average is sufficient for the unrestricted Gaussian translation at zero bias. A centered Gaussian prior of variance tending to infinity makes its posterior covariance tend to this same error covariance, and a centered Euclidean ball maximizes Gaussian posterior mass at fixed radius. This proves sharpness with the joint width requirement at zero bandwidth. If \(c_n\to0\) the scaled mean shift of any fixed affine center is \(o(1)\), giving the same first-order upper bound.

For the hidden regime the midpoint gives squared constant \(q_+/2\) at zero bandwidth in either branch. To match it from below, take \(A=\diag(a,b)\), \(v=(\sqrt a,\sqrt b)^\top/\sqrt{a+b}\), and
\[
 S=A^{1/2}\{\tau I_2+(q_+-\tau)vv^\top\}A^{1/2}.
\]
It has branch cost one and its midpoint squared loss is \(q_+(a+b)/4=q_+/2\). Its diagnostic \(t/2\) is between \(\tau\) and \(q_+\), since \(A^{1/2}(-1,1)^\top/\sqrt2\) has unit length. Interchange the two source indices; the resulting matrix lies in the other branch at the same \(t\). Their average has equal diagonal entries, so its optimal affine weight is the midpoint. Equation~\eqref{dualgram} gives \(q_+/2\). Ignoring the convexification at a fixed diagnostic would give the revealed-regime answer.

For the strict comparison at unbounded bias, take
\(S=(\begin{smallmatrix}5&5\\5&13\end{smallmatrix})\). Its \(t=8\) has \(J(4)=(3-\log4)/2<1\). Its cost in the \((3/2,1/2)\) branch is \((7/3-\log(80/39))/2<1\), and \(g(S)=5\). A small positive addition of \(\one\one^\top\) keeps both constraints satisfied while increasing \(g\). In the homoskedastic Gaussian experiment \(G_1(\infty)<q_+<5\), as \(J(5)>1\). This strict separation uses only the displayed matrices and inequalities.
\end{proof}

\section{Numerical values}

For the actual-bias problem of Theorem~\ref{ap:main}, take \(d/L\to1\). With \(B=n\|b\|^2/L\), the values of the sharp profile are
\[
\begin{array}{c|rrrrrr}
 B &0&1/4&1&4&16&100\\ \hline
 P_1(B) &4.08797&4.12243&4.18319&4.28578&4.39316&4.47479\\
 \sqrt{P_1(B)/q_1}&.95257&.95657&.96360&.97534&.98748&.99661
\end{array}
\]
The trusted squared constant is \(q_1=4.50524\). In the computational supplement, \path{check_all_bias_profiles.py} solves the two scalar stationarity equations and separately solves the matrix program \eqref{cfg:value} after whitening \((Y-X)/\sqrt2\). The two floating-point calculations agree within \(6\cdot10^{-7}\) in squared radius at the six points. It also checks the matrix program under a rotation of two diagnostic coordinates and tests removal of a diagnostic with a diverging bias eigenvalue. With \(p=0,0.5,2,10\), evaluating the critical profile at \(\tau=10^6\) gives the coefficient of \(\sqrt\tau\) in \(P_\tau(\tau p)\) within \(0.0014\) of each second-order coefficient in Theorem~\ref{th:fullstrength}. The expansion and the strict inequalities throughout the continuum follow from the proofs. For the unknown-label example and its separate numerical program see Section~\ref{sec:multisource}.

For the heterogeneous model \eqref{eq:spectralobs} take \(\tau_1=\tau_2=1/2\), \(a_1=0.3,\ a_2=2\). The squared radius is normalized by \(L/n\) in the optimization. The table reports the resulting radius relative to the trusted radius and the two coefficients multiplying the observed discrepancies.
\begin{center}
\begin{tabular}{rccc}
\toprule
Scaled bandwidth \(c\)& Radius/trusted & Weight at \(a=0.3\) & Weight at \(a=2\)\\
\midrule
0 & .85491 & .2752 & .4000\\
0.5 & .86607 & .1946 & .4000\\
1 & .88239 & .1529 & .3389\\
2 & .91771 & .1059 & .2111\\
\(\infty\)& .96640 & .0875 & .0465\\
\bottomrule
\end{tabular}
\end{center}
The two weights multiply discrepancies with different scales. For example, the auxiliary-only estimate in a block with nonzero strength is \(Y_j/a_j\), whose coefficient is \(a_j\lambda_j\). The accompanying Python code solves the problem using exponential and second-order cones. Independently it parameterizes each positive definite Gram matrix by \(g_j,t_j,\lambda_j\) and maximizes under the closed radial rate. The largest difference in squared constants in this table is less than \(2\times10^{-8}\) in these floating-point computations.

The code also evaluates the finite-sample predictive lower bound in Section~\ref{sec:manyproof} and the coverage of the diagnostic rule for \(S=C=I_d\). For the latter, both acceptance and miss probabilities are noncentral chi-square tails. On each interval of bias lengths the product is bounded above by taking the acceptance probability at the left endpoint and the miss probability at the right. Monotonicity of acceptance bounds the remaining tail. At \(L=100,\ d=10^6\), the numerical lower and upper bounds on \((R_0^2-d)/\sqrt{dL}\) are \(4.6948\) and \(4.8324\), respectively. The limiting coefficient \(2+2\sqrt2\) is about \(4.8284\). These numerical evaluations use floating-point distribution functions. The asymptotic equality follows from the proof for all procedures.

The entries are radius ratios \(\sqrt{G_\tau(c)/q_+}\), rounded to four decimals.
\begin{center}
\begin{tabular}{rccccc}
\toprule
\(d/L\to\tau\) & \(c=0\)& \(c=0.5\)& \(c=1\)& \(c=2\)& \(c=\infty\)\\
\midrule
0.5 & .7071 & .7615 & .8372 & .9354 & .9698\\
1   & .7071 & .7414 & .8011 & .8980 & .9526\\
4   & .7071 & .7176 & .7436 & .8095 & .9041\\
\bottomrule
\end{tabular}
\end{center}
For actual Gaussian observations, \texttt{auxiliary\_confidence\_balls.py} computes centers and radii for the two-study norm profile, the correlated unknown-label model, the unrestricted critical configuration, and the high-dimensional setting (Sections~\ref{sec:all-bias-profile}, \ref{sec:multisource}, \ref{sec:allorbits} and~\ref{sec:gramoracle}). In the two-study routine the solver supplies a candidate coefficient. A tangent plane to the convex cost, the observed diagnostic equality, and the coordinate bounds \(x\le Q_{a',u_L}(0)\), \(y\le(\sqrt{x}+\sqrt t)^2\) give an upper bound on the loss at that coefficient. The routine compares the resulting ball with a trusted ball after splitting the failure budget. These implementations use floating-point arithmetic. The finite-sample confidence statements concern the mathematically specified rules.

For computation put \(v=(y-x)/(2t)\). The parameterization \(x=g+t(v-1/2)^2,\ y=g+t(v+1/2)^2,\ z=g+t(v^2-1/4)\) ensures \(\det S=gt>0\). The accompanying Python script maximizes \(g\) subject to the rate constraint, then checks the result by a separate linear program using the tangent plane of the convex rate as an outer bound. The Gaussian squared constants from these two floating-point calculations agree within \(4\times10^{-7}\) at the displayed parameter values. For the hidden regime at \(\tau=1,c=\infty\) the numerical squared constant is about \(5.8902\). The script bounds that value from above by applying tangent cuts separately to each branch, with a common affine center on each diagnostic interval. Corollary~\ref{cor:mix} gives an analytic separation independent of the numerical optimization.

At \(\tau=1,c=\infty\), the script also uses exact rational arithmetic to verify
\[
  0.952564<\sqrt{G_1(\infty)/q_+}<0.952566 .
\]
For reproducibility, take rational \(t=9.0104829,\ g=4.0879668,\ v=0.42150326\) to obtain the feasible lower bound. Let \(S_0\) be that matrix, \(I_r=(x-1-\log(x-z^2/y))/2\), \(D_0=\nabla I_r(S_0)\) in \((x,y,z)\) coordinates, \(b_0=(1,1,-2)\), and let \(l\) have coefficients \((w^2,(1-w)^2,2w(1-w))\) for \(w=1/2+v\). Every feasible \(S\) has \(I_r(S)\le1\), \(b_0\cdot S\le2q_+\), and \(|z|<13\), since \(x<5,t<10,y<30\). Choose \(\gamma,\mu\) so \(l-\gamma D_0-\mu b_0\) has zero first and second entries; both multipliers are positive. Convex support and the bound on \(|z|\) give
\[
 G_1(\infty)\le
 \gamma\{1-I_r(S_0)+D_0\cdot S_0\}+
 2\mu q_++13|(l-\gamma D_0-\mu b_0)_3|.
\]
To enclose every logarithm, the script sums the first 65 terms of \(2\sum_{j\ge0} h^{2j+1}/(2j+1)\), \(h=(z-1)/(z+1)\) for a positive log argument \(z\ge1\), and bounds the rest by \(2 h^{131}/[131(1-h^2)]\). The same procedure brackets \(q_+\) between \(4.50524149\) and \(4.50524150\). This certificate uses the defining constraints directly.

\section{Finite-sample simulations}\label{sec:simulations}
We simulate the finite-sample confidence balls under the Gaussian experiment and under independent original observations across 1,996 configurations (over 40 million Monte Carlo draws). In each configuration the target is zero. We record empirical coverage, joint success (coverage with radius below the stated limiting benchmark, using the upper endpoint when given an enclosure), and quantiles of the squared radius normalized by \(L/n\), or by \(d/n\) in the high-dimensional setting. Binomial intervals are equal-tailed 95\% Clopper--Pearson intervals.

\begin{figure}[htbp]
\centering
\includegraphics[width=.98\linewidth]{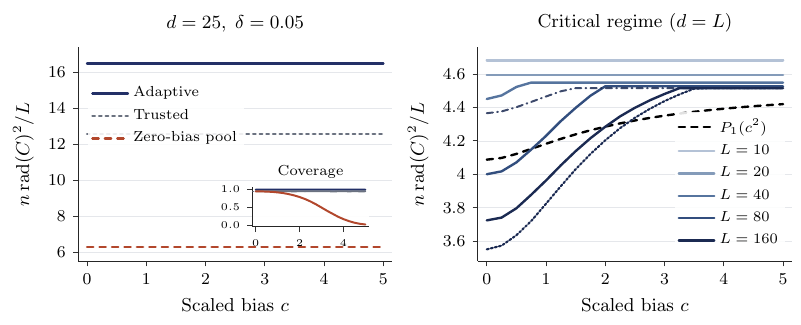}
\caption{One auxiliary study: practical coverage and squared radii at \(d=25,\ \delta=0.05\) (left), and critical-regime (\(d=L\)) behavior (right). In the right panel, the dash-dotted ideal Gram envelopes evaluate the \(1-e^{-L}\) diagnostic guarantee at \(L=10\) and \(L=160\), while solid and dotted curves show simulated 99th percentiles and medians of the reported squared radius.}\label{fig:sim-single-auxiliary}
\end{figure}

\paragraph*{One auxiliary}
We compare the adaptive rule with the exact trusted-only ball and the ball calibrated for pooling two unbiased studies (Figure~\ref{fig:sim-single-auxiliary}). Across the 252 practical settings (\(d\in\{5,10,25,50\}\), \(\delta\in\{0.05,0.01,0.001\}\)), the smallest difference between observed and nominal coverage was \(+0.09\) percentage points, whereas the lowest observed coverage of the zero-bias pool was \(0.00\%\). At \(d=25\) and \(\delta=0.05\), the adaptive median equals the Chernoff-calibrated fallback \(16.49\) across the bias grid (compared with the exact chi-square trusted radius squared \(12.57\)) because finite calibration adds \(O(\log L)\) to the unnormalized Gram cost. In the critical regime \(d=L\), the normalized Gram-cost overhead drops from \(1.279\) at \(L=10\) to \(0.124\) at \(L=160\). Because \(P_1(c^2)\) characterizes the joint \(1-e^{-L}\) upper-tail guarantee rather than a fixed quantile, Figure~\ref{fig:sim-single-auxiliary} (right) separates the two quantities: the dash-dotted ideal Gram envelopes evaluate the finite-sample \(1-e^{-L}\) diagnostic guarantee directly and approach \(P_1(c^2)\) as \(L\) grows, whereas the simulated medians and 99th percentiles summarize typical and fixed-quantile reported radii (which lie below \(P_1(c^2)\) at small \(c\) and saturate at the finite-sample fallback cap at large \(c\)).

\begin{figure}[htbp]
\centering
\includegraphics[width=.98\linewidth]{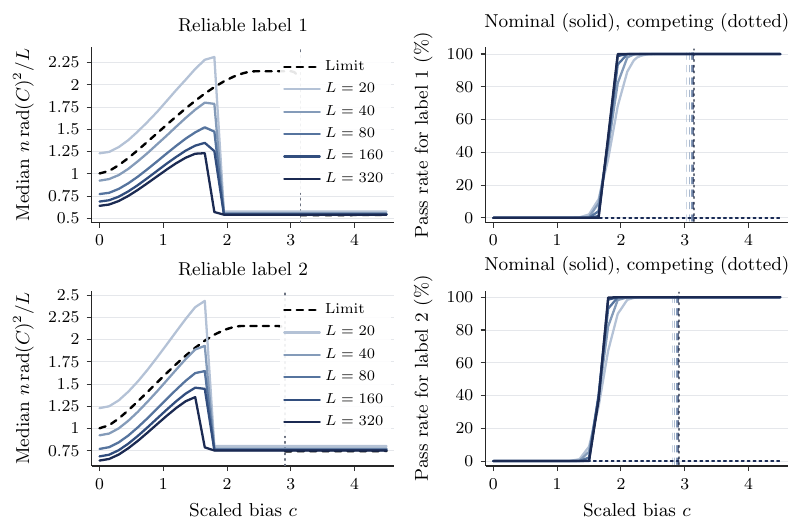}
\caption{Two auxiliaries with an unknown reliable label (\(d=L\)): simulated typical (median) squared radii (left) and label pass rates (right), compared with the asymptotic \(1-e^{-L}\) frontier (dashed black). Vertical dotted lines mark the asymptotic high-confidence contacts; thinner colored dashed lines mark the theoretical transition windows.}\label{fig:sim-label-jump}
\end{figure}

\paragraph*{Unknown reliable label}
For design \eqref{eq:ms-example}, each label is tested by a covariance-calibrated supporting-hyperplane test of the competing label, and the finite rule returns the smallest eligible ball (Figure~\ref{fig:sim-label-jump}). We compare the adaptive procedure against the joint two-label ball without label testing, the three-study single-face ball, and the revealed-label GLS ball under both exact chi-square calibration and the conservative pair cutoff used inside the adaptive rule. Across 12,240,000 draws in the practical study (2A), 9,037 missed the target and the largest pointwise wrong-label pass rate was \(0.28\%\). Across 5,100,000 draws in the critical-regime study (2B, \(L\in\{20,40,80,160,320\}\)) and 2,040,000 draws under covariance perturbations \(\|\Delta\Gamma\|_F\in\{0.005,0.01\}\) (2C), zero draws missed the target and the largest wrong-label pass rate was \(0.00\%\). At \(d=40,\ \delta=0.01,\ c=3.35\), the adaptive median squared radius matched the matched revealed-label GLS benchmark (\(2.17\) on label 1, \(3.03\) on label 2; exact GLS \(1.65\) and \(2.31\); three-study single face \(3.69\) and \(5.05\)). In Figure~\ref{fig:sim-label-jump}, the simulated curves show typical (median) reported radii and label pass rates rather than \(1-e^{-L}\) tail quantiles: because typical observations pass the supporting-hyperplane test well before worst-case \(e^{-L}\) tail observations do, the median radius drops sharply around \(c\approx1.7\)--\(1.9\), earlier than the asymptotic high-confidence contacts \(c_2^*\simeq2.91\) and \(c_1^*\simeq3.15\).

\begin{figure}[htbp]
\centering
\includegraphics[width=.98\linewidth]{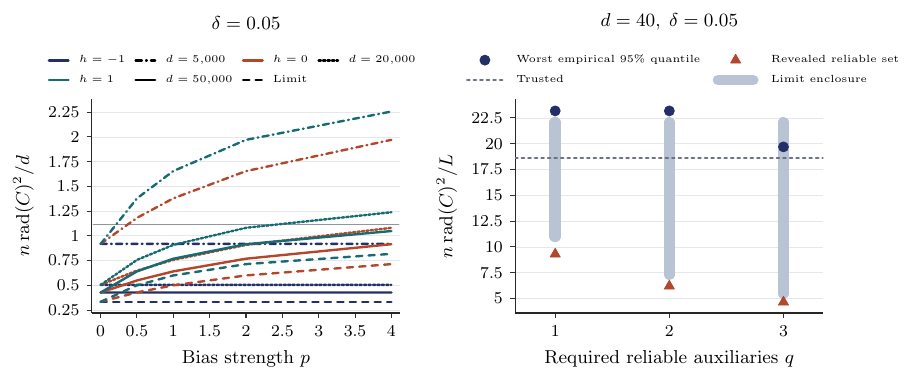}
\caption{High-dimensional bias-angle geometry (left, with gray horizontal line showing the \(d=1{,}000\) fallback) and four-auxiliary reliability faces (right, showing the largest observed 95th percentiles over the simulated bias placements).}\label{fig:sim-multisource-geometry}
\end{figure}

\paragraph*{Several auxiliaries}
In the high-dimensional two-auxiliary experiment (3A), the finite matrix-concentration guard falls back to the trusted ball at \(d=1{,}000\), but permits the adaptive rule at \(d=5{,}000,\ 20{,}000,\ 50{,}000\) (Figure~\ref{fig:sim-multisource-geometry}, left). At \(d=50{,}000,\ p=2,\ \delta=0.05\), median squared radii on the \(n/d\) scale were \(0.427, 0.769, 0.916\) for relative bias cosines \(h=-1,0,1\), approaching the limiting values \(0.333, 0.600, 0.714\) and confirming bias cancellation at \(h=-1\). For four auxiliaries at \(d=40,\ \delta=0.05\) (3B, right), the largest empirical 95th percentiles over aligned, alternating, and orthogonal bias placements for \(q=1,2,3\) reliable auxiliaries were \(23.18, 23.18, 19.69\) (exact trusted squared radius \(18.61\)).

\begin{figure}[htbp]
\centering
\includegraphics[width=.98\linewidth]{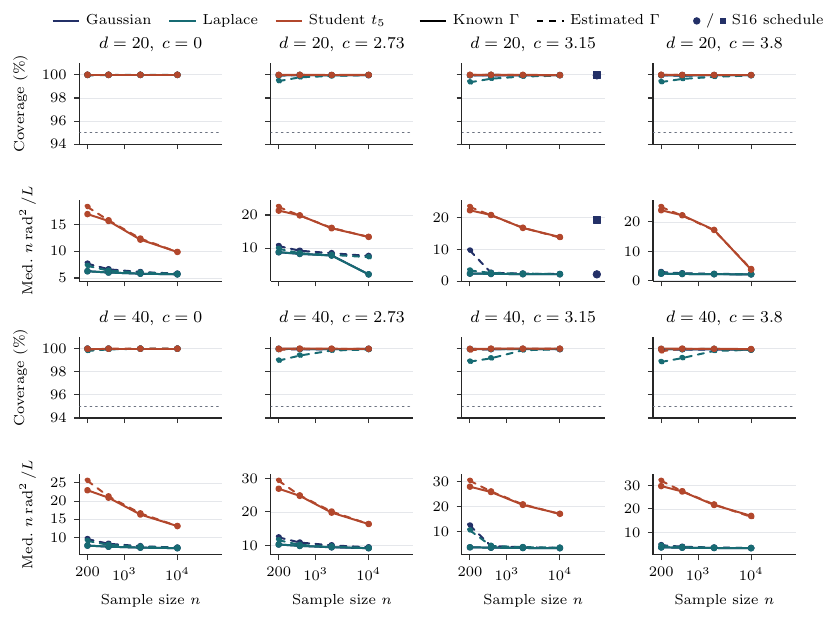}
\caption{Original-observation transfer: empirical coverage and median squared radius across Gaussian, Laplace, and Student \(t_5\) rows for known and estimated covariance, together with the \(n=50{,}000\) Section~\ref{sec:raw} schedule control (circles: known \(\Gamma\); squares: estimated \(\Gamma\) calibrated with effective main-sample size \(N\)).}\label{fig:sim-non-gaussian-transfer}
\end{figure}

\paragraph*{Original observations}
We simulate \(n\in\{200,500,2{,}000,10{,}000\}\) independent rows with repeated-block covariance \eqref{eq:ms-example} under Gaussian, multivariate Laplace, and multivariate Student \(t_5\) laws (Figure~\ref{fig:sim-non-gaussian-transfer}). Laplace and Student rows share a common random scale within each row, inducing cross-coordinate dependence. The practical unknown-covariance procedure uses a pair-difference pilot and calibrates with the effective main-sample size \(N\) and smoothing variance; the Student procedure also estimates an independent preliminary location and truncates in the estimated covariance metric. Across all 96 practical settings, empirical coverage ranged from \(99.91\%\) to \(100.00\%\) with known covariance and from \(98.85\%\) to \(100.00\%\) with estimated covariance. At \(n=50{,}000,\ d=20,\ \delta=0.05,\ c=3.15\) (4S), the exponential-tail Section~\ref{sec:raw} group-size schedule consumed \(30{,}492\) pilot rows, leaving \(N=19{,}508\) main rows: calibrating with the effective main-sample variance \((1+\sigma^2)\widehat\Gamma/N\) yielded \(99.99\%\) coverage (known covariance \(99.96\%\)), whereas naively substituting the asymptotic reference \(\widehat\Gamma/n\) underestimated the variance by \(n/N\simeq2.56\) and reduced coverage to \(54.72\%\) (\(M=10{,}000\)). Representative settings across all studies are summarized in Table~\ref{tab:simulation-summary}.

\begingroup
\small
\begin{longtable}{@{}llrrrrr@{}}
\caption{Selected finite-sample simulation settings. Coverage and joint success are percentages. Radius quantiles use \(n\operatorname{rad}(C)^2/L\), with \(d\) in place of \(L\) in study 3A. Joint success requires coverage together with a radius at most the uninflated asymptotic benchmark, so \(\text{Joint}=0.00\) can occur alongside \(100\%\) coverage whenever finite-sample calibration places the reported radius slightly above the limiting constant. A dash indicates fewer than one expected observation in the requested tail.}\label{tab:simulation-summary} \\
\toprule
Study & Method & Coverage [95\% CI] & Joint & Median & \(q_{.95}\) & \(q_{1-\delta}\) \\
\midrule
\endfirsthead
\toprule
Study & Method & Coverage [95\% CI] & Joint & Median & \(q_{.95}\) & \(q_{1-\delta}\) \\
\midrule
\endhead
\multicolumn{7}{@{}l}{1A: \(d=25,\,L=3.00,\,c=0\) (\(M=50{,}000\))} \\
1A & pooled zero & 95.05 [94.85--95.23] & 95.05 & 6.28 & 6.28 & 6.28 \\
1A & proposed & 99.75 [99.71--99.80] & 0.04 & 16.49 & 16.49 & 16.49 \\
1A & trusted & 95.08 [94.89--95.27] & 0.00 & 12.57 & 12.57 & 12.57 \\
\addlinespace
\multicolumn{7}{@{}l}{1B: \(d=80,\,L=80.00,\,c=0\) (\(M=20{,}000\))} \\
1B & pooled zero & 100.00 [99.98--100.00] & 100.00 & 2.19 & 2.19 & \textemdash \\
1B & proposed & 100.00 [99.98--100.00] & 99.97 & 3.76 & 3.93 & \textemdash \\
1B & trusted & 100.00 [99.98--100.00] & 0.00 & 4.38 & 4.38 & \textemdash \\
\addlinespace
\multicolumn{7}{@{}l}{2A: \(d=40,\,L=3.00,\,c=2.73\), label 1 (\(M=20{,}000\))} \\
2A & joint only & 100.00 [99.98--100.00] & 0.00 & 9.03 & 10.24 & 10.24 \\
2A & proposed & 99.80 [99.73--99.86] & 61.98 & 3.08 & 10.43 & 10.43 \\
2A & three-study single face & 100.00 [99.98--100.00] & 0.00 & 5.30 & 5.43 & 5.43 \\
2A & revealed GLS & 95.17 [94.86--95.46] & 95.17 & 2.22 & 2.22 & 2.22 \\
2A & revealed GLS (matched) & 99.94 [99.90--99.97] & 99.94 & 3.08 & 3.08 & 3.08 \\
2A & trusted & 95.25 [94.95--95.54] & 0.00 & 18.61 & 18.61 & 18.61 \\
\addlinespace
\multicolumn{7}{@{}l}{2A: \(d=40,\,L=4.61,\,c=3.35\), label 1 (\(M=20{,}000\))} \\
2A & joint only & 100.00 [99.98--100.00] & 0.01 & 7.34 & 8.43 & 8.85 \\
2A & proposed & 99.97 [99.93--99.99] & 99.16 & 2.17 & 2.17 & 2.17 \\
2A & three-study single face & 100.00 [99.98--100.00] & 0.07 & 3.69 & 3.75 & 3.77 \\
2A & revealed GLS & 99.00 [98.85--99.13] & 99.00 & 1.65 & 1.65 & 1.65 \\
2A & revealed GLS (matched) & 100.00 [99.97--100.00] & 100.00 & 2.17 & 2.17 & 2.17 \\
2A & trusted & 98.96 [98.81--99.10] & 0.00 & 13.83 & 13.83 & 13.83 \\
\addlinespace
\multicolumn{7}{@{}l}{2B: \(d=80,\,L=80.00,\,c=3.15\), label 1 (\(M=10{,}000\))} \\
2B & joint only & 100.00 [99.96--100.00] & 0.00 & 0.66 & 0.66 & \textemdash \\
2B & proposed & 100.00 [99.96--100.00] & 0.00 & 0.55 & 0.55 & \textemdash \\
2B & three-study single face & 100.00 [99.96--100.00] & 0.00 & 0.66 & 0.66 & \textemdash \\
2B & revealed GLS & 100.00 [99.96--100.00] & 100.00 & 0.52 & 0.52 & \textemdash \\
2B & revealed GLS (matched) & 100.00 [99.96--100.00] & 0.00 & 0.55 & 0.55 & \textemdash \\
2B & trusted & 100.00 [99.96--100.00] & 0.00 & 4.38 & 4.38 & \textemdash \\
\addlinespace
\multicolumn{7}{@{}l}{2C: \(d=80,\,L=80.00,\,c=3.15\), label 1, \(\|\Delta\Gamma\|_F=0.01\) (\(M=10{,}000\))} \\
2C & joint only & 100.00 [99.96--100.00] & 0.00 & 0.68 & 0.68 & \textemdash \\
2C & proposed & 100.00 [99.96--100.00] & 0.00 & 0.56 & 0.56 & \textemdash \\
2C & three-study single face & 100.00 [99.96--100.00] & 0.00 & 0.68 & 0.68 & \textemdash \\
2C & revealed GLS & 100.00 [99.96--100.00] & 100.00 & 0.54 & 0.54 & \textemdash \\
2C & revealed GLS (matched) & 100.00 [99.96--100.00] & 0.00 & 0.56 & 0.56 & \textemdash \\
2C & trusted & 100.00 [99.96--100.00] & 0.00 & 4.40 & 4.40 & \textemdash \\
\addlinespace
\multicolumn{7}{@{}l}{3A: \(d=1{,}000,\,p=2,\,h=0\) (\(M=10{,}000\))} \\
3A & oracle & 95.26 [94.83--95.67] & 95.26 & 0.36 & 0.36 & 0.36 \\
3A & proposed & 99.31 [99.13--99.46] & 0.00 & 1.11 & 1.11 & 1.11 \\
3A & trusted & 95.20 [94.76--95.61] & 0.00 & 1.07 & 1.07 & 1.07 \\
\addlinespace
\multicolumn{7}{@{}l}{3A: \(d=50{,}000,\,p=2,\,h=0\) (\(M=10{,}000\))} \\
3A & oracle & 95.12 [94.68--95.53] & 95.12 & 0.34 & 0.34 & 0.34 \\
3A & proposed & 100.00 [99.96--100.00] & 0.00 & 0.77 & 0.77 & 0.77 \\
3A & trusted & 95.34 [94.91--95.74] & 0.00 & 1.01 & 1.01 & 1.01 \\
\addlinespace
\multicolumn{7}{@{}l}{3B: \(q=2,\,c=3\), aligned (\(M=5{,}000\))} \\
3B & oracle & 94.94 [94.30--95.53] & 94.94 & 6.20 & 6.20 & 6.20 \\
3B & proposed & 99.56 [99.33--99.72] & 0.06 & 23.18 & 23.18 & 23.18 \\
3B & trusted & 95.00 [94.36--95.59] & 95.00 & 18.61 & 18.61 & 18.61 \\
\addlinespace
\multicolumn{7}{@{}l}{4: \(d=20,\,n=10{,}000,\,c=3.15\), Student \(t_5\) (\(M=10{,}000\))} \\
4 & estimated, main \(N\) & 99.95 [99.88--99.98] & 0.11 & 13.77 & 16.83 & 16.83 \\
4 & known & 99.98 [99.93--100.00] & 0.00 & 13.95 & 16.36 & 16.36 \\
4 & oracle Gaussian ref & 95.36 [94.93--95.76] & 95.36 & 1.25 & 1.25 & 1.25 \\
4 & trusted Gaussian ref & 94.85 [94.40--95.28] & 0.00 & 10.49 & 10.49 & 10.49 \\
\addlinespace
\multicolumn{7}{@{}l}{4S: \(d=20,\,n=50{,}000,\,c=3.15\), Gaussian (\(M=10{,}000\))} \\
4S & estimated, main \(N\) & 99.99 [99.94--100.00] & 0.00 & 19.40 & 22.37 & 22.37 \\
4S & estimated, total \(n\) & 54.72 [53.74--55.70] & 46.51 & 2.13 & 9.57 & 9.57 \\
4S & known & 99.96 [99.90--99.99] & 79.83 & 2.15 & 10.17 & 10.17 \\
4S & oracle Gaussian ref & 94.75 [94.29--95.18] & 94.75 & 1.25 & 1.25 & 1.25 \\
4S & trusted Gaussian ref & 95.29 [94.86--95.70] & 0.00 & 10.49 & 10.49 & 10.49 \\
\bottomrule
\end{longtable}
\endgroup

\ifdefined%
  \clearpage
  \renewcommand{\contentsname}{Contents of the appendix}%
  \setcounter{section}{0}%
  \setcounter{subsection}{0}%
  \setcounter{theorem}{0}%
  \setcounter{equation}{0}%
  \setcounter{figure}{0}%
  \setcounter{table}{0}%

  \expandafter 
\fi

\begin{acks}[Acknowledgments]
Lei You is the corresponding author (\href{mailto:lei.you@pm.me}{\mbox{lei.you@pm.me}}).
\end{acks}

\bibliographystyle{spr-ims-number}
\bibliography{references}

\end{document}
}

\ifdefined%
  \clearpage
  \renewcommand{\contentsname}{Contents of the appendix}%
\else
\documentclass[aos]{imsart}
\fi
\RequirePackage{amsthm,amsmath,amsfonts,amssymb}
\RequirePackage{booktabs,graphicx,longtable}
\RequirePackage[numbers,sort&compress]{natbib}
\RequirePackage[hyphens]{url}
\RequirePackage[hidelinks]{hyperref}
\graphicspath{{figures/}}
\startlocaldefs
\theoremstyle{plain}
\newtheorem{theorem}{Theorem}
\newtheorem{prop}[theorem]{Proposition}
\newtheorem{cor}[theorem]{Corollary}
\newtheorem{lemma}[theorem]{Lemma}
\newcommand{\R}{\mathbb R}
\newcommand{\Prob}{\mathbb P}
\newcommand{\E}{\mathbb E}
\newcommand{\one}{\mathbf 1}
\newcommand{\conv}{\operatorname{conv}}
\newcommand{\rad}{\operatorname{rad}}
\newcommand{\pos}{\mathbb S_{++}}
\newcommand{\diag}{\operatorname{diag}}
\newcommand{\tr}{\operatorname{tr}}
\newcommand{\argmax}{\operatorname*{arg\,max}}
\newcommand{\argmin}{\operatorname*{arg\,min}}
\newcommand{\norm}[1]{\lVert#1\rVert}
\providecommand{\proofsupplement}{supplement~\cite{supplement}}
\endlocaldefs

\begin{document}
\begin{frontmatter}
\title{Honest confidence balls with auxiliary data}
\runtitle{Honest confidence balls with auxiliary data}
\ifdefined%
  \clearpage
  \renewcommand{\contentsname}{Contents of the appendix}%
  \setcounter{section}{0}%
  \setcounter{subsection}{0}%
  \setcounter{theorem}{0}%
  \setcounter{equation}{0}%
  \setcounter{figure}{0}%
  \setcounter{table}{0}%

  \pdfsubject{Statistical inference with possibly biased auxiliary studies}
\fi

\begin{aug}
\author[A,B]{\fnms{Lei}~\snm{You}\corref{cor1}}
\author[B,C]{\fnms{Jinran}~\snm{Yi}}
\author[D]{\fnms{Lele}~\snm{Cao}}
\address[A]{The Maersk Mc-Kinney Moller Institute, University of Southern Denmark}
\address[B]{Technical University of Denmark}
\address[C]{The University of Tokyo}
\address[D]{University College London}
\end{aug}
\runauthor{L. You, J. Yi, and L. Cao}

\begin{abstract}
How much precision can auxiliary studies buy for an honest confidence ball when their biases, or even their reliability identities, are unknown? A trusted study and one or more auxiliary studies estimate a common vector, and the confidence ball must choose its center and radius without knowing the actual bias. For one independent, equally precise Gaussian auxiliary, bias magnitude controls the answer smoothly: when dimension \(d\) and log inverse error probability \(L\) are comparable, one honest ball attains the sharp radius at every bias magnitude, increasing strictly with bias length. With two auxiliary studies, a promise that at least one is reliable shifts the question from bias magnitude to reliability identification. We obtain the sharp radius at each fixed bias length for either reliable label, including the identification threshold when \(d=\tau L+O(1)\). In a correlated design the worst bias lengths fill an interval, the radius drops discontinuously at identification---so a larger bias makes honest inference strictly easier---and then increases to the limit for the reliable pair; the jump persists under small changes in the design. For several sources, reliability structure and dimension govern whether auxiliary data help at all: below the confidence exponent (\(\operatorname{rank}\Omega=o(L)\)), having at least \(q\) reliable auxiliaries among \(K\) with \(2q\le K\) buys no first-order worst-case gain over the trusted study alone, whereas at critical dimension we obtain sharp bounds for general reliability families and bias configurations. We also give an exact trace criterion for proportional gain under arbitrary covariance geometry and conditions for transfer to independent original observations.
\end{abstract}
\begin{keyword}[class=MSC]
\kwdgroup[type=primary]{\kwd{62F25}\kwd{62C20}}
\kwdgroup[type=secondary]{\kwd{62F35}\kwd{62H12}}
\end{keyword}
\begin{keyword}
\kwd{honest confidence sets}
\kwd{data fusion}
\kwd{adaptive inference}
\kwd{Gaussian mean}
\kwd{unknown bias}
\end{keyword}
\end{frontmatter}

\section{How much precision can auxiliary data buy?}\label{p:intro}
When auxiliary studies may carry unknown systematic error, how much precision can they legitimately add to an honest confidence set? Consider a randomized trial and two registries measuring the same vector of outcomes. The trial estimates each outcome without bias. A registry may be more precise, but its mean can differ systematically from the trial mean. With a single unrestricted auxiliary study, the only uncertainty is how large its bias is, and its value erodes smoothly as that bias grows. Suppose instead that the investigator knows at least one of two registries is reliable, without knowing which one. The question then shifts from bias magnitude to reliability identification. When the biases are moderate, the data can admit two competing explanations with different targets; when the biased registry moves far enough from the trial, the data can identify the reliable pair. An honest confidence ball must protect against both explanations for as long as both remain plausible at the requested confidence level.

Let \(X_j\in\R^d\), \(0\le j\le K\), denote the reported study means. They have expectations \(\theta+b_j\), where \(b_0=0\) and \(\theta\) is unrestricted. In the Gaussian model the \(d\) rows of study errors are independent and have the same known positive definite covariance \(\Gamma/n\). This allows different study precisions and correlation between studies. The positive scale \(n\) converts squared errors to variance units. Write \(L=\log(1/\delta)\), with \(L\to\infty\).

The investigator reports a Euclidean ball \(C\) based on these summaries, possibly using independent randomization. Specify a family \(\mathcal A\) of allowed bias configurations. We call the ball honest if it covers \(\theta\) with probability at least \(1-\delta\) at every \(\theta\) and every \(b\in\mathcal A\). For a subclass \(\mathcal H\subseteq\mathcal A\) define
\begin{equation}\label{p:target}
 R(\mathcal H;\mathcal A)=
 \inf_{\text{honest }C}\inf\big\{r\ge0:
 \inf_{\theta\in\R^d,\,b\in\mathcal H}
 \Prob_{\theta,b}\{\theta\in C,\ \rad(C)\le r\}\ge1-\delta\big\}.
\end{equation}
The width constraint holds on the same event as coverage. A procedure in the infimum can be designed for the particular subclass \(\mathcal H\). Simultaneous attainment means that one procedure, given the data and the coverage family, has the optimal width for all the indicated subclasses. It still reports a single ball. We use both an exact bias length and an upper bound on the length as subclasses. The distinction matters when reliable labels are unknown.

\begin{figure}[t]
\centering
\includegraphics[width=\linewidth]{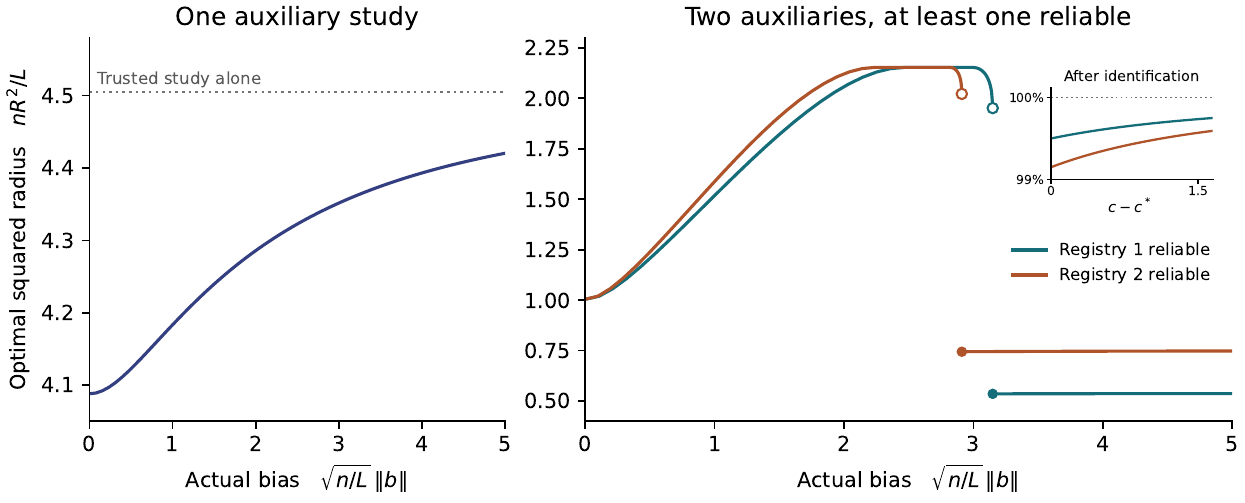}
\caption{Sharp squared radii at fixed scaled bias \(c=\sqrt{n/L}\|b\|\) when \(d=L+O(1)\). Left, one independent auxiliary with the same precision as the trusted study. Right, two auxiliaries with covariance \eqref{p:design}; at least one is reliable. The higher curve gives a width guaranteed under either label. Open points give left limits and filled points give values at identification. The inset gives the squared radius after identification as a percentage of the squared radius from the reliable pair alone.}\label{p:plot}
\end{figure}

Figure~\ref{p:plot} gives two answers. One auxiliary study with an unrestricted bias gradually loses its value as the actual bias grows. On the right, one of two registries is reliable. In this example the squared radius required whichever registry is reliable reaches \(2.153\) in units \(L/n\) over an interval of bias lengths. It then decreases. At a scaled length of about \(3.14935\) it drops from a left limit of \(1.952\) to \(0.745\), then approaches \(0.751\) from below. At an exact length the larger bias can make the label easier to identify. A guarantee for \emph{all} lengths below a bound retains the intermediate worst case, however large that bound becomes.

The elementary observation behind all of our results is that differences of study means carry no unknown target translation. Many sets of unobserved study errors---and, when labels are unknown, different reliability assignments---can produce the same observed differences. An honest center must cover the targets associated with every explanation that remains plausible at confidence level \(1-\delta\). The width required on an exact bias sphere depends on which differences can occur on that sphere with probability comparable to \(\delta\). With one auxiliary these two calculations lead to a scalar profile. With an unknown reliable label the same observed differences can require coverage under two different sets of errors. At the point where their large-deviation regions touch, the polynomial factor in a Gaussian tail determines which radius is attainable.

\paragraph*{Overview of results}
The remainder of the paper answers how bias magnitude, reliability structure, and dimension jointly govern the value of auxiliary data. Section~\ref{p:single} establishes the single-source baseline: the sharp honest radius increases strictly and continuously with bias magnitude, and exact-sphere and nested-ball guarantees coincide to first order (Theorem~\ref{p:singleth}), while sparsity restores the zero-bias radius. Sections~\ref{p:labels} and~\ref{p:example} analyze two auxiliaries with an unknown reliable label: exact-sphere and nested guarantees separate, the least favorable biases can form an interval, and the exact-sphere radius drops discontinuously at the identification threshold, with the jump persisting across an open neighborhood of covariance designs (Theorems~\ref{p:cross} and~\ref{p:shape}). Section~\ref{p:many} extends the critical-dimension theory to several sources, characterizing both unknown reliable subsets (Theorem~\ref{p:faces}) and full bias configurations where angles as well as lengths matter (Theorem~\ref{p:orbits}). Section~\ref{p:extensions} moves beyond replicated Gaussian designs: in low dimension (\(\operatorname{rank}\Omega=o(L)\)), knowing that at least \(q\) of \(K\) auxiliaries are reliable with \(2q\le K\) buys no first-order worst-case gain over the trusted study alone (Theorem~\ref{p:lowgeo}); for arbitrary covariance geometry, a trace criterion characterizes when any fixed proportional gain is possible (Theorem~\ref{p:trace}); and Theorem~\ref{p:raw} gives sample-size conditions transferring the Gaussian limits, including the contact jump, to independent original observations with known or unknown covariance. All eight main theorems, including the rational peak and contact certificates of Theorem~\ref{p:shape}, also have machine-checked Lean~4 proofs \cite{leanproofs}.

\paragraph*{Related work}
Valid inference when combining a trusted study with possibly biased auxiliary information has been studied from several complementary perspectives. Chen, Li, Zhang and Ye \cite{chen} study what an observational estimate can add to a randomized trial, obtaining minimax rates and a limitation on adaptation to unknown bias in scalar confidence intervals. Meng and Li \cite{mengli} establish universal lower bounds on honest confidence-interval length for heterogeneous transfer sources with prespecified per-source discrepancy bounds, showing that unrestricted discrepancies yield no rate improvement over the target alone. From a sensitivity analysis perspective, Lin, Bickel and Ding \cite{lin2026} combine unbiased and biased estimators (including multivariate and multi-source extensions) to construct valid confidence sets indexed by a posited bias tolerance, complementing earlier work on robustness--efficiency trade-offs \cite{bickel1984}, approximate moment conditions \cite{sensitivity}, and adaptation to misspecification \cite{aks}. In data fusion, adaptive combination of confidence distributions has long targeted valid inference \cite{singh2005,ifusion2020}; more recently, Yang, Gao, Zeng and Wang \cite{yang2023} and Hu, Wang, Li and Miao \cite{hu2026} analyze elastic and semiparametric fusion procedures under local bias and heterogeneity, addressing nonregularity and coverage correction, while Wang, Wang and Miao \cite{fusionwang} study fusion with an unknown set of biased sources. Shrinkage using experimental and observational data \cite{rosenman} and estimation of several nearby means \cite{multimeans} concern estimation loss. Rather than fixing a bias tolerance or analyzing a particular fusion estimator, we impose honesty over the full allowed bias family and determine the sharp minimax radius attainable by any honest ball at each actual bias configuration.

A related literature studies uniform inference when the identity of valid sources is unknown, particularly with invalid instrumental variables: Kang, Lee, Cai and Small \cite{kang2022} construct robust union-based confidence sets allowing as few as one valid instrument of unknown identity, and Guo \cite{guo2023} addresses post-selection undercoverage from locally invalid instruments via searching and sampling. Our multi-source model pairs a trusted study with possibly biased auxiliaries and characterizes the exact high-dimensional ball geometry, including the identification threshold and discontinuous drop in optimal radius.

Finally, the Gaussian sequence and nonparametric inference literature connects honest adaptive confidence sets directly to testing and separation between models \cite{baraud,robins,hoffmann2011,bull2013}. Cai and Low \cite{clballs} derive finite-sample lower bounds for expected squared radii and construct confidence balls adaptive over smoothness classes, and recentered confidence spheres have been optimized for expected volume near a specified mean \cite{akab}. Under Huber contamination, Diakonikolas, Gao, Kane and Luo \cite{dgl} determine the adaptive diameter and study the cost of computing a confidence set when the contamination fraction is unknown. Here the target vector is unrestricted, possible bias is attached to observed studies, and our criterion requires a small reported radius and coverage on the same event as both dimension and log inverse error probability grow. This lets us compute sharp first-order constants on each bias sphere or Gram orbit and resolve two labels whose testing error has exactly the confidence exponent.

\section{One auxiliary study}\label{p:single}
Take \(K=1\), \(\Gamma=I_2\), and allow every \(b=b_1\) for coverage. Write \(R^{=}(r)\) and \(R^{\le}(r)\) for \eqref{p:target} on \(\|b\|=r\) and \(\|b\|\le r\), respectively. We first consider \(d/L\to\tau\in(0,\infty)\). The cost of the observed difference and the cost of the center error can be computed separately.

For \(a>0,\ k\ge0\), let \(Q_a(k)\) solve the upper-tail equation for a squared Gaussian norm of scaled dimension \(a\) and squared displacement \(k\). Explicitly, let \(v>1\) solve
\[
 a(v-1-\log v)+k(v-1)^2=2,\qquad Q_a(k)=av+kv^2,
 \qquad q_a=Q_a(0).
\]
Thus the squared \((1-\delta)\)-quantile for the trusted observation alone is \((L/n)(q_\tau+o(1))\). In units \(\sqrt{n/L}\), write \(S=\left(\begin{smallmatrix}x&z\\z&y\end{smallmatrix}\right)\) for the Gram matrix of the two errors measured from the target and \(t=x+y-2z\). Only \(t=n\|X_1-X_0\|^2/L\) is observed. A center \(X_0+\lambda(X_1-X_0)\) has normalized squared error \(x+2\lambda(z-x)+\lambda^2t\). If the Gram were given, the minimum over \(\lambda\) would be \(g(S)=\det(S)/t\).

For \(J_a(y)=(y-a-a\log(y/a))/2\), define
\[
 \begin{split}
 I_a(S)&=\frac{x-a}{2}-\frac a2\log\frac{x-z^2/y}{a}
                 +J_a(y)\,\mathbf1_{\{y<a\}},\\
 h_a(t)&=\max\{g(S): S\succ0,\ I_a(S)\le1,\ x+y-2z=t\}.
 \end{split}
\]
An empty maximum here has value zero. The first cost profiles out the unknown bias. The auxiliary squared norm can have any typical value at least \(a\). The profile at squared bias \(B=nr^2/L\) is
\begin{equation}\label{p:scalar}
 P_a(B)=h_a\{2Q_a(B/2)\}.
\end{equation}

\begin{theorem}\label{p:singleth}
If \(d/L\to\tau\in(0,\infty)\), then
\[
 \sup_{r\ge0}\left|\frac{nR^{=}(r)^2}{L}-P_\tau(nr^2/L)\right|\to0 .
\]
The same conclusion holds for \(R^{\le}\). One honest ball attains both statements. The function \(P_\tau\) is continuous and strictly increasing, with
\(q_\tau/2<P_\tau(0)<q_\tau\) and \(P_\tau(B)\uparrow q_\tau\) at infinity.
\end{theorem}

For example, at \(d/L\to1\), the optimal radii at \(c=\sqrt{n/L}\|b\|=0,1,4\) are respectively \(95.26\%\), \(96.36\%\) and \(98.75\%\) of the trusted radius. The known-zero-bias radius is \(1/\sqrt2\) of the trusted radius. Requiring honesty for arbitrarily biased auxiliary means accounts for the gap at zero.

\paragraph*{Constructing the ball}
A finite-sample version uses \(a=d/L,\ a'=(d-1)/L\), \(h=L/(1+L)\) and
\[
 \widetilde I(S)=\frac{x-a'}2-\frac{a'}2\log\frac{x-z^2/y}{a'}
                       +J_a(y)\mathbf1_{\{y<a\}},\qquad
 u_L=\frac{L+\log2+3\log[2(1+L)]}{hL}.
\]
At the measured \(t\), maximize \(g\) over \(\widetilde I(S)\le u_L\) with that difference. At a maximizer \(S^*\), use weight \((x^*-z^*)/t\) and radius \(\sqrt{Lg(S^*)/n}\). An empty set can return the point \(X_0\). A single coordinate can use the trusted interval. Conditional on the auxiliary error, the projection of the trusted error along it is Gaussian and the squared perpendicular length is independent chi-square. Together with the noncentral chi-square auxiliary norm these give three independent scalar costs with exponential tails. Their exponential moment bounds put the true Gram in the constraint with probability at least \(1-\delta/2\). The derivative of the concave function \(g\) at its maximizer is the loss of the selected weight as a linear functional of \(S\). Its supporting inequality gives coverage on the entire constraint. A separate upper-tail bound on the observed difference costs \(\delta/2\) on whatever sphere is being evaluated. The rule uses the same \(t\) for every sphere.

\paragraph*{Why the converse uses a different bias}
A small-width guarantee constrains the frequency of wide reports under the \emph{actual} bias. Coverage also constrains the center under any alternative bias that can produce the same \(t\). Translation averaging makes the center offset depend only on the differences. After rotation averaging, reflection about the observed difference preserves the law of the offset. At least one of two reflected offsets incurs loss at least \(g(S)\), even for a nonlinear randomized rule. In a neighborhood where both the nominal diagnostic cost and an alternative joint cost are strictly less than one, each law assigns probability exponentially larger than \(\delta\). Wide reports cannot exhaust that neighborhood under the nominal law, and the alternative rules out the remaining small reports when \(g(S)\) exceeds their radius squared. Maximization gives \eqref{p:scalar}. The \proofsupplement{} gives the local density argument, the strict increase, and uniformity for unbounded lengths.

\paragraph*{Dimension and the direction of the bias}
For \(d=o(L)\), honesty costs the full first-order trusted radius, uniformly on the spheres. For \(d/L\to\infty\), put \(p=nr^2/d\). Uniformly in \(r\), the squared width is
\[
 nR^{=}(r)^2=
 d\frac{1+p}{2+p}
 +\sqrt{dL}\left\{\frac{4\sqrt{1+p}}{(2+p)^2}
       +\frac{2\sqrt{p^2+2p+2}}{2+p}+o(1)\right\}.
\]
The same expansion holds on the nested balls. A norm sphere tests the worst orientation. In a specified basis, if at most \(s=o(d)\) entries of the bias are nonzero and \(d/L\to\tau\in(0,\infty)\), the sharp normalized squared radius is \(P_\tau(0)+o(1)\) uniformly over all amplitudes. To attain the sparse and dense guarantees together, include the preceding norm-based ball and balls that ignore the auxiliary coordinates on each candidate support. Allocate a summable share of the error probability to the supports and select the smallest eligible ball. The support overhead \(s\log(ed/s)=o(L)\) in this regime. The supplement gives the joint calibration, which accounts for error on the discarded coordinates.

\begin{figure}[tbp]
\centering
\includegraphics[width=\linewidth]{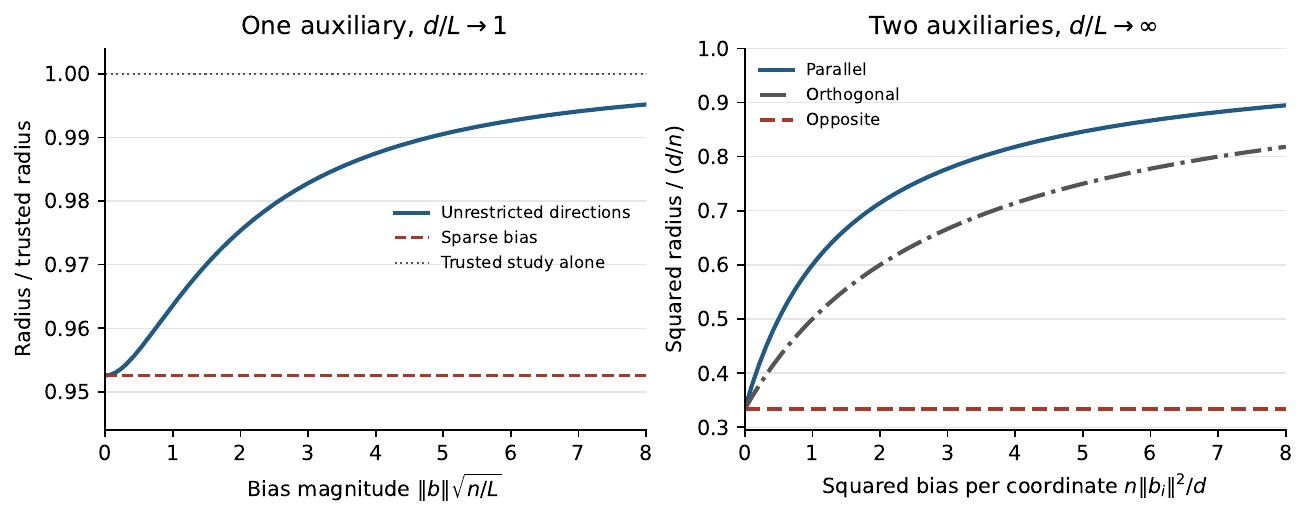}
\caption{Width at different bias configurations for independent studies with covariance \(I_d/n\). Left, one auxiliary and \(d/L\to1\). The radius is relative to the trusted radius. The dashed curve allows arbitrary amplitudes on an unknown support of size \(o(d)\). Right, two auxiliaries and \(d/L\to\infty\). Both biases have squared length \(pd/n\). At a given \(p\), the angle between them changes the optimal squared radius in units \(d/n\).}\label{fig:actualbias}
\end{figure}

Figure~\ref{fig:actualbias} shows two ways in which the configuration of a bias can change the width guarantee. In the left panel, sparsity preserves the zero-bias radius even at large amplitudes. In the right panel the two auxiliary biases have the same length. When they point in opposite directions, their contributions cancel in the equally weighted average. Section~\ref{p:many} derives the three curves in that panel.

\section{Two auxiliary studies with an unknown reliable label}\label{p:labels}
Suppose \(\Gamma\) is any fixed positive definite \(3\times3\) matrix and at least one of \(X_1,X_2\) is unbiased. Let \(i\in\{1,2\}\) denote a reliable registry and \(f=3-i\) the other one. The analyst knows this promise but does not know \(i\). Let \(W_{i,n}(B)\) be \(n/L\) times the squared optimum \eqref{p:target} on the sphere \(b_i=0,\ n\|b_f\|^2/L=B\), with coverage required under either label. An individual benchmark can be designed for that sphere. Giving the analyst a reliable label for \emph{coverage} as well defines a different, smaller benchmark.

\subsection{Observations compatible with both labels}
Let \(D=(e_1-e_0,e_2-e_0)\), \(C=D^\top\Gamma D\), and \(H=(n/L)(XD)^\top(XD)\), where \(X=[X_0,X_1,X_2]\). Use \(v=d/L\) at a finite index and \(v=\tau\) for a limiting optimization. To state the calculation, the central Gram cost for \(k\) columns with row covariance \(G/L\) is
\begin{equation}\label{p:Wcost}
 {\cal W}_{v,G}(T)=\tfrac12\{\tr(G^{-1}T)-kv
              -v\log\det(G^{-1/2}TG^{-1/2}/v)\},\qquad T\succ0.
\end{equation}
The determinant term accounts for the number of row orientations producing \(T\). If the columns indexed by \(A\) have mean zero and the remaining means are arbitrary, the joint cost at \(S\succ0\) is
\begin{equation}\label{p:Icost}
 {\cal I}_{v,G,A}(S)=
 \min_{0\prec T\preceq S}
 \left\{{\cal W}_{v,G}(T)
       +\tfrac12\tr[G_{AA}^{-1}(S-T)_{AA}]\right\}.
\end{equation}
The trace term is zero when \(A\) is empty. Rotate the possible mean columns onto finitely many rows. The remaining rows supply a central Gram \(T\). Minimizing the quadratic cost of the first rows over their free means leaves the indicated principal-block penalty. For label \(j\), let
\[
 {\cal F}_{v,j}(H)=
 \{S\succ0:D^\top SD=H,\ {\cal I}_{v,\Gamma,\{0,j\}}(S)\le1\}.
\]
Here \(S\) is the Gram of \(\sqrt{n/L}(X-\theta\one^\top)\). An honest center must account for the entire feasible set under each allowable label.

The diagnostic cost on the \emph{prescribed} sphere has a separate closed form. For \(H\succ0\) put \(h_f=e_f^\top C^{-1}e_f\), \(z_f=e_f^\top C^{-1}HC^{-1}e_f\), using the two diagnostic indices, and set
\[
 \begin{split}
 A_v(x)&=\sup_{|u|<1}\{xu+(v/2)\log(1-u^2)\},\\
 N_{v,i}(H,B)&={\cal W}_{v,C}(H)+Bh_f/2-A_v(\sqrt{Bz_f}),\\
 J_{v,i}(H)&=\min_{b\ge0}N_{v,i}(H,b).
 \end{split}
\]
The angular integral arises by rotating the unknown bias direction uniformly on its sphere. The profiled cost \(J_{v,i}\) tests whether \emph{some} length on label \(i\) can produce \(H\). In particular \({\cal F}_{v,i}(H)\ne\varnothing\) exactly when \(J_{v,i}(H)\le1\). The largest nominal squared bias for which the competing label remains possible is
\begin{equation}\label{p:contact}
 B_i^*(v)=\max\{B:\ N_{v,i}(H,B)\le1,\ J_{v,f}(H)\le1
                         \ \text{for some }H\succ0\}.
\end{equation}
These are fixed-dimensional convex constraints. Joint convexity of \(N\) in \((H,B)\) follows also from its Gaussian cumulant representation, a supremum of affine functions of these two arguments.

\subsection{The attainable radius}
Let \(g(S)=(\one^\top S^{-1}\one)^{-1}\). At a given Gram this is the minimum squared error over weights summing to one. Define the revealed-label value
\[
 F_{v,i}(B)=\max\{g(S):S\in{\cal F}_{v,i}(H),\ N_{v,i}(H,B)\le1\}
\]
where the maximum also ranges over \(H\). On the part where both labels can explain \(H\), define
\begin{equation}\label{p:mix}
 \begin{split}
 M_{v,i}(B)=\max\ \ &g\{pS_1+(1-p)S_2\},\\
 \text{over }\ &H\succ0,\ N_{v,i}(H,B)\le1,\quad 0\le p\le1,\\
 &S_j\in{\cal F}_{v,j}(H),\qquad j=1,2 .
 \end{split}
\end{equation}
Take \(M=-\infty\) for an empty feasible set. The weights on the two latent Grams describe the worst loss for a center that must use the same observations under both labels. They are distinct from the weights used to combine the three studies.

\begin{theorem}\label{p:cross}
Let \(d/L\to\tau\in(0,\infty)\). The contact \(B_i^*(\tau)\) is positive and finite. For \(B_n\to B\) away from that contact,
\[
 W_{i,n}(B_n)\ \longrightarrow\
 \begin{cases}
  \max\{F_{\tau,i}(B),M_{\tau,i}(B)\}, & B<B_i^*(\tau),\\
  F_{\tau,i}(B), & B>B_i^*(\tau).
 \end{cases}
\]
At \(B=\infty\), the second line is \(q_\tau s_i\), with
\(s_i=(\one^\top\Gamma_{\{0,i\},\{0,i\}}^{-1}\one)^{-1}\).
At contact the second line applies if
\(\lvert d-\tau L\rvert+L\lvert B_n-B_i^*(\tau)\rvert=O(1)\).
The left limit is \(\max(F,M)\) evaluated with the closed constraints at contact. One honest ball attains all these conclusions on both labels without receiving their identity or the bias length.
\end{theorem}

If the width bound must hold whichever registry is reliable, take the larger of the two values. For nested classes \(n\|b_f\|^2/L\le B\), the same rule attains the running supremum
\begin{equation}\label{p:nested}
 E_{\tau,i}(B)=\sup_{0\le b\le B}\max\{F_{\tau,i}(b),M_{\tau,i}(b)\}.
\end{equation}
This nested formula is uniform over all \(B\ge0\) under \(d/L\to\tau\), including at contact. A value approached by lengths just below a given bound is always available to the adversary in a nested class.

\paragraph*{Coverage before identification}
At the observed \(H\), take the convex hull of the joint Grams allowed by either label, with cutoffs calibrated to finite Gaussian pivots. If neither label has a feasible Gram, the rule may report the whole space. Otherwise maximize \(g\) on this hull. Normalize \(S^{-1}\one\) at a maximizing \(S\) to obtain the study weights. The corresponding center covers on the event that the true Gram passes its joint test. For a width guarantee at \(B\), the proof also bounds \(N_{v,i}(H,B)\) under that sphere. This event is used to evaluate a procedure, so the analyst needs no value of \(B\). For the converse, at a common diagnostic with all costs strictly below one, the nominal diagnostic law forces the ball to be small on all but a vanishing fraction of a small box. Each alternative joint law has density exponentially larger than \(\delta\) on its own box above that diagnostic. Translation, rotation and reflection then impose the loss of both Grams on the same weights. Convex interpolation toward a strictly feasible common diagnostic proves the matching lower bound throughout the interior overlap. The supplement gives the pivot, density and minimax details.

\paragraph*{What happens at tangency}
At \(B_i^*(v)\), the diagnostic sets touch at a unique matrix \(H_*\). Set \(A=\nabla_H N_{v,i}(H_*,B_i^*(v))\) and \(h=\tr(AH_*)\). The supporting normal on the competing set is \(-tA=\nabla_H J_{v,f}(H_*)\) for some \(t>0\). Choosing label \(i\) when \(\tr(AH)\le h\) must satisfy two error requirements. The probability of choosing it under the competing label must be small at \emph{every} competing length. The probability of overlooking it must be small at the nominal length being evaluated.

\begin{figure}[tbp]
\centering
\includegraphics[width=\linewidth]{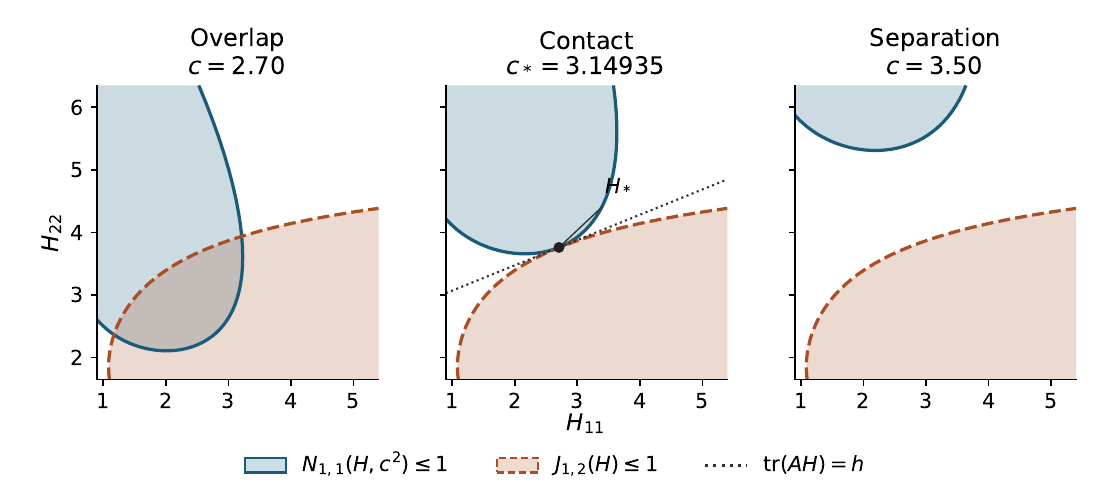}
\caption{Identification of reliable registry 1 for design \eqref{p:design} and \(\tau=1\). Each panel shows the same window in the slice \(H_{12}=(H_*)_{12}\simeq-0.96193\). The solid boundary encloses diagnostics compatible with registry 1 reliable and the specified bias length \(c=\sqrt B\). The dashed boundary allows every bias length with registry 2 reliable. At \(c_*\simeq3.14935\) the two sets touch at the dot. The dotted line is the restriction of \(\tr(AH)=h\) to this slice.}\label{fig:labelcontact}
\end{figure}

Figure~\ref{fig:labelcontact} fixes the off-diagonal entry of \(H\) at its contact value and varies the two observed squared lengths. Below contact both labels can explain some of the same observations. At contact they share \(H_*\) and a supporting line. The peak interval also requires a diagnostic that maximizes the loss over a range of bias lengths, as shown in Section~\ref{p:example}. To obtain the revealed-label width at contact itself we need the error probability of the supporting test.

Suppose the squared bias length is \(b\) in diagnostic column \(j\). For \(V=C^{1/2}UC^{1/2}\prec I/2\), completing the square gives
\[
\begin{aligned}
 \Lambda_v(U;b,j)&=L^{-1}\log\E\exp\{L\tr(UH)\}\\
 &=-\frac v2\log\det(I-2V)+b\,e_j^\top C^{-1/2}V(I-2V)^{-1}C^{-1/2}e_j .
\end{aligned}
\]
The supporting equalities are
\[
 h-\Lambda_v(A;B_i^*(v),f)=1,\qquad
 -th-\sup_{b\ge0}\Lambda_v(-tA;b,i)=1 .
\]
The second equality follows by conjugating the infimum over competing lengths. An exponential bound at either support can therefore give only \(e^{-L}\), the entire error budget.

There is an additional factor. Let \(Y=L\tr(UH)\) and tilt by \(\exp\{Y-L\Lambda_v(U;b,j)\}\), taking \(U=A\) or \(-tA\). Rotate the bias onto the first row. The other \(d-1\) rows are centered even after tilting. Diagonalizing their quadratic form exhibits a nonzero constant multiple of \(\chi^2_{d-1}\), independent of the remaining terms in \(Y\). Its maximum density is \(O(d^{-1/2})\) by Stirling's formula, uniformly in the bias length. Convolution gives the same bound on the tilted density \(f_U\) of \(Y\). For a half-space threshold \(La\), changing measure back gives
\[
 \Pr(Y\ge La)
  =e^{-L[a-\Lambda_v(U;b,j)]}
      \int_0^\infty e^{-y} f_U(La+y)\,dy .
\]
At the nominal and competing supports this bounds the two errors by \(O(L^{-1/2}e^{-L})\). The claim also holds on the bounded contact perturbations in Theorem~\ref{p:cross}. The contact is locally Lipschitz in \(v\), the two supports vary continuously, and an \(O(1/L)\) change in the nominal squared length changes the log bound by \(O(1)\). The supplement proves these properties.

The contact for \(v=d/L\) can be calculated before observing the studies. Test both labels, allocate fixed fractions of \(\delta\) to erroneous selections and to the candidate balls, and allow the single-face ball whenever its label passes. The ball covering the joint constraints remains eligible at every observation. Choose the smallest eligible ball. The preceding bounds let the procedure use the revealed-label width at contact and maintain honesty across both faces. Revealing the label throughout the experiment gives the matching lower bound there. The supplementary construction calibrates both tests at finite sample size and also covers moving lengths near identification.

\section{An interval of worst biases and a downward jump}\label{p:example}
Consider \(d=L+O(1)\) with
\begin{equation}\label{p:design}
 \Gamma=\begin{pmatrix}
 1&1/20&0\\1/20&1/8&1/40\\0&1/40&1/5
 \end{pmatrix}.
\end{equation}
Both registries are more precise than the trusted study. If their biases are known to vanish, the squared radius in units \(L/n\) is about \(0.385\). At the same zero-bias configuration, honesty when just one registry can be trusted increases the value to about \(1.004\). We next determine where the cost is greatest on each label. All heights in this section are normalized \emph{squared} radii.

\begin{theorem}\label{p:shape}
For design \eqref{p:design} and either reliable label, the limiting curve at fixed \(c=\sqrt B\) is nondecreasing up to one closed interval of global maxima and nonincreasing from that interval to its left limit at identification. The common peak lies in \([2.153172433,\,2.153209613]\). Each curve jumps downward at its own contact and then increases strictly to \(q_1s_i\). A width required under either label has one interval of global maxima and a single downward jump, at the larger of the two contacts. For all covariance matrices in an open neighborhood of \eqref{p:design}, the two label-specific downward jumps and a downward jump of the common bound persist.
\end{theorem}

\begin{table}[t]
\caption{Squared radius at fixed bias for design \eqref{p:design}. Biases, including the plateau endpoints, are in units of \(c=\sqrt{n/L}\|b_f\|\). The first two columns of numbers enclose the plateau endpoints by rational certification. Each enclosure is rounded outward. The remaining entries are numerical evaluations. The last row requires the same width under either label.}\label{p:table}
\centering
\begin{tabular}{lcccccc}
\toprule
Label & Peak starts & Peak ends & Contact & Left limit & At contact & Limit\\
\midrule
1       & $[2.451,2.482]$ & $[2.983,3.001]$ & 3.14935 & 1.95153 & 0.53574 & 0.53843\\
2       & $[2.224,2.252]$ & $[2.809,2.824]$ & 2.91067 & 2.02179 & 0.74450 & 0.75087\\
Either  & $[2.224,2.252]$ & $[2.983,3.001]$ & 3.14935 & 1.95153 & 0.74525 & 0.75087\\
\bottomrule
\end{tabular}
\end{table}

The two plateaus overlap. The earlier label-specific jump occurs while the other label is still on its plateau and is invisible in the common width. At the later jump the common bound follows the less precise of the two revealed-label curves. Even after identification the residual diagnostic from the biased registry can improve slightly on the reliable pair alone. It loses that value as its bias diverges. Table~\ref{p:table} gives the sizes of these effects.

\paragraph*{Why a whole interval can be least favorable}
Remove the nominal constraint \(N_{1,i}(H,B)\le1\) from \eqref{p:mix}, and let \({\cal H}_*\) be the diagnostics attaining this free maximum. At any such \(H\), the actual lengths capable of giving the very same worst loss are exactly those with \(N_{1,i}(H,B)\le1\). This is an interval in \(B\). For design \eqref{p:design} all the maximizing diagnostics on a given label have a common strictly feasible interior length. Their union is consequently an interval. The distinct left and right endpoints are enclosed in the supplement. To establish monotonicity on either side, fix the mixture proportion \(p\). The supremum of the concave loss subject to the convex constraints is concave in \(B\). The rational certificate verifies that the free maximizers at every proportion that can be active share a common feasible length, \(c=2.73\) on label 1 and \(c=2.53\) on label 2. The supremum over those proportions inherits the same direction of monotonicity on either side. The accompanying programs \cite{software} give the numerical evaluations and reproduce the certificate. The certificate uses interval bounds over the \emph{whole} range of proportions and checks the matrix inequalities in rational arithmetic. The plotted ordinates are numerical solutions of the original optimization.

\paragraph*{Why the jump persists}
The Gram diagnostics of the two labels meet at a unique \(H_*\) on each contact. The two typical joint Grams conditional on \(H_*\), one under each explanation, already force a mixed loss greater than \(1.73\) on either label in this example. Once the label is identified, using the reliable pair alone costs at most \(q_1\max_i s_i<0.752\). Both the contact and these typical Grams are continuous in the study covariance. The strict gap therefore persists on an open set. The supplement proves this continuity and gives a separate analytic bound for each label. The single-plateau assertion in Theorem~\ref{p:shape} uses the specified design.

\paragraph*{The quantifier at a jump}
At \(\Gamma\) in \eqref{p:design}, there are sequences with \(d/L\to1\) and \emph{identical} fixed \(B=B_i^*(1)\) on which the separate shell benchmarks have different leading constants. Adding \((v'-v)I\) to a whitened diagnostic when the dimension ratio increases from \(v\) to \(v'\) strictly reduces each positive Gaussian rate, so \(B_i^*(v)\) is strictly increasing. Approaching 1 slowly from opposite sides gives the claimed sequences. Even at \(d=L\), the points \(B_n=B_i^*(1)-1/L\) have the revealed limit while the limiting pointwise curve there tends to the larger left limit. Thus its error over all moving spheres fails to vanish uniformly. The uniform nested guarantee \eqref{p:nested} survives the jump.

There is a finer description. For \(v=d/L\) write
\[
 \rho_{v,i}(B)=\min_H\max\{N_{v,i}(H,B),J_{v,f}(H)\},\qquad
 z_n=L[1-\rho_{v,i}(B_n)]-\tfrac12\log L .
\]
When \(v\to1\) and \(B_n\to B_i^*(1)\), the revealed value applies if \(z_n\to-\infty\) and the left limit if \(z_n\to+\infty\). For \(d=L+O(1)\), this places the transition at \(B_i^*(1)-\beta_i(\log L)/L\), to within \(O(1/L)\) in squared bias, with \(\beta_1\simeq4.805,\ \beta_2\simeq4.104\). For bounded \(z_n\) the supplement gives an exact finite-sample variational criterion for any proposed collection of widths, with optimization over priors on a binary label and one scalar length. It retains the full failure budget. We use that criterion without assigning an explicit limiting height inside this window.

\section{Several auxiliary studies}\label{p:many}
Two questions are natural with \(K\) auxiliaries. An investigator may have an external guarantee that a subset of the sources is reliable and want protection for every remaining bias. Alternatively, the investigator may require coverage for every possible configuration and want to know precisely what happens at one configuration. We give both calculations, specifying the coverage family in each.

\subsection{Guarantees on the set of reliable sources}
Let \(V=\{0,\dots,K\}\). A finite list \(\mathcal A_{\rm face}\) specifies possible sets \(A\subseteq V\) of guaranteed reliable studies, each containing 0. Other studies on that face have arbitrary bias, including zero. For example, to promise at least \(s\) reliable auxiliaries, use all sets consisting of the trusted study and \(s\) others. The coverage family is the union of the listed faces. To evaluate the width, fix a set \(J\) containing at least one listed face, and let \(R_J\) be \eqref{p:target} with the subclass \(b_J=0\). There is no bound on the other biases.

For \(J\subseteq I\subseteq V\) put \(G=\Gamma_{II}\). Write \(D_I\) for the matrix of retained differences from study 0, \(h_I(S)=D_I^\top SD_I\), and \(C_I=D_I^\top G D_I\). Define
\[
 \begin{split}
 {\cal F}_I(H)&=\bigcup_{\substack{A\in\mathcal A_{\rm face}\\ A\subseteq I}}
  \{S\succ0:h_I(S)=H,\ {\cal I}_{\tau,G,A}(S)\le1\},\\
 N_{I,J}(H)&={\cal I}_{\tau,C_I,J\setminus\{0\}}(H).
 \end{split}
\]
Choose a fixed cutoff \(t_*\) for squared diagnostic lengths, greater than the upper root of \(J_\tau(q)=3\) times \(\max_{j>0}(\Gamma_{jj}+\Gamma_{00}-2\Gamma_{0j})\). This permits the exclusion of an exceptionally distant study while accounting for the possibility of deleting a reliable source.

\begin{theorem}\label{p:faces}
For fixed \(K,\Gamma\) and \(d/L\to\tau\in(0,\infty)\),
\[
 \lim \frac{nR_J^2}{L}=
 \max_{J\subseteq I\subseteq V}
 \ \max_{\substack{H:\ N_{I,J}(H)\le1\\H_{jj}\le t_*}}
 \ \max_{S\in\conv{\cal F}_I(H)}(\one^\top S^{-1}\one)^{-1}.
\]
Empty joint sets make no contribution. For \(I=\{0\}\) the contribution is \(\Gamma_{00}q_\tau\). The answer is independent of the admissible cutoff. One procedure attains these constants on all nominal faces.
\end{theorem}

The graph of possible biases matters even for independent studies. Without a trusted study, if only \(q\) of \(m\) tools are guaranteed reliable and \(2q\le m\), two disjoint groups can assign two arbitrarily distant targets to exactly the same data law. For \(\delta<1/2\) no finite width works uniformly on the full union of reliability faces. With a trusted study, the formula measures the remaining cost of label uncertainty. In the converse one may hide the means of studies outside \(I\) by averaging them over larger and larger cubes, even when their errors correlate with those retained. At each observed \(H\) the minimax choice of weights takes the convex hull over all explanations. This yields the maximum in Theorem~\ref{p:faces}, including for randomized centers.

\subsection{Width at a specified configuration}
Now allow \emph{all} auxiliary biases for coverage. Form the differences from study 0 and whiten their covariance, retaining the trusted observation as anchor. In \(\sqrt{n/L}\) units let \(M\) be the \(d\times K\) whitened bias matrix, \(B=M^\top M\) its Gram, and \(G/L\) the row noise covariance of anchor and diagnostics, with \(G_{DD}=I\). Orientation is unrestricted on the orbit \(M^\top M=B\). If the joint Gram is \(S\), write \(H=S_{DD}\) and \(g_0(S)=S_{00}-S_{0D}H^{-1}S_{D0}\). Define the noncentral cost
\[
 {\cal N}_{v,B}(H)=\min_{T,Y,M_1}
 \{{\cal W}_{v,I}(T)+\tfrac12\|Y-M_1\|_F^2:
  T\succ0,\ Y^\top Y+T=H,\ M_1^\top M_1=B\}.
\]
The two factors need at most \(2K\) rows. Introducing their joint Gram makes this a convex optimization.
\begin{theorem}\label{p:orbits}
Let \(R(B)\) be the width on the entire orbit among procedures honest at every bias configuration. Under the dimension and design conditions of Theorem~\ref{p:faces}, uniformly over \(B\succeq0\),
\[
 \frac{nR(B)^2}{L}=
 \max\{g_0(S):{\cal I}_{\tau,G,\{0\}}(S)\le1,\
                  {\cal N}_{\tau,B}(S_{DD})\le1\}+o(1).
\]
The same ball attains the whole profile, including when some bias-Gram eigenvalues diverge. For a union of orbits, take the supremum of the displayed value over its configurations.
\end{theorem}

At the data one maximizes \(g_0\) over just the joint constraint and the observed diagnostic. The nominal configuration is needed only to compute its guaranteed width. In several studies a divergent bias can eliminate a linear combination of sources while leaving another combination available. This is why the full Gram, which records angles as well as lengths, enters the answer. In Theorem~\ref{p:faces} each remaining bias is chosen adversarially within a promised model. Theorem~\ref{p:orbits} fixes their joint configuration for width and imposes coverage throughout the unrestricted model. The intersection of these two questions for an unknown reliable registry is Theorem~\ref{p:cross}.

In higher dimension this distinction has a simple first-order expression. For fixed \(K,\Gamma\), \(d/L\to\infty\), put \(G_b=(n/d)[b_0,\ldots,b_K]^\top[b_0,\ldots,b_K]\) in the original coordinates. Uniformly on the bias orbits the squared width is
\[
 \frac dn(1+o(1))\min_{\one^\top w=1} w^\top(\Gamma+G_b)w.
\]
The empirical difference Gram estimates this criterion to relative first order. For \(\Gamma=I_3\), suppose both auxiliary squared bias norms equal \(p d/n\) and their relative angle has cosine \(h\). The constant in units \(d/n\) is \((1+p(1+h))/(3+p(1+h))\). At \(p=2\), parallel biases give \(5/7\) and opposite biases \(1/3\), as in the right panel of Figure~\ref{fig:actualbias}. A calibrated matrix concentration argument also allows \(K\) to grow, under the design condition given in the supplement.

\section{Covariance shape and original observations}\label{p:extensions}
\subsection{Unknown labels with arbitrary covariance}
For a general Gaussian design, stack all study vectors into \(Z\sim N(\mu,\Omega/n)\), with known \(\Omega\succeq0\). Let \(\mathcal M\) be the union of the allowed reliability faces and \(\mathcal M_J\) the nominal face. The target \(\theta(\mu)\) is the trusted component of the mean. Write \(|u|_\Omega^2=u^\top\Omega^\dagger u\) on the range of \(\Omega\), and set \(|u|_\Omega=\infty\) elsewhere. At a hypothetical observation \(z\) define
\[
 U(z)=\{\theta(\mu):\mu\in\mathcal M,\ |z-\mu|_\Omega\le1\},
 \qquad D_J=\sup_{z:\,\inf_{\mu\in\mathcal M_J}|z-\mu|_\Omega\le1}
                         \rad U(z).
\]
Here \(\rad U\) is the radius of the smallest ball containing \(U\). Each allowed face contributes an ellipsoid of possible targets.

\begin{theorem}\label{p:lowgeo}
If \(\operatorname{rank}\Omega=o(L)\), then
\[
 R_J=(1+o(1))\sqrt{2L/n}\,D_J
\]
uniformly over covariance designs and nominal faces. A single ball attains these bounds. In particular, if at least \(q\) of \(K\) auxiliary studies are reliable and \(2q\le K\), the worst-case width on each face specifying just \(q\) reliable auxiliaries is the trusted radius to first order.
\end{theorem}
\begin{proof}
Work first in noise units with \(n=1\). Replacing 1 by \(t\) in both constraints defining \(D_J\) multiplies the answer by \(t\), since the mean classes are homogeneous. Enclose all targets consistent with the observed \(Z\) inside the noise ellipsoid of radius equal to the \((1-\delta)\)-quantile of \(\chi_{\operatorname{rank}\Omega}\). This gives coverage and the upper bound on every nominal face.

For a lower bound take any proposed width smaller than \(tD_J\). At some \(z\), the targets of at most \(a+1\) feasible states already require a larger ball, where \(a=\operatorname{rank}\Omega_{00}\) is the rank of the trusted marginal. This follows by applying Helly's theorem to fixed-radius balls in their common affine space. Include one feasible nominal state. For any one of these states an event with probability at most \(\delta\) has probability at most \(\Phi(\Phi^{-1}(\delta)+t)\) under \(N(z,\Omega)\), by the one-dimensional Gaussian likelihood ratio. Choose \(t=[\Phi^{-1}(1-\delta)-\Phi^{-1}(1-1/[2(a+2)])]_+\). There is then positive probability of covering every selected target and meeting the proposed width, which is impossible. The lower and upper factors are both asymptotic to \(\sqrt{2L}\) for positive rank \(o(L)\). Zero rank gives radius zero. For the last assertion two allowed sets of reliable auxiliaries can be chosen disjoint. Set the difference between their two means to twice a displacement in the unit noise ellipsoid whose trusted component is a longest radius of its projection. Both explanations are feasible at the midpoint and their targets span the trusted diameter. Restoring \(n\) proves the result.
\end{proof}

\subsection{A criterion for a fixed proportional gain}
The critical-dimension profiles above use replicated rows. A simpler question has an answer for arbitrary covariance geometry. In noise units, observe a trusted Gaussian vector \(T\) and a diagnostic vector \(D_0\) with means \(\theta,b\) and joint covariance
\[
  \begin{pmatrix}\Sigma&K_0\\K_0^\top&I\end{pmatrix}\succeq0 .
\]
An auxiliary measurement with a known linear dependence on \(\theta\) becomes a diagnostic after subtracting that linear function of \(T\) and whitening the diagnostic noise. The target covariance \(\Sigma\ne0\) may be singular. Let \(q_L(\Sigma)\) denote the \(1-e^{-L}\) quantile of \(\|N(0,\Sigma)\|\). At correct specification, regression on the diagnostic would remove \(K_0K_0^\top\) from the trusted covariance. Write \(R_0(L)\) for the honest width at \(b=0\) when all \(b\) are permitted.

\begin{theorem}\label{p:trace}
For arbitrary sequences of dimensions, eigenvalues and eigenspaces,
\[
 \limsup\frac{R_0(L)}{q_L(\Sigma)}<1
 \quad\Longleftrightarrow\quad
 \liminf\frac{\tr(K_0K_0^\top)}
                 {\tr\Sigma+L\|\Sigma\|_{\rm op}}>0 .
\]
When the trace fraction tends to zero, the radius ratio tends to one.
\end{theorem}
The numerator measures the noise that could be removed at zero bias. The denominator accounts for accumulation of variance and for a large error in a single direction at the required confidence level. With independent Gaussian studies of covariance \(S_1,S_2\) it gives numerator \(\tr\{S_1(S_1+S_2)^{\dagger}S_1\}\) and \(\Sigma=S_1\), where the dagger denotes the Moore--Penrose inverse. This criterion applies even when the study covariances have different eigenvectors. Computing the actual constant in that setting generally needs more spectral information. The supplement gives the full proof, a sharp radius for low-rank linear misspecification and an example where changing one measurement direction changes the first-order constant while preserving the limiting empirical spectrum.

At critical dimension, the supplement extends Theorem~\ref{p:faces} to a fixed number of independent coordinate blocks. Each replicate in a block may contain several correlated coordinates with different study eigenspaces. The label is shared across blocks, so a common set of mixture proportions is required in the maximization. There is also a continuous-spectrum result for two independent measurements with means \(\theta\) and \(F\theta+b\). For a norm bound on \(b\) and width evaluated at zero, binning the singular values gives the sharp constant when all strengths lie in a fixed interval and their limiting measure has full support there. A single unmeasured direction can change the constant if the support condition is removed.

\subsection{Transfer to independent original observations}
Let the original data be \(n\) independent copies of a \(p\)-vector with the stacked mean of the three studies and positive definite covariance \(\Omega\). In the three-study problem \(p=3d\) and \(\Omega\) repeats the study block \(\Gamma\) across coordinates. Coordinates in a row of the original sample may be dependent. For \(Z=\Omega^{-1/2}(W-\E W)\) consider either of the following fixed moment bounds, with \(K_1\) large enough to include the Gaussian submodel:
\[
 \sup_{\|u\|=1}\E e^{|u^\top Z|/K_1}\le2,\qquad
 \text{or}\qquad
 \sup_{\|u\|=1}\E|u^\top Z|^{2+\nu}\le K_1,\quad \nu>0 .
\]
The statistical procedures may use the stated moment bounds and the known repeated study structure. If \(\Gamma\) is unknown, it may range over a compact subset of positive definite study matrices. At each true \(\Gamma\), the width guarantee ranges over the specified means and every row law in the selected moment class with that covariance. With unknown \(\Gamma\), honesty ranges over the entire covariance family. The worst-case width over that family takes the supremum of its design-specific widths.
\begin{theorem}\label{p:raw}
Assume \(p=3d,\ d/L\to\tau\in(0,\infty)\) and \(L=o(n)\). Under the exponential bound, or under the polynomial bound with
\(L p^{1+1/\nu}=o(n)\), the exact-sphere limits of Theorem~\ref{p:cross} away from contact and the entire nested profile \eqref{p:nested} hold for the original observations. One procedure attains them on both labels with known or unknown \(\Gamma\).

For contact itself it suffices, respectively, that \(L^9=o(n)\) or
\(L^{10+11/\nu}=o(n)\). Under these stronger conditions the contact conclusion of Theorem~\ref{p:cross} holds, including its stated bounded perturbations. For design \eqref{p:design}, the two conclusions for \(z_n\to\pm\infty\) also transfer. The sample-size conditions here are sufficient.
\end{theorem}

A smoothed mean, with a separate covariance pilot and truncation for polynomial tails, gives a one-sided comparison with a Gaussian observation at the same mean. Under the first sample-size conditions the log density error on the relevant region is \(o(L)\). This preserves the separated optimization problems and their nested supremum. At a contact that error could overwhelm the Gaussian \(L^{-1/2}\) prefactor. Under the stronger sample-size conditions the same construction gives log density error \(o(1)\) on that region and outer failure probability \(O(e^{-5L})\). A fixed additive increase of the Gaussian confidence exponent then suffices, preserving the label test at contact. For the lower bound, a Gaussian original sample with specified covariance has a sufficient sample mean. Its within-sample residuals can be generated without knowing the target or bias. The supplement proves the comparisons for the actual observations, including the precision needed from an estimated covariance.

\section{Discussion}
Honest precision from auxiliary data is governed jointly by bias magnitude, reliability identifiability, and effective dimension. A width guarantee can ask what happens at the actual bias, or what happens at the worst bias below an upper bound. With one unrestricted auxiliary these two questions have the same first-order answer, and the value of the auxiliary decreases smoothly with bias length. With a reliable source of unknown identity their answers can separate across an interval of bias lengths: the exact-sphere width drops discontinuously when a larger bias makes the reliable pair identifiable, whereas the guarantee on a nested class retains every previously admissible length. Both statements concern the same honest confidence ball.

For several sources, source count alone does not guarantee gain: the coverage family and dimension regime matter as much as the biases where precision is assessed. Below the confidence exponent, reliability ambiguity with \(2q\le K\) eliminates any first-order worst-case gain over the trusted study alone; at critical dimension, a full description is available both for guaranteed reliability faces and for arbitrary bias Gram matrices. The two-registry experiment isolates the point at which those specifications interact. Extending its precise contact analysis to intersections of several competing labels would require tracking which label explanations meet on the same observed differences. For general coordinate covariances the trace criterion answers the proportional-gain question without replicated coordinates. Computing the complete bias profile in such designs also requires the orientation of the bias relative to the covariance.

Finite-sample Monte Carlo experiments in the \proofsupplement{} illustrate both the practical gains and the finite-sample calibration costs of these constructions. In the two-auxiliary design \eqref{p:design} at \(d=40,\ \delta=0.01,\ c=3.35\) (label 1), the adaptive ball achieves \(99.97\%\) empirical coverage with median and 99th-percentile normalized squared radius \(2.17\), compared with \(13.83\) for the trusted study alone (reducing the radius to about \(40\%\) of the trusted radius). At small \(L\) in single-auxiliary and some multi-source settings, nonasymptotic calibration overhead remains conservative and can trigger the Chernoff fallback, while the overhead shrinks rapidly as \(L\) grows and high-dimensional bias-angle cancellation emerges at larger \(d\). Across Gaussian, multivariate Laplace, and Student \(t_5\) original observations with known or estimated \(\Gamma\), practical calibration maintains honest coverage (\(98.85\%\)--\(100.00\%\)), whereas implementing the asymptotic pilot-splitting schedule at moderate sample sizes requires calibrating by the effective main-sample size and smoothing variance.

\begin{acks}[Acknowledgments]
Lei You is the corresponding author (\href{mailto:lei.you@pm.me}{\mbox{lei.you@pm.me}}).
\end{acks}

\ifdefined%
  \clearpage
  \renewcommand{\contentsname}{Contents of the appendix}%
  \setcounter{section}{0}%
  \setcounter{subsection}{0}%
  \setcounter{theorem}{0}%
  \setcounter{equation}{0}%
  \setcounter{figure}{0}%
  \setcounter{table}{0}%
\else
\begin{supplement}
\stitle{Proofs and further results}
\sdescription{The supplement gives the finite-sample and asymptotic arguments, including the analysis at label identification, the covariance extensions and the comparison with original observations.}
\end{supplement}
\fi
\begin{supplement}
\stitle{Computational supplement}
\sdescription{Python programs reproduce the figures and numerical tables, implement confidence balls, run the finite-sample simulations and verify a rational certificate for the least favorable bias lengths.}
\end{supplement}
\begin{supplement}
\stitle{Lean 4 formalization}
\sdescription{Machine-checked Lean~4 proofs of all eight main theorems, audited to depend only on the standard axioms (\texttt{propext}, \texttt{Classical.choice}, and \texttt{Quot.sound}) and replayed with \texttt{leanchecker}, are available at \url{https://github.com/youlei202/honest-confidence-balls-lean}.}
\end{supplement}

\section*{Statement on AI use}
AI tools were used to develop and check mathematical arguments concerning bias profiles, label identification and transfer to original observations. They were also used to prepare the numerical programs and figures and to draft and edit the text. Every main-text theorem has been independently verified in Lean~4 \cite{leanproofs}.

\ifdefined%
  \clearpage
  \renewcommand{\contentsname}{Contents of the appendix}%
  \setcounter{section}{0}%
  \setcounter{subsection}{0}%
  \setcounter{theorem}{0}%
  \setcounter{equation}{0}%
  \setcounter{figure}{0}%
  \setcounter{table}{0}%
  \clearpage
  \renewcommand{\contentsname}{Contents of the appendix}%
  \setcounter{section}{0}%
  \setcounter{subsection}{0}%
  \setcounter{theorem}{0}%
  \setcounter{equation}{0}%
  \setcounter{figure}{0}%
  \setcounter{table}{0}%

\fi

\bibliographystyle{spr-ims-number}
\bibliography{references}

\end{document}